\documentclass{amsart}
\usepackage[english]{babel}
\usepackage{amssymb,amsmath,amsfonts,amsthm,epsfig,amscd}
\usepackage[usenames,dvipsnames]{xcolor}
\usepackage[bookmarksopen,bookmarksdepth=2]{hyperref}
\hypersetup{colorlinks=true,citecolor=NavyBlue,linkcolor=BrickRed,urlcolor=Green} 
\usepackage[font=footnotesize,labelfont=bf]{caption}
\usepackage[mathscr]{eucal}
\usepackage{mathrsfs,calligra}
\usepackage{tikz}
\usepackage{tikz-cd}
\usepackage{tikzsymbols} 
\usepackage{adjustbox}
\usepackage{graphicx}
\usepackage{multirow}
\usepackage{enumitem}
\usepackage{dsfont}
\usepackage{verbatim}
\usepackage{mathtools}
\usepackage{slashbox}
\usepackage{fancyhdr}
\usepackage{threeparttable}
\usepackage{microtype}
\usepackage{enumitem}
\usepackage{booktabs}
\usepackage{comment}
\DeclareUnicodeCharacter{2212}{-}

\renewcommand{\mathbb}{\mathbf}

\usepackage{stmaryrd}
\usepackage[all,cmtip,poly]{xy}
\usepackage{array}   % for \newcolumntype macro
\usepackage{relsize}

\usepackage{float}
\newcolumntype{C}{>{$}c<{$}} % math-mode version of "l" column type

\newcounter{rownumber}[table]
\renewcommand{\therownumber}{(\roman{rownumber})}
\newcolumntype{N}{>{\refstepcounter{rownumber}\therownumber}c}

\DeclareUnicodeCharacter{2212}{-}

\theoremstyle{plain}
\newtheorem{theorem}[equation]{Theorem}
\newtheorem{thm}[equation]{Theorem}
\newtheorem{prop}[equation]{Proposition}
\newtheorem{proposition}[equation]{Proposition}
\newtheorem{lem}[equation]{Lemma}
\newtheorem{lemma}[equation]{Lemma}
\newtheorem{cor}[equation]{Corollary}
\newtheorem{corollary}[equation]{Corollary}

\theoremstyle{definition}

\newtheorem{remark}[equation]{Remark}

\newtheorem{ex}[equation]{Example}

\newtheorem{defn}[equation]{Definition}
\newtheorem{definition}[equation]{Definition}

\newtheorem{hypothesis}[equation]{Hypothesis}

\numberwithin{equation}{section}
\numberwithin{figure}{subsection}

\foreach \theoremenv in {theorem, thm, prop, proposition,lemma, lem, remark, cor, corollary, sublem, fact, conj, rem, notn, ex, example, defn, hypothesis, exercise, definition} {
  \AtBeginEnvironment{\theoremenv}{%
    \setlist[enumerate,1]{label={(\roman*)}}
  }
}

\newif\iffinalrun
\finalruntrue
\iffinalrun
\else
\fi

\iffinalrun
  \newcommand{\need}[1]{}
  \newcommand{\mar}[1]{}
\else
  \newcommand{\need}[1]{{\tiny *** #1}}
  \newcommand{\mar}[1]{\marginpar{\raggedright\tiny fixme #1}}
\fi

\newcommand{\A}{\AA}
\newcommand{\C}{\CC}
\newcommand{\F}{\FF}

\newcommand{\Q}{\QQ}
\newcommand{\R}{\RR}
\newcommand{\Z}{\ZZ}

\renewcommand{\AA}{{\mathbb A}}

\newcommand{\CC}{{\mathbb C}}

\newcommand{\FF}{{\mathbb F}}
\newcommand{\GG}{{\mathbb G}}

\newcommand{\PP}{{\mathbb P}}
\newcommand{\QQ}{{\mathbb Q}}
\newcommand{\RR}{{\mathbb R}}
\renewcommand{\SS}{{\mathbb S}}

\newcommand{\ZZ}{{\mathbb Z}}

\newcommand{\bT}{\ensuremath{\mathbf{T}}}

\newcommand{\bZ}{\ensuremath{\mathbf{Z}}}

\newcommand{\cA}{{\mathcal A}}
\newcommand{\cB}{{\mathcal B}}
\newcommand{\cC}{{\mathcal C}}

\newcommand{\cF}{{\mathcal F}}
\newcommand{\cG}{{\mathcal G}}
\newcommand{\cH}{{\mathcal H}}

\newcommand{\cJ}{{\mathcal J}}
\newcommand{\cK}{{\mathcal K}}
\newcommand{\cL}{{\mathcal L}}

\newcommand{\cM}{{\mathcal M}}

\newcommand{\cO}{{\mathcal O}}
\newcommand{\cP}{{\mathcal P}}

\newcommand{\cS}{{\mathcal S}}

\newcommand{\cV}{{\mathcal V}}
\newcommand{\cW}{{\mathcal W}}
\newcommand{\cX}{{\mathcal X}}

\newcommand{\cZ}{{\mathcal Z}}

\newcommand{\frakm}{\mathfrak{m}}

\newcommand{\frakt}{\mathfrak{t}}

\newcommand{\gM}{\mathfrak{M}}

\newcommand{\gS}{\mathfrak{S}}
\newcommand{\gT}{\mathfrak{T}}

\newcommand{\Fbar}{\overline{\F}}
\newcommand{\Qbar}{\overline{\Q}}

\newcommand{\Fp}{\F_p}

\newcommand{\Fpbar}{\Fbar_p}

\newcommand{\Zp}{\Z_p}

\newcommand{\Qp}{\Q_p}

\newcommand{\Qpbar}{\Qbar_p}

\DeclareMathOperator{\End}{End}

\DeclareMathOperator{\Gal}{Gal}
\DeclareMathOperator{\GL}{GL}

\DeclareMathOperator{\Hom}{Hom}
\DeclareMathOperator{\sheafHom}{\mathcal{H}\textit{\kern -1pt{om}}\,}
\DeclareMathOperator{\relSpec}{\mathcal{S}\textit{\kern -1pt{pec}}\,}

\DeclareMathOperator{\Mat}{Mat}

\DeclareMathOperator{\ord}{ord}

\DeclareMathOperator{\Proj}{Proj}

\DeclareMathOperator{\SL}{SL}

\DeclareMathOperator{\Spec}{Spec}

\DeclareMathOperator{\Spf}{Spf}

\DeclareMathOperator{\Sym}{Sym}

\newcommand{\Frob}{\mathrm{Frob}}

\newcommand{\id}{\operatorname{id}}

\newcommand{\rhobar}{\overline{\rho}}

\newcommand{\et}{\text{\'{e}t}}

\newcommand{\into}{\hookrightarrow}
\newcommand{\onto}{\twoheadrightarrow}
\newcommand{\toisom}{\buildrel\sim\over\to}

\newcommand{\Gm}{\GG_m}

\newcommand{\<}{\langle}
\renewcommand{\>}{\rangle}

\newcommand{\BT}{\operatorname{BT}}
\newcommand{\red}{\operatorname{red}}
\newcommand{\LG}{L\mathrm{G}}
\newcommand{\LGp}{L^{+}\mathrm{G}}
\newcommand{\LGn}{L^{-}\mathrm{G}}
\newcommand{\Iw}{L^{+}\cG}
\newcommand{\LGtau}{L\mathrm{G}^{\tau}}
\newcommand{\LGbd}{L\mathrm{G}^{\mathrm{bd}, v v^{\mu}}}
 
\newcommand{\KpI}{L^{+}_1\mathrm{G}} 

\newcommand{\Kn}{L^{-}_1\mathrm{G}}

\newcommand{\Grbd}{\mathrm{Gr}_1^{\mathrm{bd}, v v^{\mu}}}

\newcommand{\Y}{Y^{\eta, \tau}}
\newcommand{\YF}{Y^{\eta, \tau}_{\F}}

\newcommand{\tldz}{\widetilde{z}}
\newcommand{\tldw}{\widetilde{w}}
\newcommand{\tldl}{\widetilde{l}}
\newcommand{\tldr}{\widetilde{r}}

\newcommand{\tldB}{\widetilde{B}}
\newcommand{\tldY}{\widetilde{Y}^{\eta, \tau}}
\newcommand{\tldZ}{\widetilde{\cZ}^{\tau}}

\newcommand{\tldYz}{\widetilde{Y}^{\eta, \tau}(\widetilde{z})}
\newcommand{\tldZz}{\widetilde{\cZ}^{\tau}(\widetilde{z})}

\newcommand{\Baj}{{Ba}_j(\widetilde{z}_j)}
\newcommand{\tldBaj}{\widetilde{Ba}_j(\widetilde{z}_j)}
\newcommand{\tldBa}{\widetilde{Ba}(\widetilde{z})}

\newcommand{\pr}{\mathrm{pr}}

\newcommand{\sigmabar}{\overline{\sigma}}
\newcommand{\JH}{\mathrm{JH}}
\newcommand{\ru}{{\underline{r}}}
\newcommand{\fc}{{\mathfrak{c}}}
\newcommand{\eps}{\varepsilon}
\newcommand{\wt}{\widetilde}
\newcommand{\cl}[1]{#1}

\usepackage{amsfonts}
\usepackage[T1]{fontenc}

\DeclareSymbolFont{eulerletters}{U}{eur}{m}{n}
\DeclareMathSymbol{\eulers}{\mathord}{eulerletters}{`s}
\DeclareMathSymbol{\eulert}{\mathord}{eulerletters}{`t}

\newcommand{\sv}{\eulers}
\newcommand{\tv}{\eulert}

\usetikzlibrary{decorations.markings}

\tikzset{
    labl/.style={anchor=south, rotate=90, inner sep=.5mm}
}

\makeatletter
\tikzcdset{
  open/.code     = {\tikzcdset{hook, circled};},
  closed/.code   = {\tikzcdset{hook, slashed};},
  circled/.code  = {\tikzcdset{markwith = {\draw (0,0) circle (.5ex);}};},
  slashed/.code  = {\tikzcdset{markwith = {\draw[-] (-.4ex,-.4ex) -- (.4ex,.4ex);}};},
  markwith/.code ={
    \pgfutil@ifundefined%
    {tikz@library@decorations.markings@loaded}%
    {\pgfutil@packageerror{tikz-cd}{You need to say %
      \string\usetikzlibrary{decorations.markings} to use arrows with markings}{}}{}%
    \pgfkeysalso{/tikz/postaction = {
      /tikz/decorate,
      /tikz/decoration={markings, mark = at position 0.4 with {#1}}}
    }
  },
}
\makeatother
\title[Towards mod $p$ local-global compatibility for partial weight one]{Towards mod $p$ local-global compatibility for partial weight one Hilbert modular forms}
\author{Kalyani Kansal}
\author{Brandon Levin}
\author{David Savitt}
\begin{document}

\begin{abstract}
Let $p\geq7$ and let $F\ne\Q$ be totally real and
unramified at $p$. Fix a place $v \mid p$.  We prove local-global compatibility at $v$ for mod $p$ Hilbert modular eigenforms of prime-to-$p$ level and weight $(k,l)$,
with $1\leq k_\tau\leq p+1$ for each $\tau: F_v \into \Qpbar$, assuming compatibility in regular weights for Hilbert and certain quaternionic
modular forms. 
% We consider irreducible Galois representations attached
% to mod $p$ Hilbert modular eigenforms of prime-to-$p$ level and weight
% $(k,l)$, with $1\leq k_\tau\leq p+1$ at every embedding
% $\tau \colon F \into \Qpbar$.
% Under a local-global compatibility hypothesis in regular
% weights for Hilbert and certain quaternionic modular forms,
% we prove that the restrictions of these representations
% to decomposition groups at places above $p$ admit
% crystalline lifts with $\tau$-labelled Hodge--Tate weights
% $(k_\tau+l_\tau-1,l_\tau)$.
% Under a stronger hypothesis, we prove a version for
% Hecke-algebra-valued representations. Adapting existing arguments, we also prove unconditional
% local-global compatibility at a place $v \mid p$ when $k_\tau=1$ for every embedding inducing $v$. 
We also obtain a Hecke-algebra-valued version of local-global compatibility 
as well as an unconditional result in the case of parallel
weight one at a place above $p$. 
Our methods give explicit descriptions of the intersections of reduced special fibers of crystalline loci of $p$-bounded Hodge types in the Emerton--Gee stack for $\GL_2$. 
% For general weights, the proof combines weight-shifting
% on modular forms and Hodge types with calculations of
% scheme-theoretic intersections in the reduced rank-two
% Emerton--Gee stack, defined over $\mathbb F_p$.
% For unramified extensions of $\Qp$ of degree at least
% two, we give explicit conditions under which the reduced
% crystalline locus of a $p$-bounded Hodge type equals
% the scheme-theoretic intersection of those for its
% weight-shifts.
% In doing so, we give an explicit description of the irreducible components in the
% intersection of two reduced crystalline
% loci of non-Steinberg $p$-bounded Hodge types, and show that it is reduced when irreducible. 
\end{abstract}
\maketitle

\tableofcontents

\section{Introduction}

\subsection{Overview}\label{sec:overview}

Let $p$ be a prime and let $F\neq \Q$ be a totally real
number field in which~$p$ is unramified. 
A fundamental problem in the $p$-adic Langlands program is to understand how the weight of an automorphic form is reflected in its associated  $p$-adic or mod $p$ Galois representation. The answer is expected to relate to the restriction to decomposition group at $p$, and so is a question of \emph{local-global compatibility} at the prime~$p$.
For example, for a complex Hilbert modular eigenform over $F$ of regular weight $(k, l) := (k_{\tau},l_{\tau})_{\tau : F\into \Qpbar} $ and level prime to $p$, a comparison with \'etale cohomology shows that the associated $p$-adic representation is crystalline  locally at~$p$ with Hodge--Tate weights $(k_\tau+l_\tau-1,l_\tau)_{\tau:F\hookrightarrow\Qpbar}$. Here \emph{regular} means that $k_{\tau} \ge 2$ for all~$\tau$.

This article studies local-global compatibility at $p$ for mod $p$ Hilbert modular forms in partial weight one, i.e., when $k_\tau = 1$ for one or more embeddings~$\tau$. If a mod~$p$ Hilbert modular eigenform $f$  of regular  weight  has a lift to a characteristic zero form of the same weight, then the observation in the previous paragraph applies to the lift of $f$. In particular, the mod $p$ Galois representation associated to $f$ has a lift that, locally at places above $p$, is crystalline with the expected Hodge--Tate weights. Notoriously, however, forms of partial weight $1$ do not lift to characteristic zero in general, and so the $p$-adic Hodge theoretic properties of their associated Galois representations must be studied in some other way, such as via congruences with forms of higher weight.

To explain the main results of this paper, we recall the framework introduced by Diamond and Sasaki \cite{DiamondSasaki} for the weight part of Serre's conjecture for partial weight~$1$ Hilbert modular forms. Following \cite[Def.~3.2.2]{DiamondSasaki}, a mod~$p$ Hilbert modular form~$f$ of weight $(k,l)$ and level prime to $p$ is a global section of the automorphic line bundle of weight $(k,l)$ on a suitable Hilbert modular scheme;\ \textit{cf.}~Definition \ref{def:HMF}. If moreover $f$ is a Hecke eigenform, then Diamond and Sasaki \cite[Thm.~6.1.1]{DiamondSasaki} associate a mod $p$ Galois representation $\bar\rho_f : G_F \to \GL_2(\Fpbar)$.
An irreducible representation $\bar\rho : G_F \to \GL_2(\Fpbar)$
is said to be \emph{geometrically modular of weight
$(k,l)$} if it arises from some mod $p$ Hilbert modular eigenform of weight $(k,l)$ and level prime to $p$ in this manner.

For each place $v \mid p$, write $\bar\rho_v$ for the restriction of $\bar\rho$ to a decomposition group at $v$. Write $\Omega_v$ for the set of embeddings $F \into \Qpbar$ inducing $v$, which we identify with the embeddings $F_v \into \Qpbar$. We say that \emph{local-global compatibility holds at the place $v \mid p$ for the weight $(k,l)$} if, for every irreducible $\rhobar : G_F \to \GL_2(\Fpbar)$ that is geometrically modular of weight $(k,l)$, $\bar\rho_v$ has a crystalline lift $\rho_v : G_{F_v} \to \GL_2(\Qpbar)$ with labelled Hodge--Tate weights $(k_\tau + l_\tau - 1,l_\tau)$ for each $\tau \in \Omega_v$.

A first remark is that local-global compatibility is not expected to hold for all weights. For example, if $F$ is a quadratic extension in which $p$ is inert, then  multiplication by a partial Hasse invariant at one of the two embeddings takes a space of mod $p$ Hilbert modular forms of weight $(2,0),(2,0)$ injectively into a space of weight $(1,0),(p+2,0)$. However, the space of mod $p$ representations of $G_{\Q_{p^2}}$ having crystalline lifts with Hodge--Tate weights $(1,0),(1,0)$ is $2$-dimensional, while the space of such representations with Hodge--Tate weights $(0,0),(p+1,0)$ is $1$-dimensional. Thus, assuming standard expectations about the realizability of local representations as restrictions of automorphic representations, there will be many representations that are geometrically modular  of weight $(1,0),(p+2,0)$ but that do not have the desired local lift with Hodge--Tate weights $(0,0),(p+1,0)$.

To state precisely what we prove in this paper, fix an isomorphism $\iota : \C \toisom \Qpbar$, thus identifying the archimedean embeddings of $F$ with the $p$-adic embeddings $\Omega_p = \cup_{v \mid p}\, \Omega_v$. For each set $\Sigma \subset \Omega_p$ of even cardinality, let~$B_{\Sigma}$ be the quaternion algebra ramified at the archimedean places corresponding to~$\Sigma$, and split elsewhere. Then one can consider spaces of mod $p$ automorphic forms on $B_{\Sigma}$, and define what it means for a representation $\bar\rho : G_F \to \GL_2(\Fpbar)$ to be geometrically $\Sigma$-modular of weight $(k,l)$ (\emph{cf}.~Definition~\ref{defn:geom-modularity}). Consequently there is a corresponding notion of $\Sigma$-local-global compatibility for each weight $(k,l)$ and place $v \mid p$, with the usual notion of local-global compatibility corresponding to the case $\Sigma = \varnothing$. Then the main theorem of this paper is as follows.

\begin{thm}[Thm.~\ref{thm:lgc-residual}]\label{thm:intro-2}
      Assume that $p \ge 7$ and suppose $v \mid p$.  Assume furthermore:
      \begin{enumerate}
          \item[$(*)$] $\Sigma$-local-global compatibility holds at $v$ for all weights $(k,l)$ 
    with $2 \le k_\tau \le p+1$ for every $\tau \in \Omega_v$ and all subsets $\Sigma \subset \Omega_v$ of cardinality $0$ or $2$.
      \end{enumerate}
Then local-global compatibility holds at $v$ for all weights $(k,l)$ 
    with $1 \le k_\tau \le p+1$ for every $\tau \in \Omega_v$.
\end{thm}

For weights $k$ satisfying $k_\tau\le p$ for all $\tau$ and
certain further restrictions, Theorem~\ref{thm:intro-2}
was also recently proved by Wiersema
(\textit{cf.}~\cite[Thm.~4.2]{Wiersema2026partial}).
%Cases of Theorem~\ref{thm:intro-2} were also recently proved by Wiersema
%(\textit{cf.}~\cite[Thm.~4.2]{Wiersema2026partial}). \mar{KK: is it misleading to suggest that hypotheses for Wiersema are somewhat different? All she uses is a subset of ours.}
The hypothesis $(*)$ was established by Siqi Yang in her Ph.D.\ thesis \cite{SYang2025geometric} in the setting of real quadratic fields (and $\Sigma = \varnothing$, the totally definite case being already known), and a proof of the general case has been announced by Deding Yang and Siqi Yang in the case where $p$ is inert in $F$, thus giving the following unconditional theorem.

\begin{thm}[Thm.~\ref{thm:lgc-residual},  \cite{DedingSiqi1,DedingSiqi2}]\label{thm:intro-main}
    Assume that $p \ge 7$. Suppose that $p$ is inert in $F$ and $v \mid p$. Local-global compatibility holds at $v$ for all weights $(k,l)$ 
    with $1 \le k_\tau \le p+1$ for every $\tau \in \Omega_v$.
\end{thm}

Since theorem is proved by combining our work with that  of  Deding Yang and Siqi Yang, the result is jointly attributed to them. We expect that with modest additional work the arguments of \cite{DedingSiqi1,DedingSiqi2} would establish Theorem~\ref{thm:intro-main} in the general case where $p$ is unramified rather than inert in~$F$.

Fix $v \mid p$, and suppose for the moment that $[F_v : \Qp] > 1$.  The basic idea underlying the proof of Theorem~\ref{thm:intro-2} is that each eigenform mod $p$ is congruent to eigenforms of various other weights. 
%\mar{BL: do we need to talk about eigensystems here? } %the same Hecke eigensystem can be shown to occur in various other weights.
Recall for example that the classical Hasse invariant, which has parallel weight $p-1$, factors as a product of \emph{partial Hasse invariants} $\mathrm{Ha}_\tau$, one for each embedding $\tau : F\into \Qpbar$, each of which has $q$-expansion~$1$. For $\tau \in \Omega_v$, write $\sigma^{-1} \tau$ for the embedding in $\Omega_v$ obtained by (pre)composing $\tau$ with geometric Frobenius on $F_v$; then the weight of $\mathrm{Ha}_\tau$ at $\tau$ is $-1$, and at $\sigma^{-1}\tau$ is~$p$. If $f$ is an eigenform of weight $(k,l)$, it follows that $\mathrm{Ha}_\tau \cdot f$ has the same eigensystem and weight $\mu_\tau(k,l)$ given by
\[ 
\begin{cases} (k_{\sigma^{-1}\tau}+p,l_{\sigma^{-1}\tau}) & \textrm{at } \sigma^{-1}\tau\\
(k_\tau-1,l_\tau) & \text{at } \tau \\
(k_{\tau'},l_{\tau'}) & \text{at } \tau' \neq \tau,\sigma^{-1}\tau.
\end{cases} \]

One similarly has \emph{partial theta operators} $\Theta_\tau$, which are Hecke-equivariant and are non-vanishing on each eigenspace, possibly after enlarging the prime-to-$p$ level. If~$f$ has weight $(k,l)$ then $\Theta_\tau f$ has  
weight $\theta_\tau(k,l)$ given by
\[ 
\begin{cases} (k_{\sigma^{-1}\tau}+p,l_{\sigma^{-1}\tau}) & \textrm{at } \sigma^{-1}\tau\\
(k_\tau+1,l_\tau-1) & \text{at } \tau \\
(k_{\tau'},l_{\tau'}) & \text{at } \tau' \neq \tau,\sigma^{-1}\tau.
\end{cases} \]

To illustrate the strategy, let $[F_v:\Qp]=2$ and $f$ be a mod $p$ eigenform of weight $(\kappa,0),(1,0)$ with $2 < \kappa < p+1$. Let $\rhobar = \rhobar_f$. 
%\mar{BL: can just use $\bar \rho_f$ from above and remove this sentence. KK: We should say $\rhobar$ because $\rhobar_v$ is defined by restricting an arbitrary rhobar to $G_{F_v}$. So if we remove rhobar here, we have to write $\rhobar_f|_{G_{F_v}}$ later.}
Denoting the first embedding by $\tau$, $\mathrm{Ha}_\tau\cdot f$
has weight $(\kappa-1,0),(p+1,0)$, while $\Theta_\tau(f)$ has weight
$(\kappa+1,-1),(p+1,0)$. 
%Multiplying $f$ by the partial Hasse invariant at the first embedding yields a form of weight $(\kappa-1,0),(p+1,0)$, while 
%applying the partial theta operator yields a form of weight $(\kappa+1,-1)$, \mar{BL: can I shorten to just $\mathrm{Ha}_{\tau} (f)$ has weight blah and $\Theta_\tau(f)$ has weight blah? ...} $(p+1,0)$, each with the same Hecke eigensystem as~$f$. 
The inequalities on $\kappa$ guarantee that both of these weights are in the domain of the hypothesis $(*)$ and so, assuming that hypothesis, we deduce that $\bar\rho_v$ has one crystalline lift with Hodge--Tate weights $(\kappa-2,0),(p,0)$, and another one with Hodge--Tate weights $(\kappa-1,-1),(p,0)$. 
If one knew that any $\bar\rho_v$ with crystalline lifts of those weights also had one of weight $(\kappa-1,0),(0,0)$, then Theorem~\ref{thm:intro-2} would follow in this case. Indeed this is true, and was established by \cite[Lem.~11.2.6]{DiamondSasaki}. The case $\kappa = 2$ can be handled similarly, except that one multiplies the full Hasse invariant rather than a partial Hasse invariant. %\mar{BL: feel like we are missing a word here}

For general fields $F_v$ and an eigenform $f$ of weight  $(k,l)$ as in the theorem, one may apply partial Hasse invariants and partial theta operators in various combinations at various embeddings, until one (hopefully) arrives at a regular weight in the domain of $(*)$. Let $\mathcal{R}$ be the set of weights obtained in this manner. To conclude, one then needs a result of the form:\ if $\bar\rho_v$ has a crystalline lift with Hodge--Tate weights corresponding to each weight in $\mathcal{R}$, then it also has a crystalline lift with Hodge--Tate weights $(k_\tau + l_\tau - 1,l_\tau)$. Part~\ref{part:local} (\S\S\ref{sec:type-thm}-\ref{sec:galois-weight-shifting}) proves very general results of this form;\ or, more precisely, determines the intersections between various crystalline loci in the special fiber of the Emerton--Gee stack of rank two  representations of $G_{F_v}$. We discuss the results of Part~\ref{part:local} in more detail in Section~\ref{sec:intro-regularizations} below.

For now, return to the example $[F_v:\Qp]=2$ and observe that our earlier discussion did not settle the cases where $\kappa = 1,p+1$. When $\kappa=p+1$,
the Hasse and theta operations give modular forms of weights
$(p,0),(p+1,0)$ and $(p+2,-1),(p+1,0)$, respectively, and
the latter is outside the domain of $(*)$. And even if local-global compatibility were available for the latter weight, these two local conditions would not
suffice to prove our theorem, because the crystalline locus of
the second weight contains the entire locus of the first. This is unfortunately a genuine limitation on the method as described so far.

 To surmount this problem, we construct an additional operation on mod~$p$ Hilbert modular forms via restriction to Goren--Oort strata, i.e., to the vanishing loci of partial Hasse invariants. Arguments of this kind also appear in Siqi Yang's thesis \cite{SYang2025geometric}.   As explained by Tian--Xiao \cite{tx} and elaborated by Micolet \cite{micolet}, each Goren--Oort divisor (associated to an embedding in $\Omega_v$) of a Hilbert modular variety is a $\mathbf{P}^1$-bundle over the special fiber of a quaternionic Shimura variety. Consider the restriction of an eigenform of weight $(k,l)$ to the vanishing locus of $\mathrm{Ha}_\tau$. If this restriction is nonzero, then by pushing forward one finds the same eigensystem in a new weight $\nu_{\tau}(k,l)$,
 %that can be used in our local arguments, 
 but this time the eigensystem is found on a quaternionic Shimura variety. It is this construction that explains the appearance of the sets $\Sigma$ in the hypothesis $(*)$. %If the restriction vanishes, then one can proceed by dividing the original eigenform by $\mathrm{Ha}_\tau$ instead. 

We must also address the case $\kappa=1$, and more generally when $k_\tau=1$ for every $\tau\in\Omega_v$
(the case of \emph{parallel weight one at $v$}), where our local arguments say nothing. However, we have the following unconditional result, valid
for arbitrary $p$.
\begin{theorem}[Theorem~\ref{thm:parallel-wt-1}]\label{thm:intro-3}
Let $v\mid p$. If $k_\tau=1$ for every
$\tau\in\Omega_v$, then local-global
compatibility at $v$ holds.
\end{theorem}

There are numerous results in this direction already in the literature but not, as far as we could tell, the statement we needed. Over $\Q$, Calegari--Geraghty
\cite[Thm.~3.11]{CalegariGeraghty}
use Wiese's ``doubling'' argument \cite{Wiese2014}
to prove local-global compatibility for $p>2$, and
Calegari--Specter \cite[Thm.~1.1]{CalegariSpecter}
prove the result for $p=2$.
Emerton--Reduzzi--Xiao
\cite[Prop.~5.3]{EmertonReduzziXiao} and
Deo--Dimitrov--Wiese \cite{DDW} adapt doubling to
Hilbert modular forms and prove local-global compatibility
at $v$ under the additional assumption that $k_\tau=1$
for all $\tau\notin\Omega_v$; see also \cite{DimitrovWiese}.
In her thesis, De Maria \cite{de2020hilbert} relaxes
this assumption, allowing these $k_\tau$ to be arbitrary
 odd integers. 

Fortunately it is possible to establish Theorem~\ref{thm:intro-3}  using existing techniques. Specifically, we combine the argument
of \cite{DDW} with a slight variant of the construction in the
proof of \cite[Thm.~10.7.1]{DiamondSasaki}.
This construction embeds the higher-weight spaces arising
in the doubling argument into the reductions modulo $p$
of integral lattices in spaces of characteristic-zero
Hilbert modular forms, with additional level only at the
places above $p$ other than $v$.
The embeddings are equivariant for the prime-to-$p$
Hecke operators and $T_v$. Part~\ref{part:global} of the paper (\S\S\ref{sec:sh-var}-\ref{sec:mainthms}) contains all of the global input that we need, as well as the proofs of the main theorems.

Finally, we close this overview by mentioning that we prove Hecke-valued versions of all of our main results, subject to a Hecke-valued version of the hypothesis $(*)$. Let~$\mathfrak m$ be a prime-to-$p$ Hecke eigensystem 
in a space of mod $p$ Hilbert modular forms of weight
$(k,l)$ and level prime to $p$. 
Assume that the associated Galois representation $\bar\rho : G_F \to \GL_2(\Fpbar)$ is irreducible, and let
$\overline{\mathbb T}$ be the image of the prime-to-$p$
Hecke algebra on this space of forms, localized at
$\mathfrak m$.
The proof of \cite[Thm.~6.1.1]{DiamondSasaki} also attaches to $\frakm$
a Galois representation
$\smash{\rho_{\mathfrak m}:G_F\to\GL_2(\overline{\mathbb T})}$,
whose reduction is $\bar\rho$ (\textit{cf.}~Theorem~\ref{thm:Hecke-valued-Galois}).

Fixing $v\mid p$,
write $\bar\rho_v$ for the restriction of $\bar\rho$
to a decomposition group at $v$, and
$\smash{R_{\bar\rho_v}^{\square}}$ for its universal
framed deformation ring.
Let $\smash{R_{\bar\rho_v}^{\mathrm{crys},(k,l)}}$
denote the reduced $p$-torsion-free quotient of
$R_{\bar\rho_v}^{\square}$ whose characteristic-zero
points parametrize crystalline lifts with labelled
Hodge--Tate weights
\[
(k_\tau+l_\tau-1,l_\tau),\qquad \tau\in\Omega_v,
\]
where as before $\Omega_v$ is the set of embeddings
$F\hookrightarrow\Qpbar$ inducing $v$.
The restriction of $\rho_{\mathfrak m}$ to the
decomposition group at $v$ induces a morphism
\[
\Spec\overline{\mathbb T}\longrightarrow
\Spec(R_{\bar\rho_v}^{\square}/p).
\]
Then we have the following.

\begin{theorem}[Theorem~\ref{thm:lgc-general-weight}]
\label{thm:hecke-intro}
Assume $p\geq7$. Fix $v \mid p$ and suppose that $1\leq k_\tau\leq p+1$ for every
$\tau \in \Omega_v$.
Suppose also that $\rho_{\mathfrak m}$ satisfies a Hecke-valued version of $(*)$ (\textit{cf.}~Hypothesis~\ref{assume:lgc-regular}). 

Then the restriction of~$\rho_{\mathfrak m}$
to the decomposition group at $v$ induces a morphism
$\Spec\overline{\mathbb T}\longrightarrow
\Spec(R_{\bar\rho_v}^{\square}/p)$
that factors through
\[
\Spec\left(R_{\bar\rho_v}^{\mathrm{crys},(k,l)}/p\right).
\]
\end{theorem}

We expect that the methods of \cite{DedingSiqi1,DedingSiqi2} could be adapted and combined with Taylor--Wiles--Kisin patching
to establish Hypothesis~\ref{assume:lgc-regular}. To be precise, the patching argument should establish the Hecke-valued version of $(*)$ under the hypothesis that \(\bar\rho|_{G_{F(\zeta_p)}}\) is irreducible. When \(\bar\rho|_{G_{F(\zeta_p)}}\) is reducible, a separate argument, analogous to \cite[Lemma 6.2(ii)]{KW1}, shows that the weights necessarily lie in the Fontaine–Laffaille range, where formal smoothness avoids the need for patching. Thus we anticipate that it should be possible to give an unconditional version of Theorem~\ref{thm:hecke-intro} as well.

\subsection{Local geometry}\label{sec:intro-regularizations}
The key geometric input to the proof of Theorem \ref{thm:intro-2} is a detailed study of the intersections between various loci in the Emerton--Gee stack of rank two $(\varphi,\Gamma)$-modules for an unramified extension $K/\Qp$ of degree $f$ (with~$K$ taken to be $F_v$ in the applications described above). Let $\cX_2$ be the rank two Emerton--Gee stack for $K$,
and write $\cX_{2,\red}$ for its reduced part. Throughout this subsection, assume that $p\ge7$ and  $f\ge2$.

For this part of the introduction, it will be more convenient to write and think in terms of Hodge--Tate weights rather than modular form weights. Index the embeddings $\tau_j : K \into \Qpbar$ by $\Z/f\Z$ so that $\sigma^{-1} \tau_j = \tau_{j+1}$, with $\tau_0$ chosen arbitrarily. Then a \emph{Hodge type} is a tuple of pairs of integers $\underline{r} = (r_{j,1},r_{j,2})_{j \in \Z/f\Z}$ with $r_{j,1} \ge r_{j,2}$. For example, as we have seen in Section~\ref{sec:overview}, the Hodge type at $v \mid p$ associated to the modular form weight $(k,l)$ is $\underline{r} = (k_{\tau_j} + l_{\tau_j} -1 , l_{\tau_j})_{j \in \Z/f\Z}$ after indexing the embeddings $\tau_j \in \Omega_v$.  

We will often write $u_j$ for the difference $r_{j,1}-r_{j,2}$, and say that a Hodge type is 
\begin{itemize}
    \item \emph{$p$-bounded} if $u_j \le p$ for all $j$, \item \emph{regular} if $u_j > 0$ for all $j$, and \item \emph{Steinberg} if $u_j = p$ for all $j$.
\end{itemize}
   Note that for the Hodge type associated to the modular form weight $(k,l)$, we have $u_j = k_{\tau_j}-1$, and so the condition $k_{\tau} \le p+1$ in Theorems~\ref{thm:intro-main} and~\ref{thm:intro-2} means that those results are  concerned with the existence of crystalline lifts of various $p$-bounded Hodge types.

For a Hodge type $\ru$,
we write $\cX^{\ru}_{\red}$ for the reduced closed
substack of $\cX_{2,\red}$ whose $\Fpbar$-points classify
continuous two-dimensional $\Fpbar$-representations
of the absolute Galois group of $K$ admitting crystalline
lifts with Hodge type $\ru$, as constructed in
\cite[Thm.~4.8.12]{EGmoduli}.  It is proved in \cite[\S4.1]{APAW} that if $\ru$ is $p$-bounded and non-Steinberg, then the locus $\cX^{\ru}_{\red}$ is irreducible of codimension $\#\{j : u_j = 0\}$ in $\cX_{2,\red}$. In particular $\cX^{\ru}_{\red}$ for a regular non-Steinberg type $\ru$ is an irreducible component of $\cX_{2,\red}$. Prototypical of the results in Part~\ref{part:local} of this paper is the following theorem, which answers a question that we raised in \cite[Rem.~5.4]{APAW}. 

\begin{theorem}\label{thm:intro-intersection}
For every $p$-bounded Hodge type $\ru$, there is a set $\mathcal{R}$ of  regular
$p$-bounded Hodge types such that
\begin{equation}\label{eq:intro-intersection}
\cX^{\ru}_{\red}
=\bigcap_{\ru' \in \mathcal{R} } \cX^{\ru'}_{\red}
\end{equation}
scheme-theoretically in $\cX_{2,\red}$.
If $\ru$ is non-Steinberg, the Hodge types in $\mathcal{R}$ can
also be chosen to be non-Steinberg.
\end{theorem}

Theorem~\ref{thm:intro-intersection} is a consequence of the much more precise
Theorem~\ref{thm:intro-local} below, as we now explain. Each of the three operations $\mu_\tau$, $\theta_\tau$, $\nu_\tau$ on modular form weights that we described in Section~\ref{sec:overview} translates directly into an operation on Hodge types. We call these \emph{elementary operations} and index them
as in \cite[Def.~1.3]{KLSposet}, which we caution differs slightly from the indexing in \cite{APAW}.  The operations are given by the table below, with weights at all embeddings other than $j,j+1$ unchanged.
\[
\begin{array}{c|c|c|c}
\text{operation}
 & \text{new pair at }j
 & \text{new pair at }j+1
 & \text{valid when}\\ \hline
\mu_j
 & (r_{j,1}-1,r_{j,2})
 & (r_{j+1,1}+p,r_{j+1,2})
 & u_j>0,\ u_{j+1}=0\\[2pt]
\theta_j
 & (r_{j,1},r_{j,2}-1)
 & (r_{j+1,1}+p,r_{j+1,2})
 & u_j<p,\ u_{j+1}=0\\[2pt]
\nu_j
 & (r_{j,1},r_{j,2}-1)
 & (r_{j+1,2}+p,r_{j+1,1})
 & u_j=0
\end{array}
\]
We say that one of these operations is \emph{valid} when the conditions in the final column are satisfied. In particular each valid operation preserves $p$-boundedness. It is proved in \cite[Cor~5.3]{APAW} that if the operation $f_j$ is valid then $\cX^{\ru}_{\red} \subset \cX^{f_j(\ru)}_{\red}$. For the operations $\mu_j$ and $\theta_j$ this is a local analogue of multiplication by partial Hasse invariants and applying partial theta operators, and this observation was the motivation for looking for a Hilbert modular realization of the operation $\nu_j$. 

A composition $w$ of elementary operations is called a
\emph{regularization operator} for~$\ru$ if each operation
is valid on the Hodge type obtained from $\ru$ by the
preceding operations. We allow the empty composition, which acts as the identity.
The resulting Hodge type $w(\ru)$ need not be regular.
By \cite[Cor.~5.3]{APAW},
$\cX^\ru_{\red}$ is a closed substack of $\cX^{w(\ru)}_{\red}$. In fact, apart from two explicit families of exceptions, the inclusion relations between the $p$-bounded crystalline loci in $\cX_{2,\red}$ are generated by the elementary operations, by  \cite[Thm.~1.10, Cor.~1.11]{KLSposet}.

We study when $\cX^\ru_{\red}$ can be recovered as the
scheme-theoretic intersection of the loci
$\smash{\cX^{w(\ru)}_{\red}}$ as $w$ ranges over a chosen
family $\mathcal{W}$ of regularization operators.
For this purpose, we introduce a notion of
\emph{transversality} for such families
(Definition~\ref{defn:transverse-weight-shifts-family}).
Each operator in the family can be equipped with a
factorization in \textit{normal form}
(Definition~\ref{defn:normal-weight-shifts}), and then
a sufficient condition for transversality is that,
for each index $j$, either at least one operator in $\mathcal{W}$ has
no factor with a subscript $j$, or else the normal 
factorization of at least one operator in $\mathcal{W}$ contains $\mu_j$
and that of another contains $\theta_j$.

\begin{theorem}[Theorem~\ref{thm:transverse-weight-shifts}]\label{thm:intro-local}
Let $\ru$ be a $p$-bounded Hodge type. Let
$\mathcal{W}$ be a transverse family of regularization
operators for $\ru$, with chosen factorizations in normal form.
Then
\[
\bigcap_{w \in \mathcal{W}} \cX^{w(\ru)}_{\red}
=\cX^\ru_{\red}
\]
scheme-theoretically, except precisely when there is
an interval $[j,j']\subset\Z$ with
\[
(u_j,\ldots,u_{j'})=
\bigl(0,\,
\underbrace{p,\ldots,p}_{\text{possibly empty}},\,
\underbrace{p-1,\ldots,p-1}_{\text{nonempty}},\,
\underbrace{1,\ldots,1}_{\text{possibly empty}},\,0\bigr)
\]
and, writing $i$ and $i'$ for the first and last indices
of the string of $p-1$'s, every chosen factorization
contains $\nu_{i-1}$ or $\theta_{i'}$ as a factor.
\end{theorem}

We remark that any $p$-bounded Hodge type $\ru$, other than the ones with $u_i = 0$ for all $i$, has a regularization operator $w$ such that $w(\ru)$ is regular and all components of $w$ have type $\mu_j$ for some $j$. Including such an operator in the family $\mathcal{W}$ rules out the exceptional case of Theorem~\ref{thm:intro-local}. 

Theorem~\ref{thm:intro-local} is the local input that we require for the proof of Theorem~\ref{thm:intro-2}. The theorem is quite flexible and can answer many related questions about intersections among the loci $\cX^{\ru}_{\red}$.
For one example, when $p \ge 7$, it can be used to recover Theorem~4.9 of Wiersema \cite{wiersema2025crystalline} and prove her Conjecture 4.12 whenever all Hodge types involved are $p$-bounded.  For another, if $u_j =0$ then, as mentioned above, we have inclusions $\cX^{\ru}_{\red} \subset \cX^{w(\ru)}_{\red}$ where $w \in \{ \mu_{j-1},\theta_{j-1},\nu_j\}$ is any valid operation. Choosing two such operations $w,w'$, it is natural to ask whether one necessarily has $\cX^{w(\ru)}_{\red}\cap\cX^{w'(\ru)}_{\red}
=\cX^\ru_{\red}$. This is answered by the following.

\begin{corollary}\label{cor:APAW-intersection}
Let $\ru$ be a $p$-bounded Hodge type.
Fix $j\in\Z/f\Z$ with $u_j = 0$, and let $w,w'$ be two distinct operations
in $\{\mu_{j-1},\theta_{j-1},\nu_j\}$, both assumed to be valid for~$\ru$.
Then
\[
\cX^{w(\ru)}_{\red}\cap\cX^{w'(\ru)}_{\red}
=\cX^\ru_{\red}
\]
scheme-theoretically, except precisely when
\[
\{w,w'\}=\{\theta_{j-1},\nu_j\}
\qquad\text{and}\qquad
u_i=p-1\quad\text{for every }i\ne j.
\]
\end{corollary}

\begin{proof}
The pair $\{w,w'\}$ is always transverse.
By Theorem~\ref{thm:transverse-weight-shifts}, equality
can fail only for $\{w,w'\}=\{\theta_{j-1},\nu_j\}$.
For this pair, the exceptional condition holds precisely
when  $i-1 = j$ and $i' = j-1$;\ in which case the exceptional interval must be $[j,j+f]$ with $u_i = p-1$ for all $i\neq j$.
\end{proof}

\begin{proof}[Proof of Theorem~\ref{thm:intro-intersection}]
  We proceed by induction
on the codimension of $\cX^\ru_{\red}$, the case of regular weights being immediate. 

It suffices to consider Hodge types $\ru$ with no
pair $(u_i,u_{i+1})=(0,p)$. Indeed, applying $\nu_i$
to such a pair replaces it by $(1,0)$ without
changing the crystalline locus (\textit{cf.}~the discussion following \cite[Prop.~1.5]{KLSposet}).
Now choose $j$ with $u_j=0$, so that $u_{j+1}<p$,
and take
\[
\{w,w'\}=
\begin{cases}
\{\mu_{j-1},\nu_j\},&u_{j-1}\ge2,\\
\{\theta_{j-1},\nu_j\},&u_{j-1}\le1.
\end{cases}
\]
Both operations are valid and  Corollary~\ref{cor:APAW-intersection} gives
$
\cX^\ru_{\red}
=
\cX^{w(\ru)}_{\red}
\cap
\cX^{w'(\ru)}_{\red}
$
scheme-theoretically. 
 Since $\cX^{w(\ru)}_{\red}$
and $\cX^{w'(\ru)}_{\red}$ have strictly smaller codimension
than $\cX^{\ru}_{\red}$ and both are non-Steinberg,  the induction
hypothesis applies to both of them, and the result follows.
\end{proof}

To close this introduction, we outline the contents of \S\S\ref{sec:type-thm}-\ref{sec:galois-weight-shifting} and in doing so we say a few words about the proof of Theorem~\ref{thm:intro-local}. 

In the discussion that follows, fix a pair of 
non-Steinberg $p$-bounded Hodge types  $\ru,\ru'$ such that
$\smash{\cX^\ru_{\red}\cap\cX^{\ru'}_{\red}\ne\varnothing}$.
To study this intersection, we use local charts of the kind
first considered by Le Hung--M\'ezard--Morra \cite{lhmm} in their study of tamely
potentially Barsotti--Tate deformation rings, and subsequently
employed by the first author and Savoie \cite{KS24} to study irreducible components
of $\cX_{2,\red}$.
For a fixed non-scalar tame type, these charts cover
the reduced special fiber of the corresponding tamely
potentially Barsotti--Tate stack, which is a closed substack
of $\cX_{2,\red}$.

Apart from a short list of explicit exceptions, the results of \S\ref{sec:type-thm} allow us to produce a pair of non-scalar tame types $\tau,\tau'$ such that $\cX^{\ru}_{\red}$ and $\cX^{\ru'}_{\red}$ are contained in the reduced special fibers of the tamely potentially Barsotti--Tate stacks of type $\tau$ and~$\tau'$ respectively, and $\tau$ and $\tau'$ are ``not too far apart'' in a precise sense (for example generically one can even take $\tau = \tau'$);\ see Theorem~\ref{thm:types-final} for the exact statement.

Our choice of $\tau,\tau'$ allows us to describe the
two loci in a common ambient space and compute their
intersection locally. This is carried out in \S\S\ref{sec:charts-classes}-\ref{sec:2-type}. Remark~\ref{rmk:std-z} shows that the charts analyzed
in Sections~\ref{sec:1-type} and~\ref{sec:2-type}
suffice to cover the intersection in the smooth topology. Our main results in these sections give explicit descriptions
and a combinatorial parametrization of the irreducible
components of the intersections
(Theorems~\ref{thm:irred-comp}, \ref{prop:cyclic-intersections},
\ref{thm:twotypes-irred-comp}, and~\ref{thm:global-components}).
In the exceptional cases, where the construction of
\S\ref{sec:type-thm} does not yield a suitable pair of
non-scalar tame types, we show that the intersection is reduced and irreducible
(Theorem~\ref{thm:locked-pair-reduced}).
These detailed descriptions of scheme-theoretic intersections,
which we expect to have further applications to local-global
compatibility, also yield the following geometric consequence.

%\mar{KK: change to ``consequence'' of main result.}

\begin{theorem}\label{thm:intro-irred-intersection-reduced}
Let $\ru,\ru'$ be non-Steinberg $p$-bounded Hodge types.
If the scheme-theoretic intersection
$\cX^\ru_{\red}\cap\cX^{\ru'}_{\red}$ is irreducible,
then it is reduced.
\end{theorem}

Indeed, when suitable tame types $\tau$ and $\tau'$ can be chosen, the pullbacks of the intersection
to the charts of \S\ref{sec:charts-classes} are open subschemes
of a $\GL_2^f$-torsor over the intersection.
Since the intersection is  assumed to be irreducible, every nonempty
pullback is irreducible.
Reducedness in the pullback then follows from the
product decomposition \eqref{eq:Zproduct} and
Theorems~\ref{thm:irreducible1},
\ref{prop:cyclic-intersections},
\ref{thm:key-flip}\textup{(ii)}
and~\ref{thm:twotypes-irred-comp}. Theorem~\ref{thm:intro-irred-intersection-reduced} then 
follows by descent along the smooth cover.

% In  all cases, we give explicit descriptions and a combinatorial
% parametrization of the irreducible components of the
% intersections; see
% Theorems~\ref{thm:irred-comp},
% \ref{prop:cyclic-intersections}, \ref{thm:twotypes-irred-comp}, and ~\ref{thm:global-components}.

In Section~\ref{sec:class-HT}, we provide a dictionary between some of the combinatorial data of
\S\ref{sec:type-thm} and the  language of \cite{KS24}. Finally, Section~\ref{sec:galois-weight-shifting} contains the proof of Theorem~\ref{thm:intro-local} and our other main local results.

\subsection*{Methodology}

Our work on this project began in earnest in late 2023. 
Before large language models (LLMs) were used
in this project, a large part of the paper had already
been drafted in a rough form, and all the main theorems were known to the authors. We have used LLMs systematically to proofread the entire paper, point out errors, and check references.

We obtained substantive mathematical assistance from LLMs at the following points:
\begin{itemize}
    \item The first proof of Theorem~\ref{thm:types-genuine} was provided by an LLM. Our subsequent attempts to understand that proof led to conceptual improvements in the argument, and then to stronger results (Theorem~\ref{thm:types-final}). The exposition in \S\ref{sec:type-thm} is entirely ours. 

    \item Most of the results in \S\ref{sec:class-HT} were first proved by us, but the original proofs were much more complicated than what we present here, and some statements were weaker. Once the arguments in \S\ref{sec:type-thm} were available it was evident that they could be used to systematize the statements and simplify the arguments in \S\ref{sec:class-HT}. We used an LLM in that process.

    \item The treatment of scalar types in
\S\ref{subsec:scalar-presentations} and in the proof of Theorem~\ref{thm:transverse-weight-shifts} originated with LLMs.

   \item The argument in \S\ref{subsec:parallel-wt-one} was suggested by us, but LLMs played a substantial role
in interpreting the relevant literature and working out
details of the proof.

  \item Prior to making a first version of this article public, we prompted an LLM to review the paper for unnecessary hypotheses that might be removed. It suggested a strengthening of Theorem~\ref{thm:aut-nu} which in turn allowed us to remove a superfluous hypothesis from Theorem~\ref{thm:lgc-general-weight} without changing any other arguments.
\end{itemize}

\subsection*{Acknowledgements} 
K.K.\ is deeply indebted to George Boxer, Ana Caraiani and Toby Gee
 for numerous helpful discussions. 
She also thanks Fred Diamond and Shu Sasaki for useful
conversations. 
The three of us are grateful to George Boxer who, when we were looking for an automorphic interpretation of the $\nu_j$ operator, suggested that we look at restrictions to
Goren--Oort strata and the paper of \cite{tx}. 
We thank Vincent Pilloni for suggesting that
we include the Hecke-valued versions of our main results, and Deding Yang and Siqi Yang for sharing their
results with us.

K.K.\ was supported by the  Chapman
Fellowship at Imperial College London. B.L.\ was supported by National Science
Foundation grant DMS-2237237. D.S.\ was supported by National
Science Foundation grant DMS-1952566 and received travel
support from the Simons Foundation.

% K.K.\ is indebted to George Boxer, Ana Caraiani and Toby Gee for numerous helpful discussions, and especially to Boxer for the suggestion to look for the operation $\nu_j$ in restrictions to Goren--Oort strata and the paper of \cite{tx}.\mar{KK: I should also thank Fred Diamond and Shu Sasaki, and we should all  thank Deding and Siqi. DS: Mention also your Chapman Fellowship?} B.L.\ was supported by National Science Foundation grant DMS-2237237. D.S.\ was supported by National Science Foundation grant DMS-1952566 and by travel support from the Simons Foundation. We thank Vincent Pilloni for suggesting that we include the Hecke-valued versions of our main results.

\section{Notation and conventions}\label{sec:notation}

Throughout this paper we use notation and conventions as in the papers \cite{KS24,APAW}, which in turn follow the notation in the series of papers \cite{cegsA,cegsB,cegsC}. Parts of this section are quoted verbatim from \cite{APAW}.

\subsection{Fields.}\label{sec:fields} Let $p$ be a prime number (in \S\ref{sec:notation:HT},
we will impose $p>2$ for the remainder of this section). Throughout the paper we fix $K/\Qp$, an unramified extension of $\Qp$ of degree $f$ with uniformizer $\pi$ and residue field $k$. Let $L$ denote the unramified quadratic extension of $K$, with residue field $\ell$. 

We also fix an algebraic closure $\Qpbar$ of $\Qp$, with residue field $\Fpbar$. Our representations of the Galois group $G_K$ will have coefficients in these fields. Let $E$ be a finite extension of $\Qp$ contained in $\Qpbar$, with ring of integers $\cO$, uniformizer $\varpi$, and residue field $\F$.

The value of the integer $f'$ will change depending on the context, but will always be either $f$ or $2f$. In any such context we set $e' = p^{f'} - 1$, and  choose $\pi'$ such that $(\pi')^{e'} = \pi$. If $f' = f$ we take $K' = K(\pi')$, while if $f' = 2f$ we take $K' = L(\pi')$. Let~$k'$ be the residue field of $K'$. For all $g \in G_K$ we set $h(g) = g(\pi')/\pi' \in \mu_{e'}(K')$.  Thus $e', \pi', K', k', h$ all depend on $f'$, which will allow us to write a number of statements in a more uniform manner. In any case $K'$ is a finite tamely ramified Galois extension of~$K$ with absolute inertial degree $f'$. We always assume that $E$ is sufficiently large in the sense that all embeddings $K' \into \Qpbar$ have image in~$E$. If $f' = 2f$ we let $\mathfrak{c} \in \Gal(K'/K)$ denote the unique nontrivial element fixing $\pi'$.

\subsection{Embeddings and fundamental characters} Since $K/\Qp$ is unramified we can (and do) identify the embeddings $K \into \Qpbar$ with embeddings $k \into \Fpbar$. We fix some embedding $\kappa_0 : k \into \Fpbar$ and recursively label the remaining embeddings by elements of $\Z/f\Z$ by taking $\kappa_{i+1}^p = \kappa_i$.

 Let $\kappa'_0 : \ell \into \Fpbar$ be a fixed extension of $\kappa_0$  to $\ell$. Recursively label the embeddings $\ell \into \Fpbar$ by elements of $\Z/2f\Z$ by taking $(\kappa'_{i+1})^{p} = \kappa'_i$.

Let $f' = f$. Identifying $\mu_{e'}(K')$ with $\mu_{e'}(k')$, we define fundamental characters $\omega_i$ of level
$f$ by setting $$\omega_i = \kappa_i \circ h\colon I_K \to \Fpbar^\times$$  for
     each $i \in \Z/f\Z$ (\emph{cf.}~\cite[Lem.~1.4.1]{cegsC} and the discussion following). 
Next take $f' = 2f$,  and define  fundamental characters $\omega'_i$ of level
$2f$ by setting $$\omega'_i = \kappa'_i \circ h \colon I_K \to \Fpbar^\times$$  for
     each $i \in \Z/2f\Z$. (Recall that, as explained in \S\ref{sec:fields},~the meaning of $h$ in each of the two previous sentences depends on $f'$.)  Let $\smash{\widetilde{\omega}_i : I_K \to \Qpbar^{\times}}$ denote the multiplicative lift of $\omega_i$, and similarly for $\smash{\widetilde{\omega}'_i}$.

For integers $a,b$ we will sometimes write intervals $[a,b]$ and ordered lists
$a,\ldots,b$ of elements of $\Z/f\Z$. This notation means to take the corresponding set or list of integers and reduce each of them modulo $f$; in particular if $a>b$, this is an empty set or list.

\subsection{Hodge types}\label{sec:notation:HT} Hodge--Tate weights are normalized so that the cyclotomic character has all Hodge--Tate weights equal to $-1$.  We normalize local class field theory so that uniformizers correspond to geometric Frobenius elements.

\begin{defn}\label{def:hodge type}
A \emph{Hodge type} of rank $2$ is a tuple of integers $ \ru = \{r_{i,j}\}_{\kappa_i: K \into E, 1 \le j \le 2}$ with $r_{i,1} \ge r_{i,2}$ for all $i$.
We say that the Hodge type~$\ru$ is 
\begin{itemize}
\item \textit{$p$-bounded} if $r_{i,1} - r_{i,2} \leq p$ for all $i$, 
\item \textit{Steinberg} if  $r_{i,1} - r_{i,2} = p$ for all $i$, and 
\item \textit{regular} if $r_{i,1} - r_{i,2} > 0$ for all $i$. \end{itemize} 
\end{defn}
We say that the Hodge type $\ru$ is irregular at $i$
if $r_{i,1}-r_{i,2} = 0$, and regular otherwise.
Let $\cX_{2}$ be the Emerton--Gee stack of rank $2$ $(\varphi,\Gamma)$-modules over $K$ with $\cO$-coefficients, and $\cX^\ru \subset \cX_2$ the closed substack corresponding to crystalline representations with Hodge type $\ru$ \cite[Thm.~4.8.12]{EGmoduli}.
We write $\cX_{2,\red}$, $\cX^\ru_{\red}$ for the underlying reduced substacks of $\cX_2$ and $\cX^\ru$ respectively.

For the remainder of this section, assume $p>2$.

If the Hodge type $\ru$ is $p$-bounded and non-Steinberg then $\cX^{\ru}_{\red}$ is irreducible, by \cite[Cor.~4.19]{APAW}. The codimension of $\cX^{\ru}_{\red}$ in $\cX_{2,\red}$ is $\#\{i : r_{i,1} = r_{i,2}\}$;\ in particular if  $\ru$ is also regular then $\cX^{\ru}_{\red}$ is an irreducible component  of $\cX_{2,\red}$.

\subsection{Serre weights}
A \emph{Serre weight} is an irreducible $\Fpbar$-representation of $\GL_2(k)$. Each Serre weight has the form 
\[\sigma_{\vec{\tv},\vec{\sv}}=\otimes_{j=0}^{f-1} (\det {}^{\tv_j} \Sym^{\sv_j} k^2) \otimes_{k,\kappa_j} \Fpbar\]
for integers $\tv_j$ and integers $0 \leq \sv_j \leq p-1$. If we furthermore assume that $0 \leq \tv_j \leq p-1$  and not all $\tv_j$ are $p-1$, each Serre weight  has a unique representation as one of the  $\sigma_{\vec{\tv},\vec{\sv}}$'s. The Serre weight $\sigma_{\vec{\tv},\vec{\sv}}$ is \emph{Steinberg} if $\sv_j = p-1$ for all $j$, and \emph{non-Steinberg} otherwise.

To each representation $\rhobar : G_K \to \GL_2(\Fpbar)$ one associates a set $W(\rhobar)$ of Serre weights. In our conventions, we have $\sigma_{\vec{\tv},\vec{\sv}} \in W(\rhobar)$ if and only if $\rhobar$ has a crystalline lift with Hodge--Tate weights $\{-\sv_j-\tv_j,1-\tv_j\}$ for the embedding $\kappa_j$ (\emph{cf.}~\cite[Def.~A.3]{cegsC}). The Hodge type $\ru = (1-\tv_j,-\sv_j-\tv_j)_j$ is $p$-bounded and regular, and we write $\cZ(\sigma_{\vec{\tv},\vec{\sv}})$ for $\cX^{\ru}_{\red}$, so that $\sigma \in W(\rhobar)$ if and only if $\rhobar \in \cZ(\sigma)$. If $\sigma$ is non-Steinberg then we set $\cX(\sigma) = \cZ(\sigma)$, the irreducible component of $\cX_{2,\red}$ labelled by $\sigma$.  If $\sigma=\sigma_{\vec{\tv},(p-1,\ldots,p-1)}$ is Steinberg,
then $\cZ(\sigma)$ has two irreducible components, one 
labelled by a character and the other denoted $\cX(\sigma)$.
More precisely,
\begin{equation}\label{eq:steinberg-crystalline-locus}
\cZ(\sigma)
=
\cX(\sigma_{\vec{\tv},(0,\ldots,0)})\cup\cX(\sigma),
\end{equation}
where the union is reduced \cite[Thm.~1.2]{cegsA}.

We can also reverse the above construction to associate a Serre weight to a Hodge type.
For a regular $p$-bounded Hodge type $\ru$, set
$\sigma(\ru)=\sigma_{\vec{\tv},\vec{\sv}}$, where
$\tv_i=1-r_{i,1}$ and $\sv_i=r_{i,1}-r_{i,2}-1$. 
The map $\ru \mapsto \sigma(\ru)$ is not injective, but the differences
$r_{i,1}-r_{i,2}=\sv_i+1$ depend only on $\sigma(\ru)$. By the preceding discussion, the locus $\cX^\ru_{\red}$ also depends
only on $\sigma(\ru)$.

Suppose $\rhobar$ is semisimple. Then the set of Serre weights $W(\rhobar)$ has the following explicit description.

\begin{defn}\label{def:profile}
We say that a set $J$ is a \emph{profile} if either 
\begin{itemize}
    \item $J \subset \Z/f\Z$ is any subset;\ or
    \item $J \subset \Z/2f\Z$, and for all $i$ we have $i \in J$ if and only if $i+f \not\in J$.
\end{itemize}
\end{defn}

If $\sigma = \sigma_{\vec{\tv},\vec{\sv}}$, write $\chi = \prod_{i \in \Z/f\Z} \omega_i^{\tv_i-1}$. For each profile $J \subset \Z/f\Z$ we define
\[ \rhobar(\sigma, J) = \chi \otimes \left( \prod_{i \in J} \omega_i^{\sv_i + 1} \oplus \prod_{i \in J^c} \omega_i^{\sv_i+1} \right), \]
while for each profile $J \subset \Z/2f\Z$ we define
\[ \rhobar(\sigma, J) = \chi \otimes \left( \prod_{i \in J} (\omega'_i)^{\sv_i + 1} \oplus \prod_{i \in J^c} (\omega'_i)^{\sv_i+1} \right), \]
with the notation  $\sv_i$ extended to $i \in \Z/f'\Z$ periodically modulo $f$.

If $\rhobar$ is split we take $f' = f$, while if $\rhobar$ is irreducible we take $f' = 2f$, and then in either case we have
\begin{equation}\label{eq:W_explicit}
 W(\rhobar) = \{ \sigma : \rhobar|_{I_K} \cong \rhobar(\sigma,J) \text{ for some profile } J \subset \Z/f'\Z \}.
 \end{equation}

\begin{remark}\label{rem:same-f}
  Suppose $\rhobar|_{I_K}$ is non-scalar. If $J$ is a profile and $\rhobar|_{I_K} \cong \rhobar(\sigma,J)$ then  either $\rhobar$ is split and $J \subset \Z/f\Z$, or else $\rhobar$ is irreducible and $J \subset \Z/2f\Z$. 

  If on the other hand $\rhobar|_{I_K}$ is scalar, then it does happen that $\rhobar|_{I_K} \cong \rhobar(\sigma,J)$ with $J \subset \Z/2f\Z$. But for each such $\sigma$, there is also a witness $\rhobar|_{I_K} \cong \rhobar(\sigma,J')$ with $J' \subset \Z/f\Z$, and for this reason the description \eqref{eq:W_explicit} remains correct in the scalar case;\ see the discussion in the last paragraph of \cite[Example~7.1.7]{GHS}.
\end{remark}

\subsection{Virtual Serre weights}\label{sec:virtual}

A \emph{virtual} Serre weight is a \emph{symbol}
\[\sigma_{\vec{\tv},\vec{\sv}}=\otimes_{j=0}^{f-1} (\det {}^{\tv_j} \Sym^{\sv_j} k^2) \otimes_{k,\kappa_j} \Fpbar\]
for integers $\tv_j$ and integers $\sv_j \in [-1,p-1]$;\ that is, we now allow $\sv_j = -1$.  We identify two virtual Serre weights $\sigma_{\vec{\tv},\vec{\sv}}$, $\sigma_{\vec{\tv}\,{}',\vec{\sv}\,{}'}$ if $\vec{\sv} = \vec{\sv}\,{}'$ and if $\vec{\tv},\vec{\tv}\,{}'$ give the same determinantal twist. 
The Hodge type $\ru = (1-\tv_j,-\sv_j-\tv_j)_j$ is $p$-bounded but now possibly irregular.  We extend the notation $\cX(\sigma_{\vec{\tv},\vec{\sv}})$ and $\cZ(\sigma_{\vec{\tv},\vec{\sv}})$ to virtual Serre weights by setting 
$\cX(\sigma_{\vec{\tv},\vec{\sv}}) = \cZ(\sigma_{\vec{\tv},\vec{\sv}}) = \cX^{\ru}_{\red}$ if some $\sv_j = -1$. 
The same construction as in the regular case associates a virtual Serre weight
$\sigma(\ru)$ to any $p$-bounded Hodge type $\ru$,
and we define its Hodge--Tate weight differences as above. 
Let $W'(\rhobar)$ be the set of virtual Serre weights~$\sigma$ such that $\rhobar \in \cZ(\sigma)$. If $\rhobar$ is semisimple then we have the identical formula
\begin{equation}\label{eq:W_prime_explicit}
 W'(\rhobar) = \{ \sigma \textrm{ virtual}: \rhobar|_{I_K} \cong \rhobar(\sigma,J) \text{ for some profile } J \subset \Z/f'\Z \},
 \end{equation}
using \cite[Ch.~5, Cor.~2.7]{HWThesis} to address the issue raised in Remark~\ref{rem:same-f}. 

We identify a Serre weight with the corresponding virtual Serre weight in the obvious manner. A virtual Serre weight with $\sv_j \ge 0$ for all $j$ is a \emph{true} Serre weight.

\subsection{Tame types.}\label{sec:tame-types} Throughout the paper we write $\tau$ for a tame inertial type $I_K \to \GL_2(\cO)$. Such a representation is of the form $\tau
\simeq \eta \oplus \eta'$, and we say that $\tau$ is a \emph{principal series
  type} if 
$\eta,\eta'$ both extend to characters of $G_K$. Otherwise,
$\eta'=\eta^q$ with $q=p^f$, and $\eta$ extends to a character of~$G_L$. In this case we say
that~$\tau$ is a \emph{cuspidal type}.

\subsection{Inertial local Langlands and Serre weights}\label{sec:ill-sw}

Henniart's appendix to \cite{breuil-mezard}
associates a finite dimensional irreducible $E$-representation $\sigma(\tau)$ of
$\GL_2(\cO_K)$ to each inertial type $\tau$; we refer to this association as the {\em
  inertial local Langlands correspondence}. The reduction modulo $p$ of $\sigma(\tau)$ is not well-defined, but the Jordan--H\"older factors of its semisimplification $\sigmabar(\tau)$ are. We normalize the inertial local Langlands correspondence 
  as in \cite[\S1.4]{cegsC}, 
  so that $\rhobar$ has a potentially Barsotti--Tate lift of $\tau$ if and only if 
  $W(\rhobar)$ contains at least one Jordan--H\"older factor of the reduction mod $p$ of  $\sigma(\tau)$  by \cite[Lem~A.5]{cegsC}.

We now give an explicit description of the Jordan--H\"older factors of the reduction mod $p$ of  $\sigma(\tau)$, following  the recipe from \cite[Appendix~A]{cegsC}. Assume $\tau = \eta \oplus \eta'$ to be a non-scalar tame type, with equality rather than isomorphism here indicating that we have fixed an ordering of the two characters comprising $\tau$.
We take
\begin{align*}
f':=\begin{cases}
f &\text{ if } \tau \text{ is principal series}\\
2f &\text{ if } \tau \text{ is cuspidal.}
\end{cases}
\end{align*}

We define $0 \le \gamma_i \le p-1$ (for $i \in \Z/2f\Z$) 
to be the unique integers such that 
\begin{equation}\label{eq:gamma_i} \eta (\eta')^{-1} = \prod_{i=0}^{2f-1}
(\widetilde{\omega}'_{i})^{\gamma_i} 
\end{equation}
and such that not all $\gamma_i$ are $p-1$.
Observe in the cuspidal case  that $\gamma_i + \gamma_{i+f} = p-1$, while $\gamma_i = \gamma_{i+f}$ in the principal series case. In either case $\gamma_i$ is well-defined on $\Z/f'\Z$.

 For each profile $J \subset \Z/f'\Z$, we define tuples of integers $(\sv_{J, i})_i$ and $(\tv_{J,i})_i$ indexed by $\Z/f'\Z$, as follows. 
\begin{align}\label{def:s_J}
&\sv_{J, i} := \begin{cases}
p-1-\gamma_i - \delta_{J^{c}}(i) &\text{ if } i-1\in J, \\
\gamma_i - \delta_J(i) &\text{ if } i-1 \not\in J.
\end{cases}\\ \label{def:t_J}
&\tv_{J, i} := \begin{cases}
\gamma_i + \delta_{J^{c}}(i) \hspace{1.25cm}&\text{ if } i-1\in J, \\
0 \hspace{1.25cm}&\text{ if } i-1 \not\in J.
\end{cases}
\end{align}
Note that $\sv_{J, i} \in [-1,p-1]$, $\tv_{J, i} \in [0,p]$, and $\sv_{J, i}$ is $f$-periodic.    Define  $S^{\tau}(J) := \{i \in \Z/f\Z \,|\, \sv_{J, i} = -1\}$
and take $\cP_{\tau}$ to be the set of profiles $J \subset \Z/f'\Z$ such that $S^{\tau}(J)$ is empty.

In the principal series case define $\Theta_J : k^{\times} \to \F^\times$ to be the character $\eta' \otimes \prod_{i \in \Z/f\Z} (\kappa_i)^{\tv_{J, i}}.$
In the cuspidal case define
$\Theta_J: k^{\times} \to \F^\times$ to be the unique character such that
\begin{equation}\label{def:theta_J} \Theta_J \circ \mathrm{N}_{k'/k} = \eta' \otimes \prod_{i \in \Z/f'\Z} (\kappa'_i)^{\tv_{J, i}}.\end{equation}
Here we regard $\eta'$ as a character of $(k')^\times$ via the Artin map for $L$, and $\mathrm{N}_{k'/k}$ denotes the norm map. (It is true, but not obvious, that the right-hand side of \eqref{def:theta_J} factors through $\mathrm{N}_{k'/k}$.)

We extend this notation to scalar types $\tau=\eta\oplus\eta$
by taking $f'=f$ and $\gamma_i=0$ for all $i$, and retaining
the preceding formulas for $\sv_{J,i}$, $\tv_{J,i}$ and
$\Theta_J$ for every profile $J\subset\Z/f\Z$.
In this case we set $\cP_\tau=\{\varnothing\}$.

\begin{defn}\label{defn:def-of-sigmabar_J}

Then for each $J \in \cP_{\tau}$, we define
\[ \sigma(\tau)_J = ({\Theta}_J \circ \det) \otimes  \bigotimes_{i \in \Z/f\Z} (\Sym^{\sv_{J,i}} k^2) \otimes_{k, \kappa_i} \Fpbar,\] 
and write
\[ \JH(\sigmabar(\tau)) = \{ \sigma(\tau)_J : J \in \cP_\tau \}. \]
\end{defn}

\begin{thm}\label{thm:JH}
The set of Jordan--H\"older factors of the reduction mod $p$ of $\sigma(\tau)$ is precisely $\JH(\sigmabar(\tau))$.
\end{thm}

Finally if $J \subset \Z/f'\Z$ is \emph{any} profile, we can define a \emph{virtual} Serre weight $\sigma(\tau)_J$ by exactly the same formula as in Definition~\ref{defn:def-of-sigmabar_J}, and we write $\JH'(\sigmabar(\tau))$ for the set of these virtual Serre weights. Thus $\JH(\sigmabar(\tau))$ is identified as a subset of $\JH'(\sigmabar(\tau))$ in the obvious manner.

\subsection{Presentations}

Let $W = \{ \id, w_0 \}$ be the Weyl group of $\GL_2$. Choose elements $s_i \in W$ for $i \in \Z/f\Z$, and take $f' = \ord(s_0 \cdots s_{f-1}) \cdot f$. Set $\widetilde\omega = \widetilde\omega_0$ if $f' = f$, and $\widetilde\omega = \widetilde\omega'_0$ if $f' = 2f$.

Let $W$ act on $\Z^2$ by permuting entries. For $\mu = (\mu_i)_{i \in \Z/f\Z}$ a collection of pairs in $\Z^2$ we define a type $\tau(s,\mu)$ by the formula
\[ \tau(s,\mu) \cong \left(\sum_{i=0}^{f'-1} (s_0 s_1 \cdots s_{i-1})(\mu_i) \cdot  p^{f'-i}\right)(\widetilde\omega), \]
extending the collection $(\mu_i)$ $f$-periodically to $\Z/2f\Z$ when $f'=2f$.
Here the notation $(a,b)(\widetilde\omega)$ means the type $\widetilde\omega^a \oplus \widetilde\omega^b,$ so that the type $\tau(s,\mu)$ naturally comes with an ordering of its two characters. We say that $(s,\mu)$ is a \emph{presentation} of the type $\tau(s,\mu)$.

Write $\alpha^\vee(\mu_i) = \mu_{i,1} - \mu_{i,2}.$

\begin{defn}\label{def:small-pres}
  Suppose $p \ge 7$. We say that the presentation $(s,\mu)$ is \emph{small} if:
  \begin{enumerate}
    \item $0 \le \alpha^\vee(\mu_i) \le \tfrac{p+1}{2}$ for all $i$, and
    \item if $\alpha^\vee(\mu_i) = 0$ then $s_i  = \id$.
  \end{enumerate}
\end{defn}

The restriction to $p \ge 7$ is discussed in Remark~\ref{rem:p7} below.

\begin{remark}\label{rem:twist-pres}
 Replacing $\mu_0$ with $(\mu_{0,1} + a,\mu_{0,2}+a)$ for some $a \in \Z$ twists the type $\tau$ by $\widetilde\omega_0^a$ without altering $\alpha^\vee(\mu_i)$ for any $i$ (and so without changing whether or not the presentation is small). 
\end{remark}

\subsection{Comparison with stacks of Breuil--Kisin modules in \texorpdfstring{\cite{KS24}}{[KS]}}\label{sec:BK-compare}
Assume throughout this subsection that $\tau$ is non-scalar. Let $\cX^{\tau,\BT}$ be the Emerton--Gee stack of rank two $(\varphi,\Gamma)$-modules over $K$ with $\cO$-coefficients corresponding to potentially Barsotti--Tate representations of type $\tau$, and $\cX^{\tau,\BT}_{\red}$ its reduced special fiber. Fix an ordering $\tau = \eta \oplus \eta'$, and define $\sigma := \sigma(\tau)_J$ with respect to this ordering. Then there is an inclusion $\cX(\sigma) \subset \cX^{\tau,\BT}_{\red}$, and one of the major goals of the first part of this paper is to study the geometry of $\cX(\sigma)$, by means of this inclusion, for carefully chosen tame types $\tau$ that will be constructed in \S\ref{sec:type-thm}.

However, it is often easier to compute with the stacks of Breuil--Kisin modules and \'etale $\varphi$-modules with tame descent data defined in the series of papers \cite{cegsA,cegsB,cegsC}. Theorem~4.5 of \cite{APAW} describes an isomorphism $h^{\tau} : \cX^{\tau,\BT} \toisom \cZ^\tau$, where $\cZ^\tau$ is a stack of \'etale $\varphi$-modules with tame descent data, and which for complete local Noetherian $\cO$-algebras is given by the identity on the underlying Galois representations. It follows from this, and Theorem~4.17 of \emph{loc.\ cit.}\, that $h^{\tau}$ induces an isomorphism $\cX(\sigma) \toisom \cZ^\tau(J)$ (where the latter is our notation, and that of \cite{APAW}, for the stack denoted $\overline{\cZ}(J)$ in \cite[\S5]{cegsC}). Thus we may identify the inclusion $\cX(\sigma) \subset \cX^{\tau,\BT}_{\red}$ with the inclusion $\cZ^{\tau}(J) \subset \cZ^{\tau}_{\red}$. The stack $\cZ^{\tau}(J)$ is the scheme-theoretic image (in $\cZ^\tau_{\red}$, say) of a stack of Breuil--Kisin modules $\cC^{\tau}(J)$ with tame descent data of type $\tau$ (in the terminology of \cite{cegsC}, and denoted $\overline{\cC}(J)$ there).

In the notation and conventions of \cite[\S2.2]{KS24},
the stack called  $\cC^{\tau,\BT,1}$ in \cite{cegsA} is denoted by $Y_{\F}^{\eta,\tau}$ (\textit{cf}.~\cite[Rem~2.6]{KS24}).  (Here the superscript $\eta$ in the notation of \cite{KS24}
denotes the tuple with value $(1,0)$ at every embedding.)
By \cite[Thm.~2.7]{KS24}, the irreducible components
of this stack are indexed by tuples of symbols
$S=(S_i)_{i\in\Z/f\Z}\in\{L,R\}^{\Z/f\Z}$.
The component $Y_S^{\eta,\tau}$ is characterized by
the condition that if $S_i=L$ then the upper-left entry
of the $i$th normalized matrix of partial Frobenius 
 of a Breuil--Kisin module in $Y^{\eta,\tau}_S$ is divisible by $v$, 
 and if $S_i=R$ then the same holds for the lower-right entry.

Let $S$ be the tuple corresponding to the component
$\cC^\tau(J)$, with $J$ defined using our fixed ordering
$\tau=\eta\oplus\eta'$. Then
$Y_S^{\eta,\tau}=\cC^\tau(J)$, and there is a
scheme-theoretically dominant map
$Y_S^{\eta,\tau}\to\cX(\sigma)$ given by
\[
Y_S^{\eta,\tau}
=\cC^\tau(J)
\longrightarrow \cZ^\tau(J)
\xrightarrow{\sim}\cX(\sigma).
\]

\part{Local geometry}\label{part:local}

\section{Construction of tame types}\label{sec:type-thm}

In this section we discuss the proof of the following theorem.

\begin{thm}
\label{thm:types-genuine}
Suppose \(p\ge 7\). Let $\sigma, \sigma'$  be non-Steinberg Serre weights such that $\cX(\sigma) \cap \cX(\sigma') \neq \varnothing$.
Then there exist non-scalar tame types \(\tau,\tau'\) such that:
\begin{enumerate}
\item $\sigma\in \JH(\sigmabar(\tau))$, $\sigma'\in \JH(\sigmabar(\tau'))$, and
\item there exist small presentations
\[
\tau=\tau(s,\mu),
\qquad
\tau'=\tau(s,\mu')
\]
with the same tuple $s = (s_i)$ of Weyl group elements, 
and such that
\[
\mu'_i-\mu_i\in\{(0,0),(1,-1),(-1,1)\}
\qquad\text{for all }i\in \Z/f\Z.
\]
\end{enumerate}
\end{thm}

The condition that $\cX(\sigma) \cap \cX(\sigma') \neq \varnothing$ is equivalent to the existence of some semisimple $\rhobar$ with $\sigma,\sigma' \in W(\rhobar)$. If $\rhobar$ is non-exceptional in a suitable sense, then  Diamond  \cite[\S\S2--3]{MR2392355} proved that
 there exists a non-scalar tame type $\tau_{\rhobar}$ such that $W(\rhobar) = \JH(\sigmabar(\tau_{\rhobar}))$;\ so in the case where $\cX(\sigma) \cap \cX(\sigma')$ contains some non-exceptional~$\rhobar$,  Theorem~\ref{thm:types-genuine} follows by taking $\tau = \tau' = \tau_{\rhobar}$.  Thus our theorem can be viewed as a variant of Diamond's in which the exceptional cases have been eliminated by relaxing the condition $\mu_i = \mu'_i$ for all $i$  to the condition $\mu'_i-\mu_i\in\{(0,0),(1,-1),(-1,1)\}$ for all $i$.

The theorem was proved for us by an LLM. Our subsequent attempts to understand the proof led to conceptual improvements in the argument, and then to stronger results. We will ultimately prove a version of Theorem~\ref{thm:types-genuine} in which $\sigma,\sigma'$ are allowed to be virtual Serre weights (and $\JH$ is replaced with $\JH'$), and in which we have maximal control over the set $J$ such that $\sigma(\tau)_{J} = \sigma$. However, the statement is less clean than the above, because the more general statement does have some exceptions;\ see Theorem~\ref{thm:types-final}.

\begin{remark}
The condition that $\sigma,\sigma'$ are non-Steinberg is necessary because elements of $\JH'(\sigmabar(\tau))$ for non-scalar $\tau$ are always non-Steinberg.
\end{remark}

\begin{remark}\label{rem:p7} 
The hypothesis $p \ge 7$ relates to the definition of `small presentation'. If small presentations were defined for $p \ge 3$ by the condition $|\alpha^\vee(\mu_i)| \le \tfrac{p+1}{2}$ for all~$i$, then the theorem would remain true for all $p \ge 3$. The proof for $p \ge 5$ is uniform in $p$. When $p=3$, minor modifications are needed, for example to Lemma~\ref{lem:small-admissible}, Lemma~\ref{lem:carry-equation} and Corollary~\ref{cor:all-I-or-T}, as we note below.

On the other hand, it is more common to extend the definition of `small presentation' to small primes using the condition $|\alpha^\vee(\mu_i)| \le \min(\tfrac{p+1}{2},p-3)$. With this definition, Theorem~\ref{thm:types-genuine} would be false for $p=5$. A counterexample with $p=5$, $f=2$ is given by the Serre weights $\sigma_{(0,1),(4,1)}$ and $\sigma_{(0,0),(4,3)}$.
\end{remark}

\subsection{Types and bits}\label{sub:types_and_bits}
Before considering the problem of constructing pairs of types, we explain a crucial reformulation of the data associated to a \emph{single} type and profile.

\begin{defn} We say that an integer in $\{0,1\}$ is a \emph{bit}.
  If $a,b$ are bits, we write $a \oplus b$ for bitwise XOR, and set $\varepsilon(a) = (-1)^a$, so that $\varepsilon(a \oplus b) = \varepsilon(a) \varepsilon(b)$. It is  algebraically convenient to note that $\varepsilon(a) = 1-2a$ and $a-b = \varepsilon(b)(a \oplus b)$.  For tuples of bits $(a_i), (b_i)$ of the same length, $(a_i) \oplus (b_i)$ denotes componentwise XOR.
\end{defn}

\begin{defn}
  We say that a presentation $(s,\mu)$ is \emph{admissible} if, writing
$s_0\cdots s_{i-1}=w_0^{\alpha_i}$ for bits $\alpha_i$, the integers
\[
 \varepsilon(\alpha_i)\alpha^\vee(\mu_i)
       +p\alpha_i-\alpha_{i+1}
\]
lie in $[0,p-1]$ for all $i \in \Z/2f\Z$ and are not all $p-1$.

If $\sigma=\sigma_{\vec{\tv},\vec{\sv}}$ is a virtual Serre
weight, we say that the pair of $f$-periodic sequences of bits $(\Delta_i), (a_i)$
is \emph{admissible} if, putting
\[
 u_i=\sv_i+1,\qquad
 e_{-1}=a_{-1},\qquad e_i=e_{i-1}\oplus\Delta_i,
\]
the integers
\[
 e_{i-1}u_i+(1-e_{i-1})(p-u_i)-e_i
\]
lie in $[0,p-1]$ for all $i \in \Z/2f\Z$ and are not all $p-1$.
\end{defn}

Write $\sim$ for the equivalence on presentations in which $(s,\mu) \sim (s,\mu')$ if and only if $\mu_i - \mu'_i = (p \delta_{i-1} - \delta_i) \cdot (1,1)$ for an $f$-periodic sequence of integers $(\delta_i)$. 

\begin{lemma}\label{lem:one-type} The data of an admissible presentation $\tau(s,\mu)$ up to the equivalence~$\sim$ together with a profile $J$ is equivalent to the data of a virtual Serre weight $\sigma$ and admissible $f$-periodic sequences of bits $(\Delta_i),(a_i)$, by the following mutually inverse constructions.
\begin{enumerate}
  \item 
Given an admissible presentation $\tau = \tau(s,\mu)$ and a profile $J \subset \Z/f'\Z$ with $f' = f \cdot \ord(s_0\cdots s_{f-1})$, define the bits $\alpha_i$ by the formula $s_0 \cdots s_{i-1} = w_0^{\alpha_i}$, and put
\[ e_i = \delta_{J^c}(i), \qquad \Delta_i = e_{i-1} \oplus e_i, \qquad a_i = \alpha_{i+1} \oplus e_i .\]
The sequences of bits $(\Delta_i),(a_i)$ are $f$-periodic and admissible for the virtual Serre weight $\sigma = \sigma(\tau)_J = \sigma_{\vec{\tv},\vec{\sv}}$. Set $u_i = \sv_i + 1$. Then
\begin{equation}\label{eq:d-def}
d_i := \alpha^\vee(\mu_i) = a_{i-1} u_i + (1-a_{i-1})(p-u_i) + \varepsilon(\Delta_i \oplus a_{i-1})a_i,
\end{equation}
and moreover if we set $\tv'_i = \mu_{i,2} + (1-a_{i-1})d_i + \Delta_i a_i$ then $\sigma(\tau)_J = \sigma_{\vec{\tv}',\vec{\sv}}$ as well.
\item Conversely, given a virtual Serre weight $\sigma = \sigma_{\vec{\tv},\vec{\sv}}$ and  admissible $f$-periodic sequences of bits $(\Delta_i),(a_i)$, define $d_i$ by the formula \eqref{eq:d-def} with $u_i = \sv_i + 1$. Set 
\begin{align*}
  s_i &= w_0^{\Delta_i \oplus a_{i-1} \oplus a_i}\\
  \mu_{i,2}&= \tv_i - (1-a_{i-1})d_i - \Delta_i a_i\\
  \mu_i &= (\mu_{i,2} + d_i,\mu_{i,2}).
\end{align*}
Take $f' = f$ if $\oplus_i \Delta_i = 0$ and $f' = 2f$ otherwise. Set $e_{-1} = a_{-1}$, $e_i = e_{i-1} \oplus \Delta_i$, and define $J = \{ i : e_i = 0 \} \subset \Z/f'\Z$. Then the presentation $(s,\mu)$ is admissible and $\sigma = \sigma(\tau(s,\mu))_J.$
\end{enumerate}
\end{lemma}

\begin{proof}
We first prove the assertions of (i), viewing all sequences as indexed by
$\Z/2f\Z$. Write $s_0\cdots s_{f-1}=w_0^{\fc}$ for a bit $\fc$.
Then $\alpha_{i+f}=\alpha_i\oplus\fc$ and $e_{i+f}=e_i\oplus\fc$,
and it follows from this and the definitions that $(\Delta_i)$ and $(a_i)$ are $f$-periodic. The definitions of $(\Delta_i)$ and $(a_i)$ 
also give
\begin{equation}\label{eq:profile-presentation-bits}
 a_{-1}=e_{-1},\qquad
 s_i=w_0^{\alpha_i\oplus\alpha_{i+1}}
     =w_0^{\Delta_i\oplus a_{i-1}\oplus a_i}.
\end{equation}

Put $d_i=\alpha^\vee(\mu_i)$ and
$g_i=\varepsilon(\alpha_i)d_i+p\alpha_i-\alpha_{i+1}$.
Write $\tau=\eta\oplus\eta'$ with the ordering supplied by
the presentation. We have
\[
 \eta(\eta')^{-1}
 =\prod_{i\in\Z/2f\Z}
       (\widetilde\omega'_i)^{\varepsilon(\alpha_i)d_i}
 =\prod_{i\in\Z/2f\Z}(\widetilde\omega'_i)^{g_i},
\]
because the terms $p\alpha_i-\alpha_{i+1}$ cancel using
$(\widetilde\omega'_i)^p=\widetilde\omega'_{i-1}$.
By admissibility, the $g_i$ are therefore the canonical
digits $\gamma_i$ associated to $\tau$ with its given ordering:
\begin{equation}\label{eq:amazing-gamma-equation}
 \gamma_i=\varepsilon(\alpha_i)d_i
                  +p\alpha_i-\alpha_{i+1}.
\end{equation}
On the other hand, the definition of $\sv_{J,i}$ directly gives
\begin{equation}\label{eq:gamma-def}
 \gamma_i=e_{i-1}u_i+(1-e_{i-1})(p-u_i)-e_i.
\end{equation}
Since $\alpha_i=e_{i-1}\oplus a_{i-1}$ and
$e_i=e_{i-1}\oplus\Delta_i$, equating these expressions
and solving for $d_i$ gives \eqref{eq:d-def}.
The expression \eqref{eq:gamma-def} also proves that
$(\Delta_i),(a_i)$ are admissible for $\sigma(\tau)_J$.

To complete the proof of (i) it remains to check the final assertion.
The definitions of $\tau(s,\mu)$ and $\Theta_J$ give
\[
 \Theta_J\circ\mathrm N_{\ell/k}
 =\prod_{i\in\Z/2f\Z}
   (\kappa'_i)^{
      \mu_{i,2}+\alpha_i d_i
                +(1-e_{i-1})(\gamma_i+e_i)}.
\]
Substituting the expression \eqref{eq:amazing-gamma-equation} for $\gamma_i$, the exponent
on the right becomes
\[
 \mu_{i,2}+(1-a_{i-1})d_i+\Delta_i a_i
       +p\alpha_i a_{i-1}-\alpha_{i+1}a_i = \tv'_i + p\alpha_i a_{i-1}-\alpha_{i+1}a_i.
\]
The last two terms telescope in the character product, since
$(\kappa'_i)^p=\kappa'_{i-1}$. Since
$\kappa_i\circ\mathrm N_{\ell/k}=\kappa'_i\kappa'_{i+f}$
and the norm is surjective, we obtain
\begin{equation}\label{eq:presentation-character}
 \Theta_J=\prod_{i\in\Z/f\Z}\kappa_i^{\tv'_i},
\end{equation}
as desired.

Now let us check (ii). Put $\fc=\bigoplus_i\Delta_i$. The definition of
$s_i$ gives $s_0\cdots s_{f-1}=w_0^{\fc}$, while the
recursion for $e_i$ gives $e_{i+f}=e_i\oplus\fc$.
Thus $J$ as defined is indeed a profile for $\Z/f'\Z$.
Define $\alpha_i=e_{i-1}\oplus a_{i-1}.$ 
Then $\alpha_0=0$ and
$w_0^{\alpha_{i+1}}=w_0^{\alpha_i}s_i$, so that $s_0 \cdots s_{i-1} = w_0^{\alpha_i}$ for all $i$.
Rearranging \eqref{eq:d-def} using the expressions $\varepsilon(\alpha_i) a_{i-1} = e_{i-1} - \alpha_i$ 
and $\varepsilon(\alpha_i)(1-a_{i-1}) = 1 - e_{i-1} - \alpha_i$  now gives
\[
 \varepsilon(\alpha_i)d_i+p\alpha_i-\alpha_{i+1}
 =e_{i-1}u_i+(1-e_{i-1})(p-u_i)-e_i.
\]
Admissibility of the bit sequences therefore implies
admissibility of $(s,\mu)$, and so part (i) applies to the presentation $(s,\mu)$ and the profile $J$. Evidently the construction of part (i) recovers the bit sequences $(\Delta_i)$, $(a_i)$ that we began with. 

Write $\sigma_{\vec{\tv}',\vec{\sv}'} = \sigma(\tau(s,\mu))_J$ and set $u'_i = \sv'_i + 1$. Applying (i) to $(s,\mu)$ and $J$
we find that
\[ d_i = a_{i-1} u'_i + (1-a_{i-1})(p-u'_i) + \varepsilon(\Delta_i \oplus a_{i-1})a_i.\]
Taking the difference with

\[ d_i = a_{i-1} u_i + (1-a_{i-1})(p-u_i) + \varepsilon(\Delta_i \oplus a_{i-1})a_i\]
gives $(u'_i - u_i)(1-2a_{i-1}) = 0$, whence $u'_i = u_i$ and $\sv'_i = \sv_i$ for all $i$.
Moreover, the determinant exponents furnished by the last statement of (i)
are precisely $\mu_{i,2}+(1-a_{i-1})d_i+\Delta_i a_i=\tv_i.$
It follows that $\sigma(\tau(s,\mu))_J=\sigma$, completing the proof of (ii) and also showing that the construction in (i) inverts the construction in (ii).

The kernel of
\[
 \Z^{\Z/f\Z}\longrightarrow
 \operatorname{Hom}(k^\times,\Fpbar^\times),
 \qquad (z_i)\longmapsto\prod_i\kappa_i^{z_i},
\]
is the lattice of tuples $(p\delta_{i-1}-\delta_i)$.
Consequently, changing the choice of $\tv_i$ for a virtual Serre weight in (ii)
changes $\mu_i$ precisely by the equivalence $\sim$.
Such changes leave the ordered type unchanged, and leave $s,J,(d_i),(\Delta_i),(a_i)$ unchanged, so the construction in 
(i) also descends
to equivalence classes. Finally, starting with (i) and using the representatives $\tv'_i$
in (ii) recovers $\mu_{i,2}$ and hence the original
presentation and profile, proving that the construction in (ii) inverts the construction in (i).
\end{proof}

The following lemma is how we will check the admissibility conditions in our applications.

\begin{lem}\label{lem:small-admissible}
Suppose $p \ge 7$.
\begin{enumerate}
  \item  Every small presentation is admissible.

  \item  Given a virtual Serre weight $\sigma$ and
$f$-periodic bit sequences $(\Delta_i),(a_i)$, define $d_i$
by \eqref{eq:d-def}. If $0 \le d_i \le \frac{p+1}{2}$ for all $i$ 
and furthermore $\Delta_i\oplus a_{i-1}\oplus a_i=0$ whenever $d_i =0$, then 
these bit sequences are admissible
for $\sigma$.

\item For a small presentation $(s,\mu)$, the associated type $\tau(s,\mu)$ is scalar if and only if 
$\alpha^\vee(\mu_i) = 0$ for all $i$. In that case every $s_i = \id$.
\end{enumerate}
\end{lem}

\begin{proof}
For a small presentation, put $d_i=\alpha^\vee(\mu_i)$
and define $\alpha_i$ as in Lemma~\ref{lem:one-type}.
Smallness gives $0\le \varepsilon(\alpha_i)d_i
              +p\alpha_i-\alpha_{i+1}\le p-1$, because 
when $d_i=0$ we have $\alpha_{i+1}=\alpha_i$, and otherwise
$1\le d_i\le (p+1)/2$. To see that not all $\varepsilon(\alpha_i)d_i
              +p\alpha_i-\alpha_{i+1}$ are equal to $p-1$, 
note that in particular this is not the case when $i=0$, since $\alpha_0 = 0$. This proves (i).

For (ii), define $(s,\mu)$ by the formulas
in Lemma~\ref{lem:one-type}(ii). The stated conditions make
this presentation small, hence admissible. The identity
established in the proof of that lemma,
\[
  \varepsilon(\alpha_i)d_i+p\alpha_i-\alpha_{i+1}
  =e_{i-1}u_i+(1-e_{i-1})(p-u_i)-e_i,
\]
then proves admissibility of the bit sequences.

Finally, scalarity means that every $\gamma_i=0$.
If $\alpha_i=1$, then \eqref{eq:amazing-gamma-equation} gives
$\gamma_i\ge(p-3)/2>0$.
Thus scalarity forces every $\alpha_i=0$, and then every $d_i=0$. Conversely, if $d_i=0$ for all $i$ then smallness gives
$s_i=\id$ for all $i$. Then $\alpha_i=\gamma_i=0$ for all $i$ and the type is scalar.
\end{proof}

\subsection{Constructing pairs of tame types}\label{sub:constructing_pairs_of_tame_types}
 For the remainder of this section we assume $p \ge 7$ and fix virtual Serre weights $\sigma = \sigma_{\vec{\tv},\vec{\sv}}$ and $\sigma' = \sigma_{\vec{\tv}',\vec{\sv}'}$. Write $u_i = \sv_i + 1$ and $u'_i = \sv'_i + 1$, so that $u_i,u'_i \in [0,p]$ for all $i$. Thanks to Lemma~\ref{lem:one-type}, establishing Theorem~\ref{thm:types-genuine} (and its refinements) will be reformulated in terms of constructing sequences of bits $(\Delta_i),(a_i)$ and $(\Delta'_i),(a'_i)$ that are admissible for $\sigma$ and $\sigma'$ and that simultaneously satisfy various additional properties.

 Let $\rhobar : G_K \to \GL_2(\Fpbar)$ be semisimple with $\sigma,\sigma' \in W'(\rhobar)$ and set $f' = f$ if $\rhobar$ is split, and $f' = 2f$ otherwise. Choose profiles $\cJ,\cJ' \subset \Z/f'\Z$ with $\rhobar|_{I_K} \cong \rhobar(\sigma,\cJ) = \rhobar(\sigma',\cJ')$ (\emph{cf.}~Remark~\ref{rem:same-f}), with the latter equality rather than isomorphism meaning that the two characters of $ \rhobar(\sigma,\cJ)$ and of $\rhobar(\sigma',\cJ')$ are in the same order.

\begin{lemma}\label{lem:carry-equation}\hfill
\begin{enumerate}
  \item   There are unique  integers $(x_i) \in [-2,2]^{\Z/f'\Z}$ such that
  \[ (-1)^{\delta_{\cJ'}(i)} u'_i - (-1)^{\delta_{\cJ}(i)} u_i + x_i = p x_{i-1} \]
  for all $i \in \Z/f'\Z$. Furthermore $x_{i+f} = -x_i$ if $f' = 2f$. The parity $\theta_i$ of $x_i$ is independent of the choice of $\rhobar$ and of the profiles $\cJ,\cJ'$. 

  \item There are unique integers $(c_i)_{i\in\Z/f\Z}$ such that
\begin{equation}\label{eq:determinant-carry}
  2(\tv'_i-\tv_i)+u'_i-u_i=pc_{i-1}-c_i.
\end{equation}
They satisfy $c_i\equiv x_i\equiv\theta_i\pmod2$.
\end{enumerate}
\end{lemma}

\begin{proof} Set $\omega=\omega_0$ if $f'=f$, and $\omega=\omega'_0$ if $f'=2f$.
  The equality $\rhobar(\sigma,\cJ) = \rhobar(\sigma',\cJ')$ implies that there are congruences
  \begin{equation}\label{eq:rhobar-cong}
  \sum_{i \in \cJ} p^{f'-i} u_i  \equiv t + \sum_{i \in \cJ'} p^{f'-i} u'_i ,\quad  \sum_{i \not\in \cJ} p^{f'-i} u_i  \equiv  t+ \sum_{i\not\in \cJ'} p^{f'-i} u'_i  \pmod{p^{f'}-1}
  \end{equation}
where $\omega^t = \prod_{i \in \Z/f\Z} \omega_i^{\tv'_i - \tv_i}$, so that $t$ does not depend on $\cJ,\cJ'$.

Taking the difference and rearranging gives $ \sum_{i=0}^{f'-1} p^{f'-i} y_i \equiv 0 \pmod{p^{f'}-1}$ where  \[ y_i = (-1)^{\delta_{\cJ'}(i)} u'_i - (-1)^{\delta_\cJ(i)} u_i.\]

  The lattice $\mathcal{L}$ of vectors $(y_i) \in \Z^{\Z/f'\Z}$ such that $ \sum_{i=0}^{f'-1} p^{f'-i} y_i \equiv 0 \pmod{p^{f'}-1}$ has a basis consisting of the vectors $v_j = (v_{j,i})$ with $v_{j,j} = -1$, $v_{j,j+1} = p$, and $v_{j,i} = 0$ otherwise (with the evident modification if $f'=1$).  It follows immediately that there exist unique integers $x_i$ with $y_i = p x_{i-1} - x_i$. 

  Let $M = \max_j |x_j|$ and suppose that $|x_{i-1}| = M$. Then 
  \[ pM = |p x_{i-1}| = |y_i + x_i| \le 2p + M.  \]
  Thus $M \le 2p/(p-1) < 3$ by the hypothesis on $p$, and $x_i \in [-2,2]$ for all $i$. (If $p=3$, then the same conclusion still holds under the additional hypothesis that $u_i,u'_i$ are not all equal to $p$.)

   Suppose $f' = 2f$. The sequences $(u_i),(u'_i)$ are periodic modulo $f$, while $i \in \cJ$ if and only if $i +f \not\in \cJ$, and similarly for $\cJ'$. It follows that the tuple $(x'_i)$ with $x'_i := -x_{i+f}$ also satisfies the conditions of the lemma. By uniqueness it follows that $x_i = -x_{i+f}$.

The equality $\det \bar\rho(\sigma,\cJ) = \det \bar\rho(\sigma',\cJ')$ gives $\prod_{i\in\Z/f\Z}\omega_i^{2(\tv'_i-\tv_i)+u'_i-u_i}=1.$ The same lattice argument, with period $f$, gives the unique integers $c_i$ in \eqref{eq:determinant-carry}. Extend them $f$-periodically if $f'=2f$, and put $z_i=2(\tv'_i-\tv_i)+u'_i-u_i$. The first congruence in \eqref{eq:rhobar-cong} implies that the tuple
\[
  \frac{z_i-y_i}{2}
  =\tv'_i-\tv_i+\delta_{\cJ'}(i)u'_i-\delta_{\cJ}(i)u_i
\]
belongs to $\mathcal L$. Since $z_i = pc_{i-1} -c_i$ and $y_i = px_{i-1} - x_i$ we deduce that $c_i \equiv x_i \pmod{2}$. Since the $c_i$'s are independent of the choice of $\rhobar$
and the profiles $\cJ,\cJ'$, so are the $\theta_i$'s.
\end{proof}

We  let $\theta_i \in \{0,1\}$ be the parity of $x_i$. The $\theta_i$'s depend only on $i$ modulo $f$ even when $f' = 2f$, and depend only on $\sigma,\sigma'$ and not on the choice of $\rhobar$ or the profiles $(\cJ,\cJ')$.  We make the following elementary but crucial observation that applies in particular to the conclusion of Lemma~\ref{lem:carry-equation}.

\begin{lemma}
\label{lem:local-carry}
Let \(u_i,u'_i \in[0,p]\) and $x_{i-1},x_i \in [-2,2]$, and suppose $\eta, \eta' \in \{\pm 1\}$ are signs  such that
\begin{equation}\label{eq:local-carry}
\eta' u'_i - \eta u_i + x_i = p x_{i-1}.
\end{equation}
Writing $\theta_{i-1}, \theta_i \in \{0,1\}$ for the parities of $x_{i-1},x_i$, we have:
\begin{enumerate}
\item if \(\theta_{i-1}=0\), then
\[
|u_i-u'_i|\le 2
\qquad\text{and}\qquad
u_i-u'_i\equiv \theta_i\pmod 2;
\]
\item if \(\theta_{i-1}=1\), then
\[
|u_i+u'_i-p|\le 2
\qquad\text{and}\qquad
u_i+u'_i -p \equiv \theta_i\pmod 2.
\]
\end{enumerate}
\end{lemma}

\begin{proof}
Since $p$ is odd, the conclusions about parity are clear. To establish the inequalities, we consider the various possibilities for $x_{i-1}$. 

If \(x_{i-1}=0\), then $\eta u_i -\eta' u'_i= x_i$.  If the signs $\eta,\eta'$ are equal then 
 \(|u_i-u'_i|=|x_i|\le 2\). If they are opposite then \(u_i +u'_i=|x_i|\le 2\), so \(u_i, u'_i \in [0,2]\), and again \(|u_i-u'_i| \le 2\).

If \(x_{i-1}=\pm2\), then
\(
\eta u_i-\eta' u'_i =\pm 2p + x_i.
\)
Since \(|x_i|\le 2\), the right-hand side has absolute value at least \(2p-2\), while
\(
|u_i-u'_i|\le p.
\)
Hence \(\eta=-\eta'\) and
$u_i+u'_i\ge 2p-2$, 
which forces \(u_i,u'_i\in \left[p-2,p\right]\). Hence \(|u_i-u'_i|\le 2\). This completes the proof of (i).

If \(x_{i-1}=\pm1\), then $\eta u_i-\eta'u'_i=\pm p + x_i$.
If \(\eta=-\eta'\), then the left-hand side is \(\pm(u_i+u'_i)\), so
$|u_i+u'_i-p| = |x_i | \le 2$. If instead \(\eta=\eta'\), then $|u_i-u'_i|=|\pm p + x_i|$.
Since $|\pm p + x_i|\in [p-2,p+2]$ and \(|u_i-u'_i|\le p\), this forces \(|u_i-u'_i|\in [p-2,p]\). Hence one of \(u_i,u'_i\) lies in
\([0,2]\), the other in \([p-2,p]\), and \(|u_i+u'_i-p|\le2\). This gives (ii).
\end{proof}

In what follows we continue to let the parameters $(u_i)$, $(u'_i)$, $(\theta_i)$ be as defined above, associated to a pair of virtual Serre weights $\sigma,\sigma'$ with $\cX(\sigma) \cap \cX(\sigma') \neq \varnothing$.  In fact, until the proof of Corollary~\ref{cor:all-I-or-T}, all we will use about these parameters is that $u_i,u'_i \in [0,p]$, that $\theta_{i-1}, \theta_i \in \{0,1\}$, and that they satisfy the conclusions (i),(ii) of Lemma~\ref{lem:local-carry}.

\begin{defn}\label{def:d-definition}
  Given a bit $\Delta_i$ and pair of bits $(a_{i-1},a_{i})$, following \eqref{eq:d-def} we define
\[
d_i = a_{i-1} u_i + (1-a_{i-1})(p-u_i) + \varepsilon(\Delta_i \oplus a_{i-1}) a_{i}.
\]
Set 
\[ (a'_{i-1},a'_{i}) = (a_{i-1},a_{i}) \oplus (\theta_{i-1},\theta_i), \qquad \Delta'_i = \Delta_i \oplus \theta_{i-1} \oplus \theta_i\] and similarly define
\[ d'_i = a'_{i-1} u'_i + (1-a'_{i-1})(p-u'_i) + \varepsilon(\Delta'_i \oplus a'_{i-1}) a'_{i}. \]
Thus $d_i,d'_i$ are functions of $\Delta_i,a_{i-1},a_{i}$ (as well as the fixed parameters $u_i,u'_i,\theta_{i-1},\theta_i$),  but we often suppress this from the notation. The parameters $d_i,d'_i$ will eventually play the role of $\alpha^\vee(\mu_i)$ and $\alpha^\vee(\mu'_i)$ in the types that we construct.

Note that $d_i \ge 0$ unless $(u_i,\Delta_i,a_{i-1},a_{i})$ is either $(0,0,1,1)$ or $(p,1,0,1)$, and analogously for $d'_i$.
\end{defn}

\begin{lemma}\label{lem:d-diff}
Suppose that $u_i,u'_i \in [0,p]$, that $\theta_{i-1}, \theta_i$ are bits, and that these satisfy the conclusions (i),(ii) of Lemma~\ref{lem:local-carry}. Then for all bits $\Delta_i,a_{i-1},a_{i}$ we have \(
d_i-d'_i\in\{-2,0,2\}.
\) 
\end{lemma}

\begin{proof}
  We claim that $d_i - d'_i = \varepsilon(a_{i-1})m$ where 
  \begin{equation}\label{eq:m}
 m = (1 - \theta_{i-1})(u'_i - u_i) + \theta_{i-1}(p-u_i - u'_i) + \varepsilon(\Delta_i) \theta_i, 
 \end{equation}
and  then it follows directly from casework with the conclusions of Lemma~\ref{lem:local-carry}
that $m \in \{-2,0,2\}$.  To check the formula for $d_i - d'_i$, note that the first two of the three terms in the definition of $d_i$ can be rewritten $p - a_{i-1} p - \varepsilon(a_{i-1}) u_i$, and similarly for $d'_i$, so this part of the difference is $p(a'_{i-1} - a_{i-1}) + \varepsilon(a'_{i-1})u'_i - \varepsilon(a_{i-1}) u_i$. Using $a'_{i-1} - a_{i-1} = \varepsilon(a_{i-1}) \theta_{i-1}$ and $\varepsilon(a'_{i-1}) = \varepsilon(a_{i-1})\varepsilon(\theta_{i-1})$, this part of the difference becomes $\varepsilon(a_{i-1})( p \theta_{i-1} + \varepsilon(\theta_{i-1}) u'_i - u_i  )$. But $p \theta_{i-1} + \varepsilon(\theta_{i-1}) u'_i - u_i $ is precisely the first two terms in the definition of $m$. The analysis of the final terms is similar, using $a_{i} - \varepsilon(\theta_i) a'_{i} = \theta_i$.
\end{proof}

\begin{defn}
For a fixed bit $\Delta_i$, let $R_i \subseteq \{0,1\}^2$ be the set of pairs $(a_{i-1},a_{i})$ such that
\[ 0 \le d_i, d'_i \le \frac{p+1}{2}. \] 
\end{defn}

We will view $R_i$ as a relation on the set $\{0,1\}$, and so we establish a few preparatory facts about relations on $\{0,1\}$.

\begin{defn}
Let $X$ be a set and $R \subset X^2$ a relation. The \emph{range} of $R$ is the image of the projection $R \to X$ to the second coordinate.
\begin{enumerate}
    \item We say that $R$ is \emph{surjective} if its range is $X$.
    \item  We say that $R$ is \emph{bijective} if it is the graph of a permutation of $X$.
    \item We say that $R$ \emph{has a fixed point} if $(x,x) \in R$ for some $x\in X$.
\end{enumerate}
Recall that if $R,R'$ are two relations on a set $X$, their composition is the relation
\[ R \circ R' = \{ (x,z) \in X^2 : \exists\, y \in X \text{ with } (x,y)\in R, (y,z) \in R' \}. \]
\end{defn}

\begin{lemma}\label{lem:relation-bij}
If $R,R'$ are surjective relations on a finite set $X$, and $R\circ R'$ is bijective, then $R, R'$ are both bijective.
\end{lemma}

\begin{proof}
 Fix $y \in X$ and suppose $(y,z), (y,z') \in R'$. Choosing $x$ such that $(x,y) \in R$, we find $(x,z),(x,z') \in R \circ R'$. Bijectivity of $R\circ R'$ then implies $z=z'$. We deduce that for each $y\in X$, the set $\{ z : (y,z) \in R' \}$ has cardinality at most $1$. Since $X$ is finite and $R'$ is surjective, each set $\{ z : (y,z) \in R' \}$ has cardinality exactly $1$, and $R'$ is bijective. Now since $R'$ and $R \circ R'$ are bijective, so also is $R$. 
\end{proof}

Let $I = \{ (0,0), (1,1) \}$ (for ``identity'') and $T = \{ (0,1), (1,0) \}$ (for ``transposition'') be the two bijective relations on $\{0,1\}$.

\begin{prop}\label{prop:fixed-point-cond}
    Suppose that $R_0,\ldots,R_{f-1}$ are surjective relations on $\{0,1\}$. 
    Then $R_0 \circ \cdots \circ R_{f-1}$ has a fixed point unless $R_i \in \{ I,T\}$ for all $i$, and $\#\{ i : R_i = T\}$ is odd.
\end{prop}

\begin{proof}
 A composition of surjective relations is always surjective, so $R_0 \circ \cdots \circ R_{f-1}$ is surjective. Suppose $R_0 \circ \cdots \circ R_{f-1}$ does not have a fixed point. The only surjective relation on $\{0,1\}$ that does not have a fixed point is $T$, and therefore $R_0 \circ \cdots \circ R_{f-1} = T$. By Lemma~\ref{lem:relation-bij}, each $R_i$ is bijective, i.e., $R_i \in \{I,T\}$ for all $i$. Since the composition is $T$, an odd number of the $R_i$'s must be $T$.
\end{proof}

We now analyze the possibilities for the relations $R_i$.

\begin{lemma}
\label{lem:common-shape-onto} Suppose that $u_i,u'_i \in [0,p]$, that $\theta_{i-1}, \theta_i$ are bits, and that these satisfy the conclusions (i),(ii) of Lemma~\ref{lem:local-carry}. 

For each choice of $\Delta_i \in \{0,1\}$ the relation $R_i$ is surjective, unless either
\[  (u_i,\Delta_i) \in \{(0,0), (p,1)\} \qquad \textrm{or} \qquad (u'_i,\Delta'_i) \in \{(0,0), (p,1)\}   \]
\end{lemma}

\begin{proof} One checks directly that if $(u_i,\Delta_i) = (0,0)$ then $R_i \subseteq \{(1,0)\}$, while if $(u_i,\Delta_i) = (p,1)$ then $R_i \subseteq \{(0,0)\}$. The analysis for $(u'_i,\Delta'_i)$ is similar. Assume for the rest of the proof that we are away from these exceptional cases.

Since we are away from these exceptional cases we have $d_i,d'_i \ge 0$ for all $a_{i-1},a_{i}$. Fix $\Delta_i$ and $a_{i}$ and observe that \[ d_i(\Delta_i,0,a_{i}) + d_i(\Delta_i,1,a_{i}) = p \] and  \[ d'_i(\Delta_i,0,a_{i}) + d'_i(\Delta_i,1,a_{i}) = p. \]
These conditions along with $|d_i - d'_i| \le 2$ (Lemma~\ref{lem:d-diff}) imply that at least one of $\max(d_i(\Delta_i,0,a_{i}), d'_i(\Delta_i,0,a_{i}))$ and  $\max(d_i(\Delta_i,1,a_{i}), d'_i(\Delta_i,1,a_{i}))$ is at most $\frac{p+1}{2}$. (For example, if $d_i(\Delta_i,0,a_{i}) \ge \tfrac{p+3}{2}$, then $d_i(\Delta_i,1,a_{i}) \le \tfrac{p-3}{2}$ and so $d'_i(\Delta_i,1,a_{i}) \le \tfrac{p+1}{2}$.)  Hence $a_{i}$ is in the range of $R_i$.
\end{proof}

\begin{lemma}
\label{lem:common-shape-fixed} Suppose that $u_i,u'_i \in [0,p]$, that $\theta_{i-1}, \theta_i$ are bits, and that these satisfy the conclusions (i),(ii) of Lemma~\ref{lem:local-carry}. Fix a bit $\Delta_i$.

\begin{enumerate}
    \item 
 We have $R_i = T$  if and only if $\Delta_i = 1$ and one of the
following holds:
\begin{itemize}
  \item $(\theta_{i-1},\theta_i)=(0,0)$, $(u_i,u'_i) \in \{(\tfrac{p-3}{2},\tfrac{p+1}{2}),(\tfrac{p+1}{2},\tfrac{p-3}{2})\}$;
  \item $(\theta_{i-1},\theta_i)=(0,1)$, $(u_i,u'_i) = (\tfrac{p+1}{2},\tfrac{p-1}{2})$;

  \item $(\theta_{i-1},\theta_i)=(1,0)$, $(u_i,u'_i) \in \{(\tfrac{p-3}{2},\tfrac{p-1}{2}),(\tfrac{p+1}{2}, \tfrac{p+3}{2})\}$;

  \item  $(\theta_{i-1},\theta_i) = (1,1)$, $(u_i,u'_i) = (\tfrac{p+1}{2},\tfrac{p+1}{2})$.
\end{itemize}
    \item  We have $R_i = I$  if and only if $\Delta_i = 0$ and one of the
following holds:
\begin{itemize}
  \item $(\theta_{i-1},\theta_i)=(0,0)$, $(u_i,u'_i) \in \{(\tfrac{p-1}{2}, \tfrac{p+3}{2}),( \tfrac{p+3}{2},\tfrac{p-1}{2})\}$;
  \item $(\theta_{i-1},\theta_i)=(0,1)$, $(u_i,u'_i) = (\tfrac{p-1}{2},\tfrac{p+1}{2})$;

  \item $(\theta_{i-1},\theta_i)=(1,0)$, $(u_i,u'_i) \in \{(\tfrac{p-1}{2},\tfrac{p-3}{2}),( \tfrac{p+3}{2},\tfrac{p+1}{2})\}$;

  \item  $(\theta_{i-1},\theta_i) = (1,1)$, $(u_i,u'_i) = (\tfrac{p-1}{2},\tfrac{p-1}{2})$.
\end{itemize}
\end{enumerate}
\end{lemma}

\begin{proof} We may assume we are away from the exceptional pairs $(u_i,\Delta_i)$ or $(u'_i,\Delta'_i)$ of Lemma~\ref{lem:common-shape-onto} and so, as in the proof of that Lemma, 
that we are away from any cases where $d_i,d'_i$ could be negative. We therefore need only be concerned with the bounds $d_i,d'_i \le \tfrac{p+1}{2}$.

We have the following table of values of $(d_i,d'_i)$, with $m \in \{-2,0,2\}$ defined as in \eqref{eq:m}.
\[
\begin{aligned}
(a_{i-1},a_{i}) = (0,0)  &\implies (d_i,d'_i) = (p-u_i,p-u_i-m)\\
(a_{i-1},a_{i}) = (0,1) &\implies (d_i,d'_i) = (p-u_i + \varepsilon(\Delta_i), p-u_i +\varepsilon(\Delta_i) - m)\\ 
(a_{i-1},a_{i}) = (1,0) &\implies (d_i,d'_i) =  (u_i , u_i + m) \\
(a_{i-1},a_{i}) = (1,1)  &\implies (d_i,d'_i) =  (u_i - \varepsilon(\Delta_i), u_i - \varepsilon(\Delta_i) + m)
\end{aligned}
\]

If $u_i \le \tfrac{p-5}{2}$, then $d_i(\Delta_i,1,a_{i}) \le \tfrac{p-3}{2}$ for either choice of $a_{i}$, and so $d'_i(\Delta_i,1,a_{i})\le \tfrac{p+1}{2}$ for either choice of $a_{i}$. We conclude that $\{ (1,0), (1,1) \} \subset R_i$. Similarly if $u_i \ge \tfrac{p+5}{2}$ then $\{ (0,0),(0,1) \} \subset R_i$.  If we further assume $m \neq 2$, then $u_i \le \tfrac{p-1}{2}$ implies $\{ (1,0), (1,1) \} \subset R_i$, while $m \neq -2$ and  $u_i \ge \tfrac{p+1}{2}$ implies $\{ (0,0), (0,1) \} \subset R_i$.

Furthermore if $\Delta_i = 0$ then
\[ \max(p-u_i,p-u_i-m) + \max(u_i - 1, u_i - 1 + m) \le p - 1 + |m| \le 2\cdot \tfrac{p+1}{2}\]
and so at least one of $(0,0), (1,1)$ is in $R_i$. Similarly if $\Delta_i = 1$ then at least one of $(0,1),(1,0)$ is in $R_i$.

It remains to consider 
$u_i \in [\tfrac{p-3}{2},\tfrac{p-1}{2}]$, $m = 2$ and $u_i \in [\tfrac{p+1}{2},\tfrac{p+3}{2}]$, $m = -2$. This is now a short list of cases whose analysis leads to the classification stated above. For example, suppose $(\theta_{i-1},\theta_i) = (0,1)$. Then $m = (u'_i - u_i) + \varepsilon(\Delta_i)$, and moreover $|u_i-u'_i| = 1$ from Lemma~\ref{lem:local-carry}. If $m = 2$ we deduce $u'_i- u_i = 1$ and $\Delta_i = 0$, while if $m = -2$ we deduce $u'_i - u_i = -1$ and $\Delta_i = 1$. These lead (respectively) to the possibilities $(u_{i},u'_i) \in \{ (\tfrac{p-3}{2},\tfrac{p-1}{2}) , (\tfrac{p-1}{2},\tfrac{p+1}{2})\}$ for $R_i=I$ and
$(u_{i},u'_i) \in \{ (\tfrac{p+1}{2},\tfrac{p-1}{2}) , (\tfrac{p+3}{2},\tfrac{p+1}{2})\}$ for $R_i=T$. One sees however that if $(u_i,u'_i) = (\tfrac{p-3}{2},\tfrac{p-1}{2})$ and $m=2$ then also $(1,0) \in R_i$, ruling out $R_i = I$. The case $(\tfrac{p+3}{2},\tfrac{p+1}{2})$ is similarly ruled out. One thus obtains the two lines in the statement with $(\theta_{i-1},\theta_i) = (0,1)$. The other cases are similar.
\end{proof}

Write $\chi$ for the nontrivial quadratic character of $\GL_2(k)$, acting through the determinant.

\begin{cor}
\label{cor:all-I-or-T}
Let $\sigma,\sigma'$ be virtual Serre weights with $\cX(\sigma)\cap\cX(\sigma')\ne\varnothing$. Then $R_i\in\{I,T\}$ for all $i$ if and only if
\[
  \sigma'=\chi\otimes\sigma,\qquad
  u_i=u'_i\in\{ (p \pm 1)/2 \},\qquad
  \Delta_i=u_i-(p-1)/2
  \quad\text{for every }i,
\]
In this case $R_i=I$ when $u_i=(p-1)/2$ and $R_i=T$ when $u_i=(p+1)/2$.
\end{cor}

\begin{proof} Choose bits $(\Delta_i)$ so that $R_i\in\{I,T\}$ for all $i$.  Since $R_{i+1} \in \{I,T\}$, by Lemma~\ref{lem:common-shape-fixed} we have $|u_{i+1}+u'_{i+1}| \le p+2$. Comparing with \eqref{eq:local-carry} (with $i+1$ in place of $i$) we see using $p > 3$ that $|x_{i}|\neq 2$ for all $i$.

Assume $\theta_i = 0$. Since $x_i$ is even, we find $x_{i} = 0$. Now \eqref{eq:local-carry} (for $i$) implies that at least one of $|u_i \pm u'_i|$ is divisible by $p$. But in the classification of  Lemma~\ref{lem:common-shape-fixed} we see that one of $|u_i \pm u'_i|$ is divisible by $p$  only if $\theta_{i} = 1$, a contradiction.

It follows that $\theta_i = 1$  for all $i$. Looking again at  Lemma~\ref{lem:common-shape-fixed}, we see that $(\theta_{i-1},\theta_i) = (1,1)$ for all $i$ implies $u_i = u'_i$ for all $i$;\ equivalently, $\sigma'$ is a twist of $\sigma$. Finally if we had $\sigma' = \sigma$ then evidently we could take $\cJ = \cJ'$ and $x_i = \theta_i = 0$ for all $i$, so the twist must be nontrivial. Considering determinants, the twist must be by $\chi$. Lemma~\ref{lem:common-shape-fixed} gives the stated values of $u_i,\Delta_i,R_i$.

Conversely, if $\sigma' = \chi \otimes \sigma$ then $u'_i = u_i$ for all $i$ and \eqref{eq:determinant-carry} shows that all $c_i$ have the same parity. If they were even then \eqref{eq:determinant-carry} would give $\sigma' = \sigma$, so they must be odd and $\theta_i=1$ for all $i$. Now Lemma~\ref{lem:common-shape-fixed} gives the rest of the converse.
\end{proof}

The statement of Corollary~\ref{cor:all-I-or-T} is no longer true as written when $p=3$;\ but the only additional possibilities have $R_i = I$ for all $i$, and so the application  of the Corollary in the proof of Theorem~\ref{thm:param-choice-thm} still goes through. 

\begin{defn}\label{def:quadratic-exception}
Call $(\sigma,\sigma')$ a \emph{central pair} if $\sigma' = \chi \otimes \sigma $ and $u_i = u'_i \in \{ (p \pm 1)/2 \}$ for all $i$ and
$\#\{i:u_i=(p+1)/2\}$ is odd. Say that $(\sigma,\sigma',(\Delta_i))$ is central-exceptional if $(\sigma,\sigma')$ is a central pair and $\Delta_i = u_i - (p-1)/2$ for all $i$.
\end{defn}

\begin{defn}
\label{def:valid}  For a pair of virtual Serre weights $\sigma = \sigma_{\vec{\tv},\vec{\sv}}$ and $\sigma' = \sigma_{\vec{\tv}',\vec{\sv}'}$ with $\cX(\sigma) \cap \cX(\sigma') \neq \varnothing$, we say that a tuple of bits $(\Delta_i)_{i \in \Z/f\Z}$ is \emph{valid} if
\begin{itemize}
    \item $u_i = 0 \implies \Delta_i = 1$;
    \item $u_i = p \implies \Delta_i = 0$;
    \item $u'_i = 0 \implies \Delta'_i = 1$ (equivalently $\Delta_i = 1\oplus \theta_{i-1} \oplus \theta_i$);
    \item $u'_i = p \implies \Delta'_i = 0$ (equivalently $\Delta_i = \theta_{i-1} \oplus \theta_i$).
\end{itemize}
We note that the conditions coming from $u_i$ are never in contradiction with those coming from $u'_i$. For example, if $u_i = u'_i \in \{0,p\}$ then Lemma~\ref{lem:local-carry} implies $\theta_{i-1} = \theta_i = 0$, and the conditions coming from $u_i$ and $u'_i$ impose the same restriction on $\Delta_i$. The case $\{u_i,u'_i\} = \{0,p\}$ is similar.
\end{defn}

We consolidate this discussion in the following result.

\begin{thm}\label{thm:param-choice-thm}
Let $\sigma,\sigma'$ be virtual Serre weights with $\cX(\sigma)\cap\cX(\sigma')\ne\varnothing$. Let $(\Delta_i)$ be any valid choice of bits and suppose that $(\sigma,\sigma',(\Delta_i))$ is not central-exceptional in the sense of Definition~\ref{def:quadratic-exception}.
Then it is possible to choose $(a_i)_{i\in\Z/f\Z}$ so that
for all $i\in \Z/f\Z$ we have:
\begin{enumerate}
  \item $ 0 \le d_i, d'_i \le \frac{p+1}{2}$,
  \item $|d_i - d'_i| \in \{0,2\}$, and
  \item If \(d_i=0\) or \(d_i'=0\), then $a_{i-1}\oplus a_{i}\oplus \Delta_i=0.$
\end{enumerate}
Moreover, $(\Delta_i),(a_i)$ and $(\Delta'_i),(a'_i)$
are admissible for $\sigma$ and $\sigma'$, respectively.
\end{thm}

\begin{proof}
Since the choice of bits $(\Delta_i)$ is valid, each $R_i$ is  surjective by Lemma~\ref{lem:common-shape-onto}. Since the tuple $(\sigma,\sigma',(\Delta_i))$ is not central-exceptional, Corollary~\ref{cor:all-I-or-T} and Proposition~\ref{prop:fixed-point-cond} show that $R_1\circ\cdots\circ R_f$ has a fixed point, which we call $(a_0,a_0)$. By definition this means there exist $a_1,\ldots,a_{f-1}$ with $(a_{i-1},a_{i}) \in R_i$ for each $i \in \Z/f\Z$.

  Now conditions (i) and (ii) follow from the definition of $R_i$ and from Lemma~\ref{lem:d-diff} respectively. For (iii), suppose that $d_i = 0$. One possibility is that $u_i = 0$ or $u_i = p$, in  which case $\Delta_i = 1$ or $\Delta_i = 0$ respectively by the assumption that $(\Delta_i)$ is valid, and then $a_{i-1} = \Delta_i$ and $a_{i} = 0$ from the definition of $d_i$. The other possibility is that $u_i \in \{1,p-1\}$ and $\varepsilon(\Delta_i \oplus a_{i-1}) a_{i} = -1$, in which case $\Delta_i \oplus a_{i-1} = a_{i} = 1$. In all cases $a_{i-1} \oplus a_{i} \oplus \Delta_i = 0$, as desired. The case $d'_i = 0$ is similar.
The admissibility assertions follow from
Lemma~\ref{lem:small-admissible}, since
$\Delta'_i\oplus a'_{i-1}\oplus a'_i
 =\Delta_i\oplus a_{i-1}\oplus a_i$.
\end{proof}

\begin{remark}
    If $\sigma,\sigma'$ are generic in the sense that $\# R_i = 2$ for all $i$, and some $R_i$ is not bijective, then $R_1 \circ \cdots \circ R_{f}$ will  either be $\{(0,0),(0,1)\}$ or $\{(1,0),(1,1)\}$, and the choice of bits $a_0,\ldots,a_{f-1}$ in the proof of Theorem~\ref{thm:param-choice-thm} will be unique. However, in general there may be more than one choice.
\end{remark}

% \begin{lemma}\label{lem:wt-to-type}
%   Let $\sigma = \sigma_{\vec{\tv},\vec{\sv}}$ be a virtual Serre weight and set $u_i = \sv_i + 1 \in [0,p]$. Take $f' \in \{f,2f\}$ and let $J \subset \Z/f'\Z$ be a profile. For each $i \in \Z/f'\Z$ define
%   \[ \gamma_i = \begin{cases}
%   u_i - \delta_{J^c}(i) & \text{if } i-1 \not\in J , \\
%   p-u_i - \delta_{J^c}(i) & \text{if } i-1 \in J
%   \end{cases}\]
% Note that $\gamma_i + \gamma_{i+f} = p-1$ if $f'=2f$.   Assume that each $\gamma_i$ lies in $[0,p-1]$. Assume further that not all $\gamma_i$ are $p-1$. Let~$\tau$ be any type whose associated integers $\gamma_i$ as in \eqref{eq:gamma_i} are in fact our $\gamma_i$;\ this type is cuspidal if $f'=2f$, principal series if $f'=f$, and scalar exactly when every $\gamma_i = 0$. Then $\sigma(\tau)_{J}$ is a twist of $\sigma$. Replacing $\tau$ with an appropriate twist, we have $\sigma = \sigma(\tau)_{J}$. 
% \end{lemma} 

% \begin{proof}
% This is immediate from unwinding the definition of $\sigma(\tau)_{J}$.
% \end{proof}

We are now ready to begin constructing the types $\tau,\tau'$ that are promised by Theorem~\ref{thm:types-genuine}. 
 Let $\sigma,\sigma'$ be virtual Serre weights with $\cX(\sigma)\cap\cX(\sigma')\ne\varnothing$. Let $(\Delta_i)$ be valid, suppose $(\sigma,\sigma',(\Delta_i))$ is not central-exceptional, and choose bits $(a_i)$ as in Theorem~\ref{thm:param-choice-thm}. We define
\[ \fc = \oplus_{i \in \Z/f\Z} \Delta_i =  \oplus_{i \in \Z/f\Z} \Delta'_i \]
and we take $f' = f$ if $\fc = 0$ while $f' = 2f$ if $\fc = 1$. Set $e_j = a_{-1} \oplus \Delta_0 \oplus \cdots \oplus \Delta_j$ for all $j \ge 0$, with $e_{-1} = a_{-1}$, and observe that $J := \{ i : e_i = 0 \}$ is a profile. Define $(e'_j)$ and $J'$ similarly. Then $e'_j=e_j\oplus\theta_j$. These are precisely the profiles associated to the two
sets of admissible data by Lemma~\ref{lem:one-type}(ii).

Recall from \cite{APAW} that we call $(i-1,i)$ a \emph{transition} for $J$ if $i-1\in J$ and $i\not \in J$ or vice-versa, and a \emph{non-transition} otherwise. Thus $i$ is a transition for~$J$ if and only if $\Delta_i = 1$, and similarly for $J'$ and $\Delta'_i$. 
To translate the property of being valid into this language, 
let $\Theta = \{ i \in \Z/f'\Z : \theta_i = 1\}$  (for either $f' = f$ or $f' = 2f$, by abuse of notation). Thus $J'=J\triangle\Theta$. Then $(\Delta_i)$ is valid if and only if the profile $J \subset \Z/f'\Z$ is valid in the following sense.

\begin{defn}
\label{def:valid-J}  For a pair of virtual Serre weights $\sigma = \sigma_{\vec{\tv},\vec{\sv}}$ and $\sigma' = \sigma_{\vec{\tv}',\vec{\sv}'}$ with $\cX(\sigma) \cap \cX(\sigma') \neq \varnothing$, we say that a pair of profiles $\{ J, J^c\}$ in either $\Z/f\Z$ or $\Z/2f\Z$ is \emph{valid} if
\begin{itemize} 
    \item $u_i = 0$ implies that $(i-1,i)$ is a transition for $J$;
    \item $u_i = p$ implies that $(i-1,i)$ is not a transition for $J$;
        \item $u'_i = 0$ implies that $(i-1,i)$ is a transition for $J \triangle \Theta$;
    \item $u'_i = p$ implies that $(i-1,i)$ is not a transition for $J \triangle \Theta$,
\end{itemize}
or equivalently if the same list of conditions holds for $J^c$. As in Definition~\ref{def:valid}, the conditions for $u_i$ and for $u'_i$ are never in contradiction.
\end{defn}

\begin{remark}
     Note  that a tuple $(\Delta_i)$ determines only an unordered pair $\{J,J^c\}$, since it  determines the transitions into and out of $J$ but not whether any individual element lies in $J$;\  while a tuple $(\Delta_i)$ together with a choice of $a_{-1}$ determines $J$. For this reason it will be more natural to argue using the tuples $(\Delta_i)$, and we will translate into the language of transitions only in our final theorem statement.
\end{remark}

\begin{prop}\label{prop:small-pres}
Fix virtual Serre weights $\sigma,\sigma'$  with $\cX(\sigma)\cap\cX(\sigma')\ne\varnothing$. 
 Let $(\Delta_i)$ be valid, suppose $(\sigma,\sigma',(\Delta_i))$ is not central-exceptional, and choose bits $(a_i)$ as in Theorem~\ref{thm:param-choice-thm}. 
For the profiles $J$ and $J' = J \triangle \Theta$ just constructed, there exist types $\tau,\tau'$ (possibly scalar) such that $\sigma(\tau)_J=\sigma$ and $\sigma(\tau')_{J'} = \sigma'$, along with small presentations
\[
\tau=\tau(s,\mu),
\qquad
\tau'=\tau(s,\mu'),
\]
with the same tuple $s = (s_i)$ of Weyl group elements, such that
\[
 \mu'_i-\mu_i\in\{(0,0),(1,-1),(-1,1)\}.
\]
\end{prop}

\begin{proof}
Apply Lemma~\ref{lem:one-type}(ii) to the admissible data
$(\sigma,(\Delta_i),(a_i))$ and
$(\sigma',(\Delta'_i),(a'_i))$.
The resulting presentations $(s,\mu)$ and $(s,\widetilde\mu')$ have the same $s_i$'s, since
\[
 \Delta_i\oplus a_{i-1}\oplus a_i
 =\Delta'_i\oplus a'_{i-1}\oplus a'_i,
\]
and they are small by Theorem~\ref{thm:param-choice-thm}(i),(iii).

Let $(c_i)$ be the integers from Lemma~\ref{lem:carry-equation}(ii),
and put $
 \delta_i=\tfrac{1}{2}(c_i+a'_i-a_i). $
These are integers because
$c_i\equiv\theta_i\equiv a'_i-a_i\pmod2$.
The formulas in Lemma~\ref{lem:one-type}(ii), together with
\eqref{eq:d-def}, give
\[
 \mu_{i,1}+\mu_{i,2}
 =2\tv_i+u_i-p+pa_{i-1}-a_i,
\]
and similarly for $\widetilde\mu'$.
Taking the difference and using \eqref{eq:determinant-carry}
therefore gives
\[
 (\widetilde\mu'_{i,1}+\widetilde\mu'_{i,2})
 -(\mu_{i,1}+\mu_{i,2})
 =2(p\delta_{i-1}-\delta_i).
\]
Replace $\widetilde\mu'_i$ with
\[
 \mu'_i=\widetilde\mu'_i-(p\delta_{i-1}-\delta_i)(1,1).
\]
This gives an equivalent presentation, so preserves the type,
the associated virtual Serre weight, and smallness.
Now $\mu'_{i,1}+\mu'_{i,2} = \mu_{i,1}+\mu_{i,2}$, while
$\alpha^\vee(\mu'_i)-\alpha^\vee(\mu_i)=d'_i-d_i$.
Consequently
\[
 \mu'_i-\mu_i 
 =\tfrac12 (d'_i - d_i)\cdot (1,-1)
  \in\{(0,0),(1,-1),(-1,1)\}
\]
by Theorem~\ref{thm:param-choice-thm}(ii).
\end{proof}

To complete the proof of Theorem~\ref{thm:types-genuine} (and its appropriate generalization to virtual Serre weights)
it remains to determine when the types constructed in Proposition~\ref{prop:small-pres} are scalar.
By admissibility, the $\gamma_i$ cannot all equal $p-1$, 
so scalarity for $\tau$ means that every $\gamma_i=0$, and similarly for $\tau'$.
Examining \eqref{eq:gamma-def}, we see that $\gamma_i = 0$ under the following conditions.
\[
\begin{array}{c|c|c|c}
u_i & e_{i-1} & e_i & \Delta_i \\ \hline
0 & 1 & 0 & 1\\
1 & 1 & 1 & 0\\
p-1 & 0 & 1 & 1\\
p & 0 & 0 & 0,
\end{array}
\]
Examining the table, it follows that if $\gamma_i = 0$ for all $i$, then $u_i \in \{0,1,p-1,p\}$ for all $i$, and moreover
\[
\begin{aligned}
u_i\in\{0,p\} &\implies u_{i+1}\in\{p-1,p\},\\
u_i\in\{1,p-1\} &\implies u_{i+1}\in\{0,1\}.
\end{aligned}
\]
% The corresponding table for $\gamma_i = p-1$ is 
% \[
% \begin{array}{c|c|c|c}
% u_i & e_{i-1} & e_i & \Delta_i \\ \hline
% 0 & 0 & 1 & 1\\
% 1 & 0 & 0 & 0\\ %line1909
% p-1 & 1 & 0 & 1\\
% p & 1 & 1 & 0
% \end{array}
% \]
% and leads to exactly the same conclusions. 
For this reason we make the following definition.

\begin{defn}\label{def:boundary-wt} 
The virtual Serre weight $\sigma = \sigma_{\vec{\tv},\vec{\sv}}$ is a \emph{boundary weight} if $u_i = \sv_i + 1 \in \{0,1,p-1,p\}$ for all $i$, and  
\[
\begin{aligned}
u_i\in\{0,p\} &\implies u_{i+1}\in\{p-1,p\},\\
u_i\in\{1,p-1\} &\implies u_{i+1}\in\{0,1\}.
\end{aligned}
\]
\end{defn}

\begin{ex}\label{ex:bdry} Let $\sigma$ be a boundary weight.
  \begin{enumerate}
    \item If $\sigma$ is a true Serre weight, then either $u_i = 1$ for all $i$,  or else $\sigma$ is Steinberg.
    \item If $u_i \not\in \{1,p-1\}$ for all $i$, then $\sigma$ is Steinberg.
      \end{enumerate}
\end{ex}

Now suppose that $\sigma$ is a boundary weight, and suppose we are trying to construct types as in Theorem~\ref{thm:types-genuine} for the pair of weights $\sigma$, $\sigma'$. Let $(\Delta_i)$ be a valid tuple. Examining the table above, the condition that $\gamma_i =0 $ for all $i$ is simply that $\Delta_i \not\equiv u_i \pmod{2}$ for all $i$. 

\begin{defn}\label{def:bad-tuple}
    Let us say that $(\Delta_i)$ is \emph{bad} if $\Delta_i \not\equiv u_i \pmod{2}$ for all $i$.  Definition~\ref{def:valid} implies that such $(\Delta_i)$ is valid.
\end{defn}

If $\sigma$ is a boundary weight then it is precisely the bad tuple that leads to a scalar type $\tau$. In fact, if both $\sigma$ and $\sigma'$ are boundary weights, then the conditions $\Delta_i \not\equiv u_i \pmod{2}$ and $\Delta'_i \not\equiv u'_i \pmod{2}$ are equivalent, because \eqref{eq:local-carry} implies that $u_i - u'_i \equiv \theta_{i-1}+\theta_i \pmod{2}$. So, even if  $\sigma,\sigma'$ are both boundary weights, only one valid tuple $(\Delta_i)$ is bad.

Thus if $\sigma$ is a boundary weight, then the number of valid tuples is $2^n$ where $n$ is the number of $i\in \Z/f\Z$ with $u_i \in \{1,p-1\}$ and $u'_i \not\in \{0,p\}$, and the number of non-bad valid tuples is $2^n-1$. In particular, as long as there is at least one $i$ such that neither $u_i$ nor $u'_i$ lies in $\{0,p\}$, there are at least two valid tuples $(\Delta_i)$, and at least one valid tuple $(\Delta_i)$ not leading to scalar types.  For this reason we make the following definition.

\begin{defn}
  Suppose that $\sigma = \sigma_{\vec{\tv},\vec{\sv}}$ is a boundary weight.   We say that $\sigma'$ \emph{locks}~$\sigma$ if 
  \[ u_i \in \{1,p-1\} \implies u'_i \in \{ 0,p \} \]
for all $i$. 
\end{defn}

By Example~\ref{ex:bdry}(ii), if $\sigma$ is non-Steinberg then this condition is never vacuous. On the other hand, if $\sigma$ is Steinberg, then every $\sigma'$ locks $\sigma$.

Finally, putting it all together, we obtain the following.

\begin{thm}
\label{thm:types-final}
Suppose \(p\ge 7\). Let $\sigma, \sigma'$  be  virtual Serre weights such that $\cX(\sigma) \cap \cX(\sigma') \neq \varnothing$. Let $\{J,J^c\}$ be any valid pair of profiles (Definition~\ref{def:valid-J}). If $(\sigma,\sigma')$ is a central pair, suppose that  $(\sigma,\sigma',(\Delta_i))$ is not central-exceptional
in the sense of Definition~\ref{def:quadratic-exception}. 
\begin{enumerate}
  \item  After possibly interchanging $J$ and $J^c$, 
there exist tame types~\(\tau,\tau'\), possibly scalar, such that:
\begin{enumerate}
\item $\sigma = \sigma(\tau)_J$,
\item $\sigma' = \sigma(\tau')_{J \triangle \Theta}$,  %line1959
\item there exist small presentations
\[
\tau=\tau(s,\mu),
\qquad
\tau'=\tau(s,\mu')
\] 
with the same tuple $s = (s_i)$ of Weyl group elements, and such that
\[
\mu'_i - \mu_i \in\{(0,0), (1,-1), (-1,1)\}
\qquad\text{for all }i\in \Z/f\Z.
\]
\end{enumerate}
\item The type $\tau$ in (i) is scalar exactly when $\sigma$ is a
boundary weight and $(\Delta_i)$ is bad, and similarly for $\tau'$ and $(\Delta'_i)$.
Consequently both types are non-scalar for every valid pair except, when a boundary weight
occurs, the pair corresponding to the bad tuple.
In particular, there exists a valid pair of profiles giving
two non-scalar types unless one of the weights is boundary
and is locked by the other.
\end{enumerate}
\end{thm}

\begin{proof}
Apply Theorem~\ref{thm:param-choice-thm} and
Proposition~\ref{prop:small-pres}, followed by the boundary-weight
analysis above.
For the last assertion, at most one pair of profiles is excluded by the conditions that $(\sigma,\sigma',(\Delta_i))$ is not central-exceptional and/or that the tuple not be bad. But if $(\sigma,\sigma')$ is a central pair then every pair of profiles is valid;\ while if~$\sigma$ is a boundary  weight then  there is more than one valid pair of profiles unless $\sigma$ is locked by $\sigma'$ (and similarly with $\sigma,\sigma'$ interchanged).
\end{proof}

\begin{cor} Theorem~\ref{thm:types-genuine} holds.
\end{cor}

\begin{proof}
By Example~\ref{ex:bdry}(i), the only true non-Steinberg Serre weights that are boundary weights have $u_i = 1$ for all $i$, and the only true Serre weights that lock these are Steinberg. The last assertion of Theorem~\ref{thm:types-final} therefore applies.
\end{proof}

\begin{ex}\label{ex:negative-example}
The $f=2$ boundary weight $\sigma = \sigma_{(0,0),(-1,p-2)}$ is locked by the weight $\sigma' = \sigma_{(0,p-1),(p-3,p-1)}$, and there exists $\bar\rho \in \cX(\sigma) \cap \cX(\sigma')$ with 
$\bar\rho|_{I_K} \cong (\omega_0\omega_1)^{-1} \otimes (1 \oplus \omega_0^{p(p-1)})$. However, one can check that no pair of non-scalar types $\tau,\tau'$ satisfying the conclusion of Theorem~\ref{thm:types-final} exists for this pair of weights.
\end{ex}

In the application to Theorem~\ref{thm:transverse-weight-shifts} we will need the following variant of Theorem~\ref{thm:types-final} that applies to more than two weights simultaneously. 

\begin{thm}\label{thm:common-weight-shift-presentations} %line2009
Let $\mathcal{R}$ be a collection of $p$-bounded Hodge types $\ru$,
with associated virtual Serre weights $\sigma(\ru)$ and Hodge--Tate
weight differences $u_i(\ru)$. Suppose that for each $i \in \Z/f\Z$
the sums $r_{i,1} + r_{i,2}$ are independent of $\ru \in \mathcal{R}$, while $u_i(\ru) - u_i(\ru') \in \{-2,0,2\}$
for all $\ru,\ru' \in \mathcal{R}$.

Choose a tuple of bits $(\Delta_i)$ such that, for every $\ru \in \mathcal{R}$,
\[
 u_i(\ru)=0\Longrightarrow\Delta_i=1,\qquad
 u_i(\ru)=p\Longrightarrow\Delta_i=0.
\]
Assume for some $i,\ru$ that $u_i(\ru)$ belongs to $\{0,p\}$.

Then there exist tame types $\tau(\ru)$, possibly scalar, with small presentations $(s,\mu(\ru))$, and a common
profile $J$, with $(i-1,i)$ a transition exactly when
$\Delta_i=1$, such that
\[
 \sigma(\tau(\ru))_J=\sigma(\ru),\qquad
 \mu_i(\ru)-\mu_i(\ru')
 \in\{(0,0),(1,-1),(-1,1)\}
\]
for all $\ru,\ru' \in \mathcal{R}$.
The associated sequence of bits $(a_i)$ is common to the whole
family. The type $\tau(\ru)$ is scalar exactly when
$\sigma(\ru)$ is boundary and
$(\Delta_i)$ is bad.
In particular, if each boundary weight among the $\sigma(\ru)$ has an index with
$\Delta_i\equiv u_i(\ru) \pmod2$, then all of the types $\tau(\ru)$ are non-scalar.
If none of the $\sigma(\ru)$ is Steinberg, the tuple
$(\Delta_i)$ can always be chosen so that every type is non-scalar.
\end{thm}

\begin{proof}
For each $i$, let $R_i$ consist of the pairs
$(a_{i-1},a_i)\in\{0,1\}^2$ such that
\[
 0\le d_i(\ru)\le\frac{p+1}{2}
 \qquad\text{for every }\ru\in\mathcal R,
\]
where $d_i(\ru)$ is defined by \eqref{eq:d-def}
with $u_i=u_i(\ru)$.

For each $i$, there are at most two distinct values $u_i,u'_i$ of
$u_i(\ru)$ as $\ru$ varies over $\mathcal R$ (taking $u_i = u'_i$ if only one
value occurs), and they satisfy $|u_i - u'_i| \in \{0,2\}$.
Applying Lemma~\ref{lem:common-shape-onto} to $u_i,u'_i$
with $\theta_{i-1}=\theta_i=0$ shows that $R_i$
is surjective.
If one of $u_i,u'_i$ is $0$ then $\Delta_i=1$, so $R_i$ contains $(1,0),(1,1)$, while
if one of $u_i,u'_i$ is $p$ then $\Delta_i=0$, so $R_i$ contains $(0,0),(0,1)$.
Thus some $R_i$ is not bijective.
Proposition~\ref{prop:fixed-point-cond} gives an $f$-periodic
sequence of bits $(a_i)$ with $(a_{i-1},a_i)\in R_i$
for every $i$.

The proof of Theorem~\ref{thm:param-choice-thm}(iii)
shows that $d_i(\ru)=0$ implies
$\Delta_i\oplus a_{i-1}\oplus a_i=0$.
Thus Lemma~\ref{lem:small-admissible}(ii) makes
$(\Delta_i),(a_i)$ admissible for every $\sigma(\ru)$.

The dictionary between Serre weights and Hodge types gives $\tv_i(\ru)=1-r_{i,1}$.
Apply Lemma~\ref{lem:one-type}(ii) to each virtual Serre weight $\sigma(\ru)$, 
using the common bit sequences $(\Delta_i)$ and $(a_i)$, to obtain small presentations
$(s,\mu(\ru))$ and a common profile $J$.
Put $\tau(\ru)=\tau(s,\mu(\ru))$.
Then Lemma~\ref{lem:one-type} gives
$\sigma(\tau(\ru))_J=\sigma(\ru)$.

Equation~\eqref{eq:d-def} and the formulas for the presentations give
\begin{align*}
 d_i(\ru)-d_i(\ru')
 &=(2a_{i-1}-1)(u_i(\ru)-u_i(\ru')),\\
 \mu_{i,1}(\ru)+\mu_{i,2}(\ru)
 &=2-r_{i,1}-r_{i,2}-p(1-a_{i-1})-a_i.
\end{align*}
The second expression is independent of $\ru$. Consequently
\[
 \mu_i(\ru)-\mu_i(\ru')
 =\tfrac{1}{2}(d_i(\ru)-d_i(\ru')) \cdot (1,-1)
 \in\{(0,0),(1,-1),(-1,1)\}.
\]
Our usual  analysis of boundary weights gives the scalarity criterion.

For the final assertion, suppose none of the $\sigma(\ru)$
is Steinberg. If none is a boundary weight, every allowed tuple
$(\Delta_i)$ already gives non-scalar types.
Otherwise choose $\ru\in\mathcal R$ for which $\sigma(\ru)$
is a boundary weight. Since it is non-Steinberg, there is an index
with $u_i(\ru)\in\{1,p-1\}$.
At that index none of the $u_i(\ru')$, for $\ru'\in\mathcal R$,
is $0$ or $p$, since its difference from $u_i(\ru)$
is even and at most $2$ in absolute value.
Thus $\Delta_i$ is unrestricted.
Since all the $u_i(\ru)$ for fixed $i$ have the same parity,
all boundary weights in $\mathcal{R}$ must share the same bad tuple.
Choosing $\Delta_i$ to avoid that tuple makes every type in the construction
non-scalar.
\end{proof}

\subsection{Bits and shapes}

Assume $p\ge7$. Let $\tau=\tau(s,\mu)$ be a non-scalar
tame type with a small presentation, and let
$J\subset\Z/f'\Z$ be a profile.
Put $\sigma=\sigma(\tau)_J$ and let $S$ be the shape (as in \S\ref{sec:BK-compare}) such that
$Y_S^{\eta,\tau}=\cC^\tau(J)$.

Our goal in this subsection is to relate the shape $S$ to the data in the preceding constructions.

\begin{prop}\label{prop:interpret-S}  Let $(a_i)$ be the bits associated to $\tau(s,\mu)$ and $J$ by Lemma~\ref{lem:one-type}.
We have
\[
 S_i=L\Longleftrightarrow a_i=1,
 \qquad
 S_i=R\Longleftrightarrow a_i=0.
\]
\end{prop}

\begin{proof}
Suppose first that $\tau$ is principal series.
By the definition of the orientation permutations in
\cite[\S2.1]{KS24}, we have $s_{\mathrm{or},i}=\id$
if and only if $D_i>0$, where
\[
 D_i=\sum_{r=1}^f
       \varepsilon(\alpha_{i+r})d_{i+r}p^{f-r}.
\]
Substituting \eqref{eq:amazing-gamma-equation} and
telescoping gives
\[
 D_i=\sum_{r=1}^f\gamma_{i+r}p^{f-r}
       -(p^f-1)\alpha_{i+1}.
\]
Since $\tau$ is non-scalar and the $\gamma_i$ are in the range $[0,p-1]$, the  sum to the right of the equals sign lies strictly
between $0$ and $p^f-1$. Consequently
\[
 s_{\mathrm{or},i}=w_0^{\alpha_{i+1}}.
\]

Write $\tau=\eta_1\oplus\eta_2$ with the ordering supplied
by the presentation. The eigenbasis convention of
\cite[\S2.2]{KS24} orders the descent characters as
$(\eta_2,\eta_1)$. Thus the comparison in the proof of
\cite[Lem.~5.1]{KS24} gives
\[
 S_i=L\Longleftrightarrow
 \begin{cases}
 s_{\mathrm{or},i}=w_0,&i\in J,\\
 s_{\mathrm{or},i}=\id,&i\notin J.
 \end{cases}
\]
Since $e_i=\delta_{J^c}(i)$, this is equivalent to
$\alpha_{i+1}\oplus e_i=1$, or $a_i=1$.

Now suppose that $\tau$ is cuspidal.
Forget the additional descent from the unramified
quadratic extension $L$ to $K$. Over $L$, the type
is principal series, with the presentation obtained by
viewing $(s,\mu)$ as $2f$-periodic, and with the same
profile $J\subset\Z/2f\Z$.
The products defining $\alpha_i$ and the profile
defining $e_i$ are unchanged whether one regards $\tau(s,\mu)$ as a cuspidal type over $K$ or a principal series type over $L$, so Lemma~\ref{lem:one-type}
gives the same $f$-periodic sequence of bits $a_i=\alpha_{i+1}\oplus e_i$ in either case.
The normalized Frobenius matrices used in \cite[\S2.2]{KS24} to define the shape are also unchanged
and satisfy $A^{(i+f)}=A^{(i)}$.
Applying the principal series case over $L$ therefore
gives the asserted formula for the shape over $K$.
\end{proof}

\section{Local charts}\label{sec:charts-classes}
In this section, we recall the local charts and auxiliary
schemes of \cite{lhmm,KS24} and establish some preliminary
results for computing scheme-theoretic intersections
of reduced crystalline loci in the Emerton--Gee stack.
Let $p\ge7$. Fix a non-scalar tame type $\tau$ and a small presentation
$\tau\cong\tau(s,\mu)$ in the sense of
Definition~\ref{def:small-pres}.
Write $\eta=(1,0)$, and use the same symbol for the constant
tuple $((1,0))_{j\in\Z/f\Z}$.
We work over $\F$ throughout this section.
Take $f'=f$ if $\tau$ is principal series and $f'=2f$ if
$\tau$ is cuspidal. Let $K'$, $k'$, $e'$ and $h$ be as
defined in \S\ref{sec:fields}.

For an $\F$-algebra $\Lambda$, put
\[
\gS_{\Lambda}=(k'\otimes_{\Fp}\Lambda)[[u]],
\qquad v=u^{e'}.
\]
The Frobenius $\varphi$ acts by the $p$-power map on $k'$,
trivially on $\Lambda$, and sends $u$ to $u^p$.
The action of $\Gal(K'/K)$ on $\cO_{K'}$ induces an
action on $k'$. We extend this action to $\gS_{\Lambda}$ by
letting $\Gal(K'/K)$ act trivially on $\Lambda$ and setting
$g(u)=\overline{h(g)}u$ for $g\in\Gal(K'/K)$.

A rank two Breuil--Kisin module over $\Lambda$ with descent
data consists of a rank two finite projective
$\gS_{\Lambda}$-module $\gM$, a $\varphi$-semilinear map
$\varphi_{\gM}\colon\gM\to\gM$ whose linearization
\[
\Phi_{\gM}\colon\varphi^*\gM\longrightarrow\gM
\]
becomes an isomorphism after inverting $u$, and a semilinear
action of $\Gal(K'/K)$ commuting with $\varphi_{\gM}$.
It has height at most one if the cokernel of $\Phi_{\gM}$
is annihilated by $u^{e'}$.

The embeddings of $k'$ into $\F$ give an isomorphism
\[
k'\otimes_{\Fp}\Lambda
\xrightarrow{\sim}\prod_{\sigma:k'\hookrightarrow\F}\Lambda,
\qquad
a\otimes b\longmapsto(\sigma(a)b)_\sigma.
\]
For $j\in\Z/f'\Z$, let $\mathfrak e_j\in k'\otimes_{\Fp}\Lambda$
be the idempotent that maps to $1$ in the factor indexed by
$\kappa_j$ if $f'=f$, or by $\kappa'_j$ if $f'=2f$, and
to $0$ in every other factor.

Set $\gM_j=\mathfrak e_j\gM$, so that
$$\gM=\bigoplus_{j\in\Z/f'\Z}\gM_j.$$
We impose the determinant condition that $\det(\Phi_{\gM})$
has image $u^{e'}\det(\gM)$.
The descent data have type $\tau$ if each
$\gM_j/u\gM_j$ is Zariski-locally on $\Spec\Lambda$
isomorphic to $\tau\otimes_{\cO}\Lambda$ as a
representation of the inertia subgroup of $\Gal(K'/K)$.

Let $\YF$ be the stack of these modules of height at most
one, with the determinant condition and descent data of
type $\tau$. Thus $\YF$ is the stack $\cC^{\tau,\BT,1}$ of \cite{cegsA}; see
\cite[Rem.~2.6]{KS24}.

Write
\[
\gS_{\Lambda}^{0}
:=\gS_{\Lambda}^{\Gal(K'/K)}
=(k\otimes_{\Fp}\Lambda)[[v]].
\]
An \'etale $\varphi$-module of rank two with $\Lambda$-coefficients
is a finite projective $\gS_{\Lambda}^{0}[1/v]$-module $\cM$
of rank two, equipped with a $\varphi$-semilinear map
$\cM\to\cM$ whose linearization is an isomorphism.
For $j\in\Z/f\Z$, set
$\cM_j=\cM\otimes_{k\otimes_{\Fp}\Lambda,\,\kappa_j\otimes 1}\Lambda$.
Then
\[
\cM\cong\bigoplus_{j\in\Z/f\Z}\cM_j,
\]
and the linearization of Frobenius induces isomorphisms
$\varphi^*\cM_{j-1}\to\cM_j$, which we call the
\emph{partial Frobenius maps}.
If bases of the summands $\cM_j$ are chosen, these
isomorphisms are represented by matrices in
$\GL_2(\Lambda((v)))$. Here $\varphi$ on
$\Lambda((v))$ acts trivially on $\Lambda$ and sends
$v$ to $v^p$. We let $\Phi\text{-Mod}^{\et,2}_{K}$ be the stack over $\F$
that assigns to an $\F$-algebra $\Lambda$ the groupoid of
rank two \'etale $\varphi$-modules with $\Lambda$-coefficients.

Inverting $u$ and taking invariants gives a proper morphism
\[
\YF\longrightarrow
\Phi\text{-Mod}^{\et,2}_{K},
\qquad
\gM\longmapsto\bigl(\gM[1/u]\bigr)^{\Gal(K'/K)}.
\]
Its scheme-theoretic image $\cZ^{\tau,1}$ identifies with
$\cX^{\tau,\BT}_{\red}$ by \cite[Rem.~2.10]{KS24} and
the comparison in \S\ref{sec:BK-compare}. Write
$\pi\colon\YF\to\cZ^{\tau,1}$ for the induced morphism.

\subsection{A bounded part of the Grassmannian}
\label{sec:bdd-gr}

Let $T\subset\GL_2$ be the diagonal torus, and identify its
character lattice $X^*(T)$ with $\Z^2$ in the standard way.
Recall that the Weyl group of $\GL_2$ is $W=\{\id,w_0\}$,
with $w_0=(1\;2)$; we represent its elements by permutation
matrices. Write
\[
\widetilde W=X^*(T)\rtimes W
\]
for the extended affine Weyl group. For
$\nu=(\nu_1,\nu_2)\in X^*(T)$, let
$t_\nu=(\nu,\id)\in\widetilde W$, represented by
$v^\nu=\operatorname{diag}(v^{\nu_1},v^{\nu_2})$.
Write $\mu_j=(\mu_{j,1},\mu_{j,2})$.
The smallness hypothesis gives
$0\le\mu_{j,1}-\mu_{j,2}\le(p+1)/2<p-2$ for every $j$.

For an $\F$-algebra $\Lambda$, define
\begin{align*}
\LG(\Lambda)&:=\GL_2(\Lambda((v))),\\
\LGp(\Lambda)&:=\GL_2(\Lambda[[v]]),\\
\LGn(\Lambda)&:=\GL_2(\Lambda[1/v]),\\
\KpI(\Lambda)&:=
\{P\in\LGp(\Lambda):P\equiv\id\bmod v\},\\
\Kn(\Lambda)&:=
\{P\in\LGn(\Lambda):P\equiv\id\bmod 1/v\},\\
\Iw(\Lambda)&:=
\{P\in\LGp(\Lambda):P\bmod v\text{ is upper triangular}\},\\
\cA(\eta)(\Lambda)&:=
\left\{
P\in\Mat_2(\Lambda[[v]]):
\begin{array}{l}
P\bmod v\text{ is upper triangular},\\
\det P\in v\Lambda[[v]]^\times
\end{array}
\right\}.
\end{align*}
Let $\LGbd(\Lambda)\subset\LG(\Lambda)^{\Z/f\Z}$ be
the set of tuples $(P_j)_j$ such that, for each $j$,
\[
P_j\in v^{\mu_{j,2}}\Mat_2(\Lambda[[v]]),
\qquad
\det P_j\in
v^{\mu_{j,1}+\mu_{j,2}+1}\Lambda[[v]]^\times.
\]
Set
\[
\LGtau:=\prod_{j\in\Z/f\Z}\cA(\eta)s_j^{-1}v^{\mu_j}
\subset\LGbd.
\]

\begin{definition}
The \textit{shifted $\varphi$-conjugation} action of
$\LG^{\Z/f\Z}$ on itself is given by
\[
(P_j)_j\cdot_\varphi(Q_j)_j
:=\bigl(P_jQ_j\varphi(P_{j-1})^{-1}\bigr)_j.
\]
\end{definition}

The action of $\Iw^{\Z/f\Z}$ preserves $\LGtau$, and
\cite[Lem.~3.3]{KS24} gives an identification
\[
\YF\cong
\left[\LGtau\Big{/}_{\varphi}\Iw^{\Z/f\Z}\right].
\]
For $S=(S_j)_j\in\{L,R\}^{\Z/f\Z}$, define $\Y_S\subset\YF$
by imposing the following conditions on representatives
$(P_j)_j\in\LGtau$: for each $j$, the top left entry of
$P_jv^{-\mu_j}s_j$ is divisible by $v$ if $S_j=L$, and
the bottom right entry is divisible by $v$ if $S_j=R$.
These conditions are independent of the representative.
The substacks $\Y_S$ are precisely the irreducible
components of $\YF$ \cite[Thm.~2.7]{KS24}.
Let $\cZ^\tau_S$ be the scheme-theoretic image of $\Y_S$
under $\pi$, and write $\pi_S\colon\Y_S\to\cZ^\tau_S$
for the induced morphism.

The conditions defining $\LGbd$ are preserved by left and
right multiplication by $\LGp^{\Z/f\Z}$, and hence by
shifted $\varphi$-conjugation.
\begin{definition}
Define the fppf quotient sheaf
\[
\Grbd:=
\left[\left(\KpI^{\Z/f\Z}\right)
\Big{\backslash}\LGbd\right]
\]
by taking the quotient by left multiplication.
\end{definition}

The sheaf $\Grbd$ is representable by a finite type scheme
\cite[Rem.~3.10]{KS24}. By \cite[Lem.~3.11]{KS24},
there is an isomorphism
\[
\Grbd\cong
\left[\LGbd\Big{/}_{\varphi}
\left(\KpI^{\Z/f\Z}\right)\right].
\]
Evaluation at $v=0$ identifies $\LGp/\KpI$ with $\GL_2$,
so the natural map
\begin{equation}\label{eqn:Grbd-torsor}
\Grbd\longrightarrow
\left[\LGbd\Big{/}_{\varphi}
\left(\LGp^{\Z/f\Z}\right)\right]
\end{equation}
is a $\GL_2^{\Z/f\Z}$-torsor.

To $(P_j)_j\in\LGbd(\Lambda)$, associate the module
$(\gS_{\Lambda}^{0}[1/v])^2$ with partial Frobenius maps
given in the standard bases by
\[
v^{-(\mu_{j,1}+\mu_{j,2})}P_j.
\]
These matrices are invertible, so this is an
\'etale $\varphi$-module. Shifted $\varphi$-conjugation
by $(g_j)_j\in\LGp(\Lambda)^{\Z/f\Z}$ gives an isomorphic
module, with isomorphism given by the matrices $g_j$.
The construction therefore induces a morphism
\[
\left[\LGbd\Big{/}_{\varphi}
\left(\LGp^{\Z/f\Z}\right)\right]
\longrightarrow\Phi\text{-Mod}^{\et,2}_{K}
\]
as in \cite[(3.6)]{KS24}. It is a closed immersion
through which the morphism
$\YF\to\Phi\text{-Mod}^{\et,2}_{K}$ above factors
\cite[Props.~2.12 and~3.7]{KS24}. We therefore regard
$\cZ^{\tau,1}$ as a closed substack of this quotient.

For each $\tldz\in\widetilde W^{\Z/f\Z}$, the subscheme
\[
\widetilde U(\tldz):=
\left[\prod_{j\in\Z/f\Z}\LGn\,\tldz_j\right]
\cap\Grbd
\]
is open in $\Grbd$ and may be empty. Here brackets denote
the image in $\KpI^{\Z/f\Z}\backslash\LG^{\Z/f\Z}$.
The scheme $\widetilde U(\tldz)$ has a natural product
structure $\prod_j\widetilde U(\tldz_j)$.
Each point of $\smash{\widetilde U(\tldz_j)}$ is uniquely
represented by
\[
\kappa_jX_j\tldz_j,
\qquad \kappa_j\in\GL_2,\quad X_j\in\Kn.
\]

Following \cite[(3.17)]{KS24}, define the additional
objects and maps in the diagram below by requiring
the two squares marked $\square$ and the front, back
and side faces of both cubes to be cartesian.
\begin{equation}\label{diag:define-covers}
\begin{tikzcd}[row sep=4ex, column sep=1.7ex]
    \tldYz_S
    \arrow[rr]
    \arrow[dd, open]
    \arrow[dr, hook, "\mathit{cl.}"]
    & &
    \tldZz_S
    \arrow[hook, open]{dd}
    \arrow[dr, hook, "\mathit{cl.}"]
    \\
    &
    \widetilde{Y}^{\eta,\tau}(\tldz)
    \arrow[rr]
    \arrow[dd, open]
    & &
    \widetilde{\cZ}^{\tau,1}(\tldz)
    \arrow[dd, open]
    \arrow[r, hook, "\mathit{cl.}"]
    \arrow[ddr, phantom, "\square"]
    &
    \widetilde U(\tldz)
    \arrow[dd, open]
    \\
    \tldY_S
    \arrow[rr, "\widetilde{\pi}_S" {xshift=15pt}]
    \arrow[dd]
    \arrow[dr, hook, "\mathit{cl.}"]
    & &
    \tldZ_S
    \arrow[dd]
    \arrow[dr, hook, "\mathit{cl.}"]
    \\
    &
    \widetilde{Y}^{\eta,\tau}
    \arrow[rr, "\widetilde{\pi}" {xshift=-11pt}]
    \arrow[dd]
    & &
    \widetilde{\cZ}^{\tau,1}
    \arrow[dd]
    \arrow[r, hook, "\mathit{cl.}"]
    \arrow[ddr, phantom, "\square"]
    &
    \Grbd
    \arrow[dd, "(\ref{eqn:Grbd-torsor})"]
    \\
    \Y_S
    \arrow[rr, "\pi_S" {xshift=15pt}]
    \arrow[dr, hook, "\mathit{cl.}"]
    & &
    \cZ^\tau_S
    \arrow[dr, hook, "\mathit{cl.}"]
    \\
    &
    \YF
    \arrow[rr, "\pi"]
    & &
    \cZ^{\tau,1}
    \arrow[r, hook, "\mathit{cl.}"]
    &
    \left[\LGbd\Big{/}_{\varphi}
    \left(\LGp^{\Z/f\Z}\right)\right]
\end{tikzcd}
\end{equation}
Arrows labelled $\mathit{cl.}$ are closed immersions,
and arrows marked with a circle are open immersions.
The horizontal faces of the cubes need not be cartesian.
All objects in the upper four rows are schemes
\cite[Prop.~3.19]{KS24}.

The scheme $\tldZz_S$ is the scheme-theoretic image
of $\tldYz_S$ in $\widetilde U(\tldz)$
\cite[Lem.~3.20]{KS24}. The maps
$\tldZz_S\to\cZ^\tau_S$ are smooth, and their images
cover $\cZ^\tau_S$ as $\tldz$ varies
\cite[Rem.~3.23]{KS24}.

%\subsection{Local charts}

%\mar{BL: add remark about meaning of $\widetilde{Y}^{\eta, \tau}_S$ and $\tldZz_S$  BL: I think it would be good to explain the problem at this point, that $\cZ^{\tau}_S$ is the locus of reductions of crystalline representations of some weight, would it be possible to then also have a table of the pairs $(\tau, S)$, $(\tau', S')$ for which we need compute the intersection? this might mean moving some combinatorics earlier}
\subsection{Auxiliary schemes}\label{sec:aux} 
 Our goal in Part~\ref{part:local} is to compute the
scheme-theoretic intersection of $\cZ^\tau_S$ and
$\cZ^{\tau'}_{S'}$ for certain pairs.
To do so, we will intersect the charts
$\tldZ(\tldz)_S$ and
$\widetilde{\cZ}^{\tau'}(\tldz)_{S'}$.  This calculation would be elementary if both charts decomposed
as products over the embeddings, compatibly with the
product structure of $\widetilde U(\tldz)$.
However, such decompositions do not exist in general. Following \cite{KS24}, we therefore introduce auxiliary
schemes indexed by the embeddings and use their product
to compute these intersections.

\begin{definition}\label{defn:aux}
    Define $\tldBaj$ to be the closed $\F$--subscheme of $\PP^{1} \times \GL_2 \times \Kn \times \PP^{1}$ parameterizing tuples $$(l_j, \kappa_j, X_j, r_j) \in \PP^{1} \times \GL_2 \times \Kn \times \PP^{1}$$ such that  if $\tldl_j, \tldr_j$ are lifts to $\GL_2$ of $l_j, r_j \in \PP^{1}$ respectively under the map $\GL_2 \twoheadrightarrow \PP^{1}$ given by $\begin{psmallmatrix}
    a & b \\
    c & d
\end{psmallmatrix} \mapsto [c:d]$, then $$\widetilde{l}_j \kappa_j X_j \tldz_j \widetilde{r}_j^{-1} \in \cA(\eta) s_j^{-1} v^{\mu_j}.$$ 
\end{definition}
\begin{remark}
    The map $\GL_2 \twoheadrightarrow \PP^{1}$ mentioned in Definition \ref{defn:aux} induces a right action of $\GL_2$ on $\PP^{1}$, namely, for $r \in \PP^{1}$ and $\kappa \in \GL_2$, define $r\kappa$ by lifting $r$ to $\GL_2$, multiplying on the right by $\kappa$, and pushing down to $\PP^{1}$. We will frequently use this action.
\end{remark}

Let $\Baj \subset \tldBaj$ be the subscheme obtained by setting $\kappa_j =1$. There exists an isomorphism
    \begin{align}\label{eqn:tildeBa-decomp}
        \tldBaj &\xrightarrow{\sim} \Baj \times \GL_2 \\
    (l_j, \kappa_j, X_j, r_j) &\mapsto (l_j\kappa_j, 1, X_j, r_j), \kappa_j. \nonumber
    \end{align} 
We define further closed subschemes  $$\tldBaj_{S_j} \subset \tldBaj, \qquad \Baj_{S_j} \subset \Baj$$ by requiring that the top left entry of $\widetilde{l}_j \kappa_j X_j \tldz_j \widetilde{r}_j^{-1} v^{-\mu_j} s_j$ is divisible by $v$ if $S_j = L$ and the bottom right entry is divisible by $v$ if $S_j=R$.
Since $(s, \mu)$ is small, these criteria are independent of the choices of lifts $\tldl_j$ and $\tldr_j$. The isomorphism \eqref{eqn:tildeBa-decomp} induces $$\tldBaj_{S_j} \xrightarrow{\sim} \Baj_{S_j} \times \GL_2.$$
We define the map 
$$\widetilde{\pr_j} \colon \tldBaj_{S_j} \to \widetilde{U}(\tldz_j), \text{ by mapping } (l_j, \kappa_j, X_j, r_j) \mapsto \kappa_j X_j \tldz_j.$$ This is a projective map by \cite[Lem.~3.27]{KS24}. Denote by $\pr_j$ the restriction of $\widetilde{\pr_j}$ to $\Baj_{S_j}$ and by $Z_j$ the scheme-theoretic image of $\pr_j$. We also let $$p_j, q_j: \Baj_{S_j} \to \PP^1$$ be the maps $$(l_j, 1, X_j, r_j) \mapsto l_j, \qquad (l_j, 1, X_j, r_j)\mapsto r_j$$ respectively. 
We make the following notational remark.

\begin{remark}\label{rmk:notation-Xj}
    We will typically write $\kappa_j$ and $X_j$ for points of $\GL_2$ and
$L_1^{-}G$, respectively. We use the same symbols for the corresponding
coordinates on $\tldBaj$, their restrictions to closed subschemes, and
their pullbacks to products in which such subschemes occur as factors.
Via the multiplication isomorphism
\[
\GL_2 \times L_1^{-}G \xrightarrow{\sim} L^{-}G,
\]
the same convention applies to $\widetilde{U}(\tldz_j)\subset
L^{-}G\tldz_j$. This slight abuse of notation should cause no confusion.
\end{remark}

Let $(l_j, \kappa_j, X_j, r_j)$ be a point of $\tldBaj_{S_j}$ for each $j \in \Z/f\Z$. The closed subscheme of $$\tldBa_S := \prod_j \tldBaj_{S_j}$$ obtained by setting $l_{j-1} = r_j$ for each $j$ is isomorphic to $\tldYz_S$. The map $\pr_{\tldB} := \prod_j \widetilde{\pr_j}$ induces the horizontal arrow $\tldYz_S \to \tldZz_S$ of (\ref{diag:define-covers}).

\begin{remark}\label{rmk:scalar-auxiliary-scheme}
Let $(s,\mu)$ be a small presentation of a scalar tame type $\tau$,
and fix arbitrary tuples $\tldz\in\widetilde W^{\Z/f\Z}$ and
$S\in\{L,R\}^{\Z/f\Z}$. We may, and do, define $\Baj_{S_j}$,  $\smash{\tldBaj_{S_j}}$ and $\widetilde{\pr_j}$
in the same way as in the non-scalar case. This is possible
because Definition~\ref{defn:aux} uses
$(s,\mu)$ only through $s_j^{-1}v^{\mu_j}$, and $S_j$ specifies
which diagonal entry must be divisible by $v$. As in the case of non-scalar tame types, write
$\smash{\tldBa_S}$ for the product of the schemes $\tldBaj_{S_j}$
over $j$, and $\pr_{\tldB}$ for the product of the maps
$\widetilde{\pr_j}$.

Following the description of $\tldYz_S$ for non-scalar types, we
\emph{define} $\tldYz_S$ in the scalar case to be the closed subscheme
of $\tldBa_S$ cut out by $l_{j-1}=r_j$ for all $j$. We write
$\tldZz_S$ for its scheme-theoretic image in $\widetilde U(\tldz)$
under $\pr_{\tldB}$.
\end{remark}

 \subsection{Classification of \texorpdfstring{$\Baj_{S_j}$}{baj}}\label{subsec:classify-Baj}
We now recall from \cite[Sec.~4.1]{KS24} the following descriptions of certain
isomorphism classes of $(\Baj_{S_j},p_j,q_j,\pr_j)$

\begin{enumerate}
    \item\label{Baj-P1XP1} 
    The scheme $\Baj_{S_j}$ is isomorphic to
    $\Proj\F[x,y]\times\Proj\F[x',y']$. Under this identification,
    $X_j=\id$, $l_j\kappa_j=[x:y]$, and $r_j=[x':y']$. Thus $p_j$ and
    $q_j$ are the projections to the first and second factors, respectively.
    The map $\pr_j$ is constant, with value the point $\widetilde z_j$
    represented by $X_j=\id$. Hence
    $
        Z_j\cong\Spec\F.
    $
    \item\label{Baj-P1XA1} 
    The scheme $\Baj_{S_j}$ is isomorphic to
    $\Proj\F[x,y]\times\Spec\F[C]$. Under this identification, $l_j\kappa_j=[x:y]$, $X_j$ is parameterized by $C$ with $\Spec \F[C]$ identifying with a closed subscheme of $L_1^{-}G$, and
    $
        r_j=[C:1]$ or $r_j=[1:C].
    $
    Thus $p_j$ is projection to the first factor, while $q_j$ is projection
    to the second factor composed with the map $C \mapsto [C:1]$ or $[1:C]$. The map $\pr_j$ is projection to the second factor, and
    hence
    $
        Z_j\cong\Spec\F[C].
    $
    \item\label{Baj-blowup} 
     The scheme $\Baj_{S_j}$ is isomorphic to
    $$
        V(Dx-Cy,Bx+Dy)
        \subset\Spec\F[B,C,D]\times\Proj\F[x,y].
    $$
    Under this identification,
    $
        l_j\kappa_j=r_j=[x:y],
    $
    and $X_j$ is a point of $\Spec\F[B,C,D]/(D^2 + BC)$ which identifies with a closed subscheme of $L_1^{-}G$. The locus
    $X_j=\id$ is precisely the vanishing locus of $(B, C, D)$. Thus $p_j=q_j$ is
    projection to $\Proj\F[x,y]$, while $\pr_j$ records $B,C,D$. Consequently,
    $
        Z_j\cong\Spec\F[B,C,D]/(D^2+BC).
    $
    
    \item \label{Baj-A2} 
    The scheme $\Baj_{S_j}$ is isomorphic to $\Spec\F[B,C]$. Here $l_j\kappa_j$ is constant with value either
    $[0:1]$ or $[1:0]$, $X_j$ is a point of $\Spec \F[B, C]$ which identifies with a closed subscheme of $L_1^{-}G$, and
   $
        r_j=[C:1]$ or $r_j=[1:C].
    $
    Thus $p_j$ is constant, while $q_j$ is projection to $\Spec\F[C]$ composed with the map
    $C \mapsto [C:1]$ or $[1:C]$.
    The map $\pr_j$ induces an isomorphism
    $\Baj_{S_j}\cong Z_j \cong\Spec\F[B,C].
    $
    \item\label{Baj-P1XA1-constant-pj}The scheme $\Baj_{S_j}$ is isomorphic to
$\Spec\F[B]\times\Proj\F[x',y']$. Under this identification, $l_j\kappa_j$ is constant, with value either
    $[0:1]$ or $[1:0]$, $X_j$ is a point of $\Spec \F[B]$ which identifies with a closed subscheme of $L_1^{-}G$, and $r_j=[x':y']$. Thus $p_j$ is constant,
    $q_j$ is projection to the second factor, and $\pr_j$ is projection to
    the first factor. Hence
    $
        Z_j\cong\Spec\F[B].
    $
\end{enumerate}

Whenever $(\Baj_{S_j},p_j,q_j,\pr_j)$ admits one of the five descriptions above, we define its \textit{class} $T_j$ by setting $T_j=\cl1,\cl2,\cl3,\cl4,\cl5$ in cases
(\ref{Baj-P1XP1}), (\ref{Baj-P1XA1}), (\ref{Baj-blowup}), (\ref{Baj-A2}),
(\ref{Baj-P1XA1-constant-pj}), respectively. The class $T_j$ depends only on the data $s_j, \mu_j, \tldz_j, S_j$. Whenever we refer to $T = (T_j)_j$, we assume that every $T_j$ is defined, i.e., one of the five descriptions above applies, and in particular, $\Baj_{S_j}$ is non-empty. For each $j$ with $T_j \in \{\cl1, \cl2, \cl4, \cl5\}$, we define schemes $$\tldBaj_{S_j}^{\mathrm{I}} \subset \PP^1 \times \GL_2 \qquad \text{ and } \qquad \tldBaj_{S_j}^{\mathrm{II}} \subset L_1^{-}G \times \PP^1$$ via the following isomorphism:
\begin{align}\label{eqn:Baj-IandII}
    \tldBaj_{S_j} &\xrightarrow{\sim} \tldBaj_{S_j}^{\mathrm{I}} \times \tldBaj_{S_j}^{\mathrm{II}} \\
    (l_j, \kappa_j, X_j, r_j) &\mapsto (l_j\kappa_j, \kappa_j), (X_j, r_j). \nonumber
\end{align}

\subsection{A decomposition of \texorpdfstring{$\tldZz_S$}{ZzS} into a product of schemes} 
The scheme-theoretic image $\tldZz_S$ does not in general break into a product over the embeddings.  The different embeddings speak to each other.  However, depending on the class tuple $T$, we can break it up into a product based on intervals  (see \eqref{eq:Zproduct}) which we now describe.

\begin{definition}\label{defn:trn-schemes}
    Suppose $\frakt=(i-k,\ldots,i)$ is a sequence in $\Z/f\Z$
of length at most $f+1$ such that
$T_{i-k},T_i\in\{\cl1,\cl2,\cl4,\cl5\}$.
    \begin{enumerate}
        \item Define $B(\frakt)$ to be the scheme 
        \begin{multline*}
        \qquad \quad \widetilde{Ba}_{i-k}(\widetilde{z}_{i-k})_{S_{i-k}}^{\mathrm{I}} \times \widetilde{Ba}_{i-k+1}(\widetilde{z}_{i-k+1})_{S_{i-k+1}} \times \\
        \ldots \times \widetilde{Ba}_{i-1}(\widetilde{z}_{i-1})_{S_{i-1}} \times \widetilde{Ba}_{i}(\widetilde{z}_{i})_{S_{i}}^{\mathrm{II}}.
        \end{multline*}
        \item Define $Y(\frakt)$ to be the closed subscheme of $B(\frakt)$ obtained by setting $l_{j-1} = r_{j}$ for each $j \in \{i-k+1, \ldots, i\}$. Denote by $\Delta(\frakt)$ the map $Y(\frakt) \hookrightarrow B(\frakt)$.
        \item Let 
\begin{align*}
    Z_{\tldB}(\frakt) \stackrel{\text{def}}{=} \GL_2 \times (\GL_2 \times Z_{i-k+1}) \times \ldots \times (\GL_2 \times Z_{i-1}) \times Z_{i} 
\end{align*}
where $Z_j$ is the scheme-theoretic image of $\Baj_{S_j}$ under $\pr_j$ and $\GL_2 \times Z_j$ is isomorphic to the scheme-theoretic image of $\tldBaj_{S_j}$ under $\widetilde{\pr_j}$ (using the isomorphism $\GL_2 \times L_1^{-}G \cong L^{-}G$). 
    \end{enumerate}
    \end{definition}
\begin{definition}
    We will call a finite set $\gT$ of sequences in $\Z/f\Z$ a \textit{fragmentation compatible with} a class tuple $T$, or simply a \textit{fragmentation} if $T$ is understood, if the following conditions are satisfied:
    \begin{itemize}
        \item the length of each $\frakt \in \gT$, denoted $l(\frakt)$, is $\geq 2$;
        \item for $\frakt = (i-k, \ldots, i) \in \gT$, $T_{i-k}, T_i \in \{\cl1, \cl2, \cl4, \cl5\}$;
        \item the elements of $\gT$ can be ordered as $\frakt_1, \ldots, \frakt_m$ for some $m$ such that the end point of $\frakt_{j-1}$ is the starting point of $\frakt_{j}$ for each $j \in \{2, \ldots, m\}$, and the end point of $\frakt_{m}$ is the starting point of $\frakt_1$;
        \item $\sum_{\frakt\in\gT}(l(\frakt)-1)=f$.
    \end{itemize}
Given two fragmentations $\gT_1$ and $\gT_2$, we say $\gT_1$ is \emph{finer} than $\gT_2$ if every sequence in $\gT_1$ is a subsequence of a sequence in $\gT_2$.
\end{definition}

\begin{remark}
    If, $T_j = \cl3$ for all $j$, %or more generally if $T_j \in \{0, \cl3\}$ for each $j$, 
    then there is no fragmentation. If not, then there is a unique finest fragmentation $\gT$ compatible with $T$ with the property that for each $\frakt = (i-k, \ldots, i) \in \gT$ with $l(\frakt) \geq 3$, $T_{j} =\cl3$ for each $j \in \{i-k+1, \ldots, i-1\}$.  
\end{remark}

\begin{remark}
    There is a notion of fragmentation in \cite{lhmm} that is not applicable in our context. Our definition is literally different, although both definitions serve a similar technical purpose. The set denoted $\gT$ in \cite{KS24} is the finest fragmentation compatible with $T$ in terms of the language introduced above.
\end{remark}

\begin{remark}
    In considering a fragment $\frakt = (i-k, \ldots, i)$, we implicitly fix a representative in $\mathbb Z$ of the class
$i-k\in\mathbb Z/f\mathbb Z$, and regard $\frakt=(i-k,\ldots,i)$ as the
consecutive increasing sequence of integers beginning with this representative. We
use the same symbols for these integers and for their residue classes modulo $f$.
Consequently, inequalities involving indices in $\{i-k, \ldots, i\}$ are unambiguous. For $a,b\in\mathbb Z$, we write
$
[a,b]=\{j\in\mathbb Z\mid a\leq j\leq b\}.
$ 
\end{remark}

\begin{defn} \label{defn:irreg}
 Given a class tuple $T$, we let $T^{\mathrm{irr}}$ be the set of pairs $(i-1, i)$ of $\Z/f\Z$ such that $T_{i-1} \in \{\cl1, \cl2\}$ and $T_i \in \{\cl1, \cl5\}$. The set $T^{\mathrm{irr}}$ is a subset of the finest fragmentation compatible with $T$. 
\end{defn} 
The superscript $\mathrm{irr}$ stands for ``irregular'':
in the setting of Proposition~\ref{prop:irregular-edges}(iii) later, we will have  $(i-1,i)\in T^{\mathrm{irr}}$ if and only if the Hodge type
associated to $\cZ^\tau_S$ is irregular at $i$.

Let $\gT$ be a fragmentation. Then there exist obvious isomorphisms
\begin{align}\label{eqn:product-decomp}
    \tldBa_S \xrightarrow{\sim} \prod_{\frakt \in \gT} B(\frakt), \nonumber \\
    \tldYz_S \xrightarrow{\sim} \prod_{\frakt \in \gT} Y(\frakt)
\end{align}
which induce an identification of the scheme--theoretic image of $\tldBa_S$ under $\pr_{\tldB}$, with the scheme $\prod_{\frakt \in \gT} Z_{\tldB}(\frakt)$. Thus, the map $\pr_{\tldB}$ induces proper and scheme--theoretically dominant maps $\pr(\frakt)\colon B(\frakt) \to Z_{\tldB}(\frakt)$. Let $\cZ(\frakt)$ denote the scheme--theoretic image of $Y(\frakt)$ under $\pr(\frakt)$. We will denote the map $Y(\frakt) \to \cZ(\frakt)$ by $\pr(\frakt)$ as well. There exists an obvious isomorphism 
\begin{equation} \label{eq:Zproduct}
    \tldZz_S \xrightarrow{\sim} \prod_{\frakt \in \gT} \cZ(\frakt).
\end{equation}
%\mar{BL: might move the diagram which appears below up here to explain what all the pieces are}
If we are in a setting with varying $\tau$ and $S$,
we sometimes write $B(\frakt, \tau, S)$, $Y(\frakt, \tau, S)$, $\pr(\frakt, \tau, S)$, $Z_{\widetilde{B}}(\frakt, \tau, S)$ and $\cZ(\frakt, \tau, S)$ in lieu of $B(\frakt)$, $Y(\mathfrak{t})$, $\pr(\frakt)$, $Z_{\widetilde{B}}(\frakt)$  and $\cZ(\mathfrak{t})$ respectively. If $\tau$ is fixed but $S$ varies, we write $B(\frakt, S)$, $Y(\frakt, S)$, $\pr(\frakt, S)$, $Z_{\widetilde{B}}(\frakt, S)$ and $\cZ(\frakt, S)$ respectively.

\begin{remark}\label{rmk:fragment-data}
In the geometric arguments below, we will modify the data
on a fixed fragment to reduce to simpler cases.
These modifications may produce scalar tame types.
Moreover, the two endpoints of a fragment may coincide
in $\Z/f\Z$, preventing us from changing their data
independently. Therefore, before making any such modification, we will tacitly apply
the construction below and continue to denote the resulting
tuples by $s,\mu,\tldz,S$. The construction
copies the data on the fragment to distinct indices and
adds an entry that keeps the tame type non-scalar, without
changing the schemes associated to the fragment.

Explicitly, for a fragment $\frakt=(i-k,\ldots,i)$, define
tuples $s^{\mathrm{new}},\mu^{\mathrm{new}},\tldz^{\mathrm{new}}$
and $S^{\mathrm{new}}$, indexed by $\Z/(k+2)\Z$ with
representatives $i-k,\ldots,i+1$, by
$$
(s^{\mathrm{new}}_j,\mu^{\mathrm{new}}_j,
\tldz^{\mathrm{new}}_j,S^{\mathrm{new}}_j)
=
\begin{cases}
(s_j,\mu_j,\tldz_j,S_j), & i-k\le j\le i,\\
(\id,(1,0),v\id,R), & j=i+1.
\end{cases}
$$
When $k=f$, the data at $i-k$ and $i$ are thus copied to
two distinct indices. The class corresponding to the added datum is $\cl3$
and $\langle\mu^{\mathrm{new}}_{i+1},\alpha^\vee\rangle=1$.
Modifying $(s^{\mathrm{new}},\mu^{\mathrm{new}})$ on $[i-k,i]$
while preserving smallness therefore keeps the tame type
non-scalar.

The construction identifies $B(\frakt)$ for the original
and new tuples, preserving all coordinates, the subscheme
$Y(\frakt)$ and the projection $\pr(\frakt)$.
Thus, $\cZ(\frakt,\tau,S)$ is also unchanged.
%Henceforth, whenever we modify the data on a fixed fragment
%$\frakt=(i-k,\ldots,i)$, we tacitly apply this construction
%first, without changing notation.
\end{remark}

We now establish properties of $Y(\frakt)$, $\cZ(\frakt)$
and $\pr(\frakt)$ that will be used in our intersection
calculations. We first record information about the dimensions. 

\begin{lemma}\label{lem:Z-dim}
    Let $S$ be fixed, with corresponding class tuple $T$.  
    If a fragmentation does not exist, then $$\dim \tldZz_{S} = \dim \tldYz_S.$$ Otherwise, let $\gT$ be the finest fragmentation compatible with $T$.
 Then $$\dim \cZ(\frakt) < \dim Y(\frakt) \text{ if and only if }\frakt \in T^{\mathrm{irr}}.$$ Additionally, in this case, $Y(\frakt) \cong \PP^{1} \times \cZ(\frakt)$.

\end{lemma}
\begin{proof}
    This follows from the proofs of \cite[Lems.~4.8,~4.9]{KS24}.
\end{proof}

\begin{lemma}\label{lem:Y-dim}
    Let $S$ be a fixed shape with $T$ the associated class tuple and $\gT$ a fragmentation. If $\frakt = (i-k, \ldots, i) \in \gT$ with $T_j = \cl3$ for each $j \in \{i-k, \ldots, i\} \smallsetminus \{i-k, i\}$, then 
    \begin{align*}
        \dim Y(\frakt) = \begin{cases}
            5  l(\frakt) - 5 &\text{ if } T_{i-k}, T_i \in \{\cl1, \cl2\}, \\
            5  l(\frakt) - 5 &\text{ if } T_{i-k}, T_i \in \{\cl4, \cl5\}, \\
            5  l(\frakt) - 4 &\text{ if } T_{i-k} \in \{\cl1, \cl2\}, T_i \in \{\cl4, \cl5\}, \\
            5  l(\frakt) - 6 &\text{ if } T_{i-k} \in \{\cl4, \cl5\}, T_i \in \{\cl1, \cl2\}.
        \end{cases}
    \end{align*}
\end{lemma}
\begin{proof}
By \cite[Lem.~4.19]{KS24}, whose proof applies to any
$\tldz$ for which the class tuple $T$ is defined,
the scheme $Y(\frakt)$ is a complete intersection
in $B(\frakt)$ cut out by $l(\frakt)-1$ equations. Hence
    $$
        \dim Y(\frakt)=\dim B(\frakt)-l(\frakt)+1.
    $$
    It remains to compute $\dim B(\frakt)$. Each $j\in M =[i-k+1, i-1]$ contributes
    $$
        \dim \tldBaj_{S_j} = \dim \GL_2+\dim \Baj_{S_j} = 6,
    $$
    using \cite[Lem.~4.12]{KS24}. Therefore
    $$
        \dim B(\frakt)
        =
        \dim \widetilde{Ba}_{i-k}(\tldz_{i-k})^{\mathrm{I}}_{S_{i-k}}
        +6(l(\frakt)-2)
        +\dim \widetilde{Ba}_{i}(\tldz_{i})^{\mathrm{II}}_{S_i}.
    $$
    From the explicit descriptions of the five classes, the first term on the right hand side of the equality is $5$ if
    $T_{i-k}\in\{\cl1,\cl2\}$ and $4$ if $T_{i-k}\in\{\cl4,\cl5\}$, while the last term is $1$
    if $T_i\in\{\cl1,\cl2\}$ and $2$ if $T_i\in\{\cl4,\cl5\}$.
\end{proof}

\begin{lemma}\label{lem:T4-5-A1}
    Let $S$ be fixed with $T$ the corresponding class tuple.  Let $\gT$ be a fragmentation and $\frakt = (i-k, \ldots, i) \in \gT$.  Suppose one of the following is true:
    \begin{enumerate}
        \item $T_i =\cl4$, so that $\widetilde{Ba}_i(\tldz_i)^{\mathrm{II}}_{S_i} \cong \Spec\F[B, C]$ and $\pr_i$ induces an identification $Z_i \cong \Spec\F[B, C]$, or
        \item $T_i =\cl5$ so that $\widetilde{Ba}_i(\tldz_i)^{\mathrm{II}}_{S_i} \cong \Spec\F[B] \times \PP^{1}$ and $\pr_i$ induces an identification $Z_i \cong \Spec\F[B]$.
    \end{enumerate}
Then the vanishing locus of $B$ in $\cZ(\frakt)$ has codimension $1$ in $\cZ(\frakt)$ and is the scheme-theoretic image of the vanishing locus of $B$ in $Y(\frakt)$.  
\end{lemma}
\begin{proof}
%As before we only need to check the statement for $Y(\frakt)$ and $\cZ(\frakt)$.
The key observation is that $Y(\frakt) \cong Y'(\frakt) \times \Spec \F [B]$ where  $Y'(\frakt)$ is the subscheme of
\[\widetilde{Ba}_{i-k}(\widetilde{z}_{i-k})_{S_{i-k}}^{\mathrm{I}} \times \widetilde{Ba}_{i-k+1}(\widetilde{z}_{i-k+1})_{S_{i-k+1}} \times \\
        \ldots \times \widetilde{Ba}_{i-1}(\widetilde{z}_{i-1})_{S_{i-1}} \times \widetilde{Ba}_{i}(\widetilde{z}_{i})_{S_{i}}^{\mathrm{II}}.
\]
where $B =0$ and $l_{j-1} = r_j$ for $i-k+1 \leq j \leq i$ because, in both cases, $B$ is unconstrained in the equations $l_{j-1} = r_j$. 
Letting $Z'(\frakt)$ denote the scheme-theoretic image of $Y'(\frakt)$, we similarly see that $\cZ(\frakt)  \cong Z'(\frakt) \times \Spec \F [B]$ compatibly with $\pr(\frakt)$ using that $Z_i \cong \Spec \F[B, C]$ (resp.  $Z_i \cong \Spec \F[B]$).  
%The scheme $\widetilde{Ba}_i(\tldz_i)^{\mathrm{II}}_{S_i}$ is evidently isomorphic to an affine line over the vanishing locus of $B$, with the affine coordinate given by $B$. If $(X_i, r_i) \in \widetilde{Ba}_i(\tldz_i)^{\mathrm{II}}_{S_i}$, then $r_i$ does not satisfy any relation involving $B$. Therefore, we obtain an identification of $Y(\frakt)$ and $\cZ(\frakt)$ with affine lines over the vanishing loci of $B$ in $Y(\frakt)$ and $\cZ(\frakt)$ respectively, where the affine coordinate in each case is again given by $B$. Thus, $\pr(\frakt)$ descends to a proper and scheme-theoretically dominant morphism from the vanishing locus of $B$ in $Y(\frakt)$ onto the vanishing locus of $B$ in $\cZ(\frakt)$.
\end{proof}

Apart from the isomorphism class of $(\Baj_{S_j},p_j,q_j,\pr_j)$, the relative configuration of $\Baj_L$ and $\Baj_R$ will be relevant for our purposes. To that end, we will only consider $\tldz_j$ such that $\Baj$ satisfies certain conditions that we now explain. 

\begin{hypothesis}\label{defn:standard}
Fix $j$ and the data $(s_j,\mu_j,\tldz_j)$.
For every $S_j,S'_j\in\{L,R\}$ such that $\Baj_{S_j}$ and
$\Baj_{S'_j}$ are nonempty, their respective classes $T_j$ and $T'_j$
are defined and satisfy the following conditions:
\begin{enumerate}[label=\textup{(S\arabic*)},ref=S\arabic*]
    \item\label{std:S1}
    $S_j=S'_j$ if and only if $T_j=T'_j$;

    \item\label{std:S2}
    if $\<\mu_j,\alpha^\vee\>=0$, then
    \[
        T_j,T'_j\in\{\cl2,\cl5\};
    \]

    \item\label{std:S3}
    if $\<\mu_j,\alpha^\vee\>=1$, then either
    \[
        T_j,T'_j\in\{\cl1,\cl3\}
        \qquad\text{or}\qquad
        T_j,T'_j\in\{\cl2,\cl4\};
    \]

    \item\label{std:S4}
    if $\<\mu_j,\alpha^\vee\> > 1$, then
    \[
        T_j,T'_j\in\{\cl2,\cl4\}.
    \]
\end{enumerate}

If $\Baj_L$ and $\Baj_R$ are both nonempty, we further require that one
of the following three conditions holds:
\begin{enumerate}[label=\textup{(S5\alph*)},ref=S5\alph*]
    \item\label{std:S5a}
    The scheme $\Baj$ is a closed subscheme of
    $$
        \Proj\F[x,y]\times\Spec\F[B]\times\Proj\F[x',y'],
    $$
    where $l_j\kappa_j=[x:y]$, $r_j=[x':y']$, and $ B$ parametrizes
    $X_j$. The scheme $\Baj_L$ is cut out by
    $[x':y']=[B:1]$ or by $[x':y']=[1:B]$, while $\Baj_R$ is cut out
    by $[x:y]=[0:1]$ or by $[x:y]=[1:0]$. Thus, $S_j = L$ implies $T_j = \cl2$, and $S_j = R$ implies $T_j = \cl5$. Moreover, we have
    $$\tldBaj_{L}^{\mathrm{I}} \supset \tldBaj_{R}^{\mathrm{I}},\qquad \tldBaj_{L}^{\mathrm{II}} \subset \tldBaj_{R}^{\mathrm{II}}.$$

    \item\label{std:S5b}
    The scheme $\Baj$ is a closed subscheme of $$\Proj \F[x, y] \times \Spec \F[B, C, D]/(D^2 + BC) \times \Proj \F[x', y'],$$ where $l_j \kappa_j = [x:y]$, $r_j = [x': y']$ and the variables $B, C, D$ parametrize $X_j$. 
    The scheme $\Baj_{L}$ is the locus where $X_j = \id$ in $\Baj$ and is obtained by setting $B = C = D = 0$. On the other hand, $\Baj_{R}$ is obtained by setting $[x:y] = [x':y']$. Thus, $S_j = L$ implies $T_j = \cl1$, and $S_j = R$ implies $T_j = \cl3$.

    \item\label{std:S5c}
    The scheme $\Baj$ is a closed subscheme of
$$
\Proj \F[x, y] \times\Spec\F[B,C]
$$
where $l_j\kappa_j=[x:y]$, the variables $B,C$ parametrize $X_j$, and
$r_j=[C:1]$ or $[1:C]$. The scheme $\Baj_{L}$ is the vanishing locus of $B$, and $\Baj_R$ is cut out by $[x:y]=[0:1]$ or by $[x:y]=[1:0]$. Thus, $S_j = L$ implies $T_j = \cl2$, and $S_j = R$ implies $T_j = \cl4$. Moreover, we have
    $$\tldBaj_{L}^{\mathrm{I}} \supset \tldBaj_{R}^{\mathrm{I}},\qquad \tldBaj_{L}^{\mathrm{II}} \subset \tldBaj_{R}^{\mathrm{II}}.$$
\end{enumerate}

\end{hypothesis}

We say that $\tldz=(\tldz_j)_j$ satisfies
Hypothesis~\ref{defn:standard} relative to $\tau=\tau(s,\mu)$
if $\tldz_j$ satisfies it relative to $(s_j,\mu_j)$ for every $j$.

 \begin{remark}\label{rmk:std-z}
By \cite[Lem.~4.1, Tables~1,2, \S4.1]{KS24},
Hypothesis~\ref{defn:standard} holds for
$\tldz_j=\tldw_js_j^{-1}v^{\mu_j}$ with
$\tldw_j\in\{w_0t_\eta,t_{w_0\eta}\}$.
The proof of Proposition~\ref{prop:T-defined} will
show that it also holds for
$\smash{\tldz_j=\tldw_js_j^{-1}v^{\mu'_j}}$
when $(s_j,\tldw_j)\in
\{(\id,t_{w_0\eta}),(w_0,w_0t_\eta)\}$
and $\mu'_j=(\mu_{j,1}+1,\mu_{j,2}-1)$.
% The proof of Proposition~\ref{prop:T-defined} will
% show that it also holds for
% $\smash{\tldz_j=\tldw_js_j^{-1}v^{\mu'_j}}$
% in either of the following cases:
% \begin{itemize}
% \item $(s_j,\tldw_j)\in
% \{(\id,t_{w_0\eta}),(w_0,w_0t_\eta)\}$
% and $\mu'_j=(\mu_{j,1}+1,\mu_{j,2}-1)$.
% \item $(s_j,\tldw_j)=(\id,t_{w_0\eta})$
% and $\mu'_j=(k,k)$, where
% $k=\mu_{j,1}-1=\mu_{j,2}+1$.
% \end{itemize}
For the pairs of tame types considered in
\S\ref{subsec:setup-2-types}, the schemes
\[
\widetilde{\cZ}^{\tau}(\tldz)_S
\cap\widetilde{\cZ}^{\tau'}(\tldz)_{S'}
\]
form a smooth cover of
$\cZ^\tau_S\cap\cZ^{\tau'}_{S'}$ as $\tldz$ varies.
By Lemmas~\ref{lem:empty-chart} and~\ref{lem:redundant-zj},
this remains a smooth cover after restricting each
$\tldz_j$ to the forms listed above.
\end{remark}

For the rest of this section, we assume that $\tldz$ satisfies
Hypothesis~\ref{defn:standard}.
\begin{lemma}\label{lem:4-to-2}
   Let $S(1)$ and $S(2)$ be two shapes with corresponding class tuples $T(1)$ and $T(2)$ respectively, and $\gT$ a fragmentation compatible with both. Let $\frakt=(i-k, \ldots, i) \in \gT$. Let $T(1)_i =\cl2$ and $T(2)_i =\cl4$. Let $S$ be the shape such that
$$
S_j=S{(2)}_j \quad \text{for } j\neq i,
\qquad
S_i=S{(1)}_i.
$$
Then
$
\cZ(\frakt,S)\subset \cZ(\frakt,S{(2)}),
$
and there is a natural isomorphism
$$
\cZ(\frakt, S(1)) \cap \cZ(\frakt, S(2)) \cong \cZ(\frakt, S(1)) \cap \cZ(\frakt, S).
$$
\end{lemma}
\begin{proof}
    Since $\tldz_i$ satisfies Hypothesis~\ref{defn:standard}, $\widetilde{Ba}_i(\tldz_i)_{S(1)_i}^{\mathrm{II}}$ is the vanishing locus of $B$ in $ \widetilde{Ba}_i(\tldz_i)_{S(2)_i}^{\mathrm{II}} \cong \Spec \F[B, C]$. 
    Thus, $\cZ(\frakt, S(1)) \cap \cZ(\frakt, S(2))$ is contained in the vanishing locus of $B$ in $\cZ(\frakt, S(2))$.
    Arguing as in Lemma \ref{lem:T4-5-A1}, we see that $Y(\frakt, S(2))|_{B =0} = Y(\frakt, S)$ and that $\cZ(\frakt, S(2))|_{B =0} = \cZ(\frakt, S)$.   
   % Since the coordinate $r_{i}$ on $\widetilde{Ba}_i(\tldz_i)_{S(1)_i}^{\mathrm{II}}$ does not satisfy any non-trivial relations involving $B$, the vanishing locus of $B$ in $Y(\frakt, S(2))$ is identified with $Y(\frakt, S)$. An application of Lemma \ref{lem:T4-5-A1} finishes the proof.
\end{proof}

The remaining technical lemmas study the locus where $X_j = \mathrm{id}$ on  $\cZ(\frakt)$ in the case $T_j = \cl3$.  Note that this condition makes sense because $\widetilde{U}(\tldz_j)\subset
L^{-}G\tldz_j$ and \[\GL_2 \times L_1^{-}G \xrightarrow{\sim} L^{-}G.\]

The first lemma allows us to replace type \cl3 with type \cl1 for studying certain intersections:
\begin{lemma}\label{lem:3-to-1}
  Let $S(1)$ and $S(2)$ be shapes, with respective class tuples $T(1)$
and $T(2)$. Suppose that, for some $i\in \Z/f\Z$,
$$
T(1)_i=\cl3,\qquad T(2)_i=\cl1,
$$
and that either $T(1)_{i-1}\in\{\cl1,\cl2\}$ or
$T(1)_{i+1}\in\{\cl1,\cl5\}$. Let $S$ be the shape obtained from $S(1)$ by switching the shape at the $i$-th entry and leaving the rest the same.
Let
$$
V\subset \tldZz_{S(1)}
$$
be the closed subscheme cut out by the equation $X_i=\id$. Then there exists a
natural closed immersion $\tldZz_S\hookrightarrow \tldZz_{S(1)}$
identifying $\tldZz_S$ with $V$. Moreover,
$$
\tldZz_{S(1)}\cap\tldZz_{S(2)}
=
\tldZz_S\cap\tldZz_{S(2)}
$$
as scheme-theoretic intersections. 
\end{lemma}
\begin{proof}
Since $X_{i} = \id$ on $\tldZz_{S(2)}$, %\mar{BL:I'm confused by this claim}
$$\tldZz_{S(1)} \cap \tldZz_{S(2)} = V \cap \tldZz_{S(2)}. $$ 
Thus, it will suffice to show that $V = \tldZz_{S}$. Let $V(Y) \subset \tldYz_{S(1)}$ be the preimage of $V$. 

There exists an obvious inclusion $V(Y) \xhookrightarrow{\iota} \tldYz_S$ given by mapping 
\begin{align*}
   ((l_j, \kappa_j, X_j, r_j))_{j\in \Z/f\Z} \mapsto
    ((l_j, \kappa_j, X_j, r_j))_{j\in \Z/f\Z}.
\end{align*}
 The map $\iota$ admits a splitting $\tldYz_{S} \xrightarrow{\alpha} V(Y)$ given by
\begin{align*}
   ((l_j, \kappa_j, X_j, r_j))_{j\in \Z/f\Z} \mapsto ((l'_j, \kappa_j, X_j, r'_j))_{j\in \Z/f\Z}
\end{align*}
where, if $T(1)_{i-1} \in \{\cl1, \cl2\}$, then $l'_{j}  = r'_{j+1} =r_{j+1} = l_j$ for each $j \neq i-1$, while $l'_{i-1} = r'_{i} = l_{i} \kappa_{i}$. Otherwise, $T(1)_{i+1} \in \{\cl1, \cl5\}$ and we set $l'_{j}  = r'_{j+1} =r_{j+1} = l_j$ for each $j \neq i$, while $l'_{i} = r'_{i+1} = r_{i}\kappa_{i}^{-1}$.

Evidently, both $\iota$ and $\alpha$ are compatible with the restriction of the map $\pr_{\tldB}$ to the domain and codomain, which simply extracts the variables $\kappa_j$ and $X_j$ for each $j$. Thus, the scheme-theoretic images of $V(Y)$ and $\tldYz_{S}$ are identical. Since $V$ is the scheme-theoretic image of $V(Y)$ by Lemma \ref{lem:vanish-T3}, the proof rests.
\end{proof}

The next lemma and theorem describe the loci given by $X_j=\id$ at indices where $T_j=\cl3$:

\begin{lemma}\label{lem:vanish-T3}
Let $S$ be a shape with class tuple $T$.
For a fragment $\frakt=(i-k,\ldots,i)$ with
$l(\frakt)\geq3$ and $T_j=\cl3$ for $i-k<j<i$,
put $Y=Y(\frakt)$, $\cZ=\cZ(\frakt)$ and take
$\Pi$ to be a subset of $\{i-k+1,\ldots,i-1\}$.
If instead $T_j=\cl3$ for every $j \in \Z/f\Z$, put
$Y=\tldYz_S$, $\cZ=\tldZz_S$ and take $\Pi\subset\Z/f\Z$.

Let $Y_\Pi\subset Y$ and $\cZ_\Pi\subset\cZ$ be defined
by $X_j=\id$ for $j\in \Pi$.
Then $Y_\Pi$ is smooth and geometrically connected, and its
scheme-theoretic image is $\cZ_\Pi$, which is reduced
and irreducible.
Both inclusions have codimension $|\Pi|$, with one exception.
If $\cZ=\cZ(\frakt)$ and
\[
\Pi=\{i-k+1,\ldots,i-1\},\qquad
(T_{i-k},T_i)\in\{(\cl1,\cl1),(\cl1,\cl5),(\cl2,\cl1),(\cl2,\cl5)\},
\]
then $\cZ_\Pi\subset\cZ$ has codimension $|\Pi|+1$.
%If every $T_j=\cl3$, then
%$\dim Y_\Pi=\dim\cZ_\Pi=5f-|\Pi|$.
\end{lemma}

\begin{proof}
We leave the case $Y=\tldYz_S$ and $\Pi=\Z/f\Z$
to the end. 
When $Y=Y(\frakt)$, write
\[
\{i-k,\ldots,i\}\smallsetminus \Pi
=\{j_0<\cdots<j_r\},
\]
so that $j_0=i-k$ and $j_r=i$, and define
\[
B'_\Pi=
\widetilde{Ba}_{j_0}(\tldz_{j_0})_{S_{j_0}}^{\mathrm{I}}
\times\prod_{q=1}^{r-1}
\widetilde{Ba}_{j_q}(\tldz_{j_q})_{S_{j_q}}
\times
\widetilde{Ba}_{j_r}(\tldz_{j_r})_{S_{j_r}}^{\mathrm{II}}.
\]
When $Y=\tldYz_S$, choose representatives
$j_0<\cdots<j_r$ for the indices outside $\Pi$,
all in $[j_0,j_0+f)$, and put $j_{r+1}=j_0+f$.
Let $B'_\Pi$ be the product of
$\widetilde{Ba}_{j_q}(\tldz_{j_q})_{S_{j_q}}$
over $0\le q\le r$. Write $l'_j,\kappa'_j,X'_j,r'_j$ for the corresponding
coordinates on $B'_\Pi$.

Let $Y'_\Pi\subset B'_\Pi$ be defined by
$l'_{j_q}=r'_{j_{q+1}}$ for $0\le q<r$;
when $\smash{Y=\tldYz_S}$, impose also $l'_{j_r}=r'_{j_0}$. 
We construct an isomorphism
\begin{equation}\label{eq:contract-VJY}
Y'_\Pi\times\prod_{j\in \Pi}\GL_2\xrightarrow{\sim}Y_\Pi
\end{equation}
by first describing its inverse when $Y=Y(\frakt)$ and
$\Pi=\{i-k+1,\ldots,i-1\}$.
Set $r'_i=r_i$, $X'_i=X_i$ and
\[
\kappa'_{i-k}=\kappa_{i-1}\cdots\kappa_{i-k+1}\kappa_{i-k},
\qquad l'_{i-k}\kappa'_{i-k}=l_{i-k}\kappa_{i-k}.
\]
The map to the additional factors $\prod_{j\in \Pi}\GL_2$
is given by $(\kappa_j)_{j\in \Pi}$.
Each point of $Y'_\Pi\times\prod_{j\in \Pi}\GL_2$ has a
unique preimage in $Y_\Pi$: for $j\in \Pi$, we have
$X_j=\id$, and the equations $l_j=r_{j+1}$ and
$r_j=l_j\kappa_j$ determine $l_j,r_j$ successively,
starting from $r_i=r'_i$.
For general $\Pi$, apply the same construction on each
interval $[j_q,j_{q+1}]$ for $0\le q<r$, and also
on $[j_r,j_0+f]$ when $Y=\tldYz_S$.

Let $\pr'_\Pi$ be the projection from $B'_\Pi$ forgetting
the projective coordinates, and let $\cZ'_\Pi$ be the
scheme-theoretic image of $Y'_\Pi$ under $\pr'_\Pi$.
We claim that \eqref{eq:contract-VJY} induces an isomorphism
\begin{equation}\label{eq:contract-VJZ}
\cZ'_\Pi\times\prod_{j\in \Pi}\GL_2\xrightarrow{\sim}\cZ_\Pi,
\end{equation}
compatible with $\pr'_\Pi\times\id$ and the projection
$Y_\Pi\to\cZ_\Pi$.
Granting this, $\cZ_\Pi$ is the scheme-theoretic image of $Y_\Pi$.
Furthermore, after relabelling $j_0,\ldots,j_r$ consecutively,
$Y'_\Pi$ is a scheme associated to a fragment when
$Y=Y(\frakt)$, and a scheme of the form $\tldYz_S$
otherwise, for suitable data.
It is therefore smooth and geometrically connected by
\cite[Thm.~2.7 and Lem.~3.14]{KS24}, applied after any finite
extension of $\F$.
Thus $Y_\Pi$ is smooth and geometrically connected, and
Lemmas~\ref{lem:Y-dim} and~\ref{lem:Z-dim}
and \cite[Lem.~4.19]{KS24}, together with
\eqref{eq:contract-VJY} and \eqref{eq:contract-VJZ}, give the stated codimensions.

It remains to prove \eqref{eq:contract-VJZ}.
Write $B=B(\frakt)$ if $Y=Y(\frakt)$ and
$B=\tldBa_S$ otherwise.
There is an isomorphism
\begin{equation}\label{eq:B-contraction}
\alpha_\Pi\colon B\xrightarrow{\sim}
B'_\Pi\times\prod_{j\in \Pi}\GL_2
\times\prod_{j\in \Pi}\Baj_{S_j}.
\end{equation}
Indeed, set
\[
\kappa'_{j_q}
=\kappa_{j_{q+1}-1}\cdots\kappa_{j_q},
\qquad
l'_{j_q}\kappa'_{j_q}=l_{j_q}\kappa_{j_q}
\]
for $0\le q<r$, and also for $q=r$ when $Y=\tldYz_S$.
Set $X'_j=X_j$ and $r'_j=r_j$ wherever these
coordinates occur in $B'_\Pi$.
For $j\in \Pi$, the maps to $\GL_2$ and $\Baj_{S_j}$
are given by \eqref{eqn:tildeBa-decomp}.

The image
of $Y$ under $\alpha_\Pi$ lies in
\[
Y'_\Pi\times\prod_{j\in \Pi}\GL_2
\times\prod_{j\in \Pi}\Baj_{S_j}.
\]
Hence, taking scheme-theoretic images,
\[
\cZ\hookrightarrow
\cZ'_\Pi\times\prod_{j\in \Pi}\GL_2
\times\prod_{j\in \Pi}Z_j.
\]
For $j\in \Pi$, the condition $X_j=\id$ cuts out a
reduced point in $Z_j$.
Restricting the preceding inclusion therefore gives
\[
\cZ_\Pi\hookrightarrow
\cZ'_\Pi\times\prod_{j\in \Pi}\GL_2.
\]
On the other hand, under \eqref{eq:contract-VJY},
the composite of $Y_\Pi\to\cZ_\Pi$ with this inclusion
is $\pr'_\Pi\times\id$, whose scheme-theoretic image
is the right-hand side. This proves
\eqref{eq:contract-VJZ}.

Finally, suppose $Y=\tldYz_S$ and $\Pi=\Z/f\Z$.
The equations $l_j\kappa_j=l_{j-1}$ identify $Y_\Pi$
with the closed subscheme of $\PP^1\times\GL_2^f$
defined by $l\kappa_{f-1}\cdots\kappa_0=l$,
where $l=l_{f-1}$.
This scheme is smooth and geometrically connected of dimension $4f$.
Its projection to $\GL_2^f$ factors through $\cZ_\Pi$
and is surjective on geometric points: for any tuple
$(\kappa_j)_j$ over $\overline{\F}$, take $l$ to be
an eigenline of $\kappa_{f-1}\cdots\kappa_0$.
Hence, both $\cZ_\Pi$ and the
scheme-theoretic image of $Y_\Pi$ equal $\GL_2^f$.
Both codimensions are therefore $f$.
\end{proof}

\begin{theorem}\label{thm:global-vanish-T3}
Fix a shape $S$ and $\Pi\subset\Z/f\Z$ with
$S_j=R$ and $\<\mu_j,\alpha^\vee\>=1$ for $j\in \Pi$.
Define the closed subscheme $V\subset\tldZ_S$ by requiring
representatives $(P_j)_j\in\LGbd(\Lambda)$ to satisfy
\begin{equation}\label{eq:global-vanish-T3}
P_j\in v^{\mu_{j,2}+1}\Mat_2(\Lambda[[v]])
\qquad (j\in\Pi).
\end{equation}
Then $V$ descends to a reduced and irreducible closed substack
of $\cZ^\tau_S$.

On a chart of Remark~\ref{rmk:std-z}, $V$ is defined by
$X_j=\id$ for $j\in \Pi$ if $T_j=\cl3$ for every $j\in \Pi$,
and is empty if $T_j=\cl4$ for some $j\in \Pi$.
\end{theorem}

\begin{proof}
Condition~\eqref{eq:global-vanish-T3} is preserved by left
and right multiplication by $\LGp$.
Thus $V$ is well defined and is the inverse image of
a closed locus in $\cZ^\tau_S$ under
$\tldZ_S\to\cZ^\tau_S$.

Fix $j\in \Pi$.
If $T_j=\cl3$, then $\tldz_j=v^{\mu_{j,2}+1}\id$.
Since $X_j\in L_1^-G$, condition~\eqref{eq:global-vanish-T3}
at $j$ is equivalent to $X_j=\id$.
For the charts of Remark~\ref{rmk:std-z},
\cite[Tables~1,2]{KS24} and
Proposition~\ref{prop:T-defined} below show that
$T_j=\cl4$ implies
\[
\tldz_j=v^{\mu_{j,2}}
\begin{pmatrix}v^2&0\\0&1\end{pmatrix}
\quad\text{or}\quad
\tldz_j=v^{\mu_{j,2}}
\begin{pmatrix}0&1\\v^2&0\end{pmatrix}.
\]
Since $P_j=\kappa_jX_j\tldz_j$ on this chart,
the matrix $v^{-\mu_{j,2}}\kappa_j^{-1}P_j$
contains the entry $(X_j)_{22}$ or $(X_j)_{11}$,
respectively. That entry has constant coefficient $1$,
so \eqref{eq:global-vanish-T3} cannot hold.

Put
\[
\tldz_j^+=w_0t_\eta v^{\mu_j},
\qquad
\tldz_j^-=t_{w_0\eta}v^{\mu_j}.
\]
These are the two choices at each index in the open cover
of \cite[Lem.~3.21]{KS24}.
Every nonempty restriction of $V$ to one of these charts
is reduced and irreducible by Lemma~\ref{lem:vanish-T3} and
\eqref{eq:Zproduct}, using the finest fragmentation when
one exists. We will construct a point common to all
these nonempty open subsets. Their union will then be
connected, implying that
$V$ and its image in $\cZ^\tau_S$ are reduced and irreducible.

Set $N=\begin{psmallmatrix}1&v^{-1}\\0&1\end{psmallmatrix}$.
Choose
\[
(\tldz_j,X_j)=
\begin{cases}
(\tldz_j^-,\id), & j\in \Pi,\\
(\tldz_j^+,N), & j\notin \Pi,\quad
(S_j=R\ \text{or}\ \<\mu_j,\alpha^\vee\>=0),\\
(w_0t_\eta s_j^{-1}v^{\mu_j},\id),
& S_j=L,\quad \<\mu_j,\alpha^\vee\> >0.
\end{cases}
\]
For $j\in\Pi$, any chart with $j$-th entry $\tldz_j^+$
has empty intersection with $V$, as shown above.
If $S_j=L$ and $\<\mu_j,\alpha^\vee\>>0$, the auxiliary
scheme $Ba_j(t_{w_0\eta}s_j^{-1}v^{\mu_j})_L$ is empty
by \cite[Tables~1,2]{KS24}.
Thus every chart indexed by the choices $\tldz_j^\pm$ and
meeting $V$ has the same $j$-th entry as the tuple $\tldz$
defined above whenever we have set $X_j=\id$.

Take $l_j=[0:1]$ for every $j$, and take $r_j=[1:1]$
if $\<\mu_j,\alpha^\vee\>=0$ and $r_j=[0:1]$ otherwise.
Then $(l_j,1,X_j,r_j)\in\Baj_{S_j}$ by the formulas in
\cite[proof of Lem.~4.1]{KS24}:
when $X_j=N$, take $C=1$, $C'=0$ in cases~(2), (3),
and $C=1$ in case~(7); when $X_j=\id$, set the parameters
occurring in $X_j$ to zero in cases~(1), (3), (5), and~(6).
Choose $\kappa_j\in\GL_2$ with $r_{j+1}\kappa_j=l_j$.
Then $(r_{j+1},\kappa_j,X_j,r_j)_j\in\tldYz_S$;
let $x\in V$ be its image.

For each $j$ with $X_j=N$, we have
\[
\left(
\kappa_j
\begin{pmatrix}1&0\\-v&1\end{pmatrix}
\kappa_j^{-1}
\right)
\bigl(\kappa_jN\tldz_j^+\bigr)
=
\kappa_j
\begin{pmatrix}1&0\\0&-1\end{pmatrix}
N\tldz_j^-,
\]
where the first factor on the left lies in $\KpI$.
The right-hand side therefore represents the same
$j$-th coordinate of $x$, and $x$ also lies in the chart
obtained by replacing $\tldz_j^+$ with $\tldz_j^-$.
Thus $x$ lies in every chart of this cover meeting $V$.
\end{proof}

\section{One tame type}\label{sec:1-type}

We retain the notation of \S\ref{sec:charts-classes}
and continue to assume $p\geq7$. Throughout this section, we fix $\tau=\tau(s,\mu)$
and $\tldz$ satisfying Hypothesis~\ref{defn:standard}.

\subsection{Intersections}\label{subsec:intersections-1-type}

For each $\epsilon \in \Z/2\Z$, let $S(\epsilon)$ be a shape and $T(\epsilon)$ its corresponding class tuple, which we assume is defined.
We study the scheme-theoretic intersection
$\smash{\tldZz_{S(1)}\cap\tldZz_{S(2)}}$
inside $\widetilde U(\tldz)$.
If a fragmentation $\gT$ is compatible with both
$T(1)$ and $T(2)$, then \eqref{eq:Zproduct}
identifies this intersection with the product of
$\cZ(\frakt,S(1))\cap\cZ(\frakt,S(2))$
over $\frakt\in\gT$.
We study these first, then adapt the arguments to
pairs with no common fragmentation in
\S\ref{subsubsec:no-frag}.

\subsubsection{Pairs with a common fragmentation}
\label{subsubsec:common-fragmentation}

Suppose there is a fragmentation compatible with both
$T(1)$ and $T(2)$, and let $\gT$ be the finest such
fragmentation. Fix $\frakt=(i-k,\ldots,i)\in\gT$,
and put $M=[i-k+1,i-1]$.
For each $\epsilon\in\Z/2\Z$, we view
$\cZ(\frakt,S(\epsilon))$ as a closed subscheme of
\[
\cW\stackrel{\mathrm{def}}{=}\GL_2\times
\prod_{j\in M}\widetilde{U}(\tldz_j)
\times\widetilde{U}(\tldz_i).
\]
Write
\[
\cX \stackrel{\mathrm{def}}{=} \cZ(\frakt,S(1))\cap\cZ(\frakt,S(2))
\]
for their scheme-theoretic intersection in $\cW$.

% We fix $\tau=\tau(s,\mu)$ and $\tldz$ satisfying
% Hypothesis~\ref{defn:standard}. For each $\epsilon \in \Z/2\Z$, let $S(\epsilon)$ be a shape and $T(\epsilon)$ its corresponding class tuple, which we assume is defined. Let $\gT$ be the finest fragmentation simultaneously compatible with both $T(1)$ and $T(2)$, and let $\frakt=(i-k, \dots, i) \in \gT$. For each $\epsilon \in \Z/2\Z$, we view $\cZ(\frakt, S(\epsilon))$ as a closed subscheme of $$
% \cW \stackrel{\mathrm{def}}{=} \GL_2 \times \prod_{j \in M} \widetilde{U}(\tldz_j) \times \widetilde{U}(\tldz_i).$$ 
%  Our objective in this section is to study the scheme-theoretic intersection $$\cX \stackrel{\mathrm{def}}{=} \cZ(\frakt, S(1)) \cap \cZ(\frakt, S(2))$$ inside $\cW$.

% \subsection{Fragmentwise intersections of pairs of components}\label{subsec:intersections-1-type}
 % \mar{BL: why not just $\{1,2\}$?} \mar{KK: because in definition of $\cP$ below, $\epsilon$ can vary for different subsequences.}

%We assume that $S(1)$ and $S(2)$ are a reduced pair, defined below.
\begin{definition}\label{defn:reduced-pair}
We say that $S(1)$ and $S(2)$ are a \textit{reduced} pair (for $\frakt$) if
\begin{enumerate}
    \item $\{T(1)_i, T(2)_i\} \neq \{\cl2, \cl4\}$;
    \item for each $j \in [i-k+1, i-1]$ and $\epsilon \in \Z/2\Z$ such that $T(\epsilon)_j = \cl3$ and $T(\epsilon+1)_j = \cl1$, $T(\epsilon)_{j-1} \not\in \{\cl1, \cl2\}$ and $T(\epsilon)_{j+1} \not\in \{\cl1, \cl5\}$.
\end{enumerate}
\end{definition}
\begin{remark}  Under Hypothesis~\ref{defn:standard}, any pair $S(1)$ and $S(2)$
can be replaced by a reduced pair $S(1)^{\mathrm{new}}$ and $S(2)^{\mathrm{new}}$ such that 
\[
 \cZ(\frakt, S(1)) \cap \cZ(\frakt, S(2))= \cZ(\frakt, S(1)^{\mathrm{new}}) \cap \cZ(\frakt, S(2)^{\mathrm{new}})
\]
using Lemmas \ref{lem:4-to-2} and \ref{lem:3-to-1}. Note that after replacing with a reduced pair, a finer joint fragmentation may exist and we always work with the finest fragmentation to determine the intersection.  
%"Requiring $S(1)$ and $S(2)$ to be a reduced pair causes no loss of generality: indeed, otherwise we can replace $S(1)$ and $S(2)$ by a reduced pair $S(1)^{\mathrm{new}}$ and $S(2)^{\mathrm{new}}$ using Lemmas \ref{lem:3-to-1} and \ref{lem:4-to-2}, such that $$\cX = \cZ(\frakt, S(1)^{\mathrm{new}}) \cap \cZ(\frakt, S(2)^{\mathrm{new}}).$$
\end{remark}

The main result of the section determines the irreducible components of $\cX$ in terms of the combinatorial data.  The irreducible components arise from certain subintervals of $[i-k, i]$ on which both class tuples are $\cl3$ in the interior.  %In these cases, there are potentially two different ways to lie on the intersection: The matrices $X_j$ are all the identity, or a
%nontrivial $X_j$ may determine a line which is then propagated across the
%interval by the class-$3$ equations.  It is this second possibility that gives
%rise to a potential additional branch of the intersection. 
We now define the set of these \emph{branching intervals}:

% For a reduced pair, consider an interval $(m,\ldots,n)$
% in the definition below. At $m$, one shape determines
% $r_{m+1}$ from $\kappa_m$ and the coordinates with indices
% less than $m$, while the other leaves it free. At $n$,
% the other shape determines $r_n$ from $\kappa_n$, $X_n$
% and the coordinates with indices greater than $n$,
% while the first leaves it free. The class-$\cl3$
% equations relate $r_{m+1},\ldots,r_n$ within each lift.
% When $X_j=\id$ for every $m<j<n$, lifts of the same
% geometric point to $Y(\frakt,S(1))$ and $Y(\frakt,S(2))$
% need not agree on $r_{m+1},\ldots,r_n$, although these
% coordinates still satisfy the class-$\cl3$ equations
% within each lift. If some $X_j\ne\id$ in this range,
% it determines $r_j$ uniquely in both lifts, forcing
% them to agree on $r_{m+1},\ldots,r_n$. The locus
% admitting lifts that agree on these coordinates is
% closed. Points outside it must therefore satisfy
% $X_j=\id$ for every $m<j<n$ and cannot be limits of
% points where some such $X_j\ne\id$. This accounts for
% the additional irreducible components contained in
% the locus where $X_j=\id$ for every $m<j<n$. We call
% the elements of $\cB$ below \emph{branching intervals}.

\begin{definition}\label{defn:src-red}
    Let $\cB(\frakt)$ (or simply $\cB$ when $\frakt$ is understood) be the set of subsequences $(m, m+1, \dots, n)$ of $\frakt$ of length $\geq 3$ such that, for some $\epsilon \in \Z/2\Z$,
\begin{itemize}
    \item $(T(\epsilon)_{m}, T(\epsilon+1)_m) \in \{(\cl1, \cl3), (\cl2, \cl4), (\cl2, \cl5)\}$;
    \item $(T(\epsilon)_{n}, T(\epsilon+1)_{n}) \in \{(\cl3, \cl1),(\cl2, \cl5)\}$;
    \item for each $j \in \{m+1, \dots, n-1\}$, $T(1)_j=T(2)_j=\cl3$.
    %\item if $(T(\epsilon)_p, T(\epsilon+1)_p) = (\cl1,\cl3)$, then $T(\epsilon+1)_{p-1} \in \{\cl3, \cl4, \cl5\}$;
    %\item if $(T(\epsilon)_{p+q}, T(\epsilon+1)_{p+q}) = (\cl3,\cl1)$, then $T(\epsilon)_{p+q+1} \in \{\cl2,\cl3,\cl4\}$.
\end{itemize}

\end{definition}
\begin{remark}
Suppose $(m, m+1, \dots, n) \in \cB$. If either $\{T(\epsilon)_m, T(\epsilon+1)_m\} = \{\cl1, \cl3\}$ or $\{T(\epsilon)_n, T(\epsilon+1)_n\} = \{\cl1, \cl3\}$, the reducedness of the pair $S(1)$ and $S(2)$ automatically forces the length of the sequence $(m, m+1, \dots, n)$ to be $\geq 3$. 
\end{remark}

\begin{remark}
    For the proof of the theorem on local-global compatibility, it will suffice to restrict to the case where $\cB = \varnothing$ or $\cB = \{(i-k, i-k+1, \ldots, i)\}$. % We encourage the reader to restrict attention to these two cases at first pass.
\end{remark}

We can now state the main result:
\begin{theorem}\label{thm:irreducible1}
Assume $S(1)$ and $S(2)$ are a reduced pair. If $\cB=\varnothing$, then $\cZ(\frakt, S(1)) \cap \cZ(\frakt, S(2))$ is reduced and irreducible. 
If $\cB\neq\varnothing$, then $\cZ(\frakt, S(1)) \cap \cZ(\frakt, S(2))$ is reducible.
\end{theorem}

The theorem follows from Theorems~\ref{thm:no-branching} and \ref{thm:irred-comp} below which give explicit descriptions of the irreducible component(s). 

\vskip .2cm

\noindent \textbf{Non-branching case.}
%\mar{\color{blue}We will first assume  $\cP = \varnothing$. Going to attend this section but I am leaving everything else alone, in case we don't like it}
For any shape \(S\) with an associated class tuple $T$ satisfying $T_{i-k}, T_i \neq \cl3$ and $\Pi \subset \{i-k+1, \ldots, i-1\}$, we set
$$Y_{\Pi}(\frakt, S) := Y(\frakt, S)\big|_{X_j = \id,\, j \in \Pi}, \qquad \cZ_{\Pi}(\frakt, S) := \cZ(\frakt, S)\big|_{X_j = \id,\, j \in \Pi}.$$ 
%Recall that
%$X_j$ is viewed as a coordinate both on $Y(\frakt, S)$ and on $\cZ(\frakt, S)$ by Remark~\ref{rmk:notation-Xj}. 
By Lemma~\ref{lem:vanish-T3}, $\cZ_{\Pi}(\frakt, S)$ is the scheme-theoretic image of
$Y_{\Pi}(\frakt, S)$. Letting
\[
K:=\{\,j\in \{i-k+1, \ldots, i-1\} \mid \{T(1)_j,T(2)_j\}=\{\cl1,\cl3\}\,\},
\]
we observe that for 
\(j\in K\), membership in both \(\cZ(\frakt,S(1))\) and
\(\cZ(\frakt,S(2))\) forces \(X_j=\id\).

To prove Theorem \ref{thm:irreducible1} when $\mathcal{B} = \emptyset$, we introduce a new shape $S(\varnothing)$ and show that 
\[
 \cZ(\frakt, S(1)) \cap \cZ(\frakt, S(2)) \supset \cZ_K(\frakt, S(\varnothing)).
\]
with equality except in two exceptional cases. 

 Let $M = [i-k+1, i-1]$ denote the interior of the interval. Since we are working with the finest fragmentation, Hypothesis~\ref{defn:standard} implies that for each $j \in M$, either $T(1)_j=T(2)_j=\cl3$,
or one of $T(1)_j,T(2)_j$ is $\cl1$ and the other is $\cl3$.   Since $S(1)$ and $S(2)$ are a reduced pair, either $S(1)_i = S(2)_i$ or $\{T(1)_i, T(2)_i \}= \{2, 5\}$.
\begin{definition}\label{defn:S-empty}
Define $S(\varnothing)$ to be the unique shape such that the class tuple $T(\varnothing)$ is as follows:
\[
T(\varnothing)_j=
\begin{cases}
\cl3, & j\in M,\\
\cl4, & j=i-k \text{ and }
          \{T(1)_j,T(2)_j\}=\{\cl2,\cl4\},\\
\cl5, & j=i-k \text{ and }
          \{T(1)_j,T(2)_j\}=\{\cl2,\cl5\},\\
\cl2, & j=i \text{ and }
          \{T(1)_j,T(2)_j\}=\{\cl2,\cl5\},\\
T(1)_j = T(2)_j, & \text{otherwise}.
\end{cases}
\]
(Note that uniqueness follows from Hypothesis~\ref{defn:standard}.)
\end{definition}

\begin{lemma}\label{lem:empty-branch-inclusion}
$ \cZ_K(\frakt,S(\varnothing))$ is a closed subscheme of $\cZ(\frakt,S(1)) \cap \cZ(\frakt,S(2))$.
\end{lemma}
\begin{proof}
It is enough to show that $Y_K(\frakt,S(\varnothing))$ is a closed subscheme of $Y(\frakt,S(\epsilon))$ compatible with the projection to $\cW$ for each $\eps \in \bZ/2\bZ$.

At an interior index $j\in M$ for which
$T(1)_j=T(2)_j=\cl3$, there is nothing to check.  If instead
$\{T(1)_j,T(2)_j\}=\{\cl1,\cl3\}$, then $j\in K$, so that
$X_j=\id$ on $Y_K(\frakt,S(\varnothing))$; the desired inclusion follows from the
description in condition~\ref{std:S5b}.
At the endpoints, the definition of $S(\varnothing)$
and conditions~\ref{std:S5a} and~\ref{std:S5c} give
\[
\begin{aligned}
\widetilde{Ba}_{i-k}(\tldz_{i-k})_{S(\varnothing)_{i-k}}^{\mathrm I}
\subset
\widetilde{Ba}_{i-k}(\tldz_{i-k})_{S(\epsilon)_{i-k}}^{\mathrm I},\quad
\widetilde{Ba}_{i}(\tldz_i)_{S(\varnothing)_i}^{\mathrm{II}}
\subset
\widetilde{Ba}_{i}(\tldz_i)_{S(\epsilon)_i}^{\mathrm{II}}.
\end{aligned}
\]
\end{proof}

\begin{lemma}\label{lem:no-branch-dichotomy}
Assume $\mathcal B(\frakt)=\varnothing$.  Either $S(\varnothing) = S(1)$ or $S(2)$, or $l(\frakt)=2$ and, after possibly exchanging $S(1)$ and $S(2)$, we are in one of two exceptional cases:
    \[
    \bigl(
        T(1)_{i-k},T(1)_i,
        T(2)_{i-k},T(2)_i
    \bigr)
    \in
    \{(\cl2,\cl2,\cl4,\cl5),
      (\cl2,\cl2,\cl5,\cl5)\}.
    \]
\end{lemma}
\begin{proof}
Suppose first that $T(1)_{i-k}\neq T(2)_{i-k}$. By Hypothesis~\ref{defn:standard}, 
after exchanging $S(1)$ and $S(2)$ if necessary, we have
$$
T(1)_{i-k}=\cl2,\qquad T(2)_{i-k}\in\{\cl4,\cl5\}.
$$
Since $\cB=\varnothing$ and the pair $S(1),S(2)$ is reduced, for all $j \in M$, $(T(1)_j, T(2)_j) \in \{(3,3), (1,3) \}$.  %we have $T(2)_j=\cl3$ for every $j\in K$.
If $T(1)_i=T(2)_i$, then clearly
$S(2)=S(\varnothing)$. If $T(1)_i\neq T(2)_i$, then either
$$
(T(1)_i,T(2)_i)=(\cl5,\cl2),
$$
in which case again $S(2)=S(\varnothing)$, or else
$$
l(\frakt)=2,\qquad (T(1)_i,T(2)_i)=(\cl2,\cl5).
$$

Now suppose $T(1)_{i-k}=T(2)_{i-k}$. If $T(1)_i\neq T(2)_i$, then after
exchanging $S(1)$ and $S(2)$ if necessary,
$
(T(1)_i,T(2)_i)=(\cl5,\cl2),
$
and the same argument gives $S(2)=S(\varnothing)$. If also
$T(1)_i=T(2)_i$, then using $\cB=\varnothing$, we may exchange $S(1)$ and
$S(2)$ so that $T(2)_j=\cl3$ for every $j\in K$. Hence $S(2)=S(\varnothing)$.
\end{proof}

\begin{theorem}\label{thm:no-branching}
Assume $\mathcal B(\frakt)=\varnothing$.   If we are not in an exceptional case of Lemma \ref{lem:no-branch-dichotomy}, then
    \[
        \cX=\cZ_K(\frakt,S(\varnothing));
    \]
In the exceptional cases, 
\[
\cZ(\frakt,S(1))
        =
        \cZ(\frakt,S(2))
        =
        \cX.
    \]
In particular, $\cX$ is reduced and
irreducible.
\end{theorem}
\begin{proof}
By Lemma~\ref{lem:no-branch-dichotomy}, it remains only to identify
the intersection in the two cases.

In the first case, Lemma~\ref{lem:empty-branch-inclusion} gives
\[
    \cZ_K(\frakt,S(\varnothing))\subset \cX.
\]
Since $S(2)=S(\varnothing)$, the reverse inclusion is immediate.

In the second case, let $S^\dagger$ be the shape whose endpoint
classes are $\cl2$ and $\cl5$.  Lemma~\ref{lem:length-2-intersec}
applied to the pairs $(S^\dagger,S(1))$ and
$(S^\dagger,S(2))$ gives
\[
    \cX=\cZ(\frakt,S(1))=\cZ(\frakt,S(2)).
\]
The asserted reducedness and irreducibility follow from
Lemma~\ref{lem:vanish-T3}.
\end{proof}

\vskip 0.2cm
\noindent{\textbf{Branching case}}.
We now turn to the case of $\cB = \cB(\frakt) \neq \varnothing$.  In this case, we will show that the intersection is reducible
and give a combinatorial description of its irreducible components.
 
Let $q = |\cB|$. Write
\[
\cB=\{\mathfrak a_1,\ldots,\mathfrak a_q\},
\qquad
\mathfrak a_\nu=(m_\nu,m_\nu+1,\ldots,n_\nu),
\] where the indices $\{1, \dots, q\}$ of the elements of $\cB$ are chosen in such a way that $i-k \leq m_1 < m_2 < \dots < m_q \leq i$.
For each \(\nu \in [1, q]\), let 
$I_{\nu} = [m_{\nu}+1, n_{\nu}-1]$. For $A \subset [1, q]$, let $$I_{A} = \bigcup_{\nu \in A} I_{\nu}.$$

\begin{definition}\label{defn:S(A)}
    For $A \subset [1, q]$, let $S(A)$ be the unique shape such that class tuple $T(A)$ is given by 
\[
T(A)_j=
\begin{cases}
\cl1 & \text{ if }j \in \{m_\nu, n_{\nu}\} \text{ for some } \nu \in A, \text{ and }\{T(1)_j,T(2)_j\}=\{\cl1,\cl3\},\\ 
\cl3&
    \text{ if }j\in [i-k+1, i-1] \smallsetminus \left(\cup_{\nu \in A} \{m_{\nu}, n_{\nu}\}\right),\\
\cl4&
    \text{ if }j=i-k \text{ and }\{T(1)_j,T(2)_j\}=\{\cl2,\cl4\},\\
\cl5&
    \text{ if }j=i-k\text{ and }\{T(1)_j,T(2)_j\}=\{\cl2,\cl5\},\\
\cl2&
    \text{ if }j=i \not\in \cup_{\nu \in A} \{n_{\nu}\} \text{ and }\{T(1)_j,T(2)_j\}=\{\cl2,\cl5\},\\
\cl5&
    \text{ if }j=i \in \cup_{\nu \in A} \{n_{\nu}\} \text{ and }\{T(1)_j,T(2)_j\}=\{\cl2,\cl5\},\\
T(1)_j&
    \text{ otherwise.}
\end{cases}
\]
%For each $j$, choose $\epsilon\in\Z/2\Z$ such that
%$T(A)_j=T(\epsilon)_j$, and set
%$
%S(A)_j:=S(\epsilon)_j.
%$
%Thus, $S(A)$ is the unique shape corresponding to $T(A)$. 
\end{definition}

\begin{lemma}\label{lem:branch-inclusion} For each $A \subset [1, q]$, there exists an inclusion $$\cZ_{K \cup I_A}(\frakt, S(A)) \subset \cZ(\frakt, S(1)) \cap \cZ(\frakt, S(2)) $$ of closed subschemes of $\cW$.
\end{lemma}

\begin{proof}
Fix $\epsilon\in \Z/2\Z$. We construct a map
$$
Y_{K \cup I_A}(\frakt, S(A))\longrightarrow Y(\frakt,S(\epsilon))
$$
by sending
\begin{align*}
&\bigl((l_{i-k}\kappa_{i-k}, \kappa_{i-k}),
       ((l_j,\kappa_j,X_j,r_j))_{j\in M}, (X_i,r_i)\bigr) \longmapsto\\
&\qquad
\bigl((l'_{i-k}\kappa_{i-k}, \kappa_{i-k}),
       ((l'_j,\kappa_j,X_j,r'_j))_{j\in M}, (X_i,r'_i)\bigr),
\end{align*}
where, for $i-k+1\leq j\leq i$, $l'_{j-1}=r'_j$ are defined as follows.

Set $r'_j=r_j$ for every $j$ not lying in
$[m_\nu+1,n_\nu]$ for some $\nu\in A$.
Now let $[a,b]$ be a maximal interval contained in
$$
\bigcup_{\nu\in A}[m_\nu+1,n_\nu]
$$
such that $T(\epsilon)_j=\cl3$ for all $a\leq j<b$. Such an interval is either
$$
[m_\nu+1,n_\nu]
$$
for some $\nu\in A$, or, when $\nu,\nu+1\in A$ and $n_\nu=m_{\nu+1}$,
the interval
$$
[m_\nu+1,n_{\nu+1}].
$$
No maximal interval can be longer: otherwise, for some $\nu$, one would have
$T(\epsilon)_{m_\nu}=T(\epsilon)_{n_\nu}=\cl3$, contradicting the definition of
$\cB$. For the same reason, the two conditions
$$
T(\epsilon)_{a-1}\in\{\cl3,\cl4,\cl5\},
\qquad
T(\epsilon)_b\in\{\cl2,\cl3\}
$$
are not simultaneously satisfied.

If $T(\epsilon)_{a-1}\in\{\cl3,\cl4,\cl5\}$, let $r'_a$ be the line determined by the
class $T(\epsilon)_{a-1}$ equation at $a-1$; when $T(\epsilon)_{a-1}=\cl3$,
this uses the already defined line $r'_{a-1}$. Then define
$r'_{a+1},\ldots,r'_b$ successively by setting
$
r'_{j}=r'_{j-1}\kappa_{j-1}^{-1}$.

If instead $T(\epsilon)_b\in\{\cl2,\cl3\}$, let $r'_b$ be the line determined by the
class $T(\epsilon)_b$ equation at $b$; when $T(\epsilon)_b=\cl3$, this uses the already defined
$r'_{b+1}$. If neither end imposes a condition, set $r'_b=r_b$. Then define $r'_{b-1},\ldots,r'_a$ successively by setting $
r'_j = r'_{j+1}\kappa_j.
$

The morphism is compatible with the projection to $\cW$, since the $\kappa_j$ and
$X_j$ coordinates are unchanged. Taking scheme-theoretic images gives the desired
inclusion by Lemma~\ref{lem:vanish-T3}.
\end{proof}

\begin{lemma}\label{lem:irreducibles}
    If $q \geq 1$, then 
    $$\cZ(\frakt, S(1)) \cap \cZ(\frakt, S(2)) = \bigcup_{A \subset [1, q]} \cZ_{K \cup I_{A}}(\frakt, S(A))$$ as a topological space.
\end{lemma}
\begin{proof}
The inclusion ``\(\supset\)'' follows from Lemma~\ref{lem:branch-inclusion}, so it
suffices to prove the reverse inclusion. Set $\cX = \cZ(\frakt, S(1)) \cap \cZ(\frakt, S(2))$.  We start with two observations. 
First, the intervals $I_\nu$ are pairwise disjoint. Hence every closed point of $\cX$ determines a unique subset
$A\subset[1,q]$, characterized by the condition that
$\nu\in A$ if and only if $X_j\neq\id$ for some $j\in I_\nu$. Equivalently, $\cX$ is topologically the
disjoint union, over $A\subset [1,q]$, of the locally closed loci on which
$X_j=\id$ for every $j\in I_{A^c}$ and, for each $\nu\in A$,
there exists $j\in I_\nu$ such that $X_j\neq\id$. Here, $A^c=[1,q]\smallsetminus A$. It therefore suffices to show that for each $A$, the corresponding locally closed locus is contained in $\cZ(\frakt,S(A^{c}))$, and hence automatically in $\cZ_{K \cup I_{A^c}}(\frakt,S(A^{c}))$. 

Passing to an open subcover, it is enough to show that for an arbitrary, fixed choice of $(h_{\nu})_{\nu \in A} \in \prod_{\nu \in A} I_{\nu}$, a field valued point $(\kappa_{i-k}, (\kappa_{j}, X_{j})_{j = i-k+1}^{i-1}, X_{i})$ of $\cX$
satisfying
$$
X_j=\id \text{ for every }j\in I_{A^c},
\qquad
X_{h_\nu}\neq\id \text{ for every }\nu\in A
$$
belongs to $\cZ(\frakt,S(A^c))$.

We recall that for each $j \in M$ with $T(1)_j, T(2)_j \in \{\cl1, \cl3\}$, $X_j$ lives in a closed subscheme of $L_1^{-}G$ isomorphic to
$$
\Spec \F[B_j,C_j,D_j]/(D_j^2+B_jC_j),
$$
such that $X_j=\id$ if and only if $B_j=C_j=D_j=0$. In particular, $D(B_j) \cup D(C_j)$ give an open cover of $\cX|_{X_{j} \neq \id}$, since
$D_j^2+B_jC_j=0$.

Now fix a choice of $A$ and of $h_\nu \in I_{\nu}$ for each $\nu \in A$.
For each $\nu \in A$, set
\begin{align*}
    m_{\nu}^{-} = \begin{cases}
        m_{\nu - 1} &\text{ if } \nu-1 \in A \\
        n_{\nu - 1} &\text{ if } \nu-1 \in A^c\\
        i-k &\text{ if } \nu = 1
    \end{cases}, \qquad
       n_{\nu}^{+} = \begin{cases}
       n_{\nu +1} &\text{ if } \nu+1 \in A \\
        m_{\nu +1} &\text{ if } \nu+1 \in A^c \\
        i &\text{ if } \nu = q
    \end{cases}.
\end{align*}
Choose \(\epsilon_{\nu}\in\Z/2\Z\) such that
\(T(\epsilon_\nu)_{m_\nu}\in\{\cl1,\cl2\}\). By reducedness of the pair $S(1), S(2)$,
$$ T(\epsilon_\nu)_j=\cl3
\text{ for }m_\nu<j<n_\nu^+, \qquad T(\epsilon_\nu+1)_j=\cl3
\text{ for }m_\nu^-<j<n_\nu.
$$

We suppose $(\kappa_{i-k}, (\kappa_{j}, X_{j})_{j = i-k+1}^{i-1}, X_{i})$ is a point of the subchart
$$
\Big(\cX|_{X_j = \id, j \in I_{A^c}} \Big) \cap D\Big(\prod_{\nu \in A}B_{h_{\nu}}\Big)
$$
where \(B_{h_\nu}\) is invertible for all $\nu \in A$; the proofs for
other subcharts are similar, replacing \([-D_{h_\nu}:B_{h_\nu}]\) below by
\([C_{h_\nu}:D_{h_\nu}]\) whenever \(C_{h_\nu}\) is invertible. For each \(\nu \in A\), set
\[
\gamma_\nu:=[-D_{h_\nu}:B_{h_\nu}]\in\PP^1.
\]
Define projective coordinates $\lambda_{\nu,j}\in\PP^1$ by
$$
\lambda_{\nu,j}:=
\begin{cases}
\gamma_\nu\kappa_{h_\nu}^{-1}\kappa_{h_\nu+1}^{-1}\cdots\kappa_{j-1}^{-1},
    & h_\nu<j\leq n_\nu^+,\\[4pt]
\gamma_\nu,
    & j=h_\nu,\\[4pt]
\gamma_\nu\kappa_{h_\nu-1}\kappa_{h_\nu-2}\cdots\kappa_j,
    & m_\nu^-<j<h_\nu.
\end{cases}
$$

The class-$\cl3$ equations in the two lifts of $(\kappa_{i-k}, (\kappa_{j}, X_{j})_{j = i-k+1}^{i-1}, X_{i})$ to $Y(\frakt,S(\epsilon_\nu))$ and
$Y(\frakt,S(\epsilon_\nu+1))$ imply that for $\nu \in A$ and $j \in [m_{\nu}^{-}+1, n_{\nu}^{+}-1]$,
the coordinates \((-D_j,B_j)\) and \((C_j,D_j)\) lie on the line with
projective coordinate \(\lambda_{\nu,j}\). If $\nu,\nu+1\in A$, then the same
equations force
$$
\lambda_{\nu,h_{\nu+1}}=\gamma_{\nu+1},
\qquad
\lambda_{\nu+1,h_\nu}=\gamma_\nu.
$$
Thus, setting
$$
\Upsilon:=\bigcup_{\nu\in A}[m_\nu^-+1,n_\nu^+],
$$ the $\lambda_{\nu,j}$ glue to a well-defined family
$
\{\lambda_j\}_{j\in\Upsilon}.
$

In order to show that $(\kappa_{i-k}, (\kappa_{j}, X_{j})_{j = i-k+1}^{i-1}, X_{i})$ is a point of $\cZ(\frakt, S(A^c))$, it suffices to show that it admits a 
lift to $Y(\frakt, S(A^c))$. Thus, we need to specify $r_j \in \PP^1$ for each $j \in [i-k+1, i]$ such that, setting $l_{j-1} = r_j$, $$
(l_{i-k}\kappa_{i-k},\kappa_{i-k}),
((l_j,\kappa_j,X_j,r_j))_{j\in M},
(X_i,r_i)
$$
satisfies the defining equations of $Y(\frakt,S(A^c))$.

% First suppose $A=\varnothing$. Since $q\geq 1$, there either exists some $h \in [i-k+1, i]$ with $T(A^{c})_{h} \in \{\cl1, \cl5\}$.
% Choose $r_{i-k+1}$ satisfying the constraint, if any, imposed by
% $T(A^c)_{i-k}$, and propagate to the right (in the direction of increasing indices) by
% $$
% r_j=r_{j-1}\kappa_{j-1}^{-1}
% $$
% for $i-k+1<j\leq h$. Similarly, if $h \neq i$, choose $r_i$ satisfying the constraint, if any,
% imposed by $T(A^c)_i$, and propagate to the left by
% $$
% r_j=r_{j+1}\kappa_j
% $$
% for $h<j<i$. This gives a lift to $Y(\frakt, S(A^c))$.

%Now suppose $A\neq\varnothing$. 
For each $j \in \Upsilon$, set $r_j=\lambda_j$.
For $\nu\in A^c$, 
choose $r_{m_\nu+1}$ satisfying the constraints (if any) imposed by the
class equation at $m_\nu$. For
$j\in [m_\nu+2, n_{\nu}]$, set $r_j=r_{j-1} \kappa_{j-1}^{-1}$. It remains to define $r_j$ on the maximal intervals $[a,b]$ not covered above.
These are precisely the intervals of the following forms:
\[
[n_\nu+1,m_{\nu+1}] \quad \text{with } \nu,\nu+1\notin A,
\]
together with $[i-k+1,m_1]$ if $1\notin A$, and $[n_q+1,i]$ if $q\notin A$.
For the first type we have $T(A^c)_{a-1}=T(A^c)_b=\cl1$; for the second,
$T(A^c)_b=\cl1$; and for the third, $T(A^c)_{a-1}=\cl1$.

If $X_h\neq \id$ for some $h\in [a,b-1]$, let $r_h=[-D_h:B_h]$ if
$B_h\neq 0$, and let $r_h=[C_h:D_h]$ otherwise. Then define
$$
r_j=r_{j+1}\kappa_j \quad \text{for } a\leq j<h,
\qquad
r_j=r_{j-1}\kappa_{j-1}^{-1} \quad \text{for } h<j\leq b.
$$
The result is independent of the choice of $h$, by the class-$\cl3$ equations.

If instead $X_h=\id$ for all $h\in [a,b-1]$, then for intervals of the first or second
type choose $r_a$ satisfying the constraint, if any, imposed by $T(A^c)_{a-1}$ and define
$
r_j=r_{j-1}\kappa_{j-1}^{-1}$ for
$a<j\leq b.
$
For intervals of the third type choose $r_b$ satisfying the constraint, if any,
imposed by $T(A^c)_b$ and set
$
r_j=r_{j+1}\kappa_j$ for
$a\leq j<b.$
\end{proof}

\begin{lemma}\label{lem:maximal-closed}
Let $A\subset [1,q]$.
There exists $B\neq A$ such that
$$
\cZ_{K \cup I_A}(\frakt, S(A))\subset \cZ_{K \cup I_B}(\frakt, S(B))
$$
if and only if there exist $\nu,\nu+1\in A$ such that
$$
[n_\nu+1,m_{\nu+1}-1]\subset K.
$$
\end{lemma}
\begin{proof}
We first observe that if $\cZ_{K \cup I_A}(\frakt, S(A))\subset \cZ_{K \cup I_B}(\frakt, S(B))$, then $B\subset A$. Indeed, otherwise, choose $h \in I_{B} \smallsetminus I_A$.
Thus, $h\notin K$. The closed locus in $\cZ_{K \cup I_A}(\frakt, S(A))$
defined by $X_h=\id$ has positive codimension by Lemma~\ref{lem:vanish-T3}.
Hence $\cZ_{K \cup I_A}(\frakt, S(A))$ contains a point with $X_h\neq \id$, which is not contained in $\cZ_{K \cup I_B}(\frakt, S(B))$, giving a contradiction.

Now suppose that there exist $\nu,\nu+1\in A$ such that
$$
[n_\nu+1,m_{\nu+1}-1]\subset K.
$$
Let $B=A\smallsetminus\{\nu\}$. We construct a morphism
$$
Y_{K \cup I_A}(\frakt, S(A))\longrightarrow Y_{K \cup I_B}(\frakt, S(B))
$$
over $\cW$, given by mapping
\begin{align*}
&\bigl((l_{i-k}\kappa_{i-k}, \kappa_{i-k}),
       ((l_j,\kappa_j,X_j,r_j))_{j\in M}, (X_i,r_i)\bigr) \longmapsto\\
&\qquad
\bigl((l'_{i-k}\kappa_{i-k}, \kappa_{i-k}),
       ((l'_j,\kappa_j,X_j,r'_j))_{j\in M}, (X_i,r'_i)\bigr),
\end{align*}
where, for $i-k+1\leq j\leq i$, $r'_j$ are defined as follows and 
$l'_{j-1}=r'_j$.

Set $r'_j=r_j$ for $j\notin [m_\nu+1,m_{\nu+1}]$. If
$T(B)_{m_\nu}\in\{\cl3,\cl4,\cl5\}$, let $r'_{m_\nu+1}$ be the unique line determined by the
class $T(B)_{m_\nu}$ equation at $m_\nu$; when $T(B)_{m_\nu}=\cl3$, this uses the
already defined line $r'_{m_\nu}$. If instead $T(B)_{m_\nu}=\cl1$, choose
$r'_{m_\nu+1}$ arbitrarily, say $[0:1]$. Then define
$$
r'_{m_\nu+2},\ldots,r'_{m_{\nu+1}}
$$
successively by
$$
r'_j=r'_{j-1}\kappa_{j-1}^{-1}.
$$
Since $T(B)_{m_{\nu+1}}=\cl1$, the class equation at the index $m_{\nu + 1}$ is automatically satisfied. Moreover, on $[m_{\nu} + 1, m_{\nu+1}-1] \subset I_A \cup K$, we have $X_j = \id$. Thus the construction is compatible with the class-$\cl3$ equations
for all indices in $[m_\nu+1,m_{\nu+1}-1]$.
Taking
scheme-theoretic images gives $\cZ_{K \cup I_A}(\frakt, S(A))\subset \cZ_{K \cup I_B}(\frakt, S(B))$.

It remains to prove the converse. Assume that no pair $\nu,\nu+1\in A$ satisfies
$$
[n_\nu+1,m_{\nu+1}-1]\subset K.
$$
We claim that if $B\subsetneq A$, then $\cZ_{K \cup I_A}(\frakt, S(A))\not\subset \cZ_{K \cup I_B}(\frakt, S(B))$. 
Fix $B\subsetneq A$. The identity
map on coordinates gives a morphism
$$
Y_{K \cup I_A}(\frakt, S(B))
\longrightarrow Y_{K \cup I_A}(\frakt, S(A)).
$$
Passing to scheme-theoretic images, we obtain
$$
\cZ_{K \cup I_A}(\frakt, S(B))
\longrightarrow \cZ_{K \cup I_A}(\frakt, S(A)).
$$
It is enough to show that this inclusion is strict, because an inclusion 
$\cZ_{K \cup I_A}(\frakt, S(A))\subset \cZ_{K \cup I_B}(\frakt, S(B))$ would imply
$\cZ_{K \cup I_A}(\frakt, S(A))\subset \cZ_{K\cup I_A}(\frakt,S(B))$.

Choose $\nu\in A \smallsetminus B$. Let
$$
L=[g+1,h-1]
$$
be the maximal interval containing $I_\nu$ and contained in $I_\nu\cup K$. Then $T(B)_j = \cl3$ for each $j \in L$. By maximality of $L$ and the assumption on $A$, we have
$$
T(A)_g=T(B)_g\in\{\cl3,\cl4,\cl5\},
\qquad
T(B)_h\in\{\cl2,\cl3, \cl4\}.
$$

Let $U\subset\cW$ be the open locus where $X_g\neq\id$ if
$T(B)_g=\cl3$, and where $X_h\neq\id$ if $T(B)_h=\cl3$. The scheme $U \cap \cZ_{K \cup I_A}(\frakt, S(B))$ is
nonempty, because its complement in $\cZ_{K \cup I_A}(\frakt, S(B))$ has positive codimension by
Lemma~\ref{lem:vanish-T3}.

On $Y_{K\cup I_A}(\frakt,S(B))$, the class-$\cl3$ equations for $j\in L$
give
\begin{equation}\label{eqn:relation-rj}
    \ell := r_{g+1}\kappa_{g+1}^{-1}\cdots\kappa_{h-1}^{-1}=r_h.
\end{equation}
Over the preimage of $U$ in $Y(\frakt, S(A))$ as well as in $Y(\frakt, S(B))$, the class equation at $g$ determines $r_{g+1}$ uniquely from $\kappa_{g}$ and, if $T(B)_{g}=\cl3$, from $X_g$. Hence $\ell$ descends to a projective coordinate over both $U \cap \cZ_{K \cup I_A}(\frakt, S(A))$ and $U \cap \cZ_{K \cup I_A}(\frakt, S(B))$. On $Y(\frakt, S(B))$, $X_h$ determines $r_h$ uniquely. Hence, the relation \eqref{eqn:relation-rj} descends to a non-trivial relation on $U \cap \cZ_{K \cup I_A}(\frakt, S(B))$ implying that fixing $X_h$ fixes $\ell$. 

It suffices to show that this relation is not identically satisfied on
$U\cap\cZ_{K\cup I_A}(\frakt,S(A))$. If $n_\nu<h$, then
$T(A)_{n_\nu}=\cl1$. Thus, $\kappa_{n_\nu}$ can be
varied without changing the other $\cW$-coordinates, thus modifying $\ell$ while $X_h$ remains fixed. Suppose instead that $n_\nu=h$. Then necessarily $h=i$,
$T(A)_h=\cl5$, and $h-1\in I_\nu$. 
On the preimage of $U$ in $Y_{K\cup I_A}(\frakt,S(A))$, we may vary $\kappa_{h-1}$ while fixing all the other $\cW$-coordinates as well as  $r_{g+1},\ldots,r_{h-1}$. Since $T(A)_{h-1}=\cl3$ and $X_{h-1}=\id$, the class-$\cl3$ equation at $h-1$ is preserved by setting
$
r_h=l_{h-1}=r_{h-1}\kappa_{h-1}^{-1}.
$
The class $\cl5$ equation at $h$ imposes no relation between $r_h$ and
$X_h$, so this again varies $\ell$ while $X_h$ remains fixed.
\end{proof}

This motivates the following definition.

    \begin{definition}
We say that $A\subset [1,q]$ is \emph{peak} if, for every
$\nu\in [1,q-1]$,
$$
\nu,\nu+1\in A
\quad\Longrightarrow\quad
[n_\nu+1,m_{\nu+1}-1]\not\subset K.
$$
\end{definition}
By Lemma~\ref{lem:maximal-closed}, $A$ is peak if and only if there is no
$B\neq A$ such that
$$
\cZ_{K \cup I_A}(\frakt,S(A))\subset \cZ_{K \cup I_B}   (\frakt,S(B)).
$$

Finally, in preparation for the main theorem, we collect a few results in the case $q =0$.
\begin{lemma}\label{lem:length-2-intersec}
    Suppose $l(\frakt) = 2$, and $(T(1)_{i-1}, T(1)_i, T(2)_{i-1}, T(2)_i)$ is one of $(\cl1, \cl5, \cl1, \cl2)$, $(\cl2, \cl1, \cl4, \cl1)$, $(\cl2, \cl1, \cl5, \cl1)$, $(\cl2, \cl5, \cl2, \cl2)$, $(\cl2, \cl5, \cl4, \cl5)$ and $(\cl2, \cl5, \cl5, \cl5)$.
    Then $$\cZ(\frakt, S(1)) = \cZ(\frakt, S(2)).$$
\end{lemma}
\begin{proof}
 There exists an obvious inclusion 
$\iota \colon Y(\frakt, S(2)) \hookrightarrow Y(\frakt, S(1))$ given by $$(l_{i-1}\kappa_{i-1}, \kappa_{i-1}), (X_i, r_i) \mapsto (l_{i-1}\kappa_{i-1}, \kappa_{i-1}), (X_i, r_i),$$ with a splitting $\alpha \colon Y(\frakt, S(1)) \rightarrow Y(\frakt, S(2))$ given by $$(l_{i-1}\kappa_{i-1}, \kappa_{i-1}), (X_i, r_i) \mapsto (l'_{i-1}\kappa_{i-1}, \kappa_{i-1}), (X_i, r'_i),$$ where $l'_{i-1} = r'_i$ is uniquely determined by $\kappa_{i-1}, X_i$ because either $T(2)_{i-1} \in \{\cl4, \cl5\}$ or $T(2)_i = \cl2$. The maps $\pr(\frakt, S(1))$ and $\pr(\frakt, S(2))$ simply extract $\kappa_{i-1}$ and $X_i$. Therefore, the existence of $\iota$ and $\alpha$ implies that the scheme-theoretic images of $Y(\frakt, S(1))$ and $Y(\frakt, S(2))$ are the same under $\pr(\frakt, S(1))$ and $\pr(\frakt, S(2))$, respectively.
\end{proof}

\begin{theorem}\label{thm:irred-comp}
%If $q=0$, then $\cX$ is reduced and irreducible.
If $q\geq 1$, $\cX$ is reducible and the irreducible components of $\cX$ are precisely
$$
\cZ_{K \cup I_A}(\frakt,S(A)),\qquad A\subset [1,q]\text{ peak}.
$$

\end{theorem}

\begin{proof}
The schemes $\cZ_{K \cup I_A}(\frakt,S(A))$ are reduced and irreducible by Lemma~\ref{lem:vanish-T3}. %If $q=0$, the claim follows from Theorem~\ref{thm:empty-P}. 
That these are the irreducible components follows from
Lemmas~\ref{lem:irreducibles} and \ref{lem:maximal-closed}.
\end{proof}

%\mar{KK: can show that some intersections are reduced even if not irred, for eg, when class tuples are $(\cl2, \cl3, \dots, \cl3, \cl2)$ and $(\cl5, \cl3, \dots, \cl3, \cl5)$. A sketch of the proof is on Pg 185 of my scratch work.}
\subsubsection{Pairs with no common fragmentation}\label{subsubsec:no-frag}
We now consider $S(1),S(2)$ whose class tuples have no
common fragmentation. Thus, for each $j$, $T(1)_j, T(2)_j \in \{\cl1, \cl3\}$ and they are not both $\cl1$. If $T(1)_j=T(2)_{j+1}=\cl1$, or conversely,
Lemma~\ref{lem:3-to-1} reduces the calculation
to the case of a common fragmentation treated above. So, we assume no such $j$ exists. We define the following version of our set of branching intervals applicable to this case. 
\begin{definition}\label{defn:no-frag}
    Let $\cB$ be the set of subsequences $(m, m+1, \dots, n)$ in $\Z/f\Z$ such that, for some $\epsilon \in \Z/2\Z$,
\begin{itemize}
    \item $(T(\epsilon)_{m}, T(\epsilon+1)_m) = (1, 3)$;
    \item $(T(\epsilon)_{n}, T(\epsilon+1)_{n}) = (3, 1)$;
    \item for each $j \in \{m+1, \dots, n-1\}$, $T(1)_j=T(2)_j=\cl3$.
\end{itemize}
\end{definition}
By our assumption, every interval in $\cB$ has length at least $3$. Use the notation $q,\mathfrak a_\nu=(m_\nu,\ldots,n_\nu),
I_\nu,I_A$ from the branching case above, and let $K$
consist of all $j\in\Z/f\Z$ with $T(1)_j\ne T(2)_j$.
If $q>0$ (equivalently $q \geq 2$), lift the elements of $\cB$ to intervals in $\Z$
and number them so that $m_1<\cdots<m_q<m_1+f$.
Use the preceding definition of a peak subset $A \subset [1, q]$,
requiring also $[n_q+1,m_1+f-1]\not\subset K$
when $q>0$ and $1,q\in A$.
For $A\subset[1,q]$, let $S(A)$ be the shape with
class tuple
\[
T(A)_j=
\begin{cases}
\cl1,& j\in\{m_\nu,n_\nu\}\text{ for some }\nu\in A,\\
\cl3,& \text{otherwise}.
\end{cases}
\]
Let $C_A\subset\tldZz_{S(A)}$ be the closed subscheme
defined by $X_j=\id$ for every $j\in K\cup I_A$.

\begin{theorem}\label{prop:cyclic-intersections}
If $\cB=\varnothing$, then
\[
\tldZz_{S(1)}\cap\tldZz_{S(2)}=C_\varnothing
\]
scheme-theoretically, and this intersection is reduced
and irreducible.
If $\cB\ne\varnothing$, the intersection is reducible,
and its irreducible components are precisely the $C_A$
for peak $A\subset[1,q]$.
\end{theorem}

\begin{proof}
If $\cB=\varnothing$, after interchanging the shapes
we may assume $T(2)_j=\cl3$ for every $j$, so that
$S(2)=S(\varnothing)$.
For $Y=\tldYz_{S(\varnothing)}$, the identity on
coordinates gives $\smash{Y_K\subset\tldYz_{S(1)}}$, hence
$\smash{C_\varnothing\subset\tldZz_{S(1)}}$
by Lemma~\ref{lem:vanish-T3}.
Moreover,
$\smash{\tldZz_{S(1)}\cap\tldZz_{S(2)}\subset C_\varnothing}$,
since $X_j=\id$ on the intersection for $j\in K$.
This proves the scheme-theoretic equality, and
Lemma~\ref{lem:vanish-T3} gives reducedness and
irreducibility.

Suppose now $q>0$.
For peak $A$, $C_A$ is reduced and irreducible
by Lemma~\ref{lem:vanish-T3} and \eqref{eq:Zproduct}.
Put $\mathfrak a_0=(m_q-f,\ldots,n_q-f)$ and
$\mathfrak a_{q+1}=(m_1+f,\ldots,n_1+f)$.
We interpret the conditions $0\in A$ and $q+1\in A$ as
$q\in A$ and $1\in A$, respectively.
The constructions in the proofs of
Lemmas~\ref{lem:branch-inclusion} and~\ref{lem:irreducibles}
then give
\[
\tldZz_{S(1)}\cap\tldZz_{S(2)}
=\bigcup_{A\subset[1,q]}C_A
\]
topologically.
The proof of Lemma~\ref{lem:maximal-closed}
(which also applies when $g\equiv h \text{ mod } f$, in the notation
of that proof) shows that the $C_A$ with $A$ peak are precisely
the irreducible components. Since $q\ge2$, the subsets $\varnothing$ and $\{1\}$
are peak and give distinct components, so the
intersection is reducible.
\end{proof}

\subsection{Shape-shifting} 
We now apply the preceding results to describe loci corresponding to irregular Hodge types as intersections of loci corresponding to certain regular Hodge types.
We fix a shape $S$ such that $\tldBa_S\ne\varnothing$.
Since $\tldz$ satisfies Hypothesis~\ref{defn:standard}, the corresponding class tuple is defined; denote it by $T$. Let $\gT$ be the finest fragmentation, which we assume exists (i.e. for some $j$, $T_j \neq \cl3$). 
We consider the case $T^{\mathrm{irr}}\ne\varnothing$,
corresponding to an irregular Hodge type in the setting
of Proposition~\ref{prop:irregular-edges}(iii).
Our aim is to express the associated locus $\tldZz_S$
as a scheme-theoretic intersection of regular loci,
using the regularizations of $S$ defined below.

\begin{definition}\label{defn:regularization}
We say that a shape $S'$ is a \emph{one-step regularization} of $S$ at $i\in\Z/f\Z$ if $S'_i \neq S_i$ and $S'_j = S_j$ for $j \neq i$, either $(i-1, i)$ or $(i, i+1)$ is in $T^{\mathrm{irr}}$, and  
$\tldBa_{S'}\neq\varnothing$.

    A shape $S'$ is a \textit{regularization} of $S$ if there exists $n \in \Z_{\geq 0}$ and shapes $S^{(m)}$ for $m \in [0, n] \subset \Z$ with $S^{(0)} = S$, $S^{(n)}=S'$, and such that $S^{(m)}$ is a one-step regularization of $S^{(m-1)}$ for each $m \in [1, n]$. %We say that a regularization $S'$ of $S$ is \textit{maximal} if $S'$ does not admit any one-step regularizations. \mar{BL: has no irregular embeddings} 
    We sometimes say that $S'$ is a regularization of $S$ with respect to $(s, \mu, \tldz)$ to emphasize the dependence on these data.
\end{definition}

    %\mar{KK: the remark is not needed for later}
    \begin{remark}\label{rmk:z-independence}
        Suppose $\tldz, \tldz'$ are such that $\tldz_j, \tldz'_j \in \{w_0 t_{\eta}, t_{w_0 \eta}\}s_j^{-1}v^{\mu_j}$ for each $j$ and
        $\Baj_{S_j}, Ba_j(\tldz'_j)_{S_j} \neq \varnothing$. Then, $S'$ is a regularization of $S$ with respect to $(s, \mu, \tldz)$ if and only if it is with respect to $(s, \mu, \tldz')$. This is immediate from \cite[Tables~1,2, \S4.1]{KS24}.
    \end{remark}

    %\mar{KK: prop not needed for later}
    \begin{proposition}\label{prop:shape-shift-inc}
        If $S'$ is a regularization of $S$, then $\tldZz_{S}\subset \tldZz_{S'}$.
    \end{proposition}
    \begin{proof}
        We may assume that $S'$ is a one-step regularization of $S$ at $i$. 
        %and there exists $i$ such that
       %$S'_j = S_j$ if and only if $j \neq i$, and that $\{(i-1, i), (i, i+1)\} \cap T^{\mathrm{irr}} \neq \varnothing$. 
     By Definition \ref{defn:irreg}, $T_i \in \{\cl1, \cl2, \cl5\}$. Denote by $T'$ the class tuple associated to $S'$.
       
      If $T_i=\cl1$, then $T'_i=\cl3$. If $f=1$, then $\tldZz_S$ is the locus $X_i=\id$ and is
isomorphic to $\GL_2$. For each $\kappa_i\in\GL_2(\overline{\F})$,
choose a row eigenvector $(x,y)$ of $\kappa_i$ and set
$l_i=r_i=[x:y]$. The class-$\cl3$ description gives
$(l_i,\kappa_i,\id,r_i)\in\tldYz_{S'}(\overline{\F}).$
Since $\tldZz_S$ is reduced, the inclusion follows. For $f>1$, Definitions~\ref{defn:regularization}
and~\ref{defn:irreg} give
$T'_{i-1}\in\{\cl1,\cl2\}$ or
$T'_{i+1}\in\{\cl1,\cl5\}$, so
Lemma~\ref{lem:3-to-1} gives the inclusion.
        
        If $T_i =\cl2$, then $T_{i+1} \in \{\cl1, \cl5\}$ and $T'_i \in \{\cl4, \cl5\}$. The fragmentation $\gT$ is also the finest fragmentation compatible with $T'$. Let $\mathfrak{t}_1 = (i-k, \dots, i), \mathfrak{t}_2 = (i, i+1) \in \gT$. If $T'_i = \cl4$, then $\cZ(\frakt_1, S) \subset \cZ(\frakt_1, S')$ by Lemma~\ref{lem:4-to-2}. If $T'_i = \cl5$, then $S$ and $S'$ are a reduced pair for $\frakt_1$ and $\cB(\frakt_1) = \varnothing$. The inclusion $\cZ(\frakt_1, S) \subset \cZ(\frakt_1, S')$ follows from Lemma \ref{lem:empty-branch-inclusion} (since $K = \varnothing$). If $T'_i$ is either $\cl4$ or $\cl5$, then $\cZ(\frakt_2, S) \subset \cZ(\frakt_2, S')$ by Lemma~\ref{lem:length-2-intersec}. 

        If $T_i =\cl5$, then $T_{i-1} \in \{\cl1, \cl2\}$ and $T'_i = \cl2$. As before, $\gT$ is the finest fragmentation compatible with $T'$. Let $\mathfrak{t}_1 = (i-1, i), \mathfrak{t}_2 = (i, \dots, i+k) \in \gT$. There exists an equality $\cZ(\frakt_1, S) = \cZ(\frakt_1, S')$ by Lemma~\ref{lem:length-2-intersec}. Moreover, inclusion
    $\cZ(\frakt_2, S) \subset \cZ(\frakt_2, S')$
        follows from Lemma \ref{lem:empty-branch-inclusion} (since $K = \varnothing$), which applies because $S$ and $S'$ are a reduced pair for $\frakt_2$ and $\cB(\frakt_2) = \varnothing$, as before. 
    \end{proof}

\begin{lemma}\label{lem:regularize-1} 
    Let $S'$ be a regularization of $S$, with associated class tuples $T'$ and $T$. Suppose there exists $i$ such that $T_{i}=\cl1$ and $T'_{i}=\cl3$. 
    %then $T'_{i+1} \in \{\cl1, \cl5\}$ or $T'_{i-1} \in \{\cl1, \cl2\}$. 
    Then the unique shape $\widehat{S}$ such that $\widehat{S}_j = S'_j$ for $j \neq i$ and $\widehat{S}_i = S_i$ is a regularization of $S$.  \end{lemma}
\begin{proof}

Choose a sequence of one-step regularizations
\[
S = S^{(0)}, S^{(1)}, \ldots, S^{(n)} = S'.
\]
For each $m$, let $\widehat{S}^{(m)}$ be obtained from $S^{(m)}$ by replacing its $i$-th entry with $S_i$. We claim that either $\widehat{S}^{(m)} = \widehat{S}^{(m-1)}$ or $\widehat{S}^{(m)}$ is a one-step regularization of $\widehat{S}^{(m-1)}$.  Hence,  $\widehat{S}$ is a regularization of $S$. 

To prove the claim, let $S^{(m)}$ be a one-step regularization of $S^{(m-1)}$ at $r$.  If $r = i$, then $\widehat{S}^{(m)} = \widehat{S}^{(m-1)}$.  Otherwise, $\widehat{S}^{(m)}$ and $\widehat{S}^{(m-1)}$ differ only at $r$.  Note that the class tuple for $\widehat{S}^{(m-1)}$ is
the same as that for $S^{(m-1)}$, except for possibly
replacing $\cl3$ by $\cl1$ at index $i$.
The second condition in Definition~\ref{defn:regularization}
therefore remains satisfied.  The nonemptiness condition in Definition \ref{defn:regularization} is automatic since it can be checked at each index separately.  
     %We prove by induction on the length of the sequence of one-step regularizations leading up to $S'$. The lemma is vacuously true when $S'=S$. Suppose $S''$ is a one-step regularization of $S'$ which is in turn a regularization of $S$, and suppose the lemma holds true for $S'$. Let $T''$ be the class tuple corresponding to $S''$. Let $r \in \Z/f\Z$ be unique index such that $S'_r \neq S''_r$. By definition, we must have either $T''_{r-1} = T'_{r-1} \in \{\cl1, \cl2\}$ or $T''_{r+1} = T'_{r+1} \in \{\cl1, \cl5\}$. If $i$ as in the statement of the lemma is not equal to $r$, we can construct $S^{\prime \prime \mathrm{new}}$ by regularizing $S^{\prime \mathrm{new}}$ at $r$, instead of $S'$. If $i=r$, i.e. $T'_r = \cl1 \neq \cl3 = T''_r$, then we set $S^{\prime \prime \mathrm{new}} = S^{\prime \mathrm{new}}$.
\end{proof}

\begin{lemma}\label{lem:retain-class-one} %\mar{KK: new lemma to make it easier for section 8 theorem}
Let $S'$ be a regularization of $S$.
Let $\widehat S$ agree with $S$ at the indices where
$T_i=\cl1$, and with $S'$ elsewhere.
Then $\widehat S$ is a regularization of $S$, and
$\tldZz_{\widehat S}$ is the closed subscheme of
$\smash{\tldZz_{S'}}$ defined by
\[
X_i=\id\qquad(T_i=\cl1).
\]
\end{lemma}

\begin{proof}
For $f=1$, the only nontrivial case has
$T_0=\cl1$, $T'_0=\cl3$ and $\widehat S=S$.
The class-$\cl1$ description and
Proposition~\ref{prop:shape-shift-inc} give
$\tldZz_S=\tldZz_{S'}|_{X_0=\id}$, proving the assertion.
We may therefore assume $f\geq2$. Choose a sequence of one-step regularizations from $S$ to $S'$.
If no step changes class $\cl1$ to class $\cl3$, then
$S'=\widehat S$ and the stated equations already hold.
Otherwise, let the last such change occur at $i$.
By the table in the proof of Lemma~\ref{lem:constrain-reg},
at that step the class at $i-1$ is $\cl1$ or $\cl2$,
or the class at $i+1$ is $\cl1$ or $\cl5$.
This condition persists to $S'$: no later step changes
class $\cl1$, and, once the class at $i$ is $\cl3$,
neither class $\cl2$ at $i-1$ nor class $\cl5$ at $i+1$
can change.

Thus Lemma~\ref{lem:3-to-1} shows that replacing $S'_i$
by $S_i$ replaces $\tldZz_{S'}$ by its closed subscheme
defined by $X_i=\id$.
The resulting shape remains a regularization of $S$
by Lemma~\ref{lem:regularize-1}.
Repeating this argument proves the lemma.
\end{proof}
\begin{lemma}\label{lem:constrain-reg}
    Suppose $S'$ is a regularization of $S$ and $T'$ the corresponding class tuple. Suppose $T'_{j} = \cl1$  whenever $T_j = \cl1$. For each $j$, the following are true:
    \begin{itemize}
        \item If $T_{j} \in \{\cl3, \cl4\}$, then $T'_{j} = T_j$. 
        \item If $T_{j}= \cl2 \neq T'_{j}$, then $T'_{j+1} \in \{\cl1, \cl5\}$.
        \item If $T_{j} = \cl5 \neq T'_{j}$, then $T'_{j-1} \in \{\cl1, \cl2\}$. 
    \end{itemize}
\end{lemma}
\begin{proof}
By Lemma \ref{lem:regularize-1}, we can choose a sequence of one-step regularizations
\[
S = S^{(0)}, S^{(1)}, \ldots, S^{(n)} = S'.
\] 
such that, writing $T^{(m)}$ for class tuple of $S^{(m)}$, $T^{(m)}_j = \cl1$ whenever $T_j = \cl1$. 

By Hypothesis~\ref{defn:standard} and Definition \ref{defn:irreg}, the possible changes in a one-step
regularization at $j$ are given by the following table:
\[
\begin{array}{c|c}
\text{Class change at }j & \text{Necessary condition}\\
\hline
1\to 3 &
T_{j-1}\in\{1,2\}\text{ or }T_{j+1}\in\{1,5\}\\
2\to 4 &
T_{j+1}\in\{1,5\}\\
2\to 5 &
T_{j+1}\in\{1,5\}\\
5\to 2 &
T_{j-1}\in\{1,2\}
\end{array}
\]

In particular, a one-step regularization never changes a \{\cl3, \cl4\} class. For the second statement, if $T_j = \cl2 \neq T_j'$ then there is a last step $S^{(m)}$ in the sequence where it changes to either $\cl4$ or $\cl5$ which requires that $T^{(m-1)}_{j+1} \in \{ \cl1, \cl5 \}$. If $T^{(m-1)}_{j+1} = \cl1$, this condition persists at all further steps in the chain because we are avoiding $\cl1 \to \cl3$ in Lemma \ref{lem:regularize-1}. If  $T^{(m-1)}_{j+1} = \cl5$, then this also persists because $T^{(i)}_{j} = \cl4$ or $\cl5$ for all $i\geq m$ which doesn't allow for the $\cl5 \to \cl2$. 

The proof of the third statement is similar. 
\end{proof}

\begin{definition}\label{defn:transverse-reg}%\mar{KK: def not needed for later}
Let $n\geq 1$, and let $S(1),\ldots,S(n)$ be regularizations of $S$,
with respective class tuples $T(1),\ldots,T(n)$.
We say that $S(1),\ldots,S(n)$ form a \emph{transverse set} if,
for every $j\in\Z/f\Z$, one of the following holds:
\begin{enumerate}
    \item $S(\epsilon)_j=S_j$ for some $\epsilon\in\{1,\ldots,n\}$.
    \item $T_j=\cl2$, $T(\epsilon)_j=\cl5$ for every
    $\epsilon\in\{1,\ldots,n\}$, and $T_{j-1}\in\{\cl1,\cl2\}$.
    \item $T_j=\cl5$, $T(\epsilon)_j=\cl2$ for every
    $\epsilon\in\{1,\ldots,n\}$, and $T_{j+1}\in\{\cl1,\cl5\}$.
\end{enumerate}
\end{definition}

Our definition is motivated by the following theorem.
\begin{theorem}[Shape-shifting]\label{thm:shape-shift}%\mar{KK: thm not needed for later}
Fix $\tau, S$. Fix $\tldz$ satisfying Hypothesis~\ref{defn:standard}.
Let $S(1),\ldots,S(n)$ form a transverse set of regularizations of $S$,
and let $T(1),\ldots,T(n)$ be the associated class tuples.
Then 
\[
\bigcap_{\epsilon=1}^{n}\tldZz_{S(\epsilon)}=\tldZz_S
\]
scheme-theoretically, except in the following situation: there is a fragment $(i-k,\ldots,i)\in\gT$
such that $(T_{i-k},T_i)=(\cl5,\cl2)$
and, for every $\epsilon\in\{1,\ldots,n\}$,
\[
(T(\epsilon)_{i-k},T(\epsilon)_i)
\in\{(\cl2,\cl2),(\cl5,\cl5),(\cl2,\cl5)\}.
\]
\end{theorem}
\begin{proof}
If $f=1$, the only possible nontrivial regularization
changes class $\cl1$ to $\cl3$, so transversality forces
$S(\epsilon)=S$ for some $\epsilon$.
The exceptional case cannot occur, and the equality follows
from Proposition~\ref{prop:shape-shift-inc}.
We may therefore assume $f>1$.
If $n=1$, transversality implies that $S$ is also a
regularization of $S(1)$, so
$\tldZz_{S(1)}=\tldZz_S$ by
Proposition~\ref{prop:shape-shift-inc}.
We may therefore assume that $n\geq2$.

The first step is to reduce to the case where we can find a common fragmentation $\gT$ which is the fragmentation for every $T(\epsilon)$. Since $S(1),\ldots,S(n)$ form a transverse set, whenever $T_j=\cl1$ for some $j\in\Z/f\Z$, at least one of $T(1)_j,\ldots,T(n)_j$ equals $\cl1$, while all belong to $\{\cl1,\cl3\}$. 
% Lemmas~\ref{lem:3-to-1} and~\ref{lem:regularize-1} show that $\bigcap_{\epsilon=1}^{n}\tldZz_{S(\epsilon)}$ can be computed after replacing $S(\epsilon)$ by $S(\epsilon)'$ such that the corresponding class tuple $T(\epsilon)'$ satisfies $T(\epsilon)'_j=\cl1$ whenever $T_j=\cl1$.
% When combined with Lemma~\ref{lem:constrain-reg}, this reduces to the case where $T_j\in\{\cl1,\cl3,\cl4\}$ implies $T(\epsilon)_j=T_j$ for every $\epsilon$.
Thus $X_j=\id$ holds on
$\bigcap_\epsilon\tldZz_{S(\epsilon)}$
whenever $T_j=\cl1$.
By Lemmas~\ref{lem:retain-class-one} and~\ref{lem:constrain-reg},
we may assume $T(\epsilon)_j=T_j$ for every $\epsilon$
and every $j$ with $T_j\in\{\cl1,\cl3,\cl4\}$,
without changing the intersection.
 In this case, the fragmentation $\gT$ for $S$ is compatible with, and is the finest for, every $T(\epsilon)$. 

We will now analyze the intersection fragmentwise with a series of cases. Let $\frakt=(i-k,\dots,i)\in\gT$. 
%We will show that $\bigcap_{\epsilon=1}^{n}\cZ(\frakt,S(\epsilon))=\cZ(\frakt,S)$ but for the exceptional case in the theorem statement.
\textbf{Case 1:} If there exists $\epsilon \in \{1,\ldots,n\}$ such that $(S(\epsilon)_{i-k}, S(\epsilon)_{i}) = (S_{i-k}, S_i)$, then we are done by Proposition~\ref{prop:shape-shift-inc} since $S(\epsilon)$ must also agree on the interior.
\textbf{Case 2:} Suppose every regularization changes the same endpoint so either $S(1)_{i-k}=\cdots=S(n)_{i-k}\neq S_{i-k}$ or $
S(1)_i=\cdots=S(n)_i\neq S_i.
$ 
In this case, we claim that $l(\frakt)=2$. Suppose instead that $l(\frakt)>2$ then $T_{i-k+1}=T_{i-1}=\cl3$,
and these entries are unchanged in every $T(\epsilon)$.
At $i-k$, Lemma~\ref{lem:constrain-reg} rules out a change of class from
$\cl2$ to $\cl5$, while transversality rules out a change from
$\cl5$ to $\cl2$ by all regularizations; at $i$, the roles are reversed.
Thus neither $S_{i-k}$ nor $S_i$ could be changed by every
regularization, contradicting our assumption. Hence $l(\frakt)=2$.
 Transversality and Lemma~\ref{lem:constrain-reg} reduce to four possibilities.  In each of these cases, Lemma~\ref{lem:length-2-intersec} implies
$
\cZ(\frakt,S(1))=\cdots=\cZ(\frakt,S(n))
=
\cZ(\frakt,S).
$
%four possibilities, with the assertions about $T(\epsilon)$ holding for every $\epsilon$. If all regularizations change the class at $i-1$ from $\cl5$ to $\cl2$, then
%$T_i\in\{\cl1,\cl5\}$ and
%$T(\epsilon)_i\in\{\cl1,\cl2,\cl5\}$; if they do so at $i$, then
%$T_{i-1}\in\{\cl1,\cl2,\cl5\}$ and
%$T(\epsilon)_{i-1}\in\{\cl1,\cl2\}$.
%Similarly, if all change the class at $i$ from $\cl2$ to $\cl5$, then
%$T_{i-1}\in\{\cl1,\cl2\}$ and
%$T(\epsilon)_{i-1}\in\{\cl1,\cl2,\cl4,\cl5\}$; if they do so
%at $i-1$, then $T_i\in\{\cl1,\cl2,\cl5\}$ and
%$T(\epsilon)_i\in\{\cl1,\cl5\}$.

\textbf{Case 3:} After renumbering the regularizations, we have
$
S(1)_{i-k}\neq S_{i-k}=S(2)_{i-k}$ and $S(1)_i=S_i\neq S(2)_i.
$
Thus, neither of $T_{i-k}$ and $T_i$ equals $\cl1$ or $\cl4$. Hence, we must have $$(T_{i-k}, T_i) \in \{(\cl2, \cl2), (\cl5, \cl5), (\cl2, \cl5), (\cl5, \cl2)\}.$$ If $(T_{i-k}, T_i) = (\cl2, \cl2)$, then $(T(1)_{i-k}, T(1)_i) \in \{(\cl4, \cl2), (\cl5, \cl2)\}$, an impossibility by Lemma~\ref{lem:constrain-reg}. Similarly, if $(T_{i-k}, T_i) = (\cl5, \cl5)$, then $(T(2)_{i-k}, T(2)_i)=(\cl5, \cl2)$, also an impossibility by Lemma~\ref{lem:constrain-reg}. If $(T_{i-k}, T_i) = (\cl2, \cl5)$, then $(T(2)_{i-k}, T(2)_i) = (\cl2, \cl2)$. In this case, Lemma~\ref{lem:constrain-reg} implies $l(\frakt)=2$, and by Lemma~\ref{lem:length-2-intersec}, $\cZ(\frakt, S) = \cZ(\frakt, S(2))$. It thus suffices to show that $\cZ(\frakt, S) \subset \cZ(\frakt, S(1))$, which is true by Proposition~\ref{prop:shape-shift-inc}.

Finally, if $(T_{i-k}, T_i) = (\cl5, \cl2)$, then $(T(1)_{i-k}, T(1)_i)=(\cl2, \cl2)$. If $(T(2)_{i-k}, T(2)_i) = (\cl5, \cl4)$, then Lemma~\ref{lem:4-to-2} demonstrates that $\cZ(\frakt, S(1)) \cap \cZ(\frakt, S(2)) = \cZ(\frakt, S(1)) \cap \cZ(\frakt, S)$. The latter equals $\cZ(\frakt, S)$
by Proposition~\ref{prop:shape-shift-inc}. 

If $(T(2)_{i-k}, T(2)_i) = (\cl5, \cl5)$ and $l(\frakt)=2$, then by Theorem~\ref{thm:no-branching} and
Lemmas~\ref{lem:Z-dim} and~\ref{lem:Y-dim}, $\cZ(\frakt, S) \subsetneq \cZ(\frakt, S(1)) = \cZ(\frakt, S(2))$.
If $(T(2)_{i-k}, T(2)_i) = (\cl5, \cl5)$ and $l(\frakt)>2$, $S(1)$ and $S(2)$ are a reduced pair for $\frakt$, and $|\cB|=1$. If $l(\frakt)> 2$, Theorem \ref{thm:irred-comp} shows that $\cZ(\frakt, S(1)) \cap \cZ(\frakt, S(2))$ has two irreducible components, one of which is $\cZ(\frakt, S)$ and the other is $\cZ_{I_1}(\frakt,S(2))$, where
$I_1=[i-k+1,i-1]$.
In either of these situations, no $S(\epsilon)$ agrees with $S$ at
both $i-k$ and $i$, so Hypothesis~\ref{defn:standard} gives
\[
(T(\epsilon)_{i-k},T(\epsilon)_i)
\in\{(\cl2,\cl2),(\cl5,\cl5),(\cl2,\cl5)\}
\quad\text{for every }\epsilon.
\]
If $(T(\epsilon)_{i-k},T(\epsilon)_i)$ equals
$(\cl2,\cl2)$ or $(\cl5,\cl5)$, then
$\cZ(\frakt,S(\epsilon))$ equals $\cZ(\frakt,S(1))$
or $\cZ(\frakt,S(2))$, respectively.
If $(T(\epsilon)_{i-k},T(\epsilon)_i)=(\cl2,\cl5)$, then
$\cZ(\frakt,S(\epsilon))$ contains both $\cZ(\frakt,S(1))$
and $\cZ(\frakt,S(2))$, by condition~\ref{std:S5a}. Thus
\[
\bigcap_{\epsilon=1}^{n}\cZ(\frakt,S(\epsilon))
=\cZ(\frakt,S(1))\cap\cZ(\frakt,S(2))
\supsetneq\cZ(\frakt,S),
\]
giving the exceptional case in the statement. The theorem follows from~\eqref{eq:Zproduct}.
\end{proof}

\begin{remark}
Definition~\ref{defn:transverse-reg} and
Theorem~\ref{thm:shape-shift} treat the simpler case
of regularizations of a shape for a fixed tame type.
We generalize both in \S\ref{sec:galois-weight-shifting},
where we allow the tame type to vary.
\end{remark}

\section{Multiple tame types}\label{sec:2-type}
We retain the notation of \S\ref{sec:charts-classes}
and continue to assume $p\geq7$. In this section, we extend the intersection calculations of
\S\ref{sec:1-type} to loci associated with different tame types.
We first study the scheme-theoretic intersection
$\cZ^\tau_S\cap\cZ^{\tau'}_{S'}$ inside $\cX_{2,\red}$
for suitable pairs $\tau,\tau'$, and then consider
intersections involving several tame types.   
\subsection{Preliminaries}\label{subsec:setup-2-types}
Let $\tau$ and $\tau'$ be two tame types.
The morphism of \cite[\S4.1]{APAW}
restricts to
\[
\cX_{2,\red}\longrightarrow\Phi\text{-Mod}^{\et,2}_K.
\]
By \cite[Thm.~4.5]{APAW}, its restrictions
to $\cX^{\tau,\BT}_{\red}$ and
$\cX^{\tau',\BT}_{\red}$ are closed immersions.
The following proposition shows that the scheme-theoretic intersection
of a closed substack of $\cX^{\tau,\BT}_{\red}$ with one of
$\cX^{\tau',\BT}_{\red}$ is the same whether taken in $\cX_{2,\red}$
or in $\Phi\textup{-Mod}^{\et,2}_K$.
Thus, by computing $\cZ^\tau_S\cap\cZ^{\tau'}_{S'}$ using the local
charts of \S\ref{sec:charts-classes}, we obtain the scheme-theoretic
intersection of the corresponding components of $\cX_{2,\red}$.

\begin{prop}
The closed immersion
\[
f\colon
\cX^{\tau,\BT}_{\red}
\times_{\cX_{2,\red}}
\cX^{\tau',\BT}_{\red}
\hookrightarrow
\cX^{\tau,\BT}_{\red}
\times_{\Phi\textup{-Mod}^{\et,2}_K}
\cX^{\tau',\BT}_{\red}
\]
of algebraic stacks induced by
$\cX_{2,\red}\to\Phi\textup{-Mod}^{\et,2}_K$
is an isomorphism.
\end{prop}

\begin{proof}
Let $\Lambda$ be a local Artinian $\F$-algebra with finite
residue field. By \cite[Lem.~4.2 and the proof of Lem.~4.3]{APAW},
there exists a map
\[
g\colon
\bigl(
\cX^{\tau,\BT}_{\red}
\times_{\Phi\text{-Mod}^{\et,2}_K}
\cX^{\tau',\BT}_{\red}
\bigr)(\Lambda)
\longrightarrow
\bigl(
\cX^{\tau,\BT}_{\red}
\times_{\cX_{2,\red}}
\cX^{\tau',\BT}_{\red}
\bigr)(\Lambda)
\]
such that $g\circ f(\Lambda)$ and $f(\Lambda)\circ g$
are identity maps. Thus, $f(\Lambda)$ is an isomorphism,
implying that $f$ is a surjective and smooth closed immersion.
Therefore, $f$ is also an \'etale monomorphism, hence an
open immersion. In particular, it is an isomorphism.
\end{proof}

Fix small presentations $(s,\mu)$ and $(s,\mu')$ of non-scalar
tame types $\tau$ and $\tau'$, respectively, such that, for some
subset $P \subset \Z/f\Z$,
\[
\mu'_j =
\begin{cases}
    (\mu_{j,1} \pm 1,\ \mu_{j,2} \mp 1), & j \in P,\\
    \mu_j, & j \notin P.
\end{cases}
\]
We next show how to view $\widetilde{\cZ}^{\tau}_S$ and
$\widetilde{\cZ}^{\tau'}_{S'}$ as closed subschemes of a common
ambient scheme. To this end, define
$\widetilde{\mu} = (\widetilde{\mu}_j)_j$ by
\[
\widetilde{\mu}_j :=
\begin{cases}
    \mu_j, & \text{if } \langle \mu_j,\alpha^\vee\rangle
             \geq \langle \mu'_j,\alpha^\vee\rangle,\\
    \mu'_j, & \text{otherwise}.
\end{cases}
\]

\begin{prop}\label{prop:Grbd-subscheme}
The schemes $\mathrm{Gr}^{\mathrm{bd}, v v^{\mu}}_1$ and $\mathrm{Gr}^{\mathrm{bd}, v v^{\mu'}}_1$ admit closed immersions into $\mathrm{Gr}^{\mathrm{bd}, v v^{\widetilde{\mu}}}_1$.
\end{prop}
\begin{proof}
We will show that $\LG^{\mathrm{bd}, vv^{\mu}}$ is a closed subfunctor of $\LG^{\mathrm{bd}, vv^{\widetilde{\mu}}}$; the same argument will be applicable with $\mu'$ replacing $\mu$.
 Let $$A \in v^{\mu_{j, 2}} \Mat_2 (\Lambda[[v]])$$ for an $\F$-algebra $\Lambda$. If  $v^{\mu_{j, 2}} \Mat_2 (\Lambda[[v]]) \neq v^{\widetilde{\mu}_{j, 2}} \Mat_2 (\Lambda[[v]])$, then
     $$A \in v^{\mu_{j, 2}-1} \Mat_2 (\Lambda[[v]]) = v^{\widetilde{\mu}_{j, 2}} \Mat_2 (\Lambda[[v]]).$$
Moreover, for each $j \in \Z/f\Z$, $\det v^{\mu_j} = \det v^{\mu'_j}$. Thus, we consider scheme-theoretic intersections of the form $\widetilde{\cZ}^{\tau}_S \cap \widetilde{\cZ}^{\tau'}_{S'}$ inside $\mathrm{Gr}^{\mathrm{bd}, vv^{\widetilde{\mu}}}_1$.
\end{proof}

For fixed $\tldz \in \widetilde{W}^{\Z/f\Z} \text{ and } S, S' \in \{L, R\}^{\Z/f\Z},$ denote by $$\Baj', \; \Baj'_{S'_j}, \; \tldBa'_{S'}, \; \pr'_j, \; Z'_j, \text{ etc.}$$ the respective counterparts of $$\Baj, \; \Baj_{S_j}, \; \tldBa_{S}, \; \pr_j, \; Z_j, \text{ etc.}$$ defined using $s, \mu', \tldz, S'$, instead of $s, \mu, \tldz, S$. Whenever defined, let $T_j, T'_j \in \{\cl1, \cl2, \cl3, \cl4, \cl5\}$ be the classes associated to $s_j, \mu_j, \tldz_j, S_j$ and $s_j, \mu'_j, \tldz_j, S'_j$ respectively. If $T_j$, resp. $T'_j$, is defined for each $j$, we let $T = (T_j)_j$, resp. $T' = (T'_j)_j$.

Together with \cite[Lem.~3.1.2(3)]{lhmm} and \cite[Lem.~3.21]{KS24}, Proposition \ref{prop:Grbd-subscheme} implies the existence of a smooth cover of $\cZ^{\tau}_S \cap \cZ^{\tau'}_{S'}$ given by the open subscheme $$\bigcup_{\tldz} \tldZz_{S} \cap \widetilde{\cZ}^{\tau'}(\tldz)_{S'} \subset \widetilde{\cZ}^{\tau}_S \cap \widetilde{\cZ}^{\tau'}_{S'},$$
where the union ranges over $\tldz = (\tldz_j)_j$ with 
$$\tldz_j \in \{w_0 t_{\eta} s_{j}^{-1} v^{\mu_j}, t_{w_0 \eta} s_{j}^{-1} v^{\mu_j}, w_0 t_{\eta} s_{j}^{-1} v^{\mu'_j}, t_{w_0 \eta} s_{j}^{-1} v^{\mu'_j}\}$$ for each $j$.  In fact,
we can consider a more restricted set of such $\tldz$ by the following two lemmas.

\begin{lemma}\label{lem:empty-chart}
Let $j\in P$ satisfy
$\mu'_j=(\mu_{j,1}+1,\mu_{j,2}-1)$.
Suppose that one of the following holds:
\begin{enumerate}
\item $\tldz_j=\tldw_js_j^{-1}v^{\mu'_j}$ and
$(s_j,\tldw_j)\in
\{(\id,w_0t_\eta),(w_0,t_{w_0\eta})\}$.
\item $\tldz_j=\tldw_js_j^{-1}v^{\mu_j}$, 
$(s_j,\tldw_j)\in
\{(\id,t_{w_0\eta}),(w_0,w_0t_\eta)\}$
and $\<\mu_j,\alpha^\vee\>>0$.
\end{enumerate}
Then, for all shapes $S,S'$,
\[
\widetilde{\cZ}^{\tau}(\tldz)_S\cap\widetilde{\cZ}^{\tau'}(\tldz)_{S'}
=\varnothing.
\]
\end{lemma}
\begin{proof}
Let $k = \<\mu_{j}, \alpha^{\vee}\>$ and let $\Lambda$ be a local $\F$-algebra. Let $$(l_{j}, \kappa_{j} , X_{j}, r_{j}) \in \tldBaj(\Lambda), \quad \text{   resp. }(l_{j}, \kappa_{j} , X_{j}, r_{j}) \in \tldBaj'(\Lambda).$$ We write $X_j$ as $$X_{j} = \begin{pmatrix}
    1+\alpha & \beta \\
    \gamma & 1+ \delta
\end{pmatrix}$$ where $\alpha, \beta, \gamma, \delta \in v^{-1}\Lambda[v^{-1}]$. We let $\beta_i$ denote the coefficient of $v^{-i}$ in the expression for $\beta$.

It follows from the definition of $\tldBaj$ (resp. $\tldBaj'$), that if $\smash{\widetilde{r}_{j} = \begin{psmallmatrix}
    a & b \\
    x' & y'
\end{psmallmatrix}}$ is any lift of $r_{j}$ to $\GL_2$, then $$X_j \tldz_j \tldr_j^{-1} v^{-\mu_j} \in \Mat \Lambda[[v]], \quad \text{ resp. } X_j \tldz_j \tldr_j^{-1} v^{-\mu'_j} \in \Mat \Lambda[[v]].$$ We will show this is impossible, implying that $\Baj$, resp. $\Baj'$, is empty. This will imply in turn that $\tldZz_S$, resp. $\widetilde{\cZ}^{\tau'}(\tldz)_{S'}$, is empty.

In the first case, $\tldw_j s^{-1}_j = t_{w_{0} \eta} w_0$, hence $\tldz_j = \tldw_j s^{-1}_{j} v^{\mu'_j} v^{-\mu_j} v^{\mu_j}$ equals
    $$\begin{pmatrix}
        1 & 0 \\
        0 & v
    \end{pmatrix} \begin{pmatrix}
        0 & 1 \\
        1 & 0
    \end{pmatrix} \begin{pmatrix}
        v & 0 \\
        0 & v^{-1}
    \end{pmatrix} v^{\mu_j} =\begin{pmatrix}
        0 & v^{-1} \\
        v^2 & 0
    \end{pmatrix} v^{\mu_j}.$$
Thus,
\begin{align}\label{eqn:X}
X_{j} \begin{pmatrix}
    0 & v^{-1} \\
    v^2 & 0
\end{pmatrix} v^{\mu_{j}} \widetilde{r}_{j}^{-1}v^{-\mu_j} \in \Mat (\Lambda[[v]]).\end{align} Expanding, we find
$$\qquad \quad \begin{pmatrix}
    -x' v^{-k - 1} - \alpha x' v^{-k - 1} + \beta y' v^{2} & av^{-1} + \alpha a v^{-1} - \beta b v^{k+2} \\
    -\gamma x' v^{-k - 1} + y' v^{2} + \delta y' v^{2} & \gamma a v^{-1} - bv^{k+2} - \delta b v^{k + 2}
\end{pmatrix} \in \Mat(\Lambda[[v]]).$$ If $x'$ is not a unit, then $y'$ is necessarily a unit, and we can take $a=1$ and $b=0$. The top right entry becomes $v^{-1} + \alpha v^{-1} \in \Lambda[[v]]$, a contradiction. Therefore, $x'$ is a unit. Scaling, we can take $x'=1$ and further choose $a=0$ and $b=1$. The top right entry then becomes $-\beta v^{k+2} \in \Lambda[[v]]$ implying that $\beta_i = 0$ for all $i \geq k+ 3$. The top left entry is $-v^{-k-1} - \alpha v^{-k-1} + \beta y' v^{2} \in \Lambda[[v]]$. Collecting the coefficient of $v^{-k-1}$, we find that $y' \beta_{i} = 1$ for $i = k+ 3$. This is a contradiction.

In the second case, we have $\tldw_j s_j^{-1} = t_{w_0\eta}$, hence, $\tldz_j = \tldw_j s^{-1}_{j} v^{\mu_j} v^{-\mu'_j} v^{\mu'_j}$ equals
    $$\begin{pmatrix}
        1 & 0 \\
        0 & v
    \end{pmatrix} \begin{pmatrix}
        v^{-1} & 0 \\
        0 & v
    \end{pmatrix} v^{\mu'_j} =\begin{pmatrix}
        v^{-1} & 0 \\
        0 & v^2
    \end{pmatrix} v^{\mu'_j}.$$
Thus,
\begin{align}\label{eqn:X2}
X_{j} \begin{pmatrix}
    v^{-1}& 0 \\
    0 & v^2
\end{pmatrix} v^{\mu'_{j}} \widetilde{r}_{j}^{-1}v^{-\mu'_j} \in \Mat (\Lambda[[v]]).\end{align} Expanding, we get
$$\begin{pmatrix}
    y' v^{-1} + \alpha y'  v^{-1} - \beta x' v^{-k} & -b v^{k+1} - \alpha b v^{k+1} + \beta a v^2 \\
    \gamma y' v^{-1} - x' v^{-k} - \delta x' v^{-k} & -\gamma b v^{k+1} + a v^2 + \delta a v^2
\end{pmatrix} \in \Mat \Lambda[[v]].$$
The coefficient of $v^{-1}$ in the top left entry is $y'$. Integrality implies $y'=0$. Thus, by scaling, $x'=1$, and we can take $a=0$ and $b=1$.
With these values, the coefficient of $v^{-k}$ in the bottom left entry is $-1$, giving a contradiction.
\end{proof}

\begin{lemma}\label{lem:redundant-zj}
Let $i\in P$ satisfy $\mu'_i=(\mu_{i,1}+1,\mu_{i,2}-1)$, and let
$\tldz=(\tldz_j)_j$.
Suppose that $\tldz_i=\tldw_i s_i^{-1}v^{\mu_i}$,
where either
$(s_i,\tldw_i)\in
\{(\id,w_0t_\eta),(w_0,t_{w_0\eta})\}$,
or $\<\mu_i,\alpha^\vee\>=0$ and
$\tldw_i=t_{w_0\eta}$.
Then there exists
$$\tldw_i^{(1)}\in\{w_0t_\eta,t_{w_0\eta}\}$$
such that, for the tuple $\tldz^{(1)}$ obtained from
$\tldz$ by replacing $\tldz_i$ with
$\tldw_i^{(1)}s_i^{-1}v^{\mu'_i}$, there is an isomorphism
\[
\tldZz_S\cap\widetilde{\cZ}^{\tau'}(\tldz)_{S'}
\cong
\widetilde{\cZ}^{\tau}(\tldz^{(1)})_S
\cap\widetilde{\cZ}^{\tau'}(\tldz^{(1)})_{S'}
\]
over $\cZ^\tau_S\cap\cZ^{\tau'}_{S'}$.
\end{lemma}

\begin{proof}
Take $\tldw_i^{(1)}=t_{w_0\eta}s_i\in
\{w_0t_\eta,t_{w_0\eta}\}$. Then
\[
\tldz_i^{(1)}=\tldw_i^{(1)}s_i^{-1}v^{\mu'_i}
=t_{w_0\eta}v^{\mu'_i}.
\]
If $(s_i,\tldw_i)\in
\{(\id,w_0t_\eta),(w_0,t_{w_0\eta})\}$, we have
$\tldz_i=w_0\tldz_i^{(1)}$.
Since $w_0\in L^-G$, the charts
$\widetilde U(\tldz)$ and $\widetilde U(\tldz^{(1)})$
are equal.

Otherwise, $\<\mu_i,\alpha^\vee\>=0$ and $s_i=\id$, so
\[
\tldz_iw_0=w_0\tldz_i^{(1)}.
\]
Write $P_j=\kappa_jX_j\tldz_j$ for the matrix
representatives of a point of $\widetilde U(\tldz)$.
Changing the basis at $i-1$ by $w_0$ multiplies $P_i$
on the right and $P_{i-1}$ on the left by $w_0$.
Right multiplication by $w_0$ therefore identifies
$\widetilde U(\tldz_i)$ with
$\widetilde U(\tldz_i^{(1)})$, while left multiplication
by $w_0$ preserves every chart.
\end{proof}

Until Theorem~\ref{thm:global-components}, we fix
$\tldz=(\tldz_j)_j$ satisfying the following hypothesis.
\begin{hypothesis}\label{assume:zj}
   For each $j$, one of the
following holds.
\begin{itemize}
\item $\mu_j = \mu'_j$ and $\tldz_j = \tldw_j s_j^{-1}v^{\widetilde{\mu}_j}$ with $\tldw_j \in \{w_0 t_{\eta}, t_{w_0 \eta}\}$.
    \item $\mu_j \neq \mu'_j$ and $\tldz_j = \tldw_j s_j^{-1}v^{\widetilde{\mu}_j}$ with $(s_j, \tldw_j) \in \{(\id, t_{w_0 \eta}), (w_0, w_0 t_{\eta})\}$,
    % \item $\mu_j \neq \mu'_j$ and, up to interchanging $\mu$ and $\mu'$, 
    %   $\<\mu_j,\alpha^{\vee}\> = 0$ and 
    %   $\tldz_j = t_{w_0\eta}v^{\mu_j}$.
\end{itemize}
\end{hypothesis}
By Lemmas~\ref{lem:empty-chart} and~\ref{lem:redundant-zj},
this hypothesis causes no loss of generality.

When $\mu_j=\mu'_j$, Remark~\ref{rmk:std-z} shows that
$\tldz_j$ satisfies Hypothesis~\ref{defn:standard}
relative to both $(s_j,\mu_j)$ and $(s_j,\mu'_j)$.
Proposition~\ref{prop:T-defined} establishes the same conclusion
when $\mu_j\ne\mu'_j$ and determines the possible pairs $(T_j,T'_j)$.
For its proof, we first record the following lemma relating
the auxiliary schemes associated to $\tldz_j$ and $w_0\tldz_j$.
\begin{lemma}\label{lem:w0-z_j}
    For an $\F$-algebra $\Lambda$, $(l_j, 1, X_j, r_j)$ is a point of $\Baj_{S_j}(\Lambda)$ if and only if $(l_j w_0, 1, w_0 X_j w_0, r_j)$ is a point of $Ba_{j}(w_0\tldz_j)_{S_j}(\Lambda)$.
\end{lemma}
\begin{proof}
    Immediate from definitions.
\end{proof}

\begin{prop}\label{prop:T-defined}
    Letting $\mu'_j = (\mu_{j, 1} + 1, \mu_{j, 2} -1)$, $\tldz_j$ satisfies Hypothesis~\ref{defn:standard}
relative to $(s_j, \mu_j)$ and $(s_j, \mu'_j)$. Furthermore, if $Ba_j(\tldz_j)_{S_j}, Ba_j(\tldz_j)'_{S'_j} \neq \varnothing$, then one of the following is true:
\begin{itemize}
    \item $(T_j, T'_j) \in \{(\cl4, \cl4), (\cl5, \cl4)\}$ and $S_j = S'_j = R$;
    \item $s_j = \id$, $(T_j, T'_j) = (\cl2, \cl4)$  and $(S_j, S'_j) = (L, R)$;
    \item $s_j = w_0$, $(T_j, T'_j) = (\cl4, \cl2)$  and $(S_j, S'_j) = (R, L)$.
\end{itemize} 
\end{prop}
\begin{proof}
For an $\F$-algebra $\Lambda$, let $$(l_j, \kappa_j, X_j, r_j) \in \tldBaj_{S_j}(\Lambda) \text{ and } (l'_j, \kappa'_j, X'_j, r'_j) \in \tldBaj'_{S'_j}(\Lambda).$$  Set $k := \<\mu_{j}, \alpha^{\vee}\>$. 
By Hypothesis~\ref{assume:zj}, we have $\tldz_j = \tldw_j s_j^{-1}v^{\mu'_j}$ with $(s_j, \tldw_j) \in \{(\id, t_{w_0 \eta}), (w_0, w_0 t_{\eta})\}$.
We have, $$\tldw_j s_j^{-1} v^{\mu'_j - \mu_j} = \begin{pmatrix}
        v & 0 \\
        0 & 1
    \end{pmatrix}.$$ If $s_j = \id$,  then $\tldz_j = w_0 (w_0 t_{\eta} s_j^{-1} v^{\mu_j})$, and if $s_j = w_0$, then $\tldz_j = w_0 (t_{w_0 \eta}s_j^{-1} v^{\mu_j})$. 
    
 By (1) and (4) in the proof of \cite[Lem.~4.1]{KS24}, we deduce that $X'_j$ has the form 
\begin{align}\label{eqn:form-X'}
X'_j = \begin{pmatrix}
        1+BCv^{-k -2} & Bv^{-1} \\
        Cv^{-k-1} & 1
    \end{pmatrix}.
\end{align} If $S'_j = L$ (in which case $\Baj'_{S'_j} \neq \varnothing$ if and only if $s_j = w_0$), then $B$ vanishes, $l'_j\kappa'_j$ is free and $r'_j = [C:1]$. Thus, $T'_j = \cl2$. If $S'_j = R$, then $l'_j \kappa'_j = [0:1]$ and $r'_j = [C:1]$, implying that $T'_j = \cl4$.

On the other hand, using items (2), (3) and (7) in the proof of \cite[Lem.~4.1]{KS24} along with Lemma \ref{lem:w0-z_j}, we deduce that $X_j$ has the form
\begin{align}\label{eqn:form-X}
    X_j = \begin{pmatrix}
        1 & 0 \\
        \sum\limits_{i \in \{1,k + 1\}} C_iv^{-i} & 1
    \end{pmatrix}.
\end{align}
 If $S_j = L$ (in which case $\Baj_{S_j} \neq \varnothing$ if and only if $s_j = \id$), $C_1$ vanishes whenever $k \neq 0$, $l_j \kappa_j$ is free, and  $r_j = [C_{k + 1}:1]$; thus, $T_j = \cl2$. If $S_j = R$, then $l_j\kappa_j = [1:0]$, while $r_j = [C_{k+1}:1]$ if $k \neq 0$ and $r_j$ is free if $k=0$ (in which case $s_j =\id$). Hence, $T_j = \cl4$ if $k \neq 0$ and $T_j = \cl5$ otherwise. 
\end{proof}
\begin{remark}\label{rmk:flip-lj}
    In the proof of Proposition~\ref{prop:T-defined}, if $(T_{j}, T'_{j}) \in \{(\cl4, \cl4), (\cl5, \cl4)\}$, then $\{l_j\kappa_j, l'_j\kappa'_j\} = \{[0:1], [1:0]\}$. If $\{T_j, T'_j\} = \{\cl2, \cl4\}$, then $X_j = X'_j$ implies $r_j = r'_j$.
\end{remark}

\subsection{Fragmentwise intersections of pairs of components across tame types}\label{subsec:fragmentwise-2types}
We continue the setup and notation from \S\ref{subsec:setup-2-types}. Thus, we have fixed tame types $\tau = \tau(s, \mu)$ and $\tau' = \tau(s, \mu')$ and a subset $P \subset \Z/f\Z$ such that for each $j \in P$, $\mu'_{j} = (\mu_{j, 1} \pm 1, \mu_{j, 2} \mp 1)$, while for each $j \not\in P$, $\mu'_{j} = \mu_j$. We retain the choice of $\tldz$ satisfying Hypothesis~\ref{assume:zj}. We assume furthermore that $\smash{Ba_j(\tldz_j)_{S_j}}$ and $\smash{Ba_j(\tldz_j)'_{S'_j}}$ are non-empty. The tuples $T$ and $T'$ are defined by Proposition~\ref{prop:T-defined}.

Let $\gT$ be the finest fragmentation simultaneously compatible with both $T$ and $T'$. Let $\frakt = (i-k, \dots, i) \in \gT$. Define $M$ to be the set $[i-k+1, i-1]$. By Proposition~\ref{prop:T-defined}, $T_j, T'_j \in \{\cl1, \cl3\}$ for all $j \in M$. Hence, $\mu_j = \mu'_j$ for all $j \in M$.

Our focus for most of the rest of this section is to study the scheme-theoretic intersection
$$\cX \stackrel{\mathrm{def}}{=} \cZ(\frakt, \tau, S) \cap \cZ(\frakt, \tau', S')$$ inside the ambient space $$\cW \stackrel{\mathrm{def}}{=} \GL_2 \times \prod_{j \in M} \widetilde{U}(\tldz_j) \times \widetilde{U}(\tldz_i).$$  
%For any subset $L \subset M$, we denote by $V_{L}$ the closed subscheme of the ambient space defined by setting $X_j = \id$ for each $j \in [i-k+1, i]$, and by $U_L$ its open complement. 
For any $\Pi \subset M$, we let 
\begin{align*}
    Y_\Pi(\frakt, \tau, S) := Y(\frakt, \tau, S)|_{X_{j} = \id, j \in \Pi}, &\qquad \cZ_\Pi(\frakt, \tau, S) := \cZ(\frakt, \tau, S)|_{X_{j} = \id, j \in \Pi}, \\
    Y_\Pi(\frakt, \tau', S') := Y(\frakt, \tau', S')|_{X_{j} = \id, j \in \Pi}, &\qquad \cZ_\Pi(\frakt, \tau', S') := \cZ(\frakt, \tau', S')|_{X_{j} = \id, j \in \Pi}.
\end{align*}
By Lemma~\ref{lem:vanish-T3}, $\cZ_\Pi(\frakt, \tau, S)$ (resp. $\cZ_\Pi(\frakt, \tau', S')$) is the scheme-theoretic image of  $Y_{\Pi}(\frakt, \tau, S)$ (resp. $Y_\Pi(\frakt, \tau', S')$).

In \S\ref{sec:1-type}, we computed $\cX$  in the case $i-k$ and $i$ are both not in $P$, so here we restrict to the case where at least one of $i-k$ and $i$ is in $P$. 

We start with two lemmas that will allow us to impose constraints on the data associated to the indices $i-k$ and $i$.

\begin{lemma}\label{lem:2types-ending}
Suppose $\mu'_i=(\mu_{i,1}+1,\mu_{i,2}-1)$.
Then there exist tame types
$\tau^{\mathrm{new}}=\tau(s,\mu^{\mathrm{new}})$ and
$\tau^{\prime\mathrm{new}}=\tau(s,\mu^{\prime\mathrm{new}})$
and shapes $S^{\mathrm{new}}$ and $S^{\prime\mathrm{new}}$
satisfying the following conditions.
\begin{enumerate}
\item The tuples
$\smash{\mu^{\mathrm{new}},\mu^{\prime\mathrm{new}},
S^{\mathrm{new}},S^{\prime\mathrm{new}}}$
agree with $\mu,\mu',S,S'$, respectively,
at every $j\ne i$, and
$\smash{\mu_i^{\mathrm{new}}=\mu_i^{\prime\mathrm{new}}}$.
\item The tuple $\tldz$ satisfies
Hypothesis~\ref{defn:standard} relative to both new types.
The corresponding class tuples
$T^{\mathrm{new}},T^{\prime\mathrm{new}}$ are obtained
from $T,T'$, respectively, by replacing each occurrence
of $\cl4$ at $i$ by $\cl2$ and leaving all other entries unchanged.

\item The scheme
$\cZ(\frakt,\tau^{\mathrm{new}},S^{\mathrm{new}})$
has the same dimension as $\cZ(\frakt,\tau,S)$
if $T_i\ne\cl4$, and dimension one less if $T_i=\cl4$;
the same holds for the primed data.
Moreover, scheme-theoretically,
\[
\cX=
\cZ(\frakt,\tau^{\mathrm{new}},S^{\mathrm{new}})
\cap
\cZ(\frakt,\tau^{\prime\mathrm{new}},S^{\prime\mathrm{new}}).
\]
\end{enumerate}
\end{lemma}
\begin{proof}
We leave the data at $j\ne i$ unchanged and set
\[
\mu_i^{\mathrm{new}}=\mu_i^{\prime\mathrm{new}}=
\begin{cases}
\mu_i,&\text{ if }s_i=\id,\\
\mu'_i,&\text{ if }s_i=w_0.
\end{cases} 
\]
Thus $\tldz$ satisfies Hypothesis~\ref{defn:standard}
relative to both new types.
Set $S_i^{\mathrm{new}}=L$ when $T_i=\cl4$ and
$S_i^{\mathrm{new}}=S_i$ otherwise, and define
$S_i^{\prime\mathrm{new}}$ similarly.

The proof of Proposition~\ref{prop:T-defined} shows
that these choices give nonempty auxiliary schemes
with the stated class tuples.
Moreover, passing to $(\mu^{\mathrm{new}},S^{\mathrm{new}})$
cuts out $C_1=0$ in
$\smash{\widetilde{Ba}_i(\tldz_i)_{S_i}^{\mathrm{II}}}$
when $T_i=\cl4$, and leaves it unchanged otherwise.
When $T_i=\cl4$, this identifies
$Y(\frakt,\tau^{\mathrm{new}},S^{\mathrm{new}})$
with the vanishing locus of $C_1$ in
$Y(\frakt,\tau,S)$, compatibly with the projection to $\cW$.
Taking scheme-theoretic images and applying
Lemma~\ref{lem:T4-5-A1} therefore identifies
$\cZ(\frakt,\tau^{\mathrm{new}},S^{\mathrm{new}})$
with the closed subscheme of codimension one in
$\cZ(\frakt,\tau,S)$ defined by $C_1=0$.
Similarly, passing to
$(\mu^{\prime\mathrm{new}},S^{\prime\mathrm{new}})$
cuts out $B=0$ in
$\widetilde{Ba}_i(\tldz_i)_{S'_i}^{\prime\mathrm{II}}$
when $T'_i=\cl4$, and leaves it unchanged otherwise.
When $T'_i=\cl4$, the same argument identifies
$\cZ(\frakt,\tau^{\prime\mathrm{new}},S^{\prime\mathrm{new}})$
with the closed subscheme of codimension one in
$\cZ(\frakt,\tau',S')$ defined by $B=0$.

Comparing \eqref{eqn:form-X'} with \eqref{eqn:form-X}
shows that $C_1=0$ on $\cX$ when $T_i=\cl4$ and
$B=0$ on $\cX$ when $T'_i=\cl4$.
% Comparing \eqref{eqn:form-X'} with \eqref{eqn:form-X},
% and \eqref{eqn:form-X'2} with \eqref{eqn:form-X2},
% shows that $C_1=0$ on $\cX$ when $T_i=\cl4$ and
% $B=0$ on $\cX$ when $T'_i=\cl4$.
The modified schemes therefore have scheme-theoretic
intersection $\cX$.
\end{proof}

\begin{lemma}\label{lem:2types-easy-start}
Suppose $\mu'_{i-k}=(\mu_{i-k,1}+1,\mu_{i-k,2}-1)$
and $\{T_{i-k},T'_{i-k}\}=\{\cl2,\cl4\}$.
Then there exist tame types
$\tau^{\mathrm{new}}=\tau(s^{\mathrm{new}},\mu^{\mathrm{new}})$
and
$\tau^{\prime\mathrm{new}}
=\tau(s^{\mathrm{new}},\mu^{\prime\mathrm{new}})$
satisfying the following conditions.
\begin{enumerate}
\item The tuples
$\smash{s^{\mathrm{new}},\mu^{\mathrm{new}},
\mu^{\prime\mathrm{new}}}$
agree with $s,\mu,\mu'$, respectively,
at every $j\ne i-k$, and
$\smash{\mu_{i-k}^{\mathrm{new}}
=\mu_{i-k}^{\prime\mathrm{new}}}$.

\item The tuple $\tldz$ satisfies
Hypothesis~\ref{defn:standard} relative to both new types,
and the class tuples associated to
$(\tau^{\mathrm{new}},\tldz,S)$ and
$(\tau^{\prime\mathrm{new}},\tldz,S')$
are $T$ and $T'$, respectively.

\item We have
\[
\begin{aligned}
\cZ(\frakt,\tau^{\mathrm{new}},S)
&=\cZ(\frakt,\tau,S),\\
\cZ(\frakt,\tau^{\prime\mathrm{new}},S')
&=\cZ(\frakt,\tau',S').
\end{aligned}
\]
\end{enumerate}
\end{lemma}

% \begin{lemma}\label{lem:2types-easy-start}
% Suppose $\mu'_{i-k}=(\mu_{i-k,1}+1,\mu_{i-k,2}-1)$
% and $\{T_{i-k},T'_{i-k}\}=\{\cl2,\cl4\}$.
% Then there exist tame types
% $\tau^{\mathrm{new}}=\tau(s^{\mathrm{new}},\mu^{\mathrm{new}})$
% and $\tau^{\prime\mathrm{new}}
% =\tau(s^{\mathrm{new}},\mu^{\prime\mathrm{new}})$
% satisfying the following conditions.
% \begin{enumerate}
% \item
% $\smash{s^{\mathrm{new}},\mu^{\mathrm{new}},
% \mu^{\prime\mathrm{new}}}$
% agree with $s,\mu,\mu'$, respectively,
% at every $j\ne i-k$, and
% $\smash{\mu_{i-k}^{\mathrm{new}}=\mu_{i-k}^{\prime\mathrm{new}}}$.

% \item $\tldz$ satisfies
% Hypothesis~\ref{defn:standard} relative to both new types, and the class tuples associated to
% $(\tau^{\mathrm{new}},\tldz,S)$ and
% $(\tau^{\prime\mathrm{new}},\tldz,S')$
% are $T$ and $T'$, respectively.

% \item
% $\cZ(\frakt,\tau^{\mathrm{new}},S)
% =\cZ(\frakt,\tau,S)$ and
% $\cZ(\frakt,\tau^{\prime\mathrm{new}},S')
% =\cZ(\frakt,\tau',S').$
% \end{enumerate}
% \end{lemma}

\begin{proof}
By Hypothesis~\ref{assume:zj}, we have
$$\tldz_{i-k}=\tldw_{i-k}s_{i-k}^{-1}v^{\mu'_{i-k}},
\quad (s_{i-k},\tldw_{i-k})
\in\{(\id,t_{w_0\eta}),(w_0,w_0t_\eta)\}.$$
Then $(T_{i-k},T'_{i-k})=(\cl2,\cl4)$ if
$s_{i-k}=\id$, and $(T_{i-k},T'_{i-k})=(\cl4,\cl2)$
if $s_{i-k}=w_0$.
Set
\begin{align*}
s_{i-k}^{\mathrm{new}}=s_{i-k}w_0,\qquad
\mu_{i-k}^{\mathrm{new}}=\mu_{i-k}^{\prime\mathrm{new}}
=\begin{cases}
\mu'_{i-k} \quad &\text{ if } s_{i-k}=\id,\\
\mu_{i-k} \quad &\text{ if } s_{i-k}=w_0.
\end{cases}
\end{align*}
Then $\tldz$ satisfies
Hypothesis~\ref{defn:standard} relative to both
$\tau^{\mathrm{new}}$ and $\tau^{\prime\mathrm{new}}$,
and both class tuples are unchanged.

Finally, the proof of Proposition~\ref{prop:T-defined}
shows that the modification leaves
\[
\widetilde{Ba}_{i-k}(\tldz_{i-k})_{S_{i-k}}^{\mathrm{I}}
\quad\text{and}\quad
\widetilde{Ba}_{i-k}(\tldz_{i-k})_{S'_{i-k}}^{\prime\mathrm{I}}
\]
unchanged.
Hence,
$Y(\frakt,\tau,S)
=Y(\frakt,\tau^{\mathrm{new}},S)$ and $Y(\frakt,\tau',S')
=Y(\frakt,\tau^{\prime\mathrm{new}},S')$
compatibly with the projections to $\cW$.
Taking scheme-theoretic images finishes the proof.
\end{proof}

 For the remainder of this subsection, assume that
\[
i-k \in P, \quad i \not\in P, \quad
(T_{i-k},T'_{i-k}) \in\{(\cl4,\cl4),(\cl4,\cl5),(\cl5, \cl4)\}.
\]
By Lemmas~\ref{lem:2types-ending} and~\ref{lem:2types-easy-start},
these assumptions entail no loss of generality. As in
\S\ref{subsec:intersections-1-type}, we also assume without any loss of generality that
\((S,S')\) is a reduced pair in the sense of
Definition~\ref{defn:reduced-pair}.  Let
$\cB=\cB(\frakt)$
be the set of branching intervals defined in Definition~\ref{defn:src-red}, and put
\(q=|\cB|\). If \(q>0\), write
\[
\cB=\{\mathfrak a_1,\ldots,\mathfrak a_q\},
\qquad
\mathfrak a_\nu=(m_\nu,m_\nu+1,\ldots,n_\nu),
\]
where $m_1 < m_2 < \dots < m_q$, as in
\S\ref{sec:1-type}. For \(\nu\in[1,q]\), set
$I_\nu=[m_\nu+1,n_\nu-1]$.

We now prove versions of the results in
\S\ref{sec:1-type} applicable to the present two-type
setting, starting with the following theorem which computes $\cX$ in the case $q=0$.

\begin{theorem}\label{thm:key-flip} Put
$H=\{j\in M:T_j=\cl1\text{ or }T'_j=\cl1\}$, and $$m =\begin{cases}
    \min H - 1 &\text{ if } H\ne\varnothing,\\
    i-1 &\text{otherwise.}
\end{cases}$$
Put $K=[i-k+1, m]\cup H$. 
\begin{enumerate}
        \item There is a containment
   $$\cX \subset \cW|_{X_j = \id, j \in K}.$$
    
    \item Let $q=0$. If $H \ne \varnothing$ and $(T_{m+1}, T'_{m+1}) = (\cl1, \cl3)$, then $\cX=\cZ_K(\frakt,\tau',S')$. If $H=\varnothing$, the following statements hold:
    \begin{enumerate}
    \item If $T_i, T'_i \in \{\cl1, \cl5\}$, then $\cX = \cZ_{M}(\frakt, \tau, S) = \cZ_{M}(\frakt, \tau', S')$.
    \item If $(T_i, T'_i) = (\cl5, \cl2)$, then 
    $\cX = \cZ_{M}(\frakt, \tau', S')$.
    \item If $T_i, T'_i \in \{\cl2, \cl4\}$, then $\cX = \varnothing$.
\end{enumerate}
In particular, $\cX$ is reduced and irreducible whenever non-empty.
\end{enumerate}

\end{theorem}
\begin{proof}
        Let $(l_j, \kappa_j, X_j, r_j)$ be a point of $\tldBaj_{S_j}$ and $(l'_j, \kappa'_j, X'_j, r'_j)$ of $\tldBaj'_{S'_j}$. For $j \in [i-k+1, i]$, let $$\kappa^{(j)} := \prod_{l = 1}^{j-(i-k)} \kappa_{j-l} = \begin{pmatrix}
        a_j & b_j \\
        c_j & d_j
    \end{pmatrix}^{-1}, \qquad \kappa'^{(j)} := \prod_{l = 1}^{j-(i-k)} \kappa'_{j-l} = \begin{pmatrix}
        a'_j & b'_j \\
        c'_j & d'_j
    \end{pmatrix}^{-1}$$
for suitable $a_j, b_j, c_j, d_j, a'_j, b'_j, c'_j, d'_j$. We assume that $l_{i-k}\kappa_{i-k} = [1:0]$ and $l'_{i-k}\kappa'_{i-k} = [0:1]$ (the same arguments work when $l_{i-k}\kappa_{i-k} = [0:1]$ and $l'_{i-k}\kappa'_{i-k} = [1:0]$.)

        For (i), either $X_j$ or $X'_j$ equals $\id$ when $j \in H$, according to whether $T_j$ or $T'_j$ equals $\cl1$. Hence, $$\cX \subset \cW|_{X_j = \id, j \in H}.$$ It remains to check that $\cX \subset \cW|_{X_j = \id, j \in [i-k+1, m]}$.  For each $j \in [i-k+1,m]$, the equations $l_{j-1} = r_{j}$, $l_j = r_{j+1}$ and $l_j\kappa_j = r_j$ are satisfied on $Y(\frakt, \tau, S)$, implying that for each $j \in [i-k+1, m+1]$, $r_{j}\kappa^{(j)} = l_{i-k}\kappa_{i-k} = [1:0]$. Thus, $$r_j = [a_j : b_j].$$ Similarly, for each $j \in [i-k+1, m+1]$, $$r'_j = [c'_j:d'_j]$$ on $Y(\frakt, \tau', S')$, since $l'_{i-k}\kappa'_{i-k} = [0:1]$.
For $j \in [i-k+1,m]$, let $B_j, C_j, D_j$ be the functions on $\Baj = \Baj'$ as in \S\ref{subsec:classify-Baj}(\ref{Baj-blowup}), descending to functions on $Z_j = Z'_j$,  such that the vanishing locus of $(B_j, C_j, D_j)$ is precisely the locus $X_j=X'_j = 1$, and such that on $Y(\frakt, \tau, S)$,
$D_j a_j - C_j b_j = B_j a_j + D_j b_j = 0$, while on $Y(\frakt, \tau', S')$, $D_j c'_j - C_j d'_j = B_j c'_j + D_j d'_j = 0$.
Since $\kappa^{(j)} = \kappa'^{(j)}$ on $\cX$ for all $j \in [i-k+1, i]$, we have, for $j \in [i-k+1,m]$, the following equation on $\cX$:
$$\begin{pmatrix}
    a_j & b_j \\
    c_j & d_j
\end{pmatrix} \begin{pmatrix}
    D_j & B_j \\
    -C_j & D_j
\end{pmatrix} = 0.$$
Since $\kappa^{(j)}$ is invertible, this implies that $B_j = C_j = D_j = 0$, equivalently $X_j = \id$.

For (ii), suppose first that $H \ne \varnothing$ and $(T_{m+1}, T'_{m+1}) = (\cl1, \cl3)$. 
Since $q=0$, we have $(T_{j}, T'_{j}) = (\cl1, \cl3)$ for each $j \in H$, and $(T_i, T'_i) \neq (2, 5)$. Therefore, $(T_i, T'_i)$ is one of $(1, 1)$, $(2, 2)$, $(5, 2)$, $(4, 4)$ and $(5, 5)$ by Lemma~\ref{lem:2types-ending} and Tables \cite[Tables~1,2]{KS24}. In each of these cases, $$\widetilde{Ba}_i(\tldz_i)_{S'_i}^{\prime \mathrm{II}} \subset \widetilde{Ba}_i(\tldz_i)_{S_i}^{\mathrm{II}}.$$ There exists an inclusion $Y_{K}(\frakt, \tau', S') \hookrightarrow Y_{K}(\frakt, \tau, S)$ given by sending $$(l'_{i-k}\kappa'_{i-k}, \kappa'_{i-k}), (l'_{j}, \kappa'_j, X'_j, r'_j)_{j \in M}, (X'_i, r'_i)$$
to $(l_{i-k}\kappa'_{i-k}, \kappa'_{i-k}), (l_{j}, \kappa'_j, X'_j, r_j)_{j \in M}, (X'_i, r_i)$ where 
\begin{itemize}
    \item for $j \in [i-k+1, m+1]$, $r_{j} \kappa^{\prime (j)} = l_{i-k}\kappa'_{i-k} = [1:0]$,
    \item for $j > m+1$, $r_j = r'_j$.
\end{itemize}
This map commutes with the projections to $\cW$.
By Lemma~\ref{lem:vanish-T3}, taking scheme-theoretic images gives
$\cZ_K(\frakt,\tau',S')\subset\cZ_K(\frakt,\tau,S)$.
Together with part~\textup{(i)}, this yields
$\cX=\cZ_K(\frakt,\tau',S')$.
 
Now suppose $H=\varnothing$, so that $K=M$.
If
\[
(T_i,T'_i)\in
\{(\cl1,\cl1),(\cl5,\cl5),(\cl5,\cl2)\},
\]
the same map is defined, since the class at $i$ in the target
imposes no condition on $r_i$. It is an isomorphism when
$T_i=T'_i\in\{\cl1,\cl5\}$.
Taking scheme-theoretic images and using part~\textup{(i)}
gives the asserted equalities.

When $(T_i, T'_i)=(\cl5, \cl2)$, suppose first that $r'_i=[C:1]$. Then $r'_i = [C:1] = [c'_i: d'_i]$ on $Y(\frakt, \tau', S')$, where $C$ is the parameter describing $X'_i$ and yielding an isomorphism $Z'_i \cong \AA^1$.
Thus, the above inclusion $Y_{M}(\frakt, \tau', S') \hookrightarrow Y_{M}(\frakt, \tau, S)$
is easily checked to induce an isomorphism between $Y_{M}(\frakt, \tau', S')$ and the codimension $1$ closed subscheme of $Y_M(\frakt, \tau, S)$ obtained by setting $[C:1] = [c_i:d_i]$. Thus, $\cZ_{M}(\frakt, \tau', S')$ identifies with the closed subscheme of $\cZ_{M}(\frakt, \tau, S)$ obtained by setting $[C:1] = [c_i:d_i]$. If $r'_i=[1:C]$, the same argument applies with
$[1:C]$ in place of $[C:1]$ throughout.

When $T_i, T'_i \in \{2, 4\}$, we have $T_i = T'_i$ since $(S, S')$ is a reduced pair.
By \cite[Lem.~4.1]{KS24}, either $r_i=r'_i=[C:1]$ or $r_i=r'_i=[1:C]$ where $C$ is a global function on $$\widetilde{Ba}_i(\tldz_i)_{S_i} = \widetilde{Ba}_i(\tldz_i)'_{S'_i}$$ that descends to a global function on $Z_i = Z'_i$. We assume $r_i = r'_i = [C:1]$ (the proof in the other case is similar and omitted). Since $r_i = [C:1] = [a_i: b_i]$ holds true on $Y(\frakt, \tau, S)$, we have $[C:1] = [a_i: b_i]$ on $\cZ(\frakt, \tau, S)$. Similarly, $[C:1] = [c'_i:d'_i]$ is true on $\cZ(\frakt, \tau', S')$. For a point of $\cX$, we have $\kappa^{(j)} = \kappa^{\prime (j)}$ for each $j \in [i-k+1, i]$. Hence, $\cX$ is contained in the locus satisfying 
\begin{align}\label{eqn:empty-condition}
\begin{pmatrix}
        a_i & b_i \\
        c_i & d_i
    \end{pmatrix}
    \begin{pmatrix}
        1 \\
        -C
    \end{pmatrix} =0.\end{align} This locus is empty since $\kappa^{(i)}$ is invertible.

The integrality of $\cX$ whenever non-empty is immediate
when $M=\varnothing$ and follows from
Lemma~\ref{lem:vanish-T3} otherwise.
\end{proof}

For the remainder of this subsection, we assume $q > 0$. Our hypothesis $T_{i-k}, T'_{i-k} \in \{\cl4, \cl5\}$ implies that
\(m_1\in[i-k+1,i]\), and hence
\(\{T_{m_1},T'_{m_1}\}=\{\cl1,\cl3\}\). For each $\epsilon \in \Z/2\Z$, define $\tau(\epsilon)$, $T(\epsilon)$ and $S(\epsilon)$ such that $$\{(\tau(1), T(1), S(1)), (\tau(2), T(2), S(2))\} =\{(\tau, T, S), (\tau', T', S')\}$$ and 
\begin{align*}
(\tau(1),T(1), S(1)) = \begin{cases}
    (\tau',T', S') & \text{ if } T_{m_1}=\cl1,\\
(\tau,T, S) & \text{ otherwise.}
\end{cases}
\end{align*}
Thus, $\tau(1)$ and $\tau(2)$ give a fixed ordering of $\{\tau, \tau'\}$, and they are \textit{not interchangeable}. 
We retain $H$, $m$ and $K$ from Theorem~\ref{thm:key-flip}.
By part~\textup{(i)} of that theorem,
$$
\cX\subset\cW|_{X_j=\id,\ j\in K}.
$$
Since $q>0$, we have $H\ne\varnothing$ and $m+1\le m_1$.
By the choice of ordering, reducedness and
Definition~\ref{defn:src-red},
$$
T(1)_j=\cl3\quad(i-k<j\le m_1),
\qquad T(2)_{m+1}=\cl1.
$$

\begin{definition}[Two-type analogue of
Definition~\ref{defn:S(A)}]
For \(A\subset[1,q]\), let \(S(A)\) be the unique shape whose class tuple
relative to \(\tau(1)\) is \(T(A)\), where
\[
T(A)_j=
\begin{cases}
\cl1 & \text{ if } j \in \{m_\nu, n_{\nu}\} \text{ for some } \nu \in A, \text{ and }\{T(1)_j,T(2)_j\}=\{\cl1,\cl3\},\\ 
\cl3&
    \text{ if }j\in M \smallsetminus \left(\cup_{\nu \in A} \{m_{\nu}, n_{\nu}\}\right),\\
\cl2&
    \text{ if }j=i \not\in \cup_{\nu \in A} \{n_{\nu}\} \text{ and }\{T(1)_j,T(2)_j\}=\{\cl2,\cl5\},\\
\cl5&
    \text{ if }j=i \in \cup_{\nu \in A} \{n_{\nu}\} \text{ and }\{T(1)_j,T(2)_j\}=\{\cl2,\cl5\},\\
T(1)_j&
    \text{ otherwise.}
\end{cases}
\]
\end{definition}

\begin{lemma}\label{lem:twotype-branch-inclusion} For each $A \subset [1, q]$, there exists an inclusion $$\cZ_{K \cup I_A}(\frakt, \tau(1), S(A)) \subset \cX$$ of closed subschemes of $\cW$.
\end{lemma}
\begin{proof}
As in the proof of Lemma~\ref{lem:branch-inclusion}, it suffices to construct, for each $\epsilon \in \Z/2\Z$,  a map
$$
Y_{K \cup I_A}(\frakt, \tau(1), S(A))\longrightarrow Y(\frakt, \tau(\epsilon), S(\epsilon))
$$ compatible with the projection to $\cW$. We define it by sending
\begin{align*}
&\bigl((l_{i-k}\kappa_{i-k}, \kappa_{i-k}),
       ((l_j,\kappa_j,X_j,r_j))_{j\in M}, (X_i,r_i)\bigr) \longmapsto\\
&\qquad
\bigl((l'_{i-k}\kappa_{i-k}, \kappa_{i-k}),
       ((l'_j,\kappa_j,X_j,r'_j))_{j\in M}, (X_i,r'_i)\bigr),
\end{align*}
where, for $i-k+1\leq j\leq i$, $l'_{j-1}=r'_j$ are defined as follows.

For $\epsilon=1$, use the construction in the proof of
Lemma~\ref{lem:branch-inclusion}.
For $\epsilon=2$, define $r'_j$ for
$j\in[i-k+1,m+1]$ by
$$
r'_j\kappa_{j-1}\cdots\kappa_{i-k}
=l'_{i-k}\kappa_{i-k},
$$
where the right hand side has the fixed value prescribed by
$Y(\frakt,\tau(2),S(2))$.
For $j>m+1$, use the construction in the proof of
Lemma~\ref{lem:branch-inclusion}.
Since $X_j=\id$ for $j\in[i-k+1,m+1]$ and
$T(2)_{m+1}=\cl1$, these choices satisfy the class equations
at $i-k,\ldots,m+1$.
The maps preserve the $\kappa_j$ and $X_j$ coordinates.
Taking scheme-theoretic images gives the claimed inclusion.
% Let $m \in [i-k+1, i]$ be the smallest index such that
% $T(\epsilon)_m \neq \cl3$. Suppose first that $j \in [i-k+1, m]$. Define $r'_j$ so that it satisfies
% $r'_j \kappa_{j-1} \dots \kappa_{i-k} = l'_{i-k}\kappa_{i-k}$, where the right hand side is fixed (either $[0:1]$ or $[1:0]$ depending on the description of $Ba_{i-k}(\tldz_{i-k})$ given in the proof of Proposition~\ref{prop:T-defined}). We note that if $\epsilon = 1$, then our choice of $r'_j$ equals $r_j$, same as in the proof of Lemma~\ref{lem:branch-inclusion}. If $\epsilon= 2$, then $[i-k+1, j-1] \subset K$, hence $X'_{i-k+1} = \dots = X'_{j-1} = \id$ whenever $j-1 \geq i-k+1$, by Theorem~\ref{thm:key-flip}. In this case, it is easy to check that our choice of $r'_j$ is compatible with the class equations.
% For $j \in [m+1, i]$, the definition of $r'_j$ is the same as in the proof of Lemma~\ref{lem:branch-inclusion}.
\end{proof}

\begin{lemma}\label{lem:twotype-irreducibles}
    If $q \geq 1$, then 
    $$\cX = \bigcup_{A \subset [1, q]} \cZ_{K \cup I_A}(\frakt, \tau(1), S(A))$$ as a topological space.
\end{lemma}
\begin{proof}
The proof of Lemma~\ref{lem:irreducibles} applies unchanged.
\end{proof}

\begin{theorem}\label{thm:twotypes-irred-comp}
If $q\geq 1$, $\cX$ is reducible and the irreducible components of $\cX$ are precisely
$$
\cZ_{K \cup I_A}(\frakt, \tau(1), S(A)),\qquad A\subset [1,q]\text{ peak}.
$$

\end{theorem}
\begin{proof}
The schemes $\cZ_{K\cup I_A}(\frakt,\tau(1),S(A))$ are reduced
and irreducible by Lemma~\ref{lem:vanish-T3}.
The claim follows from Lemma~\ref{lem:twotype-irreducibles}
and the proof of Lemma~\ref{lem:maximal-closed}.
\end{proof}

We now let $\tldz$ vary and use the preceding calculations to
determine the irreducible components of
$\cZ^\tau_S\cap\cZ^{\tau'}_{S'}$.

\begin{theorem}\label{thm:global-components}
Suppose $\cZ^\tau_S\cap\cZ^{\tau'}_{S'}$ is nonempty.
Among the tuples $\tldz=(\tldz_j)_{j\in\Z/f\Z}$ satisfying
Hypothesis~\ref{assume:zj} for which both $T_j$ and $T'_j$ are
defined for every $j$, choose $\tldz^\ast$ for which both classes
are $\cl3$ at the maximum possible number of indices.
Then the natural map
\[
\widetilde{\cZ}^{\tau}(\tldz^\ast)_S
\cap\widetilde{\cZ}^{\tau'}(\tldz^\ast)_{S'}
\longrightarrow \cZ^\tau_S\cap\cZ^{\tau'}_{S'}
\]
induces a bijection on irreducible components, sending each
component to the closure of its image.
\end{theorem}

\begin{proof}
By Remark~\ref{rmk:std-z}, the intersections on the charts indexed
by tuples $\tldz=(\tldz_j)_j$ satisfying Hypothesis~\ref{assume:zj},
with both $T_j$ and $T'_j$ defined for every $j$, form a smooth
cover of $\smash{\cZ^\tau_S\cap\cZ^{\tau'}_{S'}}$. Since the torsor~\eqref{eqn:Grbd-torsor} has geometrically
irreducible fibres, it suffices to show that for every such
$\tldz$, each irreducible component of
$\widetilde{\cZ}^{\tau}(\tldz)_S
\cap\widetilde{\cZ}^{\tau'}(\tldz)_{S'}$
meets $\widetilde U(\tldz^\ast)$.
Fix such a $\tldz$ and an irreducible component of the
intersection on the corresponding chart.
We use the construction in the proof of
Theorem~\ref{thm:global-vanish-T3}.

To apply this construction, we first show that
$\tldz_j=\tldz^\ast_j$ whenever $X_j=\id$ at every point of the
component. Fix such a $j$.
If $j\in P$, Hypothesis~\ref{assume:zj}
gives $\tldz_j=\tldz^\ast_j=t_{w_0\eta}v^{\widetilde{\mu}_j}$.
Now suppose $j\notin P$. Hypothesis~\ref{assume:zj} gives
$\tldz_j,\tldz^\ast_j\in
\{w_0t_\eta v^{\mu_j},t_{w_0\eta}v^{\mu_j}\}$.
Since $X_j=\id$ at every point of the component, at least one
of the two class tuples on $\tldz$ has $j$-th entry $\cl1$,
or both have $j$-th entry $\cl3$. In the first case,
$\tldz_j$ is the only choice for which both classes are defined,
so that $\tldz_j=\tldz^\ast_j$. In the second case, if
$\tldz^\ast_j\ne\tldz_j$, replacing only $\tldz^\ast_j$ by
$\tldz_j$ would change the pair of classes at $j$ from $(\cl4,\cl4)$ to
$(\cl3,\cl3)$, contradicting the choice of $\tldz^\ast$.

The construction in the proof of Theorem~\ref{thm:global-vanish-T3}
now gives a point of the chosen irreducible component in
$\widetilde U(\tldz^\ast)$, taking $X_j=\id$ whenever
$\tldz_j=\tldz^\ast_j$. The choice $X_j=\id$ at these indices is possible by
\cite[proof of Lem.~4.1]{KS24} for $j\notin P$ and by
\eqref{eqn:form-X'} and \eqref{eqn:form-X} for $j\in P$.
For a product over fragments, we apply the argument to each factor.
\end{proof}

\subsection{Intersections across \texorpdfstring{$n$}{n} tame types} 
Fix $n\geq1$ and small presentations $(s,\mu(\epsilon))$
of non-scalar tame types $\tau(\epsilon)$
for $1\leq\epsilon\leq n$, such that
\[
\mu(\epsilon)_j-\mu(\delta)_j
\in\{(0,0),(1,-1),(-1,1)\}
\qquad\text{for all }j,\epsilon,\delta.
\]
Let $P = \{j: \mu(\epsilon)_j \neq \mu(\delta)_j \text{ for some } \epsilon, \delta\}$. For each $j$, let $\widetilde\mu_j \in \{\mu(\epsilon)_j\}_\epsilon$ be the element with maximal pairing with $\alpha^\vee$.
Fix an open chart $$\widetilde{U}(\tldz) \subset \mathrm{Gr}^{\mathrm{bd},vv^{\widetilde\mu}}_1$$
where $\tldz$ satisfies Hypothesis~\ref{assume:zj},
applied at each $j$ to the elements of $\{\mu(\epsilon)_j\}_\epsilon$
with minimal and maximal pairing with $\alpha^\vee$.
Fix shapes $S(1),\dots,S(n)$.
Assume that $Ba_j(\tldz_j)_{S(\epsilon)_j}$, defined relative to
$\tau(\epsilon)$, is nonempty for every $j,\epsilon$.
Write $T(\epsilon)$ for the class tuple of
$(\tau(\epsilon),S(\epsilon))$.

Choose $\mu$ with $\mu_j\in\{\mu(\epsilon)_j\}_\epsilon$
and a shape $S$ such that the auxiliary schemes defined by
$(s,\mu,S)$ are nonempty at every index and have class
$\cl2$ or $\cl5$ at every $j\in P$.
Write $T$ for the corresponding class tuple.
Put $\tau=\tau(s,\mu)$.
Assume that $T_j\ne\cl3$ for some $j$ and that
\[
T(\epsilon)_j=\cl3 \quad\Longleftrightarrow\quad T_j=\cl3
\qquad\text{for every }j,\epsilon.
\]
Let $\gT$ be the finest fragmentation simultaneously compatible
with $T,T(1),\dots,T(n)$.

 For $j\in P$, $\mu_j$ is the unique value among
the $\mu(\epsilon)_j$ for which the auxiliary scheme
of shape $L$ at $j$ is nonempty, as in the proof of
Lemma~\ref{lem:2types-ending}. For each $\frakt=(i-k,\dots,i)\in\gT$ and $\epsilon$,
let $(\mu(\epsilon)^{\mathrm{new}},S(\epsilon)^{\mathrm{new}})$
agree with $(\mu(\epsilon),S(\epsilon))$ at every index other than $i$.
At $i$, replace $(\mu(\epsilon)_i,S(\epsilon)_i)$ by
$(\mu_i,L)$ if $i\in P$ and $T(\epsilon)_i=\cl4$,
and leave it unchanged otherwise.
Write $T(\epsilon)^{\mathrm{new}}$ for the resulting class
tuple on $\frakt$; its only possible change is from
$\cl4$ to $\cl2$ at $i$.

\begin{theorem}
\label{thm:n-types}
The scheme-theoretic inclusion
\[
\bigcap_{\epsilon=1}^{n}
\widetilde{\cZ}^{\tau(\epsilon)}(\tldz)_{S(\epsilon)}
\subset \tldZz_S
\]
holds if, for each $\frakt=(i-k,\dots,i)\in\gT$,
one of the following holds:
\begin{enumerate}
    \item For some $\epsilon$,
    \[
    (T(\epsilon)^{\mathrm{new}}_{i-k},
     T(\epsilon)^{\mathrm{new}}_i)
    =(T_{i-k},T_i).
    \]

    \item $l(\frakt)=2$ and $T_i\in\{\cl1,\cl5\}$.

    \item $i-k\notin P$, and the following conditions hold:
\begin{enumerate}
    \item If $T_{i-k}=\cl4$, then
    $T(\epsilon)_{i-k}=\cl4$ for every $\epsilon$.

    \item If $T_{i-k}=\cl5$, then either
    $T(\epsilon)_{i-k}=\cl5$ for some $\epsilon$ or
    $T_{i-k+1}\in\{\cl1,\cl5\}$.
    If $i\notin P$ and $T_i=\cl2$, then either
    $T(\epsilon)_i=\cl2$ for some $\epsilon$, or
    $T(\epsilon)_i=\cl5$ for every $\epsilon$ and
    $T_{i-1}\in\{\cl1,\cl2\}$.

    \item If $(T_{i-k},T_i)=(\cl5,\cl2)$, then
    some $\epsilon$ satisfies
    \[
    T(\epsilon)_{i-k}=\cl5,\qquad
    T(\epsilon)_i\ne\cl5.
    \]
\end{enumerate}
\end{enumerate}
\end{theorem}

\begin{proof}
Fix $\frakt=(i-k,\dots,i)\in\gT$ and write
$\cZ(\epsilon)=\cZ(\frakt,\tau(\epsilon),S(\epsilon))$.
By \eqref{eq:Zproduct}, it suffices to show that
\[
\bigcap_{\epsilon=1}^{n}\cZ(\epsilon)
\subset\cZ(\frakt,\tau,S).
\]

If $i\in P$ and $T(\epsilon)_i=\cl4$, choose $\delta$
with $\mu(\delta)_i\ne\mu(\epsilon)_i$.
By the proof of Lemma~\ref{lem:2types-ending}, the
scheme-theoretic image under $\pr(\frakt)$ of $Y(\frakt)$
defined using
$(s,\mu(\epsilon)^{\mathrm{new}},S(\epsilon)^{\mathrm{new}})$
is a closed subscheme of $\cZ(\epsilon)$ containing
$\cZ(\epsilon)\cap\cZ(\delta)$.
Thus defining each $\cZ(\epsilon)$ using
$(s,\mu(\epsilon)^{\mathrm{new}},S(\epsilon)^{\mathrm{new}})$
leaves $\bigcap_\epsilon\cZ(\epsilon)$ unchanged.
We use this definition henceforth.

By construction and Proposition~\ref{prop:T-defined},
$\mu(\epsilon)^{\mathrm{new}}_i=\mu_i$ for every $\epsilon$.
For $i-k<j<i$, we have $j\notin P$ and
$T(\epsilon)^{\mathrm{new}}_j=T_j=\cl3$.
Since $\tldz$ satisfies Hypothesis~\ref{defn:standard}, we obtain
\[
(\mu(\epsilon)^{\mathrm{new}}_j,S(\epsilon)^{\mathrm{new}}_j)
=(\mu_j,S_j).
\]

In case \textup{(i)}, we have
$\mu(\epsilon)^{\mathrm{new}}_{i-k}=\mu_{i-k}$. Otherwise, if $\mu(\epsilon)^{\mathrm{new}}_{i-k}\ne\mu_{i-k}$,
then $i-k\in P$, and Proposition~\ref{prop:T-defined}
implies that at least one of
$T(\epsilon)^{\mathrm{new}}_{i-k}$ and $T_{i-k}$ equals $\cl4$,
contrary to
$T(\epsilon)^{\mathrm{new}}_{i-k}=T_{i-k}\in\{\cl2,\cl5\}$.
Condition~\ref{std:S1} then gives
$S(\epsilon)^{\mathrm{new}}_j=S_j$ for $j=i-k,i$.
Hence $\cZ(\epsilon)=\cZ(\frakt,\tau,S)$.

In case \textup{(ii)}, the auxiliary schemes at $i$ for
$(s,\mu,S)$ and
$(s,\mu(\epsilon)^{\mathrm{new}},S(\epsilon)^{\mathrm{new}})$
have the same scheme-theoretic image under $\pr_i$:
their values of $\mu_i$ agree, and their classes are
either both $\cl1$ or both in $\{\cl2,\cl5\}$.
For $(s,\mu,S)$, $r_i$ is unrestricted for fixed $X_i$,
so $l_{i-1}=r_i$ imposes no condition on
$(\kappa_{i-1},X_i)$. Hence
$\cZ(\epsilon)\subset\cZ(\frakt,\tau,S)$
for every $\epsilon$.

In case \textup{(iii)}, $\mu(\epsilon)^{\mathrm{new}}_j=\mu_j$
for every $j\in[i-k,i]$ and $\epsilon$.
Also, $T(\epsilon)^{\mathrm{new}}_j=T_j$ when
$T_j\in\{\cl1,\cl3\}$: this is assumed for $\cl3$;
for $T_j=\cl1$, Hypothesis~\ref{defn:standard} implies $T(\epsilon)^{\mathrm{new}}_j \in \{\cl1, \cl3\}$, and $\cl3$ is excluded by assumption.
By \textup{(iii)(a)} and conditions~\ref{std:S5a} and~\ref{std:S5c},
$\cZ(\epsilon)\subset\cZ(\frakt,\tau,S)$ whenever
\[
\begin{aligned}
T_{i-k}=\cl5&\Longrightarrow
T(\epsilon)^{\mathrm{new}}_{i-k}=\cl5,\\
T_i=\cl2&\Longrightarrow
T(\epsilon)^{\mathrm{new}}_i=\cl2.
\end{aligned}
\]
If $i\in P$, an $\epsilon$ with $\mu(\epsilon)_i\ne\mu_i$
has $T(\epsilon)_i=\cl4$, hence
$T(\epsilon)^{\mathrm{new}}_i=\cl2$.

Suppose that no $\cZ(\epsilon)$ is contained in
$\cZ(\frakt,\tau,S)$.
If $(T_{i-k},T_i)\ne(\cl5,\cl2)$, then either
$T_{i-k}=\cl5$ and
$T(\epsilon)^{\mathrm{new}}_{i-k}=\cl2$ for every $\epsilon$,
or $T_i=\cl2$ and $T(\epsilon)^{\mathrm{new}}_i\ne\cl2$
for every $\epsilon$.
In the first case, \textup{(iii)(b)}
requires $T_{i-k+1}\in\{\cl1,\cl5\}$.
In the second, $i\notin P$, and \textup{(iii)(b)}
requires $T(\epsilon)^{\mathrm{new}}_i=\cl5$ for every $\epsilon$
and $T_{i-1}\in\{\cl1,\cl2\}$.
Since $T_j=\cl3$ for $i-k<j<i$, both cases force
$l(\frakt)=2$.
The proof of Lemma~\ref{lem:length-2-intersec} then gives
$\cZ(\epsilon)=\cZ(\frakt,\tau,S)$ for every $\epsilon$,
a contradiction.

Thus $(T_{i-k},T_i)=(\cl5,\cl2)$.
By \textup{(iii)(c)}, choose $\epsilon$ with
$T(\epsilon)_{i-k}=\cl5$ and $T(\epsilon)_i\ne\cl5$.
Since the only change at $i$ is from $\cl4$ to $\cl2$,
we have $T(\epsilon)^{\mathrm{new}}_i\ne\cl5$.
Our assumption excludes $T(\epsilon)^{\mathrm{new}}_i=\cl2$,
so $T(\epsilon)^{\mathrm{new}}_i=\cl4$ and $i\notin P$.
Condition \textup{(iii)(b)} now gives $\delta$ with
$T(\delta)_i=\cl2$, since $T(\epsilon)_i=\cl4$.
Our assumption then forces $T(\delta)_{i-k}=\cl2$.
Lemma~\ref{lem:4-to-2} therefore gives
$\cZ(\delta)\cap\cZ(\epsilon)
=\cZ(\delta)\cap\cZ(\frakt,\tau,S)
\subset\cZ(\frakt,\tau,S).$\end{proof}

\subsection{Intersections involving boundary weights}
\label{subsec:scalar-presentations}

We use the notation and terminology of \S\ref{sec:type-thm}
throughout this subsection. Our aim is to apply the preceding
intersection calculations to prove that
$\cX(\sigma)\cap\cX(\sigma')$ is reduced whenever
$\sigma,\sigma'$ are non-Steinberg virtual Serre weights,
$\sigma$ is a boundary weight and $\sigma'$ locks it.
For such a pair, the construction of \S\ref{sec:type-thm}
produces types $\tau=\tau(s,\mu)$ and $\tau'=\tau(s,\mu')$, of which
at least $\tau$ is scalar.
Set $S_i=L$ if $a_i=1$ and $S_i=R$ otherwise,
and define $S'$ similarly from $a'$. 

We first show how to modify $(s,\mu)$ to obtain a
non-scalar type without changing the virtual weight or
the auxiliary schemes $\widetilde{Ba}_i(\tldz_i)_{S_i}$.
% Let $(s,\lambda)$ be a small presentation of a tame type
% $\tau$, possibly scalar,
% \mar{KK: the small presentation for $\tau$ works for scalar types as well. The only issue is that $a_j$ doesn't correlate to $S_j$ which doesn't have the right meaning for scalar types, but we can still define all of the parameters other than $S_j$.}
% and let $J\subset\Z/f'\Z$ be a profile with
% $\sigma=\sigma(\tau)_J$.
% Use $\sigma(\tau)_J$ and $\Theta_J$ from
% \S\ref{sec:ill-sw}, extending their definitions to scalar
% $\tau$ by taking $\gamma_i=0$.
% As in \S\ref{sec:type-thm}, put
% $d_i=\lambda_{i,1}-\lambda_{i,2}$ and
% $e_i=\delta_{J^c}(i)$, and define $\alpha_i\in\{0,1\}$
% by $s_0\cdots s_{i-1}=w_0^{\alpha_i}$.
% Let $\Delta_i=1$ when $(i-1,i)$ is a transition of $J$,
% and $0$ otherwise.
% Tuples indexed modulo $f$ or $f'$ are extended
% periodically to $\Z/2f\Z$.
% Recover $(a_i)\in\{0,1\}^{\Z/f\Z}$ by
% \mar{KK: move this equation to Sec 3}
% \begin{equation}\label{eq:profile-presentation-bits}
%  a_{-1}=\delta_{J^c}(-1),\qquad
%  s_i=w_0^{\Delta_i\oplus a_{i-1}\oplus a_i}.
% \end{equation}
% Then $a_i=\alpha_{i+1}\oplus e_i$.
% The calculations leading to \eqref{eq:amazing-gamma-equation},
% \eqref{eq:pres-eqn} and \eqref{eq:d-def} apply also to
% scalar $\tau$.

% Set $S_i=L$ if $a_i=1$ and $S_i=R$ otherwise.
% For non-scalar $\tau$, the calculation in the proof of
% Proposition~\ref{prop:interpret-S} identifies $S$
% as the shape corresponding to $J$.
\begin{lemma}\label{lem:presentation-weight-formulas}
Suppose $s_h=\id$, $\mu_h=(c,c)$ and $S_h=L$.
Set
\begin{equation}\label{eq:scalar-presentation-change}
 \widehat s_h=w_0,\qquad \widehat\mu_h=(c+1,c-1),
\end{equation}
and $\widehat s_i=s_i$, $\widehat\mu_i=\mu_i$ for $i\ne h$.
Keep $S$ fixed, and let $\widehat J$ be the profile determined
by $\widehat s$ and the unchanged $a_i$ through
\eqref{eq:profile-presentation-bits}.
Then $(\widehat s,\widehat\mu)$ is a small presentation
of a non-scalar type $\widehat\tau$ satisfying
\[
 \sigma(\widehat\tau)_{\widehat J}=\sigma.
\]
For fixed $\tldz$, the scheme $\tldBa_S$ is unchanged,
with all coordinates fixed.
\end{lemma}

\begin{proof}
Since $S_h=L$, we have $a_h=1$.
Equation~\eqref{eq:profile-presentation-bits} gives
$\Delta_h=1-a_{h-1}$ before replacement and
$\Delta_h=a_{h-1}$ afterwards. The new presentation is small because $2\leq(p+1)/2$.
Since $d_h$ changes from $0$ to $2$, \eqref{eq:d-def} shows that
$\sigma(\widehat\tau)_{\widehat J}$ and $\sigma$ have the same
Hodge--Tate weight differences.
Since $\widehat s_h=w_0$,
\eqref{eq:amazing-gamma-equation} shows that the new value
of $\gamma_h$ lies in $\{1,p-2\}$, so the new type is non-scalar.

The exponent of $\kappa_h$ in \eqref{eq:presentation-character}
is $c+1-a_{h-1}$ before replacement and
\[
 (c-1)+2(1-a_{h-1})+a_{h-1}=c+1-a_{h-1}
\]
afterwards. Every other exponent is unchanged.
Thus the characters agree, giving equality of the virtual weights.

The definition of $\widetilde{Ba}_h(\tldz_h)_{S_h}$ requires
\[
 W=\widetilde l_h \kappa_h X_h\tldz_h\widetilde r_h^{-1}
 v^{-\mu_h}s_h
\]
to have power series entries, first column divisible by $v$,
and determinant $v$ times a unit.
Keeping $l_h,\kappa_h,X_h,r_h$ unchanged, replacing $s_h$
and $\mu_h$ multiplies $W$ on the right by
$\begin{psmallmatrix}0&v^{-1}\\v&0\end{psmallmatrix}$.
The resulting matrix satisfies the defining conditions for
the new auxiliary scheme. Since this multiplication is its
own inverse, the two schemes agree over every $\F$-algebra.
\end{proof}

\begin{theorem}\label{thm:locked-pair-reduced}
Let $\sigma,\sigma'$ be non-Steinberg virtual Serre weights.
If $\sigma$ is a boundary weight and $\sigma'$ locks
$\sigma$, then $\cX(\sigma)\cap\cX(\sigma')$ is either empty or reduced
and irreducible.
\end{theorem}

\begin{proof}
We may assume that the intersection is nonempty.
Write $u_i$ for the Hodge--Tate weight differences
associated with $\sigma$.
We apply the construction of tame types with small presentations in
\S\ref{sec:type-thm} to $\sigma,\sigma'$, using the bad
tuple and taking $a_i=1$ precisely when $u_i\in\{1,p-1\}$.
Denote the resulting presentations by $(s,\mu)$ and
$(s,\mu')$, and put $\tau=\tau(s,\mu)$ and
$\tau'=\tau(s,\mu')$. Then
\[
s_i=\id,\qquad
\mu_i=(c_i,c_i),\qquad
\mu'_i-\mu_i\in\{(0,0),(1,-1)\}
\]
for integers $c_i$.

Since $\sigma$ is non-Steinberg and $d_i=0$ for every $i$,
\eqref{eq:d-def} gives an index $h$ with $S_h=L$.
Let $\widehat\tau$ be the type obtained from $(s,\mu)$
by replacing $(s_h,\mu_h)$ with $(w_0,\mu_h+(1,-1))$,
leaving the other entries and $S$ unchanged.
If $\tau'$ is scalar, the same argument gives an
index $h'$ with $S'_{h'}=L$.
In this case, let $\widehat\tau'$ be the type obtained
from $(s,\mu')$ by replacing $(s_{h'},\mu'_{h'})$
with $(w_0,\mu'_{h'}+(1,-1))$, leaving the other
entries and $S'$ unchanged.
Otherwise, put $\widehat\tau'=\tau'$.
By Lemma~\ref{lem:presentation-weight-formulas}, these
types are non-scalar, and the replacements preserve the
virtual weights and the auxiliary schemes, with all
coordinates fixed.

Put
\[
Z=\widetilde{\cZ}^{\widehat\tau}_S,
\qquad
Z'=\widetilde{\cZ}^{\widehat\tau'}_{S'}.
\]
For an $\F$-algebra $\Lambda$, the equations defining
$\tldBa_S$ give
$P_i=\kappa_iX_i\tldz_i\in v^{c_i}\Mat_2(\Lambda[[v]])$;
those defining $\tldBa'_{S'}$ give
$P_i\in v^{\mu'_{i,2}}\Mat_2(\Lambda[[v]])$.
In both cases,
$\det P_i\in v^{2c_i+1}\Lambda[[v]]^\times$.
Since the replacements fix all coordinates, we obtain
\[
Z\subset\mathrm{Gr}^{\mathrm{bd},vv^\mu}_1,
\qquad
Z'\subset\mathrm{Gr}^{\mathrm{bd},vv^{\mu'}}_1.
\]
We view both schemes inside
$\mathrm{Gr}^{\mathrm{bd},vv^{\mu'}}_1$
by Proposition~\ref{prop:Grbd-subscheme}.
Using Proposition~\ref{prop:interpret-S} and arguing
as in \S\ref{subsec:setup-2-types}, we obtain a smooth
cover of $\cX(\sigma)\cap\cX(\sigma')$ by the schemes
$Z\cap Z'\cap\widetilde U(\tldz)$, with $\tldz$
satisfying Hypothesis~\ref{assume:zj} relative to
$(s,\mu),(s,\mu')$.

Fix $\tldz$ such that $Z\cap Z'\cap\widetilde U(\tldz)$
is nonempty. The class descriptions and
Proposition~\ref{prop:T-defined} give
\[
T_i\in\{\cl2,\cl5\},
\qquad
T'_i\in\{\cl2,\cl4,\cl5\}.
\]
Thus the finest common fragmentation consists of
$(i-1,i)$ for all $i$.
By Remark~\ref{rmk:fragment-data},
Lemmas~\ref{lem:2types-ending}, \ref{lem:2types-easy-start}
and Theorems~\ref{thm:irreducible1}, \ref{thm:key-flip}(ii),
the scheme
$\cZ(\frakt,\tau,S)\cap\cZ(\frakt,\tau',S')$
is reduced and irreducible for every
fragment $\frakt$.
By \eqref{eq:Zproduct},
$Z\cap Z'\cap\widetilde U(\tldz)$ is reduced.
Reducedness of $\cX(\sigma)\cap\cX(\sigma')$ follows
by smooth descent.

Since the cited results also apply over $\overline{\F}$,
$Z\cap Z'\cap\widetilde U(\tldz)$ is geometrically irreducible.
We now show that one of these schemes maps
surjectively onto $\cX(\sigma)\cap\cX(\sigma')$ proving irreducibility of the latter.
Take $\tldz_i=t_\eta v^{\mu_i}$ for every $i$.
If $\mu_i=\mu'_i$, then $w_0\tldz_i$ satisfies
Hypothesis~\ref{assume:zj} and defines the same open
as $\tldz_i$, since $w_0\in\LGn$.
If $\mu_i\ne\mu'_i$, then
$\tldz_i=t_{w_0\eta}v^{\mu'_i}$ already satisfies
that hypothesis.

Let $\Lambda$ be an algebraically closed extension of
$\F$, and lift a $\Lambda$-point of this intersection
to a point of $Z\cap Z'$ represented by $(P_i)_i$.
For $g_i\in\GL_2(\Lambda)$, the torsor action is
$P_i\mapsto g_iP_i g_{i-1}^{-1}$
\cite[Rem.~3.13]{KS24}.
Each $v^{-c_i}P_i\bmod v$ has rank one.
Using this action, we may replace the lift by
another point with the same image in
$\cX(\sigma)\cap\cX(\sigma')$, such that
$\ker(v^{-c_i}P_i\bmod v)$ is spanned by
$(1,0)^{\mathrm t}$ for every $i$.

Fix $i$ and write $A=v^{-c_i}P_i=(A_1,A_2)$ in columns.
Then $A_1$ is divisible by $v$, and
\[
A=\left(v^{-1}A_1,A_2\right)t_\eta,
\qquad
\left(v^{-1}A_1,A_2\right)\in\GL_2(\Lambda[[v]]),
\]
since the determinant of the first factor is the unit
$\det(A)/v$.
Modulo left multiplication by $L_1^+G$, this factor
may be replaced by its constant term.
Thus the class of $P_i=v^{c_i}A$ lies in
$\widetilde U(t_\eta v^{\mu_i})$ for every $i$.
Every geometric point therefore has a lift in
$Z\cap Z'\cap\widetilde U(\tldz)$.
\end{proof}

\section{Types and classes}\label{sec:class-HT}

The purpose of this section is to describe the charts of
\cite{KS24} as summarized in \S\ref{subsec:classify-Baj}, as well as the 
additional charts of Lemma~\ref{lem:w0-z_j} and Proposition~\ref{prop:T-defined}, in terms of the combinatorial
data of \S\ref{sec:type-thm}.

Assume $p\ge7$. Let $\tau=\tau(s,\mu)$ be a tame type,
possibly scalar, with a small presentation, and let $J$
be a profile. Write
$\sigma=\sigma(\tau)_J=\sigma_{\vec{\tv},\vec{\sv}}$,
put $u_i=\sv_i+1$ and $d_i=\alpha^\vee(\mu_i)$, and let
$(\Delta_i),(a_i)$ be the associated sequences of bits
from Lemma~\ref{lem:one-type}.
Define $S_i=L$ if $a_i=1$ and $S_i=R$ if $a_i=0$.
When $\tau$ is non-scalar, Proposition~\ref{prop:interpret-S}
identifies $S$ with the shape satisfying
$Y_S^{\eta,\tau}=\cC^\tau(J)$. 

Write $\eta=(1,0)$. For each $i$, consider the auxiliary
schemes $Ba_i(\tldz_i)_{S_i}$ of \S\ref{sec:aux}
(\textit{cf.}~Remark~\ref{rmk:scalar-auxiliary-scheme} for the case when $\tau$ is scalar) where
either
\[
 \tldz_i=\tldw_i s_i^{-1}v^{\mu_i},
 \qquad
 \tldw_i\in\{w_0t_\eta,t_{w_0(\eta)}\},
\]
or
\[
 \tldz_i=t_{w_0(\eta)}
             v^{(\mu_{i,1}+1,\mu_{i,2}-1)},
\]
the latter occurring in the comparison of distinct
tame types in \S\ref{subsec:setup-2-types}.
Assume that every $Ba_i(\tldz_i)_{S_i}$ is nonempty,
and let $T_i\in\{\cl1,\ldots,\cl5\}$ be its class,
in the sense of \S\ref{subsec:classify-Baj}.

We write $\varepsilon_i=\Delta_i\oplus a_{i-1}\oplus a_i$,
so that $s_i=w_0^{\varepsilon_i}$.
The following table converts the conditions appearing
in the classes of \cite{KS24} into the notation of
\S\ref{sec:type-thm}.
\[
\begin{array}{c|c}
\text{\cite{KS24}} & \text{\S\ref{sec:type-thm}} \\
\midrule
\langle\mu_i,\alpha^\vee\rangle & d_i \\
S_i=R & a_{i}=0 \\
S_i=L & a_{i}=1 \\
s_i=\id & \varepsilon_i=0 \\
s_i=w_0 & \varepsilon_i=1 \\
\end{array}
\]
For $\tldz_i=\tldw_i s_i^{-1}v^{\mu_i}$, the
classification in \cite[\S4.1]{KS24} gives the
following table.
%\mar{KK: this list will need to be updated to include information on the additional charts needed in the two-tame-type analysis. For $T_i = 2$, we have the following addition: $\tldz_i = t_{w_0 \eta} v^{(\mu_{i, 1} + 1, \mu_{i, 2-1}})$ with $\Delta_i \oplus a_{i-1} = 1$ (no condition on $d_i$). For $T_i = 4$, we have the following addition: $d_i = 1$ and $\tldz_i = t_{w_0 \eta}v^{(\mu_{i, 1} + 1, \mu_{i, 2}-1)}$. None of the subsequent lemmas are affected.}
\[
\renewcommand{\arraystretch}{1.4}
\begin{array}{c|p{0.72\textwidth}}
\text{class} & \text{condition} \\
\midrule
T_i=\cl1
& $a_{i}=1$, $(d_i,\Delta_i \oplus a_{i-1}) = (1,0)$, and $\wt w_i=w_0t_\eta$. 
\\ 
T_i=\cl2
& $a_{i}=1$, and either
  $\wt w_i=w_0t_\eta$ with $(d_i,\Delta_i \oplus a_{i-1})\neq(1,0)$,
  or $\wt w_i=t_{w_0(\eta)}$ with $(d_i,\Delta_i \oplus a_{i-1})=(0,1)$. \\
T_i=\cl3
& $a_{i}=0$, $d_i=1$, and $(\Delta_i\oplus a_{i-1},\wt w_i)$ is $(0,t_{w_0(\eta)})$ or $(1,w_0t_\eta)$. \\
T_i=\cl4
& $a_{i}=0$, and either $d_i>1$, or $d_i=1$ and $(\Delta_i\oplus a_{i-1},\wt w_i)$ is $(1,t_{w_0(\eta)})$ or $(0,w_0t_\eta)$. \\
T_i=\cl5
& $a_{i}=0$ and $d_i=0$.
\end{array}
\]
For the additional charts 
$ \tldz_i=t_{w_0(\eta)}
             v^{(\mu_{i,1}+1,\mu_{i,2}-1)}$
the classes are instead as follows.
\[
\begin{array}{c|l}
\text{class}&\text{condition}\\
\midrule
T_i=\cl2 & a_i=1,\quad \Delta_i\oplus a_{i-1}=1,\\
T_i=\cl4 & a_i=0,\quad d_i>0,\\
T_i=\cl5 & a_i=0,\quad d_i=0.
\end{array}
\]
The chart is empty if $a_i=1$ and
$\Delta_i\oplus a_{i-1}=0$.
These descriptions follow from the proof of
Proposition~\ref{prop:T-defined}.
%These descriptions follow from Lemma~\ref{lem:w0-z_j}
%and \cite[Tables~1,2]{KS24}; see also the proof of
%Proposition~\ref{prop:T-defined}.

\begin{prop}\label{prop:125}
Assume that the chart $Ba_i(\widetilde{z}_i)_{S_i}$ is nonempty. We can reinterpret the classes $T_i$ as follows.
\begin{enumerate}

\item
$T_i=\cl5$ if and only if
\(
  a_{i}=0\) and \(
  u_i\in\{0,p\}.
\)

\item 
$T_i = \cl1$ if and only if $a_{i} = 1$ and $u_i \in \{0,p\}$.

\item 
$T_i = \cl2$ if and only if $a_{i} = 1$ and $u_i \in [1,p-1]$.

\item If $T_i=\cl3$ then $a_{i} = 0$ and
\(
  u_i\in\{1,p-1\}. 
\) Conversely if $a_{i} = 0$ and $u_i \in \{1,p-1\}$, it is possible to choose 
$\tldz_i$ so that $T_i=\cl3$.

\item $T_i = \cl4$ in all  other cases.
\end{enumerate}
\end{prop}

In what follows we make frequent use of the observation that if  $u_i \le \frac{p-5}{2}$ then smallness forces $a_{i-1} = 1$, while if $u_i \ge \frac{p+5}{2}$ then smallness forces $a_{i-1} = 0$.

\begin{proof}
\textit{(i)} Suppose $a_{i}=0$. Then
\[
  d_i=a_{i-1} u_i+(1-a_{i-1})(p-u_i).
\]
Then $d_i=0$ forces either $(u_i,a_{i-1})=(0,1)$ or $(p,0)$, giving one direction. Conversely $u_i \in \{0,p\}$ then $d_i \in \{0,p\}$, and smallness gives $d_i = 0$.

\textit{(ii)} Suppose $a_{i} = 1$. Then 
\[
  d_i=a_{i-1} u_i+(1-a_{i-1})(p-u_i)+\varepsilon(\Delta_i\oplus a_{i-1}).
\]
If $T_i = \cl1$ then $(d_i,\Delta_i \oplus a_{i-1}) = (1,0)$ and $0 = a_{i-1} u_i+(1-a_{i-1})(p-u_i)$. Again $(u_i,a_{i-1})=(0,1)$ or $(p,0)$.  Conversely suppose $u_i \in \{0,p\}$. Smallness forces $a_{i-1} = 1$ if $u_i = 0$ and $a_{i-1} = 0$ if $u_i = p$. Then $d_i = \varepsilon(\Delta_i \oplus a_{i-1})$, and their common value must be $1$, so $(d_i,\Delta_i \oplus a_{i-1}) = (1,0)$. Examining the two tables, this is impossible for $T_i=\cl2$, and so $T_i = \cl1$.

\textit{(iii)} Immediate since $T_i = \cl2$ contains all other cases with $a_{i} = 1$.

\textit{(iv)} The forward direction is a calculation similar to that of \emph{(ii)}. For the reverse, note that $u_i \in \{1,p-1\}$ and $a_{i} = 0$ and smallness force $d_i = 1$, and the first table shows that it is possible to choose $\widetilde{w}$ as claimed.

\textit{(v)} Immediate.
\end{proof}

 Recall from Definition~\ref{defn:irreg} that  $T^{\mathrm{irr}}$ is  the set of pairs $(i-1, i)$ of $\Z/f\Z$ such that $T_{i-1} \in \{\cl1, \cl2\}$ and $T_i \in \{\cl1, \cl5\}$. 

\begin{prop}\label{prop:irregular-edges} Assume that the chart $Ba_i(\widetilde{z}_i)_{S_i}$ is nonempty.
\begin{enumerate}
  \item If $T_i = \cl2$ and $d_i = 0$ then $(u_i,\Delta_i) = (1,0)$ or $(p-1,1)$.

 \item If $T_i = \cl3$ then
\[\begin{array}{c|c}
\text{condition on }s_i & \text{ }(u_i,\Delta_i) \\
\midrule
s_i=w_0
& (1,0)\text{ or }(p-1,1) \\
s_i=\id
& (1,1)\text{ or }(p-1,0).
\end{array}
\] 
\item We have
\[
 (i-1,i)\in T^{\mathrm{irr}}
 \Longleftrightarrow u_i=0.
\]
\end{enumerate}
\end{prop}

\begin{proof}
  \emph{(i)} If $T_i = \cl2$ and $d_i = 0$ then $\varepsilon(\Delta_i \oplus a_{i-1}) = -1$ and either $(u_i,a_{i-1}) = (1,1)$ or $(p-1,0)$.  \emph{(ii)} Straightforward from Proposition~\ref{prop:125}, using $s_i = w_0^{\Delta_i \oplus a_{i-1} \oplus a_{i}}$, $a_{i} = 0$, and the fact that smallness determines $a_{i-1}$ given $u_i$.  \emph{(iii)} Observe that $a_{i-1} = 1$ if and only if $T_{i-1} \in \{\cl1,\cl2\}$. If also $T_i \in \{\cl1,\cl5\}$ then $u_i \in \{0,p\}$ by Proposition~\ref{prop:125}, and smallness (together with $a_{i-1} = 1$) forces $u_i = 0$. 
  For the reverse, note that $u_i = 0$ implies $a_{i-1} = 1$ by smallness, and parts \emph{(i),(ii)} of Proposition~\ref{prop:125} give $T_i \in \{\cl1,\cl5\}$.
\end{proof}

\begin{lemma}\label{lem:d-u-eq} \hfill
\begin{enumerate}
  \item If $T_{i-1} \in \{\cl1,\cl2\}$ and $T_i \in \{\cl1,\cl2\}$ then $|d_i - u_i| = 1$.
  \item If $T_{i-1} \in \{\cl1,\cl2\}$ and $T_i \in \{\cl3,\cl4,\cl5\}$ then $d_i = u_i$.
  \item If $T_{i-1} \in \{\cl3,\cl4,\cl5\}$ and $T_i \in \{\cl1,\cl2\}$ then $|d_i + u_i - p| = 1$.
  \item If $T_{i-1} \in \{\cl3,\cl4,\cl5\}$ and $T_i \in \{\cl3,\cl4,\cl5\}$ then $d_i + u_i = p$.
\end{enumerate}
\end{lemma}
\begin{proof}
This follows directly from the definition of $d_i$, using that $T_{i-1} \in \{\cl1,\cl2\}$ implies $a_{i-1} = 1$ and so forth.
\end{proof}

\begin{cor}\label{cor:classes-and-u}\hfill
  \begin{enumerate}
  \item If $T_i \in \{\cl1,\cl5\}$ then \[ T_{i-1} \in \{\cl1,\cl2\} \implies u_i = 0,\qquad T_{i-1} \in \{\cl3,\cl4,\cl5\} \implies u_i = p.\]
  \item If $T_i = \cl3$, or $(T_i,d_i) = (\cl2,0)$ then 
  \[ T_{i-1} \in \{\cl1,\cl2\} \implies u_i = 1,\qquad T_{i-1} \in \{\cl3,\cl4,\cl5\} \implies u_i = p-1.\]
\end{enumerate}
\end{cor}

\begin{proof}
Each of these follows by combining Proposition~\ref{prop:125} with Lemma~\ref{lem:d-u-eq} (and using smallness to rule out $d_i = p-1,p$).
\end{proof}

\begin{prop}\label{prop:next-class} Assume that the chart $Ba_j(\widetilde{z}_j)_{S_j}$ is nonempty.
\begin{enumerate}
  \item If $u_j \in \{0,p\}$ then
 \[ u_{j+1} \le \tfrac{p-5}{2} \implies T_j = \cl1, \qquad u_{j+1} \ge \tfrac{p+5}{2} \implies T_j = \cl5. \]
  \item If $u_{j} = 1$ then
 \[ u_{j+1} \le \tfrac{p-5}{2} \implies (T_j,d_j) = (\cl2,2 \cdot \Delta_j),\qquad u_{j+1} \ge \tfrac{p+5}{2} \implies T_j \in \{\cl3,\cl4\}. \]
  \item If $u_{j} = p-1$ then
\[ u_{j+1} \le \tfrac{p-5}{2} \implies (T_j,d_j) = (\cl2,2(1-\Delta_j)),\qquad
u_{j+1} \ge \tfrac{p+5}{2} \implies T_j \in \{\cl3,\cl4\}.  \]
\end{enumerate}
In parts {(ii),(iii)}, if $T_j \in \{\cl3,\cl4\}$ then each of $T_j = \cl3$ and $T_j = \cl4$ occurs for a suitable choice of $\widetilde{z}_j$.
\end{prop}

\begin{proof}
\emph{(i)} The inequalities on $u_{j+1}$ determine $a_{j}$ via smallness of $d_{j+1}$, and so determine $T_j$. \emph{(ii)} In the first case, the inequality on $u_{j+1}$ implies $a_{j} = 1$. Since $u_j = 1$  we have $T_j = \cl2$, and moreover $a_{j-1} = 1$. Then $d_j = u_j - \varepsilon(\Delta_j) = 2 \Delta_j$. In the second case, the inequality on $u_{j+1}$ implies $a_{j} = 0$, and therefore $T_j \in \{\cl3,\cl4\}$. 
The first table shows that both possibilities occur
for suitable choices of $\widetilde w_j$. \emph{(iii)} is analogous to \emph{(ii)}.
\end{proof}

\section{Weight-shifting on the Galois side}\label{sec:galois-weight-shifting}

We consider the weight-shifts of
\cite{KLSposet,APAW} and apply the results of
\S\ref{sec:1-type} and \S\ref{sec:2-type}
to describe intersections of the corresponding crystalline loci.
Throughout this section, $f\geq2$ and $p\geq7$.
Fix a $p$-bounded Hodge type $\ru$, with Hodge--Tate weight
differences $u_i = r_{i, 1}-r_{i, 2}$, and put $\sigma=\sigma(\ru)$.

\subsection{Weight--shifting operations}
The elementary operations $\mu_j,\theta_j,\nu_j$ and their
validity conditions are defined in
\S\ref{sec:intro-regularizations}.
Validity depends only on the Hodge--Tate weight differences,
and each operation commutes with simultaneous translation
of the two Hodge--Tate weights at each embedding.
The operations therefore descend to virtual Serre weights,
where we denote them by the same symbols.

The regularization operators for $\ru$ defined in
\S\ref{sec:intro-regularizations} likewise induce
regularization operators for $\sigma$.
For fixed $\sigma$, we identify two such operators $w_1,w_2$
when $w_1(\sigma)=w_2(\sigma)$.
In particular, we identify $\nu_j$ and $\theta_j$ when
$u_j=u_{j+1}=0$.
The following proposition relates these operations to the
shape-shifts of \S\ref{sec:1-type}.

\begin{proposition}\label{prop:weight-shape-dictionary}
Let $\tau=\tau(s,\lambda)$ be a non-scalar tame type with a small
presentation, and let $J$ be a profile with
$\sigma=\sigma(\tau)_J$.
Fix $\tldz = (\tldz_i)_i$ such that each $\tldz_i$ has one of the forms in
Remark~\ref{rmk:std-z} relative to $(s_i,\lambda_i)$, and the
shape $S$ corresponding to $J$ has a defined class tuple $T$. For $j\in\Z/f\Z$, let $S^{(j)}$ be the shape that differs from $S$ exactly at $j$.

Then $S^{(j)}$ is a one-step regularization of $S$ if and
only if $u_j=0$ or $u_{j+1}=0$.
In this case, its class tuple is defined and its associated
virtual weight is
\[
\begin{cases}
 \nu_j(\sigma),&\text{if }u_j=0,\\
 \mu_j(\sigma),&\text{if }u_{j+1}=0 \text{ and } (j-1, j) \text{ is not a transition},\\
 \theta_j(\sigma),&\text{if }u_{j+1}=0 \text{ and } (j-1, j) \text{ is a transition}.
\end{cases}
\]
\end{proposition}

\begin{proof}
By Definition~\ref{defn:regularization} and the calculation in
Proposition~\ref{prop:irregular-edges}(iii), $S^{(j)}$ is a
one-step regularization of $S$ precisely when
$\tldBa_{S^{(j)}}$ is nonempty and at least one of
$u_j,u_{j+1}$ is zero.
Suppose $u_j=0$ or $u_{j+1}=0$.
Since $S^{(j)}$ differs from $S$ only at $j$, it suffices
to prove
 $$Ba_j(\tldz_j)_{S^{(j)}_j}\ne\varnothing.$$
We have $T_j\in\{\cl1,\cl2,\cl5\}$, so nonemptiness follows
from the descriptions in \cite[Tables~1,2, \S4.1]{KS24}
and the proof of Proposition~\ref{prop:T-defined}.
Since $\tldz$ satisfies Hypothesis~\ref{defn:standard}
by Remark~\ref{rmk:std-z},
the class tuple of $S^{(j)}$ is defined.

By \eqref{eq:profile-presentation-bits} and
Proposition~\ref{prop:interpret-S}, the profile corresponding
to $S^{(j)}$ is obtained from $J$ by changing membership
at the indices congruent to $j$ modulo $f$. To identify the virtual Serre weight associated to $S^{(j)}$, note that \eqref{def:s_J} gives
\begin{align*}
 &(j-1, j) \text{ is not a transition }\Longrightarrow 1\leq u_j\leq p,
 \\
 &(j-1, j) \text{ is a transition }\Longrightarrow 0\leq u_j\leq p-1.
\end{align*}
If $u_j=0$, then $(j-1, j)$ is a transition, and
\eqref{def:s_J} gives
Hodge--Tate weight differences $(1,p-u_{j+1})$ at $j,j+1$, as for $\nu_j$.
If $u_{j+1}=0$, it gives $(u_j-1,p)$ when $(j-1, j)$ is not a transition,
and $(u_j+1,p)$ when $(j-1, j)$ is a transition, as for $\mu_j$
and $\theta_j$, respectively.
The bounds on $u_j$ ensure validity of these operations.

By their definitions, $\mu_j,\theta_j,\nu_j$ multiply
the character $\Theta_J$ defined in \S\ref{sec:ill-sw}
by
\[
 \kappa_j\kappa_{j+1}^{-p}=1,\qquad
 \kappa_{j+1}^{-p},\qquad
 \kappa_{j+1}^{u_{j+1}-p},
\] respectively.
By \eqref{def:t_J}, the change of profile multiplies
$\Theta_J$ by these same factors in the corresponding cases.
This proves the claimed identities of virtual weights.
\end{proof}

\subsection{Factorizations of regularization operators}

We factorize a regularization operator for $\sigma$ in terms of factors
\[
\mu_j,\qquad\theta_j,\qquad\nu_j,\qquad\theta_j\circ\nu_j.
\]
A factor is \emph{elementary} if it is $\mu_j$, $\theta_j$
or $\nu_j$. Whenever $\nu_j$ immediately precedes $\theta_j$
in order of application, we group them as the single factor
$\theta_j\circ\nu_j$.
The factor $\theta_j\circ\nu_j$ is valid for $\sigma$
precisely when $u_j=0$ and $u_{j+1}=p$. 
After application, the Hodge--Tate weight differences
are $2$ at $j$ and $p$ at $j+1$.

The \emph{support} of a factor at $j$ is $\{j,j+1\}$,
the set of indices at which its action on Hodge types
changes the pair of Hodge--Tate weights.
The support of a factorization is the union of the
supports of its factors.

\begin{definition}\label{defn:normal-weight-shifts}
A factorization with at most one factor at each index is in
\emph{normal form} if the following conditions hold:
\begin{enumerate}
\item If the factorization contains a factor at $j$ and the
virtual Serre weight to which it is applied has
Hodge--Tate weight difference $0$ at both $j$ and $j+1$,
then the factor is written as $\nu_j$.
\item Whenever $\nu_{j-1}$ and either $\mu_j$ or $\theta_j$
occur as factors, the factor at $j$ is applied first.
\end{enumerate}
\end{definition}

We first show that every regularization operator for $\sigma$
admits a normal-form factorization.
\begin{lemma}\label{lem:interchanging-weight-shifts}
Each of the following changes to a factorization of a
regularization operator for $\sigma$ gives another
factorization of the same operator:
\begin{enumerate}
\item Interchanging consecutive elementary operations or
consecutive factors at $j,k$ when
$j-k\not\equiv0,\pm1\pmod f$.
\item Replacing one of the consecutive pairs of elementary operations
$\mu_j\circ\nu_{j-1}$ and $\nu_{j-1}\circ\theta_j$
by the other, or one of
$\theta_j\circ\nu_{j-1}$ and $\nu_{j-1}\circ\mu_j$
by the other.
\item Replacing $\theta_j$ by $\nu_j$, or conversely, when
the two Hodge--Tate weights coincide at each of $j,j+1$
immediately before application.
\item Deleting consecutive elementary operations
$\nu_j\circ\mu_j$ or $\mu_j\circ\nu_j$.
\end{enumerate}
The changes in \textup{(i)--(iii)} also preserve the resulting
Hodge type.
\end{lemma}

\begin{proof}
Part (i) follows from disjointness of supports. For part (ii), write $u_i$ for the difference in Hodge--Tate weights at $i$ immediately
before the specified pair is applied. For $f\geq3$,
the two compositions in the first exchange of (ii) are valid
precisely when $u_{j-1}=u_{j+1}=0$ and $u_j<p$; for the second
exchange, the conditions are $u_{j-1}=u_{j+1}=0$ and $u_j>0$. Substitution gives the
same Hodge type on both sides. For $f=2$, none of these
compositions is valid. The formulas also prove (iii).

Each composition in (iv) translates both Hodge--Tate weights
by $-1$ at $j$ and by $p$ at $j+1$, keeping the virtual weight unchanged.
\end{proof}

In particular, applying \cite[Prop.~1.5]{KLSposet} in
both directions gives
\begin{equation}\label{eq:weight-shifts-preserving-locus}
\begin{aligned}
 \cZ(\mu_j(\sigma))&=\cZ(\sigma)
 &&\text{if }(u_j,u_{j+1})=(1,0),\\
 \cZ(\nu_j(\sigma))&=\cZ(\sigma)
 &&\text{if }(u_j,u_{j+1})=(0,p).
\end{aligned}
\end{equation}

\begin{lemma}\label{lem:normal-weight-shifts}
In a factorization with at most one factor at each index:
\begin{enumerate}
\item If the factor at $i$ is $\nu_i$ or
$\theta_i\circ\nu_i$, any factor at $i-1$ is $\nu_{i-1}$.
\item If the factor at $i$ is $\mu_i$ or $\theta_i$,
any factor at $i+1$ is $\mu_{i+1}$.
\item If the factorization is in normal form and $\theta_i$ is a factor, then $0<u_i<p$.
\item If the factorization is in normal form, $0<u_i<p$,
and a factor occurs at $i$, then this factor is $\mu_i$
or $\theta_i$ and precedes any factor at $i-1$.
There is an integer $q$ with $i<q<i+f$ such that
\[
 u_j=1\quad(i<j<q),\qquad u_q=0.
\]
By commuting factors with disjoint support, one can apply
the factors $\mu_j$ for $i<j<q$ in decreasing index order,
followed by the factor at $i$, before every factor indexed
outside $[i,q-1]$.
\end{enumerate}
\end{lemma}

\begin{proof}
Only factors at $i-1$ and $i$ can change the weight
difference at $i$.
For \textup{(i)}, the factor at $i$ requires this difference
to be $0$ and changes it to $1$ or $2$.
Any factor at $i-1$ other than $\nu_{i-1}$ requires
difference $0$ or $p$ at $i$, and after its application
the difference is $p$.
Neither order of application is therefore possible.

For \textup{(ii)}, a factor at $i+1$ applied before
the factor at $i$ must make the Hodge--Tate weight difference at
$i+1$ zero. If applied afterwards, it must be valid
when that difference is $p$.
Each condition forces $\mu_{i+1}$.

For \textup{(iii)}, normal form prevents $\theta_i$
from being applied after $\nu_{i-1}$.
Any other factor at $i-1$ applied before $\theta_i$
would make the Hodge--Tate weight difference at $i$ equal to $p$,
contradicting validity.
Thus validity gives $u_i<p$.
If $u_i=0$, the first normal-form condition would require
the factor to be written as $\nu_i$.
Hence $0<u_i<p$.

For \textup{(iv)}, suppose $0<u_i<p$ and a factor occurs
at $i$. If this factor were $\nu_i$ or
$\theta_i\circ\nu_i$, then \textup{(i)} would give weight
difference $u_i$ or $p-u_i$ at $i$ immediately before
application. Both are nonzero, contradicting validity.
Hence the factor is $\mu_i$ or $\theta_i$.
An earlier $\nu_{i-1}$ is excluded by normal form;
any other earlier factor at $i-1$ would require
$u_i=0$ or $p$, giving a contradiction.

Since the factorization is nonempty, some elementary
operation is valid for $\sigma$, so $u_j=0$ for some $j$. Let $q>i$ be the least integer with $u_q=0$.
Since $u_i>0$, we have $q<i+f$.
Starting with the factor at $i$, argue successively for
$i<r<q$. The factor at $r-1$ requires Hodge--Tate weight difference
$0$ at $r$, whereas $u_r>0$. Thus a factor at $r$ must
be applied first, and \textup{(ii)} forces it to be $\mu_r$.
Since the factor at $r-1$ has not yet been applied,
the difference at $r$ is still $u_r$ when $\mu_r$
is applied. Validity of the factor at $r-1$ therefore
requires $u_r-1=0$, so $u_r=1$. 
These factors are therefore applied in decreasing index order before
the factor at $i$. A factor at $i-1$ follows the factor
at $i$, as shown above. Any factor at $q$ is $\mu_q$
by \textup{(ii)} and follows the factor at $q-1$, since
$u_q=0$. These are the only indices outside $[i,q-1]$
at which a factor can have support meeting $[i,q]$, proving the claim.
\end{proof}

\begin{lemma}\label{lem:grouping-weight-shifts}
Every regularization operator for $\sigma$ admits a
factorization with at most one factor at each index. Such a
factorization can
be obtained using the exchanges in
Lemma~\ref{lem:interchanging-weight-shifts}(i),(ii) and the
deletions in (iv).
\end{lemma}

\begin{proof}
The only valid consecutive pairs of elementary operations at
the same index are
\[
 \nu_j\circ\mu_j,\qquad \mu_j\circ\nu_j,
 \qquad \theta_j\circ\nu_j.
\]
The first two may be deleted by
Lemma~\ref{lem:interchanging-weight-shifts}(iv). After the third,
no further elementary operation at $j$ is valid without an
intervening operation at another index. Thus consecutive factors
at one index reduce to at most one factor.
If $f=2$, two consecutive factors at different indices leave
the two Hodge--Tate weights distinct at each index.
No further elementary operation is then valid, proving
the assertion for $f=2$.

Suppose $f\geq3$. Starting from any factorization, choose one obtainable using
Lemma~\ref{lem:interchanging-weight-shifts}(i), (ii), (iv)
with the fewest elementary operations and, subject to this,
the fewest factors.
Suppose an index is repeated. Among all pairs of factors
at a common index, choose one with the fewest intervening
factors, and denote the common index by $j$.
The intervening indices are distinct and different from $j$.

Consider the last elementary operation of the earlier factor
and the first elementary operation of the later factor, where
earlier and later refer to order of application.
If the earlier operation is $\mu_j$ or $\theta_j$, it leaves
Hodge--Tate weight difference $p$ at $j+1$. Any intervening factor at $j+1$
can only change this difference to $p-1$, so the later operation
must be $\nu_j$.
If the earlier operation is $\nu_j$, it leaves Hodge--Tate weight difference
$1$ at $j$. Any intervening factor at $j-1$ can only change this
difference to $p-1$, so the later operation must be $\mu_j$ or
$\theta_j$.
Thus the two selected operations are
$\nu_j$ and $f_j\in\{\mu_j,\theta_j\}$, in some order.

Each selected operation immediately precedes or follows
the intervening factors. Retaining either operation and
the intervening factors, in their original order, gives
a valid composition with at most one factor at each index.
For the composition containing $\nu_j$,
Lemma~\ref{lem:normal-weight-shifts}(i) shows that any
factor at $j-1$ is $\nu_{j-1}$.
For the composition containing $f_j$, part (ii) shows
that any factor at $j+1$ is $\mu_{j+1}$.

If there were an intervening factor at every index other
than $j$, part (ii), applied successively in the composition
containing $f_j$, would force the factor at each such
index $i$ to be $\mu_i$. In particular, the factor at
$j-1$ would be $\mu_{j-1}$, contradicting the occurrence
of $\nu_{j-1}$.
We may therefore choose an integer $k$ whose residue
modulo $f$ is different from $j$ and does not occur
among the intervening indices.
Use representatives strictly between $k$ and $k+f$ for
all other indices, including $j$.
Partition the intervening factors into those with indices
below $j$ and those with indices above $j$.

If $f_j$ precedes $\nu_j$, place the intervening factors
with indices below $j$ before those with indices above $j$ using Lemma~\ref{lem:interchanging-weight-shifts}(i), preserving the order within each part.
If $\nu_j$ precedes $f_j$, place them in the opposite order.
Then apply successive exchanges to make the two operations
at $j$ consecutive, using
Lemma~\ref{lem:interchanging-weight-shifts}(i), except when
exchanging $f_j$ with $\nu_{j-1}$ or $\nu_j$ with
$\mu_{j+1}$, where part (ii) applies.

The two operations at $j$ can now be deleted or grouped as
$\theta_j\circ\nu_j$. Deleting them reduces the number of
elementary operations. If they form $\theta_j\circ\nu_j$,
the earlier chosen factor ended with $\nu_j$ and the later
began with $\mu_j$ or $\theta_j$, so both chosen factors
were elementary. Thus, grouping them reduces the number of factors.
Both conclusions contradict our choice of factorization.
\end{proof}

    \begin{theorem}\label{thm:normal-form-existence}
Every regularization operator for $\sigma$ admits a
normal-form factorization.
\end{theorem}
\begin{proof}

Fix a factorization of the operator.
Among factorizations with at most one factor at each index,
using only indices occurring in the fixed factorization,
choose one maximizing the number of factors written as $\nu_i$ and,
subject to this, minimizing the number of pairs in which
$\nu_{j-1}$ precedes $\mu_j$ or $\theta_j$.
Such factorizations exist by
Lemma~\ref{lem:grouping-weight-shifts}.
The first condition of normal form holds: otherwise,
Lemma~\ref{lem:interchanging-weight-shifts}(iii) allows us
to rewrite a factor $\theta_j$ as $\nu_j$, contradicting the choice of factorization.

Suppose $\nu_{j-1}$ precedes $\mu_j$ or $\theta_j$.
By Lemma~\ref{lem:normal-weight-shifts}(ii), there is
an index at which no factor occurs; otherwise, applying
part (ii) successively from $j$ would force the factor
at $j-1$ to be $\mu_{j-1}$.
Choose $k\in\Z$ with no factor at $k$, and represent
the other indices strictly between $k$ and $k+f$.
Using Lemma~\ref{lem:interchanging-weight-shifts}(i), move
the intervening factors with indices above $j$ before
$\nu_{j-1}$ and those with indices below $j-1$ after
the factor at $j$, preserving their order within each group.
The factors at $j-1$ and $j$ are now consecutive;
reverse their order using part (ii).
This preserves the number of factors $\nu_i$ and decreases
by one the number of pairs in which $\nu_{i-1}$ precedes
$\mu_i$ or $\theta_i$, contradicting our choice of factorization.
\end{proof}

\subsection{Transverse regularizations}

\begin{definition}\label{defn:transverse-weight-shifts-family}
Let $w_1,\ldots,w_n$ be regularization operators for $\sigma$,
with chosen normal-form factorizations, where $n\geq1$.
Write $x_j^\epsilon$ for the factor at $j$ in the chosen
factorization of $w_\epsilon$, and put $x_j^\epsilon=\id$
when the factorization has no factor at $j$.
The family is \emph{transverse} if, at every index $j$,
at least one of the following holds:
\begin{enumerate}
\item $x_j^\epsilon=\id$ for some $\epsilon$;
\item $x_j^\epsilon=\mu_j$ for every $\epsilon$, and $u_j=1$;
\item $x_j^\epsilon=\nu_j$ for every $\epsilon$, and $u_{j+1}=p$;
\item both $\mu_j$ and $\theta_j$ occur among the $x_j^\epsilon$;
\item $x_j^{\epsilon}=x_j^{\delta}=\mu_j$ for some
$\epsilon,\delta$, and there is an integer $i$ with
$j-f<i\leq j$ such that $u_i\in\{0,p\}$,
$u_r=0$ for $i<r\leq j$, and
\[
(x_{i-1}^{\epsilon},x_{i-1}^{\delta})
=
\begin{cases}
(\mu_{i-1},\theta_{i-1}),&u_i=0,\\
(\id,\theta_{i-1}\circ\nu_{i-1}),&u_i=p.
\end{cases}
\]
\end{enumerate}
\end{definition}

% \begin{definition}\label{defn:transverse-weight-shifts-family}
% Let $w_1,\ldots,w_n$ be regularization operators for $\sigma$,
% with chosen normal-form factorizations, where $n\geq1$.
% Write $x_j^\epsilon$ for the factor at $j$ in the chosen factorization of $w_\epsilon$,
% and put $x_j^\epsilon=\id$ when the factorization has no factor at $j$.
% The family is \emph{transverse} if, at every index $j$,
% at least one of the following holds:
% \begin{enumerate}
% \item $x_j^\epsilon=\id$ for some $\epsilon$;
% \item $x_j^\epsilon=\mu_j$ for every $\epsilon$, and $u_j=1$;
% \item $x_j^\epsilon=\nu_j$ for every $\epsilon$, and $u_{j+1}=p$;
% \item both $\mu_j$ and $\theta_j$ occur among the $x_j^\epsilon$.
% \end{enumerate}
% \end{definition}

\begin{remark}\label{rmk:one-type-concrete}
In the setting of Proposition~\ref{prop:weight-shape-dictionary},
let $w_1,\ldots,w_n$ be the regularization operators
obtained from regularizations $S(1),\ldots,S(n)$ of $S$.
After putting their factorizations in normal form,
the three alternatives of Definition~\ref{defn:transverse-reg}
are equivalent, respectively, to the first three
alternatives above.
The fourth and fifth alternatives cannot occur for regularizations
of a fixed shape relative to a fixed tame type.
\end{remark}

\begin{lemma}\label{lem:transversality-independent}
Transversality of a family of regularization operators for
$\sigma$ is independent of the choice of normal-form
factorizations.
\end{lemma}
\begin{proof}
Compare two normal-form factorizations of the same operator
for $\sigma$. Let $c_i,c'_i\in\{0,1,2\}$ count the elementary operations
at $i$ in the two factorizations, thus counting
$\theta_i\circ\nu_i$ twice. Put $\delta_i=c_i-c'_i$.

Apply both compositions to the fixed Hodge type $\ru$
representing $\sigma$. Every elementary operation indexed by $i$ decreases
the sum of the two Hodge--Tate weights by $1$ at $i$
and increases it by $p$ at $i+1$. 
The resulting pairs of Hodge--Tate weights at $i$ have the same difference, hence
adding $\frac12(p\delta_{i-1}-\delta_i)$ to each of the two
Hodge--Tate weights obtained from the second factorization
gives the pair obtained from the first.
These numbers are integers, hence all $\delta_i$ have the
same parity. Since the resulting virtual weights agree,
\[
 1=\prod_{i=0}^{f-1}\kappa_i^{(p\delta_{i-1}-\delta_i)/2}
  =\kappa_{f-1}^{(p^f-1)\delta_{f-1}/2},
\]
using $\kappa_{i+1}^p=\kappa_i$.
Since $\kappa_{f-1}$ has order $p^f-1$ on $k^\times$,
$\delta_{f-1}$, and hence every $\delta_i$, is even.

If $c_i\ne c'_i$, one factorization therefore has
$\theta_i\circ\nu_i$ and the other has no factor at $i$.
By Lemma~\ref{lem:normal-weight-shifts}(i) and validity,
the first possibility requires $u_i\in\{0,p\}$ and gives
Hodge--Tate weight difference $2$ or $p-2$ at $i$ after all factors
have been applied. In the factorization with no factor at $i$, the weight
difference at $i$ is $0$ or $p$ after all factors have
been applied.
The resulting virtual weights therefore differ, giving a contradiction.
Hence $c_i=c'_i$ for every $i$.

Suppose $0<u_i<p$ and a factor occurs at $i$.
By Lemma~\ref{lem:normal-weight-shifts}(iv), this factor is
$\mu_i$ or $\theta_i$ and is applied before any factor at $i-1$. Consider the Hodge--Tate weight difference at $i$ after all factors
have been applied.
If $c_{i-1}=0$, the choices $\mu_i$ and $\theta_i$ at $i$
give $u_i-1$ and $u_i+1$, respectively.
If $c_{i-1}=1$, these choices give $p-u_i+1$ and
$p-u_i-1$, respectively.
If $c_{i-1}=2$, validity permits only $\theta_i$, with
$u_i=p-1$.
Since $c_{i-1}=c'_{i-1}$ and the resulting virtual weights
agree, the two factorizations have the same factor at $i$. 

For each operator, changing the normal-form factorization
preserves absence of a factor at $i$, since $c_i=c'_i$,
and preserves the factor at $i$ when $u_i=1$.
The first two conditions in Definition~\ref{defn:transverse-weight-shifts-family} are therefore unchanged.
The fourth is also unchanged: $\theta_i$ forces
$0<u_i<p$ by Lemma~\ref{lem:normal-weight-shifts}(iii),
where each operator's factor at $i$ is fixed.

For the third condition, suppose $u_{i+1}=p$.
If the factor at $i$ were $\mu_i$ or $\theta_i$,
Lemma~\ref{lem:normal-weight-shifts}(ii) would force any
factor at $i+1$, if present, to be $\mu_{i+1}$.
The difference at $i+1$ before the factor at $i$
would remain $p$, or decrease to $p-1$ if $\mu_{i+1}$
had been applied. Neither value permits $\mu_i$ or $\theta_i$.
Thus $\nu_i$ occurs exactly when $c_i=1$.
Since $c_i=c'_i$, the third condition is also unchanged.

Suppose the fifth condition holds, with indices $i,j,\epsilon,\delta$.
In a normal-form factorization, a factor $\mu_r$ with $u_r=0$
must be preceded by $\mu_{r-1}$ or $\theta_{r-1}$.
For $i<r\leq j$, Lemma~\ref{lem:normal-weight-shifts}(iii)
excludes $\theta_{r-1}$, since $u_{r-1}\in\{0,p\}$.
Starting from $x_j^\epsilon=x_j^\delta=\mu_j$, we therefore obtain
$x_r^\epsilon=x_r^\delta=\mu_r$ for all $i\leq r\leq j$.
If the factors at $i-1$ are $\mu_{i-1}$ and $\theta_{i-1}$,
then $0<u_{i-1}<p$; we have already shown that the factor
at such an index is independent of the normal-form
factorization.
If they are $\id$ and $\theta_{i-1}\circ\nu_{i-1}$,
they remain unchanged because $c_{i-1}=c'_{i-1}$ for
each of the two operators, and these are the only
possibilities with zero and two elementary operations,
respectively.
For both operators, $c_r=c'_r=1$ for $i\leq r\leq j$,
so each new factorization still has one elementary
factor at every such index.
The unchanged factors at $i-1$ and validity force the factor
at $i$ in both factorizations to be $\mu_i$.
Lemma~\ref{lem:normal-weight-shifts}(ii) then forces the factors
$\mu_r$ for $i<r\leq j$, so the fifth condition is unchanged.
\end{proof}

We now strengthen Theorem~\ref{thm:shape-shift} and
express the result in terms of virtual Serre weights.

\begin{theorem}\label{thm:transverse-weight-shifts}
Let $w_1,\ldots,w_n$ be a transverse family of regularization
operators for $\sigma$.
Choose normal-form factorizations and use the notation
$x_r^\epsilon$ of
Definition~\ref{defn:transverse-weight-shifts-family}.
Then
\[
\bigcap_{\epsilon=1}^n\cZ(w_\epsilon(\sigma))
=\cZ(\sigma)
\]
scheme-theoretically, except precisely in the following case:
there is an interval $[h,k]\subset\Z$ such that
\begin{equation}\label{eq:bad-interval}
 (u_h,\ldots,u_k)=
 \bigl(
 0,\,
 \underbrace{p,\ldots,p}_{\text{possibly empty}},\,
 \underbrace{p-1,\ldots,p-1}_{\text{nonempty}},\,
 \underbrace{1,\ldots,1}_{\text{possibly empty}},\,
 0
 \bigr),
\end{equation}
and, writing $j$ and $l$ for the first and last
indices of the string of $p-1$'s, every $\epsilon$
satisfies at least one of the following:
\begin{enumerate}
\item $x_{j-1}^\epsilon=\nu_{j-1}$;
\item $x_l^\epsilon=\theta_l$.
\end{enumerate}
\end{theorem}
\begin{proof}
We first suppose that every $w_\epsilon(\sigma)$
is non-Steinberg. 
By \cite[Prop.~1.5]{KLSposet}
$\cZ(\sigma)\subset\bigcap_\epsilon\cZ(w_\epsilon(\sigma))$.
We note that for any interval $[h,k]$ satisfying \eqref{eq:bad-interval},
with $j,l$ as in the statement, validity and
Lemma~\ref{lem:normal-weight-shifts}(i) show that
$x_{j-1}^\epsilon=\nu_{j-1}$ implies
$x_r^\epsilon=\nu_r$ for $h\leq r<j$.
Similarly, Lemma~\ref{lem:normal-weight-shifts}(iv)
shows that $x_l^\epsilon=\theta_l$ implies
$x_r^\epsilon=\mu_r$ for $l<r<k$.

\par\medskip
\noindent\textbf{Sufficiency: preliminary reductions.}
We first prove the equality assuming that, for every choice
of integers $h< j \leq l< k$ satisfying
\eqref{eq:bad-interval}, there is an
$\epsilon$ for which neither \textup{(i)} nor \textup{(ii)}
of Theorem~\ref{thm:transverse-weight-shifts} holds.
If every chosen factorization is empty, the assertion is
   immediate. Otherwise, validity of the first elementary
   operation in a nonempty factorization gives $u_i=0$
   for some $i$.
   
Let $I$ consist of the indices $i$ for which both $\mu_i$
and $\theta_i$ occur among $x_i^1,\ldots,x_i^n$. We reduce to the case where $u_{i+1}=0$ for every $i\in I$.
By Lemma~\ref{lem:normal-weight-shifts}(iii),
$0<u_i<p$ for $i\in I$.
For each $q\in\{0,\ldots,f-1\}$ with $u_q=0$, consider
the integers $i$ satisfying
\[
 q-f<i<q-1,\qquad i\bmod f\in I,\qquad
 u_{i+1}=\cdots=u_{q-1}=1.
\]
If any exist, let $a-1$ be the least, where $a$ depends
on $q$, and put $M_q=\mu_a\circ\cdots\circ\mu_{q-1}$.
Products and unions over $q$ below are restricted to
those $q$ for which $M_q$ is defined.
The supports $[a,q]$ are disjoint modulo $f$, since
an overlap would force some $u_i$ to equal both $0$
and $1$.
Put $M=\prod_q M_q$.
On each $[a,q]$, $M$ changes the Hodge--Tate weight differences
from $(1,\ldots,1,0)$ to $(0,p,\ldots,p)$, and
\eqref{eq:weight-shifts-preserving-locus} gives
$\cZ(M(\sigma))=\cZ(\sigma)$.

By Lemma~\ref{lem:normal-weight-shifts}(iv) and
disjointness of supports, the factors indexed by
$\bigcup_q[a,q-1]$ can be applied first in each
$w_\epsilon$.
On each $[a,q-1]$, every factor is $\mu_j$ or $\theta_j$,
and a factor at $j$ forces $\mu_r$ at every $j<r<q$. Define a regularization operator $w_\epsilon^{\mathrm{new}}$
to be applied to $M(\sigma)$ with the following table specifying the factors
at each index $j\in\bigcup_q[a,q-1]$, retaining
the factors of $w_{\epsilon}$ at every other index.
\begin{equation}
\begin{array}{c|ccc}
 x_j^\epsilon
 & \id & \mu_j & \theta_j\\[2pt]
 \text{factor of }w_\epsilon^{\mathrm{new}}\text{ at }j
 & \nu_j & \text{no factor} & \theta_j\circ\nu_j
\end{array}
\end{equation}
The order of application is as follows: For each $q$, apply the new factors at
$a,a+1,\ldots,q-1$ in that order.
The compositions for distinct $q$ have disjoint supports
and may be applied in any order.
Then apply the unchanged factors of $w_\epsilon$
in their original order.
Starting from $M(\sigma)$, each factor $\nu_j$ or
$\theta_j\circ\nu_j$ in the second row is applied when the Hodge--Tate weight differences at $j,j+1$ are $(0,p)$.
Cancelling $\nu_j\circ\mu_j$ in
$w_\epsilon^{\mathrm{new}}\circ M$ by
Lemma~\ref{lem:interchanging-weight-shifts}(iv)
recovers $w_\epsilon$.
Thus
$w_\epsilon^{\mathrm{new}}(M(\sigma))=w_\epsilon(\sigma)$.

Since $u_q=0$, Lemma~\ref{lem:normal-weight-shifts}(iii)
implies $x_{q}^{\epsilon} \neq \theta_q$ for all $\epsilon$.
If there exists $\epsilon$ such that $w_{\epsilon}^{\mathrm{new}}$ has the factor $\nu_{q-1}$, then
$x_{q-1}^\epsilon=\id$, so $x_{q}^{\epsilon} \neq \mu_q$ by validity.
Thus the new factorizations are in normal form. For each $q$, the factors at $a-1\in I$ are unchanged.
Choose $\epsilon$ with $x_{a-1}^\epsilon=\mu_{a-1}$.
By construction,
$w_\epsilon^{\mathrm{new}}$ has no factor at $a,\ldots,q-1$.
For $j\notin\bigcup_q[a-1,q-1]$, the factors at $j$
are unchanged, as are the conditions that the
Hodge--Tate weight difference at $j$ equals $1$
and that at $j+1$ equals $p$. Now, suppose condition~\textup{(v)} of
Definition~\ref{defn:transverse-weight-shifts-family}
holds at $j$, and choose $i,\epsilon,\delta$ as in that condition.
The construction retains the factors $\mu_r$ of
$w_\epsilon$ and $w_\delta$ for $i\leq r\leq j$.
The differences $u_i,\ldots,u_j$ and the factors at $i-1$
are unchanged unless $i\equiv q\pmod f$ for some $q$
with $M_q$ defined.
In that case, the difference at $i$ changes from $0$ to $p$,
and the pair $(\mu_{i-1},\theta_{i-1})$ is replaced by
$(\id,\theta_{i-1}\circ\nu_{i-1})$.
Thus condition~\textup{(v)} still holds at $j$.
Hence $\{w_\epsilon^{\mathrm{new}}\}_\epsilon$ is transverse.

Any string as in \eqref{eq:bad-interval} for $M(\sigma)$
gives one for $\sigma$ with the same string of $p-1$'s,
a possibly shorter string of $p$'s and a possibly longer
string of $1$'s.
Write $[h,k]$ for the resulting interval for $\sigma$,
and $j,l$ for the first and last indices in this interval with Hodge--Tate weight
difference $p-1$. If $w_\epsilon^{\mathrm{new}}$ satisfies \textup{(i)}
for the string in $M(\sigma)$,
then $x_r^\epsilon=\nu_r$ for $h\leq r< j$,
since these factors are unchanged.
If it satisfies \textup{(ii)}, then
$x_l^\epsilon=\theta_l$, and
Lemma~\ref{lem:normal-weight-shifts}(iv) gives
$x_r^\epsilon=\mu_r$ for $l<r<k$.

We may, and do, therefore replace $\sigma$ by $M(\sigma)$
and $w_\epsilon$ by $w_\epsilon^{\mathrm{new}}$.
Use $u_i$ for the new Hodge--Tate weight differences, and define
$x_i^\epsilon$ and $I$ from the new factorizations
as before. For the new data, $u_{i+1}=0$ for every $i\in I$.

\par\smallskip
\noindent\textit{Construction of auxiliary Hodge types.}
Set
$P=I\cup\{j:x_j^\epsilon=\theta_j\circ\nu_j
\text{ for some }\epsilon\}$.
Choose $\Delta_i\in\{0,1\}$ as follows.
At $i\in I$, require $\Delta_i=1$ if $u_i=1$ and $\Delta_i=0$
if $u_i=p-1$, and put $\Delta_{i+1}=0$.
For $i\notin I$ with $i-1\notin I$, require
\[
 \Delta_i=
 \begin{cases}
 1,&u_i=0,\\
 0,&u_i=p,\\
 0,&0<u_i<p\text{ and }x_i^\epsilon=\mu_i
     \text{ for some }\epsilon,\\
 1,&0<u_i<p\text{ and }x_i^\epsilon=\theta_i
     \text{ for some }\epsilon.
 \end{cases}
\]
Choose the remaining $\Delta_i$ freely.

Choose a Hodge type $\ru$ representing $\sigma$.
Whenever $\theta_j\circ\nu_j$ is valid, adding $(1,-1)$ to the pair of Hodge--Tate weights at $j$
gives the same Hodge type as applying $\theta_j\circ\nu_j$ and then
adding $(1,1)$ at $j$ and $(-p,-p)$ at $j+1$.
These last two additions preserve the virtual weight and commute
with every elementary operation.

By Lemma~\ref{lem:normal-weight-shifts}(i), the addition of $(1,-1)$ at $j$
commutes with the remaining factors except possibly $\nu_{j-1}$.
If $u_j=0$, any $\nu_{j-1}$ occurs after $\theta_j\circ\nu_j$.
If $u_j=p$, validity requires it to occur before
$\theta_j\circ\nu_j$. Since adding $(-1,1)$ at $j$ before applying
$\nu_{j-1}$ gives the same Hodge type as adding $(1,-1)$ afterwards, we let, for each $\epsilon$, $\widehat{\ru}^{(\epsilon)}$ be the Hodge type obtained
from $\ru$ by adding $(1,-1)$ at each $j$ with
$x_j^\epsilon=\theta_j\circ\nu_j$ and $u_j=0$, and $(-1,1)$
when $u_j=p$. Deleting these factors from the chosen factorization of $w_\epsilon$
gives a regularization operator taking
$\sigma(\widehat{\ru}^{(\epsilon)})$ to $w_\epsilon(\sigma)$.

For $i\in I$ with $x_i^\epsilon\ne\id$, the pairs of Hodge--Tate weights at $i,i+1$
are unchanged in constructing $\widehat{\ru}^{(\epsilon)}$, by
Lemma~\ref{lem:normal-weight-shifts}(ii).
Thus the factors indexed by $I$, which may all be applied first by Lemma~\ref{lem:normal-weight-shifts}(iv), remain valid.
Apply them to $\widehat{\ru}^{(\epsilon)}$.
The remaining elementary factors of $w_\epsilon$, in their original
order, form a regularization operator taking the resulting virtual
weight to $w_\epsilon(\sigma)$.
Then, at each $i\in I$ with $x_i^\epsilon=\id$, subtract
$(\Delta_i,1-\Delta_i)$ from the pair of Hodge--Tate weights at $i$ and replace the pair
$(x,y)$ at $i+1$ by $(y+p,x)$.
Since no two indices in $I$ are adjacent, these changes may be
made in any order.
Denote the resulting Hodge type by $\ru^{(\epsilon)}$, its Hodge--Tate weight
differences by $u_i^{(\epsilon)}$, and its associated virtual
Serre weight by $\sigma^{(\epsilon)}$.
These Hodge types are $p$-bounded, and the sum of the two
Hodge--Tate weights at each index is independent of $\epsilon$.
For all $i,\epsilon,\delta$, we have
\[
 \begin{gathered}
 u_i^{(\epsilon)}-u_i^{(\delta)}\in\{-2,0,2\},\\
 u_i^{(\epsilon)}=0\Longrightarrow\Delta_i=1,\qquad
 u_i^{(\epsilon)}=p\Longrightarrow\Delta_i=0.
 \end{gathered}
\]

\par\medskip
\noindent\textbf{Sufficiency under a parity condition.}
Suppose the $\Delta_i$ can be chosen so that every boundary weight
$\sigma^{(\epsilon)}$ satisfies
\begin{equation}\label{eq:family-nonscalar}
 \Delta_i\equiv u_i^{(\epsilon)}\pmod2
 \quad\text{for some }i.
\end{equation}
Some $u_i^{(\epsilon)}$ is $0$ or $p$. Indeed, choose $i$ with $u_i=0$.
Transversality gives $\epsilon$ with
$x_i^\epsilon\ne\theta_i\circ\nu_i$, and then
$u_i^{(\epsilon)}\in\{0,p\}$ by construction.
Theorem~\ref{thm:common-weight-shift-presentations} therefore gives
small presentations $(s,\lambda^{(\epsilon)})$ of non-scalar types
$\tau_\epsilon$, and a common profile $J$, with
\[
 \sigma(\tau_\epsilon)_J=\sigma^{(\epsilon)},\qquad
 \lambda_i^{(\epsilon)}-\lambda_i^{(\delta)}
 \in\{(0,0),(1,-1),(-1,1)\}.
\]
The common sequence of bits $(a_i)$ of Theorem~\ref{thm:common-weight-shift-presentations}  also gives a common shape $S$:
by Proposition~\ref{prop:interpret-S},
$S_i=L$ exactly when $a_i=1$, independently of $\epsilon$.

Write $d_i^{(\epsilon)}=\lambda_{i,1}^{(\epsilon)}-\lambda_{i,2}^{(\epsilon)}$.
For $i\in I$, choose $\epsilon$ with $x_i^\epsilon=\theta_i$; then
$u_{i+1}^{(\epsilon)}=p$ by construction. For $i\in P\smallsetminus I$,
choose $\epsilon$ with $x_i^\epsilon=\theta_i\circ\nu_i$. Validity requires
$u_{i+1}=p$, or $u_{i+1}=p-1$ with $\theta_{i+1}$ applied before
$\theta_i\circ\nu_i$. Lemma~\ref{lem:normal-weight-shifts}(i) excludes
$x_{i+1}^\epsilon=\theta_{i+1}\circ\nu_{i+1}$, so the construction gives
$u_{i+1}^{(\epsilon)}\geq p-1$. The observation
preceding the proof of Proposition~\ref{prop:125} then gives $S_i=R$ for every $i\in P$.

Fix $\epsilon$. Starting from $S$, change $R$ to $L$ at each $i\in I$ with
$x_i^\epsilon=\id$. By \eqref{eq:d-def} and
\eqref{eq:presentation-character}, this subtracts
$(1-\Delta_i,\Delta_i)$ from the pair at $i$ and replaces
$(x,y)$ at $i+1$ by $(y+p,x)$.
Thus, on virtual weights, the shape change undoes the subtraction
and replacement made at $i,i+1$ when constructing $\ru^{(\epsilon)}$. Deleting the factors indexed by $I$
and all factors $\theta_j\circ\nu_j$ from $w_\epsilon$ gives a
regularization operator taking the resulting virtual weight to $w_\epsilon(\sigma)$. Next interchange $L$ and $R$ at the indices of the remaining
factors and denote
the resulting shape by $S(\epsilon)$.
By \eqref{def:s_J} and \eqref{def:t_J}, these profile changes
have the same effect on the virtual weight as applying those
factors. Hence the virtual weight associated to
$(\tau_\epsilon,S(\epsilon))$ is $w_\epsilon(\sigma)$.

For each $i$, let $\widetilde\lambda_i$ be the value among
the $\lambda_i^{(\epsilon)}$ with maximal $d_i^{(\epsilon)}$.
As in \S\ref{subsec:setup-2-types} and \S\ref{sec:BK-compare},
the nonempty intersections
\[
\bigcap_\epsilon
\widetilde{\cZ}^{\tau_\epsilon}(\tldz)_{S(\epsilon)},
\]
taken in the charts
$\widetilde U(\tldz)\subset
\mathrm{Gr}^{\mathrm{bd},vv^{\widetilde\lambda}}_1$,
form a smooth cover of $\bigcap_\epsilon\cZ(w_\epsilon(\sigma))$.
It suffices to show that the covering morphisms factor through
$\cZ(\sigma)$.
By Lemmas~\ref{lem:empty-chart} and~\ref{lem:redundant-zj},
we may assume that $\tldz$ satisfies Hypothesis~\ref{assume:zj},
using at each $i$ the values of $\lambda_i^{(\epsilon)}$
minimizing and maximizing $d_i^{(\epsilon)}$.

Since the intersection is nonempty, the auxiliary schemes
$\Baj_{S(\epsilon)_j}$ defined relative to $\tau_\epsilon$
are nonempty for every $j,\epsilon$. 
The same holds with $S(\epsilon)$ replaced by $S$. Indeed, at $i\in I$,
each value of $\lambda_i^{(\epsilon)}$ occurs for some $\delta$
with $x_i^\delta\in\{\mu_i,\theta_i\}$; at
$i\in P\smallsetminus I$, the two values occur with
$x_i^\delta=\id$ or $x_i^\delta=\theta_i\circ\nu_i$.
In both cases $S(\delta)_i=S_i=R$.
For $i\notin P$, $\lambda_i^{(\epsilon)}$ is independent of
$\epsilon$. Suppose first that condition~(v) of
Definition~\ref{defn:transverse-weight-shifts-family}
does not hold at $i$. Transversality supplies $\delta$ with
$x_i^\delta=\id$, unless every $x_i^\epsilon=\mu_i$ and
$u_i=1$, or every $x_i^\epsilon=\nu_i$ and $u_{i+1}=p$.
In the first case, Lemma~\ref{lem:normal-weight-shifts}(ii),(iv)
and the construction give $u_i^{(\epsilon)}=1$,
$\smash{u_{i+1}^{(\epsilon)}}\in\{0,1\}$ and $\Delta_i=0$.
Smallness and \eqref{eq:d-def} give \begin{equation}\label{eq:mu-nonemptiness-data}
a_{i-1}=a_i=1,\qquad d_i^{(\epsilon)}=0.
\end{equation}
In the second case, parts~(i),(iv) and the construction give
$u_i^{(\epsilon)}=u_i\in\{0,p\}$.
By transversality, there exists $\delta$ with
$\smash{x_{i+1}^{\delta}}\ne\theta_{i+1}\circ\nu_{i+1}$,
so $\smash{u_{i+1}^{(\delta)}}=p$.
Smallness and \eqref{eq:d-def} give \begin{equation}\label{eq:nu-nonemptiness-data}
a_i=0,\qquad d_i^{(\epsilon)}=0.
\end{equation}
Thus $s_i=\id$ in both cases, and
Hypothesis~\ref{assume:zj} gives
$\tldz_i\in\{w_0t_\eta,t_{w_0\eta}\}v^{\lambda_i^{(\epsilon)}}$.
For either choice, $Ba_i(\tldz_i)_{S_i}$, defined relative
to $\tau_\epsilon$, is nonempty by \cite[Tables~1,2]{KS24}.

Suppose now that the fifth condition holds at $j$, and
choose $i,\epsilon,\delta$ as in that condition.
For $i\leq r\leq j$, we have $x_r^\epsilon=x_r^\delta=\mu_r$.
Since $u_r\in\{0,p\}$, none of the chosen factorizations
contains $\theta_r$, by Lemma~\ref{lem:normal-weight-shifts}(iii).
Validity and part~(ii) give $u_{r+1}\leq1$, whereas a factor
$\theta_r\circ\nu_r$ would require $u_{r+1}\geq p-1$.
Thus $r\notin P$.
The construction of the auxiliary Hodge types, smallness
and \eqref{eq:d-def} give $S_r=L$, $s_r=w_0$ and
$d_r^{(\epsilon)}=1$, whereas $S(\epsilon)_r=S(\delta)_r=R$.
For each such $r$, the auxiliary schemes
$Ba_r(\tldz_r)_{S(\epsilon)_r}$ and
$Ba_r(\tldz_r)_{S(\delta)_r}$, defined relative to
$\tau_\epsilon$ and $\tau_\delta$, respectively,
have the same class, either $\cl3$ or $\cl4$.
At $i-1$, we have $S(\epsilon)_{i-1}=S(\delta)_{i-1}=R$
and $\lambda_{i-1}^{(\epsilon)}\ne\lambda_{i-1}^{(\delta)}$,
so Proposition~\ref{prop:T-defined} gives the pair of
classes $(\cl4,\cl4)$, $(\cl4,\cl5)$ or $(\cl5,\cl4)$.
Suppose that class $\cl4$ occurs at some index in $[i,j]$,
and let $h$ be the least such index.
For $i\leq r<h$, both auxiliary schemes at $r$ have
class $\cl3$, and those at $h$ have class $\cl4$.
Theorem~\ref{thm:key-flip}(ii)(c), applied to the fragment
$(i-1,\ldots,h)$, shows that
$\widetilde{\cZ}^{\tau_\epsilon}(\tldz)_{S(\epsilon)}$
and $\widetilde{\cZ}^{\tau_\delta}(\tldz)_{S(\delta)}$
have empty intersection, contradicting the nonemptiness assumption.
Thus, for every $i\leq r\leq j$, both auxiliary schemes
at $r$ have class $\cl3$.
The table preceding Proposition~\ref{prop:125} then shows
that $Ba_r(\tldz_r)_{S_r}$ is nonempty of class $\cl1$
for every $i\leq r\leq j$ and every tame type in the family.
The calculation in the proof of
Theorem~\ref{thm:key-flip}(i) therefore gives
$X_r=\id$ for every $i\leq r\leq j$
on the scheme-theoretic intersection
\[
\widetilde{\cZ}^{\tau_\epsilon}(\tldz)_{S(\epsilon)}
\cap
\widetilde{\cZ}^{\tau_\delta}(\tldz)_{S(\delta)},
\]
and hence on the intersection over the whole family.

We claim that we may replace $S(\epsilon)_i$ by $S_i$
whenever $i\notin P$ and $Ba_i(\tldz_i)_{S_i}$,
defined relative to $\tau_\epsilon$, has class $\cl1$,
without changing the scheme-theoretic intersection.
Fix $\epsilon$. Changing $R$ to $L$ in $S$ at
$i\in I$ with $x_i^\epsilon=\id$ replaces classes
$\cl4$ or $\cl5$ by $\cl2$,
by the proof of Proposition~\ref{prop:T-defined}.
The remaining shape changes form a sequence of one-step
regularizations ending at $S(\epsilon)$,
by Proposition~\ref{prop:weight-shape-dictionary}.
By Lemma~\ref{lem:retain-class-one}, it suffices to show
that $X_i=\id$ holds on the intersection whenever
$i\notin P$ and $Ba_i(\tldz_i)_{S_i}$, defined relative
to $\tau_\epsilon$, has class $\cl1$. This was proved above in case~(v) of
Definition~\ref{defn:transverse-weight-shifts-family}. Otherwise, some $x_i^\delta=\id$, so
$S(\delta)_i=S_i$; the auxiliary scheme
$Ba_i(\tldz_i)_{S_i}$, defined relative to $\tau_\delta$,
has class $\cl1$ and therefore imposes $X_i=\id$.
We now make the replacements described in the claim.
We retain the notation $S(\epsilon)$ for the resulting
shapes and write $T(\epsilon)$ for their class tuples.
By Lemma~\ref{lem:constrain-reg}, for $i\notin I$,
$T(\epsilon)_i$ equals the class of
$Ba_i(\tldz_i)_{S_i}$, defined relative to $\tau_\epsilon$,
whenever that class is $\cl3$ or $\cl4$.

Set $S_i^*=L$ for $i \in I$ and $S_i^*=S_i$ otherwise.
For each $i\in P$, choose $\epsilon$ such that
\begin{equation}\label{eq:family-intersection-data}
 x_i^\epsilon=
 \begin{cases}
 \theta_i,&i\in I,\ \Delta_i=0,\\
 \mu_i,&i\in I,\ \Delta_i=1,\\
 \id,&i\in P\smallsetminus I.
 \end{cases}
\end{equation}
For $i\notin P$, choose $\epsilon$ arbitrarily.
In each case, set $\lambda_i^*=\lambda_i^{(\epsilon)}$.
The presentation $(s,\lambda^*)$ is small.

Let $J^*$ be the profile determined by $s$ and $S^*$ through
\eqref{eq:profile-presentation-bits}.
By the construction of $\ru^{(\epsilon)}$ and the choice
of $\lambda^*$,
\[
\sigma(\tau(s,\lambda^*))_{J^*}=\sigma.
\]
It suffices to prove the inclusion 
\begin{equation}\label{eqn:chart-inclusion}
\bigcap_\epsilon
\widetilde{\cZ}^{\tau_\epsilon}(\tldz)_{S(\epsilon)}
\subset \tldZz_{S^*},
\end{equation}
where the right-hand side is defined relative to
$(s,\lambda^*)$.
When $\tau(s,\lambda^*)$ is non-scalar, this gives the
desired equality by \S\ref{sec:BK-compare} and
\eqref{diag:define-covers}.
If $\tau(s,\lambda^*)$ is scalar, smallness and
\eqref{eq:amazing-gamma-equation} give $s_i=\id$ and
$\lambda_{i,1}^*=\lambda_{i,2}^*$ for every $i$.
There exists some $h$ such that $S_h^*=L$, since otherwise \eqref{eq:d-def} would give
$u_i>0$ for every $i$, whereas some $u_i=0$.
Lemma~\ref{lem:presentation-weight-formulas} gives a
small presentation of a non-scalar tame type, preserving
the virtual weight associated to $S^*$ and the scheme
$\tldZz_{S^*}$. Thus \eqref{eqn:chart-inclusion} implies the desired equality
in this case as well.

\par\smallskip
\noindent\textit{Proof of \eqref{eqn:chart-inclusion}.}
We verify the hypotheses of Theorem~\ref{thm:n-types},
checking first that $\tldBa_{S^*}$, defined relative to
$(s,\lambda^*)$, is nonempty.

At $i\in I$, we have $a_i=0$.
The choice of $\lambda_i^*$ and \eqref{eq:d-def} show that
$\alpha^\vee(\lambda_i^*)$ is the smaller of the two values
$\smash{\alpha^\vee(\lambda_i^{(\epsilon)})}$ if $a_{i-1}=\Delta_i$,
and the larger otherwise.
By \eqref{eq:profile-presentation-bits}, these cases correspond
to $s_i=\id$ and $s_i=w_0$, respectively.
Since $S_i^*=L$, the proof of
Proposition~\ref{prop:T-defined} shows that
$Ba_i(\tldz_i)_{S_i^*}$ is nonempty and has class $\cl2$.
At $i\in P\smallsetminus I$, we have
$\smash{\lambda_i^*=\lambda_i^{(\epsilon)}}$ for some $\epsilon$
with $x_i^\epsilon=\id$, and $S_i^*=S_i=R$.
The auxiliary scheme at $i$ therefore agrees with that for
$(\tau_\epsilon,S)$, so it is nonempty.
Since the construction gives $u_i^{(\epsilon)}\in\{0,p\}$,
Proposition~\ref{prop:125}(i) shows that this scheme
has class $\cl5$.
Outside $P$, the auxiliary schemes agree with the nonempty
schemes for $(\tau_\epsilon,S)$ for every $\epsilon$.
Write $T^*$ for the class tuple of $\tldBa_{S^*}$.

By construction, the $\lambda_i^{(\epsilon)}$ vary with
$\epsilon$ precisely for $i\in P$.
For each $\epsilon$, the shape regularized to obtain
$S(\epsilon)$ agrees with $S^*$ outside $P$.
By Proposition~\ref{prop:T-defined}, its class tuple
relative to $\tau_\epsilon$ agrees with $T^*$ wherever
either has class $\cl1$ or $\cl3$.
The construction preserves class $\cl1$, so the proof of
Lemma~\ref{lem:constrain-reg} shows that $T^*$ and
$T(\epsilon)$ have class $\cl3$ at the same indices.
Since some $u_i=0$, the proof of Proposition~\ref{prop:125}
gives $T_i^*\ne\cl3$ at such an index.
Thus the finest fragmentations for $T^*$ and the
$T(\epsilon)$ exist and coincide.
We check that each fragment $\frakt=(i-k,\ldots,i)$
satisfies one of conditions~(i)--(iii) of the theorem.

Suppose first that $i-k\in P$.
If $i-k\in I$, then $u_{i-k+1}=0$.
If $i-k\in P\smallsetminus I$, validity of
$\theta_{i-k}\circ\nu_{i-k}$ gives $u_{i-k+1}=p$,
or $u_{i-k+1}=p-1$ with $\theta_{i-k+1}$ occurring.
In the latter case, Lemma~\ref{lem:normal-weight-shifts}(iv)
gives $u_{i-k+2}\leq1$.
Propositions~\ref{prop:125} and~\ref{prop:next-class}(iii)
give $k=1$ and either $T_i^*\in\{\cl1,\cl5\}$,
in which case condition~(ii) holds, or
$(T_{i-k}^*,T_i^*)=(\cl5,\cl2)$.

If $i-k\notin P$ and $T_{i-k}^*=\cl4$, then
$T(\epsilon)_{i-k}=\cl4$ for every $\epsilon$,
by Lemma~\ref{lem:constrain-reg}.
This verifies condition~(iii)(a) of
Theorem~\ref{thm:n-types}. 

To check (iii)(b), fix $j\notin P$ with
$T_j^*\in\{\cl2,\cl5\}$.
If $x_j^\epsilon=\id$ for some $\epsilon$, then
$T(\epsilon)_j=T_j^*$, as required.
We may therefore assume that no such $\epsilon$ exists.
The fifth condition in
Definition~\ref{defn:transverse-weight-shifts-family}
is also excluded: otherwise, as shown above,
$Ba_j(\tldz_j)_{S_j}$, defined relative to any
$\tau_\epsilon$, would have class $\cl1$,
and hence $T_j^*=\cl1$.
Transversality,
\eqref{eq:mu-nonemptiness-data},
\eqref{eq:nu-nonemptiness-data} and
Proposition~\ref{prop:125} then give two possibilities.
In the first, $T_j^*=\cl2$,
$T(\epsilon)_j=\cl5$ for every $\epsilon$, and
$T_{j-1}^*\in\{\cl1,\cl2\}$.
In the second, $T_j^*=\cl5$ and
$T_{j+1}^*\in\{\cl1,\cl5\}$.
Thus (iii)(b) is satisfied.

Suppose now that $(T_{i-k}^*,T_i^*)=(\cl5,\cl2)$,
so $i-k\notin I$.
We show that some $\epsilon$ satisfies
$T(\epsilon)_{i-k}=\cl5$ and $T(\epsilon)_i\ne\cl5$.
Otherwise, choose $\delta$ with $T(\delta)_{i-k}=\cl5$:
if $i-k\in P\smallsetminus I$, transversality supplies
$x_{i-k}^\delta=\id$;
if $i-k\notin P$, use~(iii)(b), since
$T_{i-k+1}^*\notin\{\cl1,\cl5\}$.
Then $T(\delta)_i=\cl5$.
Proposition~\ref{prop:T-defined} gives
$\smash{\lambda_i^{(\delta)}=\lambda_i^*}$, and
conditions~\ref{std:S3} and~\ref{std:S4} give
$\lambda_{i,1}^*=\lambda_{i,2}^*$.
Applying Corollary~\ref{cor:classes-and-u}(ii) at
$i-k+1,\ldots,i$ gives
\[
u_{i-k+1}=\cdots=u_i=p-1.
\]
Since $u_{i-k+1}=p-1>1$, validity and
Lemma~\ref{lem:normal-weight-shifts}(ii) give
$x_{i-k}^\epsilon\notin\{\mu_{i-k},\theta_{i-k}\}$.
Part~(iv) of the same lemma gives $i-1\notin I$ and
$x_i^\epsilon\in\{\id,\mu_i,\theta_i\}$.
Proposition~\ref{prop:irregular-edges}(i) shows that
$(i-1,i)$ is a transition for $J^*$.
By construction, $J$ and $J^*$ differ precisely on $I$.
If $i\notin I$, then $\Delta_i=1$, so the construction
gives $x_i^\epsilon\ne\mu_i$ for every $\epsilon$.
If $i\in I$, then $\Delta_i=0$, and
$\lambda_i^{(\epsilon)}\ne\lambda_i^*$ precisely when
$x_i^\epsilon=\mu_i$.
In both cases, the construction and
Proposition~\ref{prop:T-defined} give
$T(\epsilon)_i=\cl5,\cl4,\cl2$ when
$x_i^\epsilon=\theta_i,\mu_i,\id$, respectively.
If $x_{i-k}^\epsilon=\theta_{i-k}\circ\nu_{i-k}$,
then $i-k\in P$, so $k=1$ as shown above.
Validity then forces $x_i^\epsilon=\theta_i$.
If $x_{i-k}^\epsilon=\id$, then
$T(\epsilon)_{i-k}=\cl5$, so $T(\epsilon)_i=\cl5$
by assumption and hence $x_i^\epsilon=\theta_i$.
Thus every $\epsilon$ satisfies
$x_{i-k}^\epsilon=\nu_{i-k}$ or $x_i^\epsilon=\theta_i$.

Transversality excludes either equality holding for every
$\epsilon$, so each holds for some $\epsilon$.
Let $h$ be the greatest integer at most $i-k$ with $u_h=0$,
and $l$ the least integer greater than $i$ with $u_l=0$.
Validity and Lemma~\ref{lem:normal-weight-shifts}(i),(iv)
show that $(u_h,\ldots,u_l)$ has the form
\eqref{eq:bad-interval}, with entries equal to $p-1$
precisely at the indices $i-k+1,\ldots,i$.
Moreover, $x_{i-k}^\epsilon=\nu_{i-k}$ forces
$x_r^\epsilon=\nu_r$ for $h\leq r\leq i-k$, and
$x_i^\epsilon=\theta_i$ forces $x_r^\epsilon=\mu_r$
for $i<r<l$, by the same lemma.
This contradicts the assumed nonexistence of such an interval.

Hence we may choose $\epsilon$ with
$T(\epsilon)_{i-k}=\cl5$ and $T(\epsilon)_i\ne\cl5$.
This proves~(iii) when $i-k\notin P$.
If $i-k\in P$, then $k=1$, $u_i=p-1$ and
$x_i^\delta=\theta_i$ for some $\delta$, as shown above.
The construction and Proposition~\ref{prop:T-defined}
give $T(\epsilon)_i=\cl2$, or $i\in I$ and
$T(\epsilon)_i=\cl4$. In the latter case, the replacement at $i$ specified
before Theorem~\ref{thm:n-types} changes $\cl4$ to $\cl2$.
Thus condition~(i) holds. 
Theorem~\ref{thm:n-types} therefore proves \eqref{eqn:chart-inclusion}.

\par\medskip
\noindent\textbf{Sufficiency in the remaining case.} Suppose now that no choice of $(\Delta_i)$ subject to the
requirements in the construction of the auxiliary Hodge types
satisfies \eqref{eq:family-nonscalar} for every boundary weight
$\sigma^{(\epsilon)}$.
By that construction, the parity of $u_i^{(\epsilon)}$ is
independent of $\epsilon$ and of these choices, so every such
tuple satisfies
\begin{equation}\label{eqn:boundary-parity}
    \Delta_i\equiv u_i^{(\epsilon)}+1\pmod2
\qquad\text{for every }i,\epsilon.
\end{equation}
We first show that $\sigma$ is boundary.
Some $\sigma^{(\epsilon)}$ is boundary; renumber so that
$\sigma^{(1)}$ is boundary.
No factor of $w_1$ is $\theta_j\circ\nu_j$, since it would
give $u_j^{(1)}\in\{2,p-2\}$.
For $i\in I$, the construction gives $u_{i+1}^{(1)}=p$,
so $u_i^{(1)}\in\{0,p\}$ by Definition~\ref{def:boundary-wt}.
Reversing the modifications defining $\ru^{(1)}$, we recover $(u_j)_j$ from $(u_j^{(1)})_j$
by changing $(0,p)$ to $(1,0)$ or $(p,p)$ to $(p-1,0)$
at each pair $(i,i+1)$ with $i\in I$, leaving all other
entries unchanged.
These changes preserve the conditions of
Definition~\ref{def:boundary-wt}, so $\sigma$ is boundary.

Moreover, $x_i^1=\mu_i$ implies $u_i=1$, and
$x_i^1=\theta_i$ implies $u_i=p-1$.
For $i\in I$, this follows from the construction and
$u_i^{(1)}\in\{0,p\}$.
For $i\notin I$ with $x_i^1\in\{\mu_i,\theta_i\}$,
Lemma~\ref{lem:normal-weight-shifts}(ii) gives
$x_{i+1}^1\in\{\id,\mu_{i+1}\}$.
Immediately before $x_i^1$ is applied, the Hodge--Tate weight
difference at $i+1$ is therefore $u_{i+1}$ or $u_{i+1}-1$.
Validity of $x_i^1$ requires this to be zero, so
$u_{i+1}\in\{0,1\}$ and, since $\sigma$ is boundary,
$u_i\in\{1,p-1\}$.
Since $u_{j+1}=0$ for $j\in I$, we have $i-1\notin I$,
and the construction gives $u_i^{(1)}=u_i$.
For $x_i^1=\mu_i$, the prescribed choice $\Delta_i=0$
and \eqref{eqn:boundary-parity} make $u_i$ odd, so $u_i=1$.
For $x_i^1=\theta_i$, the choice $\Delta_i=1$
similarly gives $u_i=p-1$.

\par\smallskip
\noindent\textit{An intersection formula for boundary weights.}
 For each $i\in\{0,\ldots,f-1\}$ with $u_i=0$, let $k+1$
be the least integer greater than $i$ with $u_{k+1}=0$.
Definition~\ref{def:boundary-wt} gives a unique integer $j$
with $i\leq j<k<i+f$ such that
\[
\begin{aligned}
u_r&=p &&\text{for }i<r\leq j,\\
u_{j+1}&=p-1,\\
u_r&=1 &&\text{for }j+1<r\leq k.
\end{aligned}
\]
Set
\[
A_i=\nu_j\circ\cdots\circ\nu_i,
\qquad
B_i=\theta_{j+1}\circ\mu_{j+2}\circ\cdots\circ\mu_k.
\]
The $A_i$ have pairwise disjoint supports.
Let $v$ be a product of distinct $A_i$.
Then $v$ is a regularization operator for $\sigma$,
and $v(\sigma)$ is non-Steinberg.
Let $w$ be a possibly different regularization operator for $\sigma$
with $w(\sigma)$ non-Steinberg. Choose a normal-form factorization of $w$,
and let $v'$ be the product of those $A_i$ in $v$ for which
this factorization contains all factors of $A_i$ or all
factors of $B_i$. To compute $\bigcap_\epsilon\cZ(w_\epsilon(\sigma))$
by successive intersections, we first prove
\begin{equation}\label{eq:boundary-intersection}
\cZ(v(\sigma))\cap\cZ(w(\sigma))=\cZ(v'(\sigma)).
\end{equation}
By validity and
Lemma~\ref{lem:normal-weight-shifts}(i),(ii),(iv), the factors
of $w$ indexed in $[i,j]$, if any, are
$\nu_i,\ldots,\nu_h$ for some $i\leq h\leq j$,
except that the factor at $h$ may be $\theta_h\circ\nu_h$.
Those indexed in $[j+1,k]$, if any, are
$\mu_l,\ldots,\mu_k$ for some $j+1\leq l\leq k$,
except that the factor at $l$ may be $\theta_l$.

If $\theta_j\circ\nu_j$ occurs, validity requires all
factors of $B_i$ to occur in the same factorization.
Whenever all factors of $B_i$ occur, Lemma~\ref{lem:normal-weight-shifts}(iv) allows them to be applied first.
There is then no factor at $k+1$, by part~(ii) of the same lemma and
validity, since the boundary conditions give
$u_{k+2}\ge p-1$. In that case, $k+1\not\equiv i\pmod f$: otherwise
$B_i(\sigma)$ would be Steinberg and admit no further
valid operation, contrary to $w(\sigma)$ being non-Steinberg.

For $k+1\not\equiv i\pmod f$,
we verify directly from the formulas for the elementary operations that
\begin{equation}\label{eq:boundary-replacement}
B_i(\sigma)
=(\mu_i\circ\cdots\circ\mu_k\circ A_i)(\sigma).
\end{equation}

Suppose first that $v'$ contains every $A_i$.
If the chosen factorization of $w$ lacks a factor of some
$A_i$, it contains all factors of $B_i$, hence no factor
at $k+1$. It must therefore contain all factors of
$B_{k+1}$. Continuing cyclically gives every $B_i$;
applying them gives a Steinberg weight, a contradiction.
Thus $w$ contains all factors of every $A_i$.
Since $\nu_{k+1}$ occurs, neither $\mu_k$ nor $\theta_k$
can occur, by Lemma~\ref{lem:normal-weight-shifts}(ii).
Part~(iv) of the same lemma therefore excludes any factor
indexed in $[j+1,k]$.
Hence $w(\sigma)=v(\sigma)=v'(\sigma)$.

Otherwise, renumber so that $u_0=0$ and $A_0$
does not occur in $v'$. We show that both $v$ and $w$ admit factorizations in
which the $A_i$ occurring in $v'$ are applied first,
in increasing order of $i$. The new factorization of $w$ need not be in normal form.

For $v$, this follows from disjointness of supports.
For $w$, we proceed by induction over the indices $i$
for which $A_i$ occurs in $v'$, in increasing order.
Fix such an $i$, write $A_i=\nu_j\circ\cdots\circ\nu_i$,
and let $k+1$ be the least integer greater than $i$
with $u_{k+1}=0$.
Assume that a factorization of $w$ has been obtained
in which the $A_r$ occurring in $v'$ with $r<i$
are applied first, in increasing order of $r$,
and the remaining factors indexed outside $[1,i-1]$
are unchanged from the originally chosen normal-form
factorization and retain their relative order. Assume that this factorization was obtained using the
changes in Lemma~\ref{lem:interchanging-weight-shifts}(i),(ii)
and replacements \eqref{eq:boundary-replacement}
for $B_r$ with $r<i$ whose factors occur in the
original factorization.
For the least such $i$, the original factorization
satisfies these assumptions, since no $A_r$ with $r<i$
occurs in $v'$.
We show that $A_i$ can be applied next, leaving the
factors indexed outside $[i,k]$ unchanged and in the
same relative order.

Suppose first that all factors of $A_i$ occur in the
original factorization.
Since $0<u_{i-1}<p$, Lemma~\ref{lem:normal-weight-shifts}(i),(iv)
excludes an original factor at $i-1$.
No earlier replacement can introduce a factor at $i-1$ either,
since this would require a $B_r$ containing a factor
at $i-1$ in the original factorization.
Thus Lemma~\ref{lem:interchanging-weight-shifts}(i),(ii)
allows $A_i$ to be applied next.
If a factor occurs at $j+1$, it changes from $\mu_{j+1}$
to $\theta_{j+1}$ or vice versa.

Suppose instead that not all factors of $A_i$ occur in
the original factorization. Then all factors of $B_i$
occur in that factorization.
The compositions $A_r$ already applied have support
in $[1,i-1]$, and the factors introduced or altered earlier
have support in $[1,i]$.
These supports are disjoint from $[j+1,k+1]$, the support
of $B_i$, including when $k+1=f$.
Thus Lemma~\ref{lem:interchanging-weight-shifts}(i)
allows $B_i$ to be applied next by commuting factors with disjoint support.
Replace it using \eqref{eq:boundary-replacement} by $A_i$
followed by $\mu_k,\ldots,\mu_i$ in order of application.
In both cases, these changes leave the factors indexed
outside $[i,k]$ unchanged and preserve their relative order.
The next index $i'$ with $A_{i'}$ occurring in $v'$,
if any, satisfies $i'>k$, so the induction continues, giving a factorization of $w$ in which $v'$ is applied first.

For each $A_i=\nu_j\circ\cdots\circ\nu_i$ in $v$ but
not in $v'$, the elementary operations $\nu_r$ with
$i\leq r\leq j$ in the original factorization of $w$,
if any, are $\nu_i,\ldots,\nu_h$ with $h<j$.
Indeed, if $\nu_j$ occurred, that factorization would
contain all factors of $A_i$ or the factor
$\theta_j\circ\nu_j$, which forces all factors of $B_i$.
As in the argument above when all factors of $A_i$
occur in the original factorization of $w$, we may
apply $\nu_i,\ldots,\nu_h$ next in both factorizations,
in increasing order of their indices.
If the original factor at $h$ is $\theta_h\circ\nu_h$,
leave $\theta_h$ among the remaining factors of $w$. 

Each $A_i=\nu_j\circ\cdots\circ\nu_i$ in $v'$ makes
the Hodge--Tate weight differences at $i,\ldots,j+1$ equal to $1$,
so $v'(\sigma)$ is boundary.
Let $\sigma'$ be the weight obtained from $v'(\sigma)$
by the elementary operations $\nu_r$ just applied
in both factorizations.
Each of these operations replaces Hodge--Tate weight differences
$(0,p)$ by $(1,0)$, so $\sigma'$ is boundary as well, and
\eqref{eq:weight-shifts-preserving-locus} gives
$\cZ(\sigma')=\cZ(v'(\sigma))$.

Let $\widetilde v,\widetilde w$ be the regularization
operators for $\sigma'$ defined by the factors still
to be applied in the factorizations of $v,w$, respectively.
Then $\widetilde v(\sigma')=v(\sigma)$ and
$\widetilde w(\sigma')=w(\sigma)$.
For each $A_i=\nu_j\circ\cdots\circ\nu_i$ in $v$ but
not in $v'$, the induction above leaves the factors
indexed in $[i,j+1]$ unchanged when arranging for $v'$
to be applied first. The only possible factor of $\widetilde w$
indexed in $[i,j]$ is a $\theta_h$ left after applying
$\nu_h$ in both factorizations, with $h<j$.
At $j+1$, the factor of $\widetilde w$, if present,
is $\mu_{j+1}$, since an original factor $\theta_{j+1}$
would require all factors of $B_i$.
The factors of $\widetilde v$ are the unapplied $\nu_r$
from these $A_i$, so no index occurs in both factorizations. Using the changes in
Lemma~\ref{lem:interchanging-weight-shifts}, as in the
proof of Theorem~\ref{thm:normal-form-existence}, we may
put both factorizations in normal form without introducing
factors at new indices. The two operators therefore form a transverse family
for $\sigma'$.
The factor of $\widetilde w$ at $j+1$, if present,
remains $\mu_{j+1}$: changing it to $\theta_{j+1}$
requires an exchange with $\nu_j$, and no factor at $j$
is introduced.

If either operator is the identity, one of
$\cZ(v(\sigma))$ and $\cZ(w(\sigma))$ equals
$\cZ(\sigma')$ and is contained in the other by
\cite[Prop.~1.5]{KLSposet}.
Since $\cZ(\sigma')=\cZ(v'(\sigma))$, this proves
\eqref{eq:boundary-intersection}.
Otherwise, apply the construction preceding
\eqref{eq:family-nonscalar} to $\sigma'$ and
$\widetilde v,\widetilde w$, writing $\Delta'_r$
in place of $\Delta_r$.
Since $\widetilde v\ne\id$, choose
$A_i=\nu_j\circ\cdots\circ\nu_i$ in $v$ but not in $v'$.
At $j+1$, the Hodge--Tate weight difference associated to $\sigma'$ is $p-1$,
and any factor at this index in the chosen normal-form factorizations
of $\widetilde v,\widetilde w$ is $\mu_{j+1}$.
The construction leaves this difference unchanged,
and we may take $\Delta'_{j+1}=0\equiv p-1\pmod2$,
giving \eqref{eq:family-nonscalar}.
Since $\sigma'$ is boundary, any sequence of its Hodge--Tate weight
differences of the form \eqref{eq:bad-interval} has
exactly one entry $p-1$.
If $\widetilde v$ satisfies either condition of the theorem
for such a sequence, it satisfies~(i), since all its
factors are $\nu_r$.
The entry $p-1$ is then at $j+1$ for some
$A_i=\nu_j\circ\cdots\circ\nu_i$ in $v$ but not in $v'$.
But $\widetilde w$ contains neither $\nu_j$ nor
$\theta_{j+1}$, so it satisfies neither condition.
The sufficiency result under the parity condition therefore
gives \eqref{eq:boundary-intersection}.

\par\smallskip
\noindent\textit{Application to the family of regularization operators.}
Now take $w=w_1$ and let $v$ be the product of all $A_i$.
Write $v_1$ for the resulting $v'$. We first show that
\begin{equation}\label{eq:family-boundary-v}
\cZ(w_1(\sigma))=\cZ(v_1(\sigma)).
\end{equation}
Recall that the original normal-form factorization of $w_1$
contains no $\theta_r\circ\nu_r$, and that $\mu_r$ and
$\theta_r$ occur only when $u_r=1$ and $u_r=p-1$, respectively.
Use the factorization of $w_1$ constructed above with
$v_1$ applied first.
For each replacement \eqref{eq:boundary-replacement} of $B_i$,
the factors $\mu_r$ introduced for $i\leq r\leq k$
are applied in decreasing order of $r$.
If the chosen normal-form factorization of $w_1$ contains
factors indexed in $[i,j]$, they are $\nu_i,\ldots,\nu_h$
for some $i\leq h<j$.
In the new factorization, they are applied after $\mu_i$,
in increasing order of their indices.
There is then no factor at $i-1$ in either factorization,
by the argument used above to move $A_i$ first.
We may therefore cancel $\mu_r$ with $\nu_r$ for
$i\leq r\leq h$, in increasing order of $r$, using
Lemma~\ref{lem:interchanging-weight-shifts}(i) to make
each pair consecutive by commuting factors with disjoint
support, and part~(iv) to cancel it.

After these cancellations, the factors still to be applied
to $v_1(\sigma)$ are $\mu_r$ at some indices and $\nu_r$
at others. The factors $\nu_r$ occur in sequences
$\nu_i,\ldots,\nu_h$ with $i\leq h<j$, where
$A_i=\nu_j\circ\cdots\circ\nu_i$ does not occur in $v_1$.
Each factor in these strings acts on Hodge--Tate weight differences
$(0,p)$ at $r, r+1$, and the strings have supports disjoint from
those of the remaining factors $\mu_r$.
For each such $\mu_r$, the Hodge--Tate weight difference
at $r$ associated to $v_1(\sigma)$ is $1$, so validity
forces $\mu_r$ to act on Hodge--Tate weight differences $(1,0)$ at $r, r+1$.
Thus \eqref{eq:weight-shifts-preserving-locus} gives
\[ %\label{eq:family-boundary-v}
\cZ(w_1(\sigma))=\cZ(v_1(\sigma))
\]
as claimed.

For $2\leq\epsilon\leq n$, let $v_\epsilon$ be the product
of those $A_i$ occurring in $v_{\epsilon-1}$ for which
the chosen factorization of $w_\epsilon$ contains all
factors of $A_i$ or all factors of $B_i$.
Starting from \eqref{eq:family-boundary-v}, apply
\eqref{eq:boundary-intersection} with
$v=v_{\epsilon-1}$ and $w=w_\epsilon$ for
$\epsilon=2,\ldots,n$.
This gives
\[
\bigcap_{\epsilon=1}^n\cZ(w_\epsilon(\sigma))
=\cZ(v_n(\sigma)).
\]
If $A_i$ occurred in $v_n$, every $w_\epsilon$ would
satisfy \textup{(i)} or \textup{(ii)} of the theorem
for the sequence $(u_i,\ldots,u_{k+1})$, which has
the form \eqref{eq:bad-interval}, contrary to the hypothesis.
Thus $v_n=\id$, proving sufficiency.

\par\medskip
\noindent\textbf{Necessity.}
For necessity, take $\sigma$ and the factorizations of
$w_\epsilon$ as in the theorem.
Suppose $(u_h,\ldots,u_k)$ has the form
\eqref{eq:bad-interval} and every $w_\epsilon$ satisfies
\textup{(i)} or \textup{(ii)}.
Renumber so that
\[
\begin{gathered}
u_0=u_d=0,\qquad u_r=p\quad(0< r< a),\\
u_r=p-1\quad(a\leq r\leq b),\qquad
u_r=1\quad(b<r<d),
\end{gathered}
\]
where $0 < a \leq b<d\leq f$. Let $N$ be the regularization operator for $\sigma$
obtained by applying $\nu_r$ for $0\leq r<a$,
in increasing order of $r$. Let $H$ be obtained by applying $\mu_r$ for $b<r<d$,
in decreasing order of $r$, followed by $\theta_b$.

For each $\epsilon$, the chosen factorization of $w_\epsilon$
contains all factors of $N$ or all factors of $H$.
Some chosen factorization contains all factors of $N$,
and some contains all factors of $H$, by transversality.
When all factors of $N$ occur, they can be applied first.
Indeed, among the other factors, only those at $-1$ and $a$
have support meeting that of $N$.
By Lemma~\ref{lem:normal-weight-shifts}(i), any factor at
$-1$ is $\nu_{-1}$ and follows $\nu_0$ by validity.
A factor at $a$ is $\mu_a$ or $\theta_a$
by part~(iv) of the same lemma.
Thus no factor occurs at $a$ if $a\equiv-1\pmod f$.
Otherwise, Lemma~\ref{lem:interchanging-weight-shifts}(i),(ii)
allows any factor at $a$ to be moved after $\nu_{a-1}$,
replacing $\mu_a$ by $\theta_a$ or vice versa.
When all factors of $H$ occur, they can be applied first
by Lemma~\ref{lem:normal-weight-shifts}(iv) at $b$.
Since every $w_\epsilon(\sigma)$ is non-Steinberg and no
elementary operation is valid for a Steinberg weight,
$N(\sigma)$ and $H(\sigma)$ are non-Steinberg.
The case $a=b$, $d=f$ is therefore excluded, since
$H(\sigma)$ would be Steinberg.
By \cite[Prop.~1.5]{KLSposet}
\[
\cZ(N(\sigma))\cap\cZ(H(\sigma))
\subset\bigcap_\epsilon\cZ(w_\epsilon(\sigma)).
\]

Choose a $p$-bounded Hodge type $\ru$ representing $\sigma$,
and set $\sigma^\dagger=\sigma(\ru^\dagger)$, where
\[
\ru_j^\dagger=
\begin{cases}
(r_{j,1},r_{j,2}-1),&j=a,\\
(r_{j,1},r_{j,1}),&a<j\leq b,\\
(r_{j,2}+p,r_{j,1}),&j=b+1,\\
\ru_j,&\text{otherwise}.
\end{cases}
\]
The formulas for the elementary operations give $N(\sigma)$
from $\sigma^\dagger$ by applying $\nu_r$ first for
$a<r\leq b$ in decreasing order, then for $0\leq r\leq a$
in increasing order.
They give $H(\sigma)$ by applying $\mu_r$ for $a\leq r<b$
in increasing order, followed, if $b+1<d$, by the $\mu_r$
for $b+1<r<d$ in decreasing order and then $\theta_{b+1}$.
All these operations are valid.
Therefore, by \cite[Prop.~1.5]{KLSposet},
\[
\cZ(\sigma^\dagger)
\subset \cZ(N(\sigma))\cap\cZ(H(\sigma))
\subset \bigcap_\epsilon\cZ(w_\epsilon(\sigma)).
\]

It remains to show that $\cZ(\sigma^\dagger)$ is not contained
in $\cZ(\sigma)$.
Write $u_j^\dagger$ for the Hodge--Tate weight differences of
$\sigma^\dagger$.
If this containment held, \eqref{eq:W_prime_explicit} and
\cite[Lemma~2.1]{KLSposet}, applied to the empty profile
for $\sigma^\dagger$, would give
integers $c_j\in[-2,2]$ and signs $\eta_j\in\{\pm1\}$ with
\[
\eta_j u_j-u_j^\dagger=pc_{j-1}-c_j
\qquad(j\in\Z/f\Z).
\]
Since $u_0=0$ and $u_0^\dagger\in\{0,p\}$, we have $c_0=0$.
The equations at $1,\ldots,b$ successively give $c_j=0$
for $0<j<a$ and $c_j=1$ for $a\leq j\leq b$.
At $b+1$, we have $u_{b+1}\in\{0,1\}$ and
$u_{b+1}^\dagger=p-u_{b+1}$, so
\[
(\eta_{b+1}+1)u_{b+1}-p=p-c_{b+1}.
\]
The left-hand side is negative and the right-hand side
positive, a contradiction. This proves necessity.

\par\medskip
\noindent\textbf{The Steinberg case.}
Suppose now that $w_\epsilon(\sigma)$ is Steinberg
for some $\epsilon$.
If $\sigma$ is a true Serre weight, every $w_\epsilon$
is the identity and the assertion is immediate.
We may therefore assume that $\sigma$ is not a true Serre weight.
The formulas for the elementary operations show that
a valid operation gives a boundary weight only if
the weight to which it is applied is boundary.
Since $w_\epsilon(\sigma)$ is Steinberg for some $\epsilon$,
it follows that $\sigma$ is boundary.

For the boundary weight $\sigma$, take $A_i,B_i$
and the associated indices $j,k$ as in the construction
preceding \eqref{eq:boundary-intersection}. If $w_\epsilon(\sigma)$ is Steinberg,
Lemma~\ref{lem:normal-weight-shifts}(i) shows that its
chosen factorization contains neither $\nu_r$ nor
$\theta_r\circ\nu_r$.
For each $i$ with $u_i=0$, $\theta_{j+1}$ must occur
to make the Hodge--Tate weights at $\kappa_{j+1}$
differ by $p$, and validity forces $\mu_r$ for
$j+1<r\leq k$.
Thus the chosen factorization consists precisely
of the factors of all the $B_i$.

Put
\[
\chi=\left(\prod_{u_i=0}A_i\right)(\sigma),
\qquad
\sigma_{\mathrm{St}}
=\left(\prod_{u_i=0}B_i\right)(\sigma).
\]
The Hodge--Tate weights associated to $\chi$ differ
by $1$ at every embedding, so $\chi$ is one-dimensional.
The formulas for the elementary operations and
$\kappa_{r+1}^p=\kappa_r$ give
\[
\sigma_{\mathrm{St}}
=
\chi\otimes
\bigotimes_{r=0}^{f-1}
\left(\Sym^{p-1}k^2\otimes_{k,\kappa_r}\Fpbar\right).
\]
Hence \eqref{eq:steinberg-crystalline-locus} gives
$\cZ(\sigma_{\mathrm{St}})
=\cZ(\chi)\cup\cX(\sigma_{\mathrm{St}})$.

If $w_\epsilon(\sigma)$ is Steinberg, then
$x_r^\epsilon=\theta_r$ for every $r$ with $u_r=p-1$.
Transversality therefore ensures that at least one
$w_\epsilon(\sigma)$ is non-Steinberg. Let $Y$ be the intersection of the loci
$\cZ(w_\epsilon(\sigma))$ over those $\epsilon$
for which $w_\epsilon(\sigma)$ is non-Steinberg.
Let $v$ be the product of those $A_i$ such that,
for every $\epsilon$ with $w_\epsilon(\sigma)$ non-Steinberg,
the chosen factorization of $w_\epsilon$ contains
all the factors of $A_i$ or all the factors of $B_i$.
Successive applications of \eqref{eq:boundary-intersection}
give
\[
\cZ(\chi)\cap Y=\cZ(v(\sigma)).
\]

Since $\sigma$ is boundary, the exceptional case in the
statement of the theorem occurs exactly when, for some
$i$ with $u_i=0$, every chosen factorization contains
all the factors of $A_i$ or all the factors of $B_i$,
by validity and Lemma~\ref{lem:normal-weight-shifts}(i),(iv).
The factorizations for which $w_\epsilon(\sigma)$
is Steinberg already contain all the factors of every $B_i$.
Thus this case occurs exactly when $v\ne\id$.

In the exceptional case, $v\ne\id$, so a Hodge type corresponding to $v(\sigma)$
is irregular at fewer indices than one corresponding to $\sigma$.
By \cite[Prop.~1.5]{KLSposet} and the
codimension formula in \S\ref{sec:notation:HT},
\[
\cZ(\sigma)\subsetneq\cZ(v(\sigma))
\subset\bigcap_\epsilon\cZ(w_\epsilon(\sigma)).
\]

Suppose now that $v=\id$.
We claim that $Y\cap\cX(\sigma_{\mathrm{St}})=\varnothing$.
Otherwise, choose a semisimple $\Fpbar$-point $\bar\rho$
in this closed intersection. It belongs to $\cZ(\chi)$
\cite[\S1.1]{KLSposet}, so
$\bar\rho\in Y\cap\cZ(\chi)=\cZ(\sigma)$.
Choose $\epsilon$ with
$w_\epsilon(\sigma)=\sigma_{\mathrm{St}}$, and let
$\sigma'$ be the weight before the last operation
$\theta_r$ in its chosen factorization.
Since $\theta_r(\sigma')=\sigma_{\mathrm{St}}$,
\cite[Thm.~1.18 and the $\theta_r$ case of
Prop.~5.1]{KLSposet} excludes every semisimple point
of $\cX(\sigma_{\mathrm{St}})$ from $\cZ(\sigma')$.
But \cite[Prop.~1.5]{KLSposet} gives
$\bar\rho\in\cZ(\sigma)\subset\cZ(\sigma')$,
a contradiction.

The disjointness therefore gives
\[
\bigcap_\epsilon\cZ(w_\epsilon(\sigma))
=Y\cap\cZ(\sigma_{\mathrm{St}})
=Y\cap\cZ(\chi)
=\cZ(\sigma)
\] scheme-theoretically, as required.
\end{proof}

\part{Local-global compatibility}\label{part:global}

\section{Quaternionic Shimura varieties}\label{sec:sh-var}
In this section and the next two, $p$ may be any prime
unless otherwise stated. Let $F$ be a totally real extension of $\Q$ of degree $d>1$ with ring of integers $\cO_F$ and different ideal $\mathfrak{d} = \mathfrak{d}_{F/\Q} \subset \cO_F$. We assume that $p$ is unramified in $F$. Let $\cO_{F, (p)} = \cO_F \otimes_{\Z} \Z_{(p)}$ and 
$\cO_{F, p} = \cO_F \otimes_{\Z} \Zp$. For any prime $v$ of $F$, let $\cO_{F, v}$ be the ring of integers of the completion of $F$ at $v$. Denote by $G_F$ a fixed absolute Galois group of $F$, and by $G_{F_v} \subset G_{F}$ the decomposition subgroup at a place $v$ of $F$. For any subset $S \subset F$, we denote by $S_{+}$ the set of totally positive elements of $S$.

Fix an isomorphism $\iota:\C\xrightarrow{\sim}\Qpbar$,
where $\Qpbar$ is the algebraic closure fixed in
\S\ref{sec:fields}.
Let $\Omega_{\infty} = \Hom(F, \C)$ and $\Omega_{p} = \Hom(F, \Qpbar) \cong \Hom(\cO_F, \Fpbar)$. Post-composition with $\iota$ induces a bijection $\smash{\Omega_{\infty} \xrightarrow{\sim} \Omega_p}$. We will frequently identify the sets $\Omega_{\infty}$, $\Omega_p$ and $\Hom(\cO_F, \Fpbar)$ in this way, without further comment, and denote them simply as $\Omega$. Since the arithmetic Frobenius $\sigma$ acts on $\Hom(\cO_F, \Fpbar)$ by post-composition, we obtain an action of $\sigma$ on $\Omega$. We denote this action as $\tau \mapsto \sigma \tau$.
For each prime $v|p$ of $F$, denote by
$$\Omega_{v} \subset \Omega$$
the subset corresponding to the embeddings $F \hookrightarrow \Qpbar$ inducing the $p$-adic place $v$. Evidently, $\{\Omega_{v}\}_{v|p}$ is the set of orbits for the action of $\sigma$. 
%We write $F_\frakp$ for the completion of $F$ at a prime $\frakp|p$, and $\cO_{F, \frakp}$ for its ring of integers. 

\subsection{Shimura datum} 
 Let $\Sigma$ be a subset of $\Omega_{\infty}$ of even cardinality. Let $B_\Sigma$ be a quaternion algebra over $F$ that is ramified at the archimedean places in $\Sigma$ and split everywhere else. Let $G_\Sigma$ denote the algebraic group over $\Q$ defined by $G_\Sigma(R) = (B_\Sigma \otimes_{\Q} R)^{\times}$.

 For each $\tau \in \Omega_{\infty} - \Sigma$, we fix an identification $B_\Sigma \otimes_{F, \tau} \R \cong M_2(\R)$.  Let $\SS = \mathrm{Res}_{\C/\R} \Gm$ denote the Deligne torus. Thus, for an $\R$-algebra $R$, $\SS(R) = (\C \otimes_{\R} R)^{\times}$, and so, by choosing a basis $\{1, i\}$ of $\C$ over $\R$, each $R$-point of $\SS$ can be written as $x + iy$ for $x, y \in R$. We define  $$h_\Sigma: \SS \to G_\Sigma \times_{\Q} \R$$ by mapping $z = x+ iy$ to $(z_{\tau})_{\tau \in \Omega_{\infty}}$, where \begin{align*}
    z_\tau = \begin{cases} \begin{pmatrix}
    x & y \\
    -y & x
\end{pmatrix} & \text{ if } \tau \in \Omega_{\infty} - \Sigma, \\
1 & \text{otherwise.}
    \end{cases}
    \end{align*}

If $\Sigma \neq \Omega_{\infty}$, the pair $(G_\Sigma, [h_\Sigma])$ is a Shimura datum. On the other hand, if $\Sigma = \Omega_{\infty}$, the pair $(G_\Sigma, [h_\Sigma])$ constitutes a \textit{weak} Shimura datum (see  \cite[Sec.~2.2]{tx} for a definition; essentially, the third axiom for Shimura datum is not satisfied and $G_\Sigma^{\text{ad}}(\R)$ is compact). In any case, the reflex field $L_{\Sigma} \subset \Qbar \subset \C$ associated to the (weak) Shimura datum $(G_\Sigma, [h_\Sigma])$ is the fixed field of the stabilizer of $\Sigma$ in $\Gal(\Qbar/\Q)$ where the latter acts on $\Omega_{\infty}$ by post-composition. We note that it is unramified at $p$.

\subsubsection{Integral model}\label{subsubsec:int-model} Let $U = U^p U_p$ be an open compact subgroup of $G_\Sigma(\AA^{\infty}) = (B_\Sigma \otimes_{\Q} \AA^{\infty})^{\times}$, where $U^p$ is a sufficiently small open compact subgroup of $(B_\Sigma \otimes_{\Q} \AA^{\infty, p})^{\times}$ and $U_p$ is the group of units of a fixed maximal order $\cO_{B_{\Sigma}, p}$ of $B_{\Sigma} \otimes \Qp$ (i.e. $U$ is \emph{hyperspecial} at $p$). 
Associated to $(G_{\Sigma}, [h_{\Sigma}])$ and $U$ is a Shimura variety $\mathrm{Sh}_{U}(G_\Sigma)$ defined over $L_\Sigma$ whose $\C$-points are 
$$G_\Sigma(\Q) \backslash (\C - \R)^{\Omega_{\infty} - \Sigma} \times G_\Sigma(\A^{\infty})/U.$$

Let $\cO_\Sigma$ be the completion of the ring of integers
of the reflex field $L_\Sigma$ at the place above $p$
determined by $\iota$. We regard
$\mathrm{Frac}(\cO_\Sigma)$ as a subfield of $\Qpbar$
via $\iota$, and we let $W$ denote the ring of integers
of its maximal unramified extension inside $\Qpbar$,
with residue field identified with $\Fpbar$.
We denote by $Y_U(G_\Sigma)_W$ the integral canonical
model over $W$ constructed in \cite[\S2.3.3]{dks},
and briefly recall some key aspects of its construction.

We choose an auxiliary quadratic CM extension $E/F$ in which every prime of $F$ above $p$ splits, together with a subset $\widetilde{\Sigma}$ of the archimedean embeddings of $E$ such that the restriction of the embedding to $F$ induces a bijection between $\widetilde{\Sigma}$ and $\Sigma$. 
These choices determine a unitary Shimura datum $(G'_{\Sigma}, [h'_{\Sigma}])$ constructed from $(G_{\Sigma}, [h_{\Sigma}])$ and described in \cite[\S2.2.1]{dks}. We also fix a sufficiently small open compact subgroup \(U' = U^{\prime p}U'_p \subset G'_{\Sigma}(\A^{\infty})\),
where \(U^{\prime p}\) is contained in \(G'_{\Sigma}(\A^{\infty,p})\) and \(U'_p\) is a fixed maximal open compact subgroup of \(G'_{\Sigma}(\Q_p)\) (i.e. \(U'\) is hyperspecial at \(p\)). We moreover require that \(U'\) be related to \(U\) as in \cite[\S2.3.1, 2.3.2]{dks}.
An integral model $Y'_{U'}(G'_{\Sigma})_W$ over $W$ for the corresponding unitary Shimura variety is then constructed as a quotient of a $W$-scheme $\widetilde{Y}'_{U'}(G'_{\Sigma})_W$ representing a specific moduli problem of isomorphism classes of abelian varieties equipped with additional data, explained in \cite[\S2.2.2]{dks}. 
By \cite[Lem.~2.3.2]{dks}, the scheme $Y_{U}(G_{\Sigma})_W$ identifies with an open and closed subscheme of $Y'_{U'}(G'_{\Sigma})_W$. We denote by $\widetilde{Y}'_{U'}(G'_{\Sigma})$, $Y'_{U'}(G'_{\Sigma})$ and $Y_{U}(G_{\Sigma})$ the special fibers of $\widetilde{Y}'_{U'}(G'_{\Sigma})_W$, $Y'_{U'}(G'_{\Sigma})_W$ and $Y_{U}(G_{\Sigma})_W$ respectively, living over $\Fpbar$.

\begin{remark}
We say that the auxiliary level structure $U'$ is sufficiently small if it is
sufficiently small in the sense of \cite[Lem.~2.2.1]{dks} and, in addition,
\(\alpha-1\in p\cO_F\) for all \(\alpha \in U'\cap \cO_E^\times\).
The integral models are defined without this additional hypothesis, but we impose
it because it is used in \cite[\S3.1.2]{dks} for the construction of automorphic vector bundles on $Y'_{U'}(G'_{\Sigma})$ by descent. We say that $U$ is sufficiently small if \cite[Lem.~2.3.1]{dks} applies
for some sufficiently small $U'$ and some open compact subgroup
$V_E\subset (\AA_E^\infty)^\times$ that is sufficiently small relative to $U$
in the sense of \cite[\S2.3.1]{dks}.
\end{remark}

\subsubsection{Prime-to-\texorpdfstring{$p$}{p} Hecke morphisms}\label{subsubsec:Hecke-morphisms}
The constructions in \cite[\S2]{dks} also define prime-to-\(p\) Hecke morphisms. More precisely, let \(g \in G'_{\Sigma}(\AA^{\infty,p})\), and let \(U'_1,U'_2 \subset G'_{\Sigma}(\AA^\infty)\) be sufficiently small open compact subgroups, hyperspecial at \(p\), such that
\(
g^{-1}U'_1g \subset U'_2,
\)
where \(g\) is viewed as an element of \(G'_{\Sigma}(\AA^\infty)\) with trivial \(p\)-component. 
Then there are maps
\begin{align*}
\widetilde{\rho}_g &\colon \widetilde{Y}'_{U'_1}(G'_{\Sigma})_W \longrightarrow \widetilde{Y}'_{U'_2}(G'_{\Sigma})_W, \\
\rho_g &\colon Y'_{U'_1}(G'_{\Sigma})_W \longrightarrow Y'_{U'_2}(G'_{\Sigma})_W,
\end{align*}
inducing an action of \(G'_{\Sigma}(\A^{\infty,p})\) on the projective systems $\varprojlim_{U'} \widetilde{Y}'_{U'}(G'_{\Sigma})_W$ and
$\varprojlim_{U'} Y'_{U'}(G'_{\Sigma})_W$.

Similarly, if \(g \in G_{\Sigma}(\A^{\infty,p})\) and \(U_1,U_2 \subset G_{\Sigma}(\A^\infty)\) are sufficiently small open compact subgroups, hyperspecial at \(p\), satisfying \(g^{-1}U_1g \subset U_2\)
then there is a prime-to-$p$ Hecke morphism
\[
\rho_g \colon Y_{U_1}(G_{\Sigma})_W \longrightarrow Y_{U_2}(G_{\Sigma})_W
\] inducing an action of $G_{\Sigma}(\AA^{\infty, p})$ on $\varprojlim_{U} Y_{U}(G_{\Sigma})_W$. Here, $\rho_g$ is obtained from $\tilde{\rho}_g$ via descent and restriction, and on complex points, it is induced by right multiplication by \(g\).

\begin{remark}
    By explicit construction, \(\widetilde \rho_g\) depends only on the
    image of \(g\) in \(U'_1\backslash G'_{\Sigma}(\A^\infty)/U'_2\), and \(\rho_g\)
    depends only on the image of \(g\) in
    \(U_1\backslash G_{\Sigma}(\A^\infty)/U_2\). 
    In particular, if
    \(g \in G_{\Sigma}(\A^{\infty,p})\), \(h \in \cO_{B_{\Sigma}, p}^{\times}\), and
    \(U_1,U_2 \subset G_{\Sigma}(\A^\infty)\) are sufficiently small open compact
    subgroups hyperspecial at \(p\) such that
    \[
        (gh)^{-1}U_1(gh)\subset U_2,
    \]
    then \(g\) and \(gh\) determine the same double coset, and hence the same Hecke
    morphism. We therefore set \(\rho_{gh}:=\rho_g\). We also define $\rho_{U_1 g U_2} := \rho_g$.
\end{remark}
    
\subsection{Hilbert modular scheme}\label{subsec:compare-HMV-construction}

 If \(\Sigma=\varnothing\), write \(B:=B_{\varnothing}\) and \(G:=G_{\varnothing}\).
Fix once and for all an $F$-algebra isomorphism $B \cong M_2(F)$,
and use it to identify \(B\) with \(M_2(F)\). Via this identification, we
regard $G$ as $\operatorname{Res}_{F/\mathbf Q}\GL_2$.
For each \(\tau\in\Omega_\infty\), the
chosen isomorphism
$
B\otimes_{F,\tau}\mathbf R \cong M_2(\mathbf R)
$
is then the one induced by the fixed identification \(B=M_2(F)\).
The reflex field of the corresponding Shimura datum is $\Q$.
Let \(U=U^pU_p\subset \GL_2(\A_F^\infty)\) be a sufficiently small open compact
subgroup with
$U_p=\GL_2(\cO_{F,p}).$
Then \(Y_U(G)\) is the special fiber of the Hilbert modular scheme of level \(U\).

\subsubsection{Alternate constructions}
The construction recalled in \S\ref{subsubsec:int-model} is one out of a few. Another is given in \cite[\S2.1]{dks} via a non-unitary moduli problem,
and the relation between these two constructions is made explicit in
\cite[\S2.3.4]{dks}. A third construction is given in \cite[\S2.2]{DiamondSasaki},
using a moduli problem closely related to that of \cite[\S2.1]{dks}. We briefly explain below the precise relation between these latter two constructions,
and the convention change relating \cite[\S2.1.2]{dks} to
\cite[\S2.2]{diamond2023geometric}.

After shrinking the level subgroups away from $p$ if necessary,
we may assume throughout this subsubsection that they are contained
in $\GL_2(\widehat{\cO}_F)$. Fix \(N\ge 3\), prime to \(p\), such that \(U(N)\subset U\), where
\[
U(N):=\ker\bigl(\GL_2(\widehat{\mathcal O}_F)\to \GL_2(\mathcal O_F/N\mathcal O_F)\bigr).
\]
Let \(J\) be a fractional ideal of \(F\) and let \(
J^{+}:=\{x\in J:\tau(x)>0\text{ for all }\tau\in \Omega_{\infty}\}.
\) Denote by \(Y_{J,N}\) the $W$-scheme representing the moduli problem of \cite[Defn.~2.2.1]{DiamondSasaki}, and by \(\widetilde Y_{U(N)}\) the $W$-scheme representing the moduli problem in \cite[\S2.1.2]{dks} for the level structure given by $U(N)$. We refer the reader to \textit{loc. cit.} for descriptions of the moduli problems.
Let
\[
(A,\iota,\beta,\eta)\in Y_{J,N}(S).
\] 
The pair
$(A,\iota)$ satisfies the condition on $\operatorname{Lie}(A/S)$ appearing
in \cite[\S2.1.2]{dks}, by \cite[Cor.~2.9]{DelignePappas}. Moreover, the level structure
\(
\eta:(\mathcal O_F/N)^2\xrightarrow{\sim}A[N]
\)
is equivalent to the prime-to-\(p\) \(U(N)^p\)-level structure appearing in \cite[\S2.1.2]{dks}.
Thus, $(A, \iota, \eta)$ give three components of the quadruple required to produce a point of \(\widetilde Y_{U(N)}\).  The fourth component is a prime-to-$p$ quasi-polarization $A \to A^{\vee}$, such that $\iota$ is invariant under the associated Rosati involution. We now construct it using \(\beta\), which is an isomorphism of ordered invertible \(\mathcal O_F\)-module sheaves
\[
\beta:J \xrightarrow{\sim} \mathrm{Sym}(A/S),
\]
where \(\mathrm{Sym}(A/S)\) is the \'etale sheaf of symmetric \(\mathcal O_F\)-linear morphisms \(A\to A^{\vee}\), and $\beta$ induces an identification of $J^{+}$ with the subsheaf \(\mathrm{Pol}(A/S)\subset \mathrm{Sym}(A/S)\) whose sections are polarizations.
The induced morphism
\[
\varphi_{\beta}:A\otimes_{\mathcal O_F}J\xrightarrow{\sim}A^{\vee}
\]
is an isomorphism. 

We choose $j \in J^{+}$ such that $j$ generates $J_{(p)}:=J\otimes_{\cO_F} \cO_{F, (p)}$ as a module over $\cO_{F,(p)}$. 
Namely, if \(j_0\) is any generator of \(J_{(p)}\), then by weak approximation there exists \(u\in \mathcal O_{F,(p)}^\times\) such that \(\tau(uj_0)>0\) for all \(\tau\in\Omega_\infty\); choosing \(n\in \Z_{>0}\), prime to \(p\), with \(nuj_0\in J\), we may take \(j:=nuj_0\).

 Thus, $\beta(j)$ is a polarization.
We claim that it has degree prime to \(p\).
Indeed, letting
\[
m_{j}:A\longrightarrow A\otimes_{\mathcal O_F}J,\qquad a\longmapsto a\otimes j,
\]
we have
\(
\beta(j)=\varphi_{\beta}\circ m_{j}.
\)
Since \(\varphi_{\beta}\) is an isomorphism, it is enough to prove that \(m_{j}\) has degree prime to \(p\). Equivalently, it is enough to show that the induced morphism on \(p\)-divisible groups
is an isomorphism. But this is immediate since multiplication by $j$ induces an isomorphism $\cO_{F, (p)} \xrightarrow{\sim} J_{(p)}$.

Since $\beta(j)$ is $\mathcal O_F$-linear, its associated Rosati
involution fixes $\iota$. We thus obtain a morphism
\[
f_j : Y_{J,N}\longrightarrow \widetilde Y_{U(N)},
\]
whose composite with the quotient map to $Y_U(G)_W$
is independent of $j$, since changing $j$ multiplies
$\beta(j)$ by an element of $\mathcal O_{F,(p),+}^{\times}$.
Choose fixed representatives $\{J_k\}_k$ of the strict ideal class group
$(\A_F^\infty)^\times/F_+^\times\widehat{\mathcal O}_F^\times$ and for each $k$, a totally positive
generator $j_k\in J_k^+$ of $(J_{k})_{(p)}$. One readily checks that there exists a commutative  diagram
\begin{center}
\begin{tikzcd}
    \sqcup_{k} Y_{J_k, N} \arrow[rr, "\sqcup f_{j_{k}}"] \arrow[two heads]{dr} && \widetilde{Y}_{U(N)} \arrow[two heads]{dl}\\
    &Y_{U}(G)_W 
\end{tikzcd}
\end{center} where the right diagonal arrow is the quotient map described in
\cite[\S2.1.3]{dks}, and the left diagonal arrow is the quotient map
described in \cite[\S2.5]{DiamondSasaki} followed by an isomorphism
induced on quotients by $\sqcup_k f_{j_k}$.
Finally, the moduli problem in \cite[\S2.1.2]{dks} is isomorphic to that in \cite[\S2.2]{diamond2023geometric} via $A\mapsto \mathfrak d^{-1}\otimes_{\cO_F}A$,
with the induced $\cO_F$-action, quasi-polarization, and level structure. Since
$p$ is unramified in $F$, the Pappas--Rapoport filtration datum is automatic.

We now explain the compatibility with prime-to-$p$ Hecke morphisms. Let $g\in G(\A^{\infty})$ such that the component at $p$ is in  $\GL_2(\cO_{F, p})$. Let $U_1, U_2 \subset G(\AA^{\infty})$ be a pair of sufficiently small open compact subgroups, hyperspecial at $p$, such that $g^{-1}U_1g\subset U_2$. Choose
\(N_1,N_2\ge 3\) integers prime to \(p\) such that $U(N_1) \subset U_1$ and $U(N_2) \subset U_2$.
To define the finite-level Hecke morphism in \cite[\S4.1]{DiamondSasaki}, one chooses
\(\alpha\in \cO_F\) with \(\alpha\in \cO_{F,(p)}^\times\), \(\alpha g\in M_2(\widehat{\cO}_F)\), and
\[
(\alpha g)^{-1}N_1/N_2\in M_2(\widehat{\cO}_F);
\] the latter can be arranged by enlarging $N_1$ if necessary, which does not alter the descended Hecke morphism to $Y_{U}(G)_W$. 
If \((A_1,\iota_1,\beta_1,\eta_1)\) is the universal point of $Y_{J_1, N_1}$, let
\[
C=(\cO_F/N_1)^2\cdot (\alpha g)^{-1}N_1 \subset (\cO_F/N_1)^2,
\]
and set \(A_2=A_1/\eta_1(C)\). This gives a prime-to-\(p\) isogeny
\[\pi:A_1\to A_2\]
and an induced level \(N_2\)-structure and $\cO_F$-action on \(A_2\).
If $I \subset \cO_F$ is the ideal $\cO_F \cap \det(\alpha g) \widehat{\cO}_F$,
then \cite[\S4.1]{DiamondSasaki} shows that the map 
$\Sym(A_2/S) \to \Sym(A_1/S)$ induced by $\pi$ yields an isomorphism
\(I J_1 \xrightarrow{\sim} \Sym(A_2/S),
\)
compatibly with the positive cones. Choosing \(J_2\) to be the fixed representative of the
strict ideal class of \(I J_1\), and \(b\in F^\times_+\) such that \(bJ_2=I J_1\), one obtains a
\(J_2\)-polarization \(\beta_2\) on \(A_2\). Thus the Hecke morphism on the \cite{DiamondSasaki}
side sends \(Y_{J_1,N_1}\) to \(Y_{J_2,N_2}\).

On the \cite{dks} side, the finite-level morphism
\[
\widetilde Y_{U(N_1)} \longrightarrow \widetilde Y_{U(N_2)}
\]
is defined from the prime-to-$p$ quasi-isogeny \(\pi \circ \iota_1(\alpha)^{-1}\), by transporting the prime-to-\(p\)
quasi-polarization and the prime-to-\(p\) level structure.

To compare the two constructions, choose \(j'_1\in J_1^+\) generating \(J_{1,(p)}\), and
\(d\in I\cap F^\times_+\) generating \(I_{(p)}\) as \(\cO_{F,(p)}\)-modules. Since \(d\in \cO_{F,(p)}^\times\), $j_1 := d j'_1 \in J_1^{+}$ is another generator of \(J_{1,(p)}\).
Setting
\[
j_2=\alpha^{2} b^{-1}j_1\in J_2^+,
\]
the polarization \(\beta_2(j_2)\) on \(A_2\) pulls back along \(\pi \circ \iota_1(\alpha)^{-1}\) to \(\beta_1(j_1)\). 
Hence the comparison morphisms
\[
f_{j_1}:Y_{J_1,N_1}\to \widetilde Y_{U(N_1)},
\qquad
f_{j_2}:Y_{J_2,N_2}\to \widetilde Y_{U(N_2)}
\]
intertwine the Hecke morphisms defined by \(g\). Thus, the induced Hecke
morphisms on \(Y_U(G)\) defined via descent from the two sides agree. Moreover, the Hecke morphism induced by $g$ in \cite[\S2.2]{diamond2023geometric} is compatible with the one in
\cite{dks}, since the $\mathfrak d^{-1}$-twist commutes with the defining
prime-to-$p$ quasi-isogeny.

\subsection{Automorphic vector bundles}\label{subsec:aut-vb}
For each prime $v\mid p$ of $F$, fix a prime $\widetilde v$ of the
auxiliary CM extension $E$ above $v$. Put
\[
\widetilde{\Omega}
= \Hom(E,\C) \cong \Hom(E,\Qpbar) \cong \Hom(\cO_E,\Fpbar).
\]
For $\tau\in\Omega$ inducing $v$, let $\tilde\tau\in\widetilde\Omega$
be the unique lift of $\tau$ inducing $\widetilde v$.
Since $\sigma^{-1}\tilde\tau$ extends $\sigma^{-1}\tau$ and still
induces $\widetilde v$, we have
$\sigma^{-1}\tilde\tau=\widetilde{\sigma^{-1}\tau}$.
Here, the action of the Frobenius $\sigma$ on $\widetilde{\Omega}$ is in the same way as on $\Omega$. We impose no compatibility between these chosen lifts and the subset $\widetilde{\Sigma}$. Letting $c$ denote the nontrivial element of $\Gal(E/F)$, we write
$\widetilde v^c=c(\widetilde v)$ for the other prime of $E$ above $v$
and, for each $\kappa\in\widetilde\Omega$, write
$\kappa^c=\kappa\circ c$ for the other lift of $\kappa|_F$ to $E$.

Using these choices, together with the auxiliary data defining the unitary Shimura variety and some further choices that we suppress, we follow \cite[\S3.1.3]{dks} in associating to each $\tau \in \Omega$ vector bundles $\omega_{\tau}$, $\cV_{\tau}$, and $v_{\tau}$ on $Y_U(G_\Sigma)$, fitting into a short exact sequence
\begin{align}\label{eqn:Hodge-to-dR-quat}
0 \to \omega_{\tau} \to \cV_{\tau} \to v_{\tau} \to 0.
\end{align}
Here $\cV_{\tau}$ has rank $2$, while $\omega_{\tau}$ has rank
$$
\operatorname{rank}\,\omega_{\tau} =
\begin{cases}
1, & \tau \notin \Sigma,\\
0, & \tau \in \Sigma \text{ and } \widetilde{\tau} \in \widetilde{\Sigma},\\
2, & \tau \in \Sigma \text{ and } \widetilde{\tau}^c \in \widetilde{\Sigma}.
\end{cases}
$$
We write $\delta_{\tau} := \det \cV_{\tau}$.
\begin{defn}
    For \(k,l \in \mathbf Z^{\Omega}\), define
\[
\cL^{k,l}:=
\left(\otimes_{\tau\in\Omega\smallsetminus\Sigma}\delta_{\tau}^{l_{\tau}} \omega_{\tau}^{\,k_{\tau}}\right)
\otimes
\left(\otimes_{\tau\in\Sigma}\delta_{\tau}^{l_{\tau}+1} \Sym^{k_{\tau}-2}\cV_{\tau}\right)
\]
on \(Y_U(G_{\Sigma})\), with the convention that \(\cL^{k,l}=0\) if \(k_\tau<2\) for some
\(\tau\in\Sigma\).
\end{defn}

\subsubsection{Construction of the automorphic vector bundles} We briefly summarize the construction in \cite[\S3.1.3]{dks}.
Let
\[
s \colon \cA \to \widetilde{Y}'_{U'}(G'_{\Sigma})
\]
denote the universal abelian scheme, and put $S=\widetilde{Y}'_{U'}(G'_{\Sigma})$. 
The universal abelian scheme $\cA$ is equipped with a left action of a maximal order $\cO_D$ in the central simple algebra $D = B_{\Sigma} \otimes_{F} E$ over $E$, chosen so that $\cO_D \otimes \Zp = \cO_{B_{\Sigma}, p} \otimes_{\cO_F} \cO_E$. So, the exact sequence induced by the Hodge-to-de Rham spectral sequence, 
\begin{align}\label{eqn:hodge-to-dR}
0 \to s_{*}\Omega^{1}_{\cA/\widetilde{Y}'_{U'}(G'_{\Sigma})} \to \cH^{1}_{\mathrm{dR}}(\cA/\widetilde{Y}'_{U'}(G'_{\Sigma})) \to R^{1}s_{*}\cO_{\cA} \to 0,
\end{align}
is equivariant for the natural right action by $\cO_D$. Fixing an isomorphism $M_2(\cO_{F, p}) \cong \cO_{B_{\Sigma}, p}$, we obtain an extension to an isomorphism $M_2(\cO_{E, p}) \cong \cO_{D} \otimes \Zp$. The image of the matrix $\begin{psmallmatrix}
    1 & 0 \\
    0 & 0
\end{psmallmatrix}$ under this isomorphism gives an idempotent in $\cO_{D} \otimes \cO_S$, commuting with $\cO_E \otimes \cO_S$ in the center.
 It cuts out the following $\cO_E \otimes \cO_S$-equivariant short exact sequence from (\ref{eqn:hodge-to-dR}): \[
0 \to (s_{*}\Omega^{1}_{\cA/\widetilde{Y}'_{U'}(G'_{\Sigma})})^{\circ} \to \cH^{1}_{\mathrm{dR}}(\cA/\widetilde{Y}'_{U'}(G'_{\Sigma}))^{\circ} \to (R^{1}s_{*}\cO_{\cA})^{\circ} \to 0.
\] 
Using the decomposition
\[
\cO_E \otimes_{\Z} \cO_S \cong \prod_{\kappa:\cO_E\to \Fpbar} \cO_S \quad \text{ via } \quad x \otimes y \mapsto (\kappa(x)y)_{\kappa},
\]
we observe that each $\kappa \in \widetilde{\Omega}$ determines an idempotent in $\cO_E \otimes \cO_S$. Multiplication by this idempotent yields the summands $\widetilde{\omega}_{\kappa}$, $\widetilde{\cV}_{\kappa}$ and $\widetilde{v}_{\kappa}$ of 
\begin{center}
$(s_{*}\Omega^{1}_{\cA/\widetilde{Y}'_{U'}(G'_{\Sigma})})^{\circ}$, $\cH^{1}_{\mathrm{dR}}(\cA/\widetilde{Y}'_{U'}(G'_{\Sigma}))^{\circ}$ and $(R^{1}s_{*}\cO_{\cA})^{\circ}$, \end{center} respectively. Thus, we obtain the exact sequence called the reduced \emph{Hodge filtration}:
\begin{align}\label{eqn:idempotent-H-to-dR}
0 \to \widetilde{\omega}_{\kappa} \to \widetilde{\cV}_{\kappa} \to \widetilde{v}_{\kappa} \to 0.
\end{align}
Here, $\operatorname{rank}\; \widetilde{\cV}_{\kappa} = 2$ while
\[
\operatorname{rank}\;\widetilde{\omega}_{\kappa} =
\begin{cases}
1, & \kappa|_F \notin \Sigma,\\
0, & \kappa \in \widetilde{\Sigma},\\
2, & \kappa^c \in \widetilde{\Sigma}.
\end{cases}
\]
Setting $\kappa = \tilde{\tau}$, we obtain the exact sequence (\ref{eqn:Hodge-to-dR-quat}) from (\ref{eqn:idempotent-H-to-dR}) by descending to $Y'_{U'}(G'_{\Sigma})$ and restricting to the open and closed subscheme $Y_U(G_{\Sigma})$.

To simplify notation, we will suppress the level and the set \(\Sigma\), and use
the same symbols
\(\widetilde{\omega}_{\kappa}, \widetilde{\cV}_{\kappa}, \widetilde{v}_{\kappa}\)
(and similarly \(\omega_{\tau}, \cV_{\tau}, v_{\tau}, \delta_{\tau}, \cL^{k, l}\))
for the corresponding bundles on the various Shimura varieties under consideration;
the precise meaning will always be clear from the context.

\subsubsection{Prime-to-\texorpdfstring{$p$}{p} Hecke action on automorphic vector bundles}
\label{subsubsec:Hecke-action}
For $g\in G'_\Sigma(\A^{\infty,p})$ and levels $U'_1,U'_2$
as in \S\ref{subsubsec:Hecke-morphisms}, write
\[
\widetilde\rho_g\colon \widetilde Y'_{U'_1}(G'_\Sigma)
\longrightarrow \widetilde Y'_{U'_2}(G'_\Sigma)
\]
for the induced Hecke morphism on the special fibers.
Let $\cA_i$ denote the universal abelian scheme over
$\widetilde Y'_{U'_i}(G'_\Sigma)$ for $i=1,2$.
The definition of $\widetilde\rho_g$ entails the construction of an $\cO_D$-linear
prime-to-$p$ quasi-isogeny
\[
\phi_g\colon \cA_1\to\widetilde\rho_g^*\cA_2.
\]
Pullback along \(\phi_g\) induces an
$\smash{\cO_D\otimes\cO_{\widetilde{Y}'_{U'_1}(G'_{\Sigma})}}$-equivariant isomorphism
\[
\widetilde{\rho}_g^*
\cH^1_{\mathrm{dR}}(\cA_2/\widetilde{Y}'_{U'_2}(G'_{\Sigma}))
\xrightarrow{\sim}
\cH^1_{\mathrm{dR}}(\cA_1/\widetilde{Y}'_{U'_1}(G'_{\Sigma})),
\]
compatible with the Hodge filtration.
Hence, for each \(\kappa\in\widetilde{\Omega}\), we obtain isomorphisms
\[
\widetilde{\rho}_g^*\widetilde{\cV}_{\kappa} \xrightarrow{\sim} \widetilde{\cV}_{\kappa},
\qquad
\widetilde{\rho}_g^*\widetilde{\omega}_{\kappa} \xrightarrow{\sim} \widetilde{\omega}_{\kappa},
\qquad
\widetilde{\rho}_g^*\widetilde{v}_{\kappa} \xrightarrow{\sim} \widetilde{v}_{\kappa},
\]
compatible with composition of prime-to-$p$ Hecke morphisms.

For $g\in G_\Sigma(\A^{\infty,p})$ and levels $U_1,U_2$
as in \S\ref{subsubsec:Hecke-morphisms}, write
$\rho_g\colon Y_{U_1}(G_\Sigma)\to Y_{U_2}(G_\Sigma)$
for the induced Hecke morphism on the special fibers.
By descent and restriction, we obtain isomorphisms
\[
\rho_g^*\cV_{\tau} \xrightarrow{\sim} \cV_{\tau},\qquad
\rho_g^*\omega_{\tau} \xrightarrow{\sim} \omega_{\tau},\qquad
\rho_g^*v_{\tau} \xrightarrow{\sim} v_{\tau},
\]
for every \(\tau\in\Omega\), and hence an isomorphism
\(\rho_g^*\cL^{k,l}\xrightarrow{\sim}\cL^{k,l}.\)
We define
\begin{align}\label{eqn:Hecke-action}
[U_1gU_2]\colon H^i(Y_{U_2}(G_{\Sigma}),\cL^{k,l})
\longrightarrow H^i(Y_{U_1}(G_{\Sigma}),\cL^{k,l})
\end{align}
to be $\left\lVert\det g\right\rVert$ times the composite
\[
H^i(Y_{U_2}(G_{\Sigma}),\cL^{k,l})
\longrightarrow H^i(Y_{U_1}(G_{\Sigma}),\rho_g^*\cL^{k,l})
\xrightarrow{\sim} H^i(Y_{U_1}(G_{\Sigma}),\cL^{k,l}),
\]
where the first arrow is induced by pullback and the second by the isomorphism described above. Here $\left\lVert\cdot\right\rVert$ denotes the finite idelic
norm, normalized by
$\left\lVert x \right\rVert=\prod_v\mathrm{Nm}_{F/\Q}(v)^{-\mathrm{ord}_v(x_v)}$
for $x=(x_v)_v\in(\A_{F}^{\infty})^\times$.
These maps are compatible with composition:
if \(g_1^{-1}U_1g_1 \subset U_2\) and \(g_2^{-1}U_2g_2 \subset U_3\), then
\[
[U_1g_1U_2]\circ[U_2g_2U_3]=[U_1g_1g_2U_3].
\]

Now suppose that $U_1 \subset U_2$. Pullback along the natural finite \'etale morphism
$Y_{U_1}(G_{\Sigma}) \to Y_{U_2}(G_{\Sigma})$ induces an injective map
$$H^0(Y_{U_2}(G_{\Sigma}), \cL^{k,l}) \hookrightarrow H^0(Y_{U_1}(G_{\Sigma}), \cL^{k,l}).$$
With these as transition maps, we define
$$
H^0(\Sigma,\cL^{k,l}) := \varinjlim_U H^0(Y_U(G_{\Sigma}),\cL^{k,l}),
$$
where the direct limit runs over all sufficiently small open compact subgroups
$U \subset G_{\Sigma}(\A^\infty)$ that are hyperspecial at $p$. By compatibility with composition, the operators in \eqref{eqn:Hecke-action}
induce an action of $G_{\Sigma}(\A^{\infty,p})$ on $H^0(\Sigma,\cL^{k,l})$, and
\'etale descent identifies $H^0(Y_U(G_{\Sigma}),\cL^{k,l}) = H^0(\Sigma,\cL^{k,l})^U$.

For arbitrary sufficiently small open compact subgroups
$U_1,U_2 \subset G_{\Sigma}(\A^\infty)$, hyperspecial at $p$, and
$g \in G_{\Sigma}(\A^{\infty,p})$, we define the Hecke operator
$$
[U_1 g U_2] \colon H^0(\Sigma,\cL^{k,l})^{U_2}
\longrightarrow H^0(\Sigma,\cL^{k,l})^{U_1}
$$
by $[U_1 g U_2]f := \sum_i g_i f$, where $U_1 g U_2 = \bigsqcup_i g_i U_2$.
This agrees with the definition in \eqref{eqn:Hecke-action} whenever
$g^{-1}U_1g \subset U_2$.

For each $\Sigma \subset \Omega_{\infty}$, fix an identification
\begin{align}\label{eqn:quaternion-adelic-isom}
    \xi_{\Sigma} \colon B_{\Sigma}\otimes \A_F^{\infty} \cong M_2(\A_F^{\infty}),
\end{align}
taking $\xi_{\varnothing}$ to be the identity. We choose the component of $\xi_\Sigma$ at $p$ to extend
the inverse of the $\cO_{F,p}$-algebra isomorphism
$M_2(\cO_{F,p})\cong\cO_{B_\Sigma,p}$ fixed above. Fix a sufficiently
small open compact subgroup $U \subset G_{\Sigma}(\A^\infty)$, hyperspecial at $p$, and let
$Q$ be a finite set of primes containing all $v | p $ and all $v$
such that $\GL_2(\cO_{F, v}) \not \subset \xi_{\Sigma}(U)$.
For each $v \not\in Q$, choose a uniformizer $\varpi_v$ of $\cO_{F,v}$, and define endomorphisms
of $H^0(Y_U(G_{\Sigma}),\cL^{k,l})$ by
$$
T_v := \left[U \; \xi_{\Sigma}^{-1}\left(\begin{pmatrix} 1 & 0 \\ 0 & \varpi_v \end{pmatrix}\right) \; U\right],
\qquad
S_v := \left[U \; \xi_{\Sigma}^{-1} \left(\begin{pmatrix} \varpi_v & 0 \\ 0 & \varpi_v \end{pmatrix} \right) \; U\right].
$$
These operators are independent of the choice of $\varpi_v$, and they commute with each other.

\begin{definition}
Let $\bT^{\mathrm{univ}}_Q$ denote the commutative $W$-algebra generated by symbols $t_v$ and $s_v$, indexed by finite places $v \notin Q$. It acts on $H^{0}(Y_{U}(G_{\Sigma}), \cL^{k,l})$ through the $W$-algebra homomorphism
$$
\bT^{\mathrm{univ}}_Q \to
\End_{\Fpbar}\left(H^{0}(Y_{U}(G_{\Sigma}), \cL^{k,l})\right)
$$
sending $t_v$ to $f \mapsto T_v f$ and $s_v$ to $f \mapsto S_v f$.
\end{definition}

\begin{remark}\label{rmk:Hecke-normalization}
When $\Sigma=\varnothing$, the morphisms $[U_1 g U_2]$ defined above agree with the morphisms of \cite[\S4.2]{DiamondSasaki}, since both are induced by the same prime-to-$p$ quasi-isogenies of abelian schemes,
%, up to a normalizing scalar. 
by \S\ref{subsec:compare-HMV-construction} and \cite[\S2.3.4]{dks}. 
%Thus, if $[U_1 g U_2]^{\mathrm{DS}}$ denotes the morphism denoted $[U_1 g U_2]$ in \cite{DiamondSasaki}, then
% \[
% [U_1 g U_2]^{\mathrm{DS}}=\mathrm{Nm}_{F/\mathbf{Q}}(\det g)^{-1}[U_1 g U_2].
% \]
% The normalization convention we adopt here is the same as that in \cite[\S3.2]{DSr}.
\end{remark}

\subsection{Goren--Oort strata}\label{subsec:GO-strata}

For a scheme $S$ in characteristic $p$ and an $S$-scheme $X$, write $X^{(p)}$ for the pullback of $X$ along the absolute Frobenius of $S$. Similarly, if $\cF$ is a sheaf on $S$, write $\cF^{(p)}$ for its pullback along the absolute Frobenius. The Verschiebung map $V_{\cA}: \cA^{(p)} \to \cA$ on the universal abelian scheme $\cA$ over $\widetilde{Y}'_{U'}(G'_{\Sigma})$ induces, via pullback, a map 
$$ \cH^{1}_{\mathrm{dR}}(\cA/\widetilde{Y}'_{U'}(G'_{\Sigma}))_{\kappa} \to \cH^{1}_{\mathrm{dR}}(\cA^{(p)}/\widetilde{Y}'_{U'}(G'_{\Sigma}))_{\kappa} \cong \cH^{1}_{\mathrm{dR}}(\cA/\widetilde{Y}'_{U'}(G'_{\Sigma}))_{\sigma^{-1}\kappa}^{(p)}.$$
This restricts to a map $\widetilde{\mathrm{Ha}}_{\kappa}: \widetilde{\omega}_{\kappa} \to \widetilde{\omega}^{(p)}_{ \sigma^{-1}\kappa}.$ If $\tau, \sigma^{-1}\tau \not\in \Sigma$, we obtain from $\widetilde{\mathrm{Ha}}_{\widetilde{\tau}}$, via descent and restriction, the \emph{partial Hasse invariant} at $\tau$:
$$\mathrm{Ha}_{\tau} \in H^{0}(Y_{U}(G_{\Sigma}), \omega_{\tau}^{-1} \otimes \omega^{\otimes p}_{\sigma^{-1}\tau}).$$
There is a more general definition when $\tau\notin\Sigma$ but $\sigma^{-1}\tau\in\Sigma$; we omit it since it will not be needed for our purposes.

For the remainder of this section, assume that
$\Omega_v\smallsetminus\Sigma\ne\varnothing$ for every $v\mid p$,
and fix $$J\subset\Omega\smallsetminus\Sigma\: \text{ such that } \: \sigma^{-1}J\subset\Omega\smallsetminus (\Sigma \cup J).$$ Let $\widetilde{Y}'_J \subset \widetilde{Y}'_{U'}(G'_{\Sigma})$ be the scheme-theoretic intersection of the vanishing loci of $\widetilde{\mathrm{Ha}}_{\widetilde{\tau}}$ for $\tau\in J$. It descends to a closed subscheme $Y'_J$ of $Y'_{U'}(G'_{\Sigma})$, whose restriction to $Y_U(G_{\Sigma})$ is the closed subscheme $Y_J$ cut out by the sections $\mathrm{Ha}_{\tau}$ for $\tau\in J$. These are the \emph{Goren--Oort strata}. The prime-to-$p$ Hecke correspondences preserve these strata, and hence induce correspondences on $\widetilde{Y}'_J$, $Y'_J$, and $Y_J$; see \cite[\S\S3.2.2, 3.3]{micolet}.

Following \cite[\S6.3.3]{micolet}, we define subsets $\Sigma_{IJ}$ and $\widetilde{\Sigma}_{IJ}$ of archimedean places of $F$ and $E$ respectively as follows:
\begin{align*}
    &\Sigma_{IJ} = J \cup \sigma^{-1} J \cup \Sigma \\
    &\widetilde{\Sigma}_{IJ} = \{\tilde{\tau}^{c} | \tau \in J\} \cup \{\sigma^{-1}\tilde{\tau} | \tau \in J\} \cup  \widetilde{\Sigma}
\end{align*}
(For our application, the set denoted $I$ in \emph{loc. cit.} equals $\Omega \smallsetminus \Sigma$.) 
Put $B_{IJ}=B_{\Sigma_{IJ}}$ and $G_{IJ}=G_{\Sigma_{IJ}}$. Define the $\A_F^\infty$-algebra isomorphism
\begin{equation}\label{eqn:xi-isom}
\xi_{\Sigma,J}:=\xi_\Sigma^{-1}\circ\xi_{\Sigma_{IJ}}
\colon B_{IJ}\otimes_F\A_F^\infty
\xrightarrow{\sim} B_\Sigma\otimes_F\A_F^\infty,
\end{equation}
and put $U_{IJ}:=\xi_{\Sigma,J}^{-1}(U)$. 

The construction in \S\ref{subsubsec:int-model}, applied to
$B_{IJ}$, $E/F$, and $\widetilde{\Sigma}_{IJ}$, gives a
unitary Shimura datum $(G'_{IJ},[h'_{IJ}])$.
Let $U'_{IJ}\subset G'_{IJ}(\A^\infty)$ be the inverse
image of $U'$ under the isomorphism
$G'_{IJ}(\A^\infty)\cong G'_\Sigma(\A^\infty)$
induced by $\xi_{\Sigma,J}$.
Following \cite[\S6.3.3]{micolet}, we choose the auxiliary
data for the integral models associated to $G'_{IJ}$
compatibly with $\xi_{\Sigma,J}$ and the data already
fixed for the integral models associated to $G'_\Sigma$.
As outlined in \S\ref{subsubsec:int-model}, these data give rise to Shimura varieties over \(\overline{\F}_p\),
\[
\widetilde{Y}'_{U'_{IJ}}(G'_{IJ}), \qquad
Y'_{U'_{IJ}}(G'_{IJ}), \qquad
Y_{U_{IJ}}(G_{IJ}).
\]

\begin{theorem}\label{thm:GO-strata-unitary}
    There exists a prime-to-$p$ Hecke-equivariant isomorphism 
    $$\widetilde{\Psi}'_{IJ}: \widetilde{Y}'_J \xrightarrow{\sim} \prod_{\tau \in J} \PP^{1}_{\widetilde{Y}'_{U'_{IJ}}(G'_{IJ})} (\widetilde{\cV}_{\sigma^{-1}\tilde{\tau}}).$$
\end{theorem}
\begin{proof}
The source of the morphism in \cite[\S6.3.3, (16)]{micolet}
carries a universal isogeny $\cB_1\to\cB_2$ of $p$-power degree
\cite[\S4.2.1]{micolet}.
The morphism that forgets $\cB_2$ and the isogeny induces an
isomorphism from this source to $\widetilde Y'_J$
\cite[proof of Prop.~5.18]{micolet}, which is prime-to-$p$ Hecke-equivariant by construction
\cite[\S2.2.4 (p.~22) and \S4.2.3 just before Prop.~4.9]{micolet}.
Its inverse pulls back $\cB_1\to\cB_2$ to the restriction to
$\widetilde Y'_J$ of the \emph{essential Frobenius isogeny} at $(p)$
on $\cA$ \cite[\S\S5.3.1--5.3.2]{micolet}.
Composing this inverse with the isomorphism of \cite[Thm.~6.7]{micolet}
gives the isomorphism in the statement of the theorem. It remains to verify the prime-to-$p$ Hecke-equivariance of
the morphism in \cite[\S6.3.3, (16)]{micolet}.
We begin by recalling its construction in our setting.

Let $H\subset\cB_1$ be the $\cO_D$-stable finite flat subgroup
constructed in \cite[Lem.~5.10, \S6.3.1 and Rem.~6.8]{micolet}
from the kernel of $\cB_1\to\cB_2$ and the polarization of $\cB_1$. We have maps
\[
\cB_1 \xrightarrow{\pi_1} \cB_1/H
\xlongleftarrow{\iota}
(\cB_1/H)\otimes_{\cO_E}\Bigl(\prod_{v\mid p}\widetilde v^c\Bigr),
\]
where $\pi_1$ is the quotient map and $\iota$ is induced
by the inclusion $\prod_{v\mid p}\widetilde v^c\hookrightarrow\cO_E$.
By \cite[\S6.3.1, (14)]{micolet}, the abelian scheme on the right
also identifies with a quotient of $\cB_2\otimes(p)$.
With the additional structure constructed in
\cite[\S\S6.3.1, 6.3.3]{micolet}, including the $U'_{IJ}$-level
structure induced from the $U'$-level
structure on $\cB_2$, the abelian scheme on the right defines the morphism
$\widetilde Y'_J\to\widetilde Y'_{U'_{IJ}}(G'_{IJ})$. 

We next describe the maps to the projective-bundle factors
in the target of $\widetilde\Psi'_{IJ}$. Since $\prod_{v\mid p}\widetilde v^c$ is prime to each
$\widetilde v$, $\iota^*$ induces an isomorphism on the
$\tilde\tau$-summand of $H^1_{\mathrm{dR}}$ for every $\tau\in\Omega$.
Using the identification in \cite[\S6.3.3]{micolet} between
the summands of de Rham cohomology cut out by the matrix
idempotents for $\Sigma_{IJ}$ and $\Sigma$, the composite
$\pi_1^*(\iota^*)^{-1}$ induces a map $c_\tau$ from the pullback
of $\widetilde{\cV}_{\tilde\tau}$ along
$\widetilde Y'_J\to\widetilde Y'_{U'_{IJ}}(G'_{IJ})$
to $\smash{\widetilde{\cV}_{\tilde\tau}|_{\widetilde Y'_J}}$. 

Fix $\tau\in J$. Since $\sigma^{-1}\tau\notin J$, $c_{\sigma^{-1}\tau}$ is an
isomorphism by \cite[Cor.~6.5, third bullet]{micolet}. Since
$\sigma^{-1}\tau\notin\Sigma$, $\widetilde v_{\sigma^{-1}\tilde\tau}$
is a line bundle. Let $\operatorname{pr}_\tau$ denote the projection
onto the $\tau$-factor in the target of $\widetilde\Psi'_{IJ}$.
By \cite[\S6.3.3]{micolet}, the quotient defining
$\operatorname{pr}_\tau\circ\widetilde\Psi'_{IJ}$ is the composite
of $c_{\sigma^{-1}\tau}$ with the surjection
\[
\widetilde{\cV}_{\sigma^{-1}\tilde\tau}|_{\widetilde Y'_J}
\twoheadrightarrow
\widetilde v_{\sigma^{-1}\tilde\tau}|_{\widetilde Y'_J}
\]
obtained by restricting \eqref{eqn:idempotent-H-to-dR} to
$\widetilde Y'_J$. Thus, for the tautological quotient line bundle
$\cO(1)$ on this factor, we have a canonical identification
\begin{equation}\label{eqn:pullback-O1}
(\operatorname{pr}_\tau\circ\widetilde\Psi'_{IJ})^*\cO(1)
\cong \widetilde v_{\sigma^{-1}\tilde\tau}|_{\widetilde Y'_J}.
\end{equation}

Now, let $\widetilde\rho_g$ be a prime-to-$p$ Hecke morphism from
level $U'_1$ to level $U'_2$. For the rest of the proof, we use a superscript $(i)$ to denote
the data $\cB_j$, $H$, $\pi_1$, $\iota$, and $c_\tau$
at level $U'_i$.
Applying the construction of $\widetilde\rho_g$ in \cite[\S2.2.4]{micolet}
to $\cB_1$ and $\cB_2$ gives the commutative right-hand square below,
whose vertical arrows are prime-to-$p$ quasi-isogenies, top arrow is the universal isogeny at level $U'_1$, and the bottom
arrow is the pullback along $\widetilde\rho_g$ of the universal isogeny
at level $U'_2$.
\begin{center}
\begin{tikzcd}[column sep=small]
(\cB_1^{(1)}/H^{(1)})\otimes_{\cO_E}
  \bigl(\prod_{v\mid p}\widetilde v^c\bigr)
  \arrow[r,"\iota^{(1)}"] \arrow[d,"\bar q\otimes 1"'] &[1.5em]
\cB_1^{(1)}/H^{(1)} \arrow[d,"\bar q"] &[1.5em]
\cB_1^{(1)} \arrow[l,"\pi_1^{(1)}"'] \arrow[r] \arrow[d,"q"] &
\cB_2^{(1)} \arrow[d] \\
\widetilde\rho_g^*\Bigl(
  (\cB_1^{(2)}/H^{(2)})\otimes_{\cO_E}
  \bigl(\prod_{v\mid p}\widetilde v^c\bigr)\Bigr)
  \arrow[r,"\widetilde\rho_g^*(\iota^{(2)})"'] &
\widetilde\rho_g^*(\cB_1^{(2)}/H^{(2)}) &
\widetilde\rho_g^*\cB_1^{(2)}
  \arrow[l,"\widetilde\rho_g^*(\pi_1^{(2)})"] \arrow[r] &
\widetilde\rho_g^*\cB_2^{(2)} .
\end{tikzcd}
\end{center}
The vertical quasi-isogenies in the right-hand square are
$\cO_D$-linear and preserve the polarization pairings on $p$-power
torsion \cite[\S2.2.4]{micolet}. Thus $q$ carries $H^{(1)}$ onto
$\widetilde\rho_g^*H^{(2)}$ and induces the quasi-isogeny $\bar q$
making the middle square commute. The left-hand square commutes by
functoriality of the Serre tensor construction and its compatibility
with base change. By construction of $\widetilde\rho_g$, the rightmost vertical
arrow, tensored with $(p)$, induces $\bar q\otimes1$ on the
quotients identified with the leftmost terms. Thus $\bar q\otimes1$ defines the corresponding Hecke morphism
for $G'_{IJ}$, and the map
$\widetilde Y'_J\to\widetilde Y'_{U'_{IJ}}(G'_{IJ})$
is prime-to-$p$ Hecke-equivariant.
The maps $c_\tau$ are compatible with these Hecke morphisms:
by $\cO_D$-linearity and the commutativity of the left and
middle squares, we obtain
\begin{equation}\label{eqn:c-tau-hecke}
c_\tau^{(1)}\circ(\bar q\otimes1)^*
  =q^*\circ\widetilde\rho_g^*(c_\tau^{(2)}).
\end{equation}

For $\tau\in J$, the isomorphism
$q^*\colon\widetilde\rho_g^*\widetilde{\cV}_{\sigma^{-1}\tilde\tau}
\xrightarrow{\sim}\widetilde{\cV}_{\sigma^{-1}\tilde\tau}$
induces
$\widetilde\rho_g^*\widetilde v_{\sigma^{-1}\tilde\tau}
\xrightarrow{\sim}\widetilde v_{\sigma^{-1}\tilde\tau}$
on the quotients in \eqref{eqn:idempotent-H-to-dR}.
Together with \eqref{eqn:c-tau-hecke},
this proves the prime-to-$p$ Hecke-equivariance of
$\operatorname{pr}_\tau\circ\widetilde\Psi'_{IJ}$.
Hence $\widetilde\Psi'_{IJ}$ is prime-to-$p$ Hecke-equivariant.
\end{proof}

By descent, Theorem~\ref{thm:GO-strata-unitary} yields a corresponding description of \(Y'_J\) as a product of projective bundles over \(Y'_{U'_{IJ}}(G'_{IJ})\); denote the resulting morphism by \(\Psi'_{IJ}\). We may choose an element \(u\) of the center of \(G'_\Sigma(\A^{\infty,p})\) such that the restriction of \(\Psi'_{IJ}\circ \rho_u\) induces the following:
\begin{theorem}\label{thm:GO-strata-quat} There exists a prime-to-$p$ Hecke-equivariant isomorphism
    \[
    \Psi_{IJ}: Y_J \xrightarrow{\sim} \prod_{\tau \in J} \PP^1_{Y_{U_{IJ}}(G_{IJ})}(\cV_{\sigma^{-1}\tau}).
    \]
\end{theorem}
\begin{proof}
    Special case of \cite[Thm.~6.11]{micolet}.
\end{proof}

For Theorems~\ref{thm:GO-strata-unitary} and \ref{thm:GO-strata-quat}, the term prime-to-$p$ Hecke-equivariant is to be understood in the following sense: In the setting of Theorem~\ref{thm:GO-strata-unitary}, for \(g \in G'_{\Sigma}(\A^{\infty,p})\) and the corresponding \(g_{IJ} \in G'_{IJ}(\A^{\infty,p})\) under the natural identification induced by (\ref{eqn:xi-isom}), the evident square formed by the Hecke action \(\widetilde{\rho}_g\) on the source and the action of \(\widetilde{\rho}_{g_{IJ}}\) on the target commutes whenever these morphisms are defined. Here the action on the target projective bundle is induced from the Hecke action on the base \(\widetilde{Y}'_{U'_{IJ}}(G'_{IJ})\), together with the canonical isomorphism $$\widetilde{\rho}_{g_{IJ}}^{*} \widetilde{\cV}_{\sigma^{-1}\tilde{\tau}} \cong \widetilde{\cV}_{\sigma^{-1}\tilde{\tau}}.$$ 
The same convention applies to Theorem~\ref{thm:GO-strata-quat}.
See \cite[\S6.5.1, \S6.5.2]{micolet} for details of the Hecke action.

\subsubsection{Comparisons of vector bundles}
Denote by $\tilde{t}$ and $t$ respectively the structure morphisms 
$$\prod_{\tau \in J} \PP^{1}_{\widetilde{Y}'_{U'_{IJ}}(G'_{IJ})} (\widetilde{\cV}_{\sigma^{-1}\tilde{\tau}}) \to \widetilde{Y}'_{U'_{IJ}}(G'_{IJ}) \text{ and } \prod_{\tau \in J} \PP^{1}_{{Y}_{U_{IJ}}(G_{IJ})} ({\cV}_{\sigma^{-1}{\tau}}) \to {Y}_{U_{IJ}}(G_{IJ}).$$ Denote by $\cA$ and $\cA_{IJ}$ the universal abelian schemes on $\widetilde{Y}'_{U'}(G'_{\Sigma})$ and $\widetilde{Y}'_{U'_{IJ}}(G'_{IJ})$ respectively.

%Denote by $T^1 \subset \Omega$ the set obtained by taking the union of $J$ with maximal subsets of $\Sigma$ of the form $\{\tau, \sigma^{-1}\tau, \dots, \sigma^{-n}\tau\}$ such that $\sigma \tau \in J$. Note that by maximality, and by assumption on $J$, $\sigma^{-n-1}\tau = \sigma^{-1}\sigma \tau \not\in J$.

\begin{lemma}\label{lem:pullback-omega}
For each $\tau\in\Omega\smallsetminus J$, there is a
prime-to-$p$ Hecke-equivariant isomorphism
$\Psi_{IJ}^{*}t^{*}\cV_\tau\cong\cV_\tau|_{Y_J}$.
If $\sigma\tau\notin J$, this isomorphism restricts to
$\Psi_{IJ}^{*}t^{*}\omega_\tau\cong\omega_\tau|_{Y_J}$.
\end{lemma}
\begin{proof}
Let $\tau\in\Omega\smallsetminus J$ and put $\kappa=\tilde\tau$.
The map $c_\tau$ constructed in the proof of
Theorem~\ref{thm:GO-strata-unitary} is prime-to-$p$
Hecke-equivariant by \eqref{eqn:c-tau-hecke}.
By \cite[Cor.~6.5, third bullet]{micolet}, it is an isomorphism
\begin{align}\label{eqn:pullback-V_tau}
\widetilde{\Psi}_{IJ}^{\prime *}\tilde{t}^{*}\widetilde{\cV}_{\kappa}
\xrightarrow{\sim}
\widetilde{\cV}_{\kappa}\big|_{\widetilde{Y}'_J},
\end{align}
and, if $\sigma\tau\notin J$, restricts to an isomorphism
\begin{align}\label{eqn:pullback-omega_tau}
\widetilde{\Psi}_{IJ}^{\prime *}\tilde{t}^{*}\widetilde{\omega}_{\tilde{\tau}}
\xrightarrow{\sim}
\widetilde{\omega}_{\tilde{\tau}}\big|_{\widetilde{Y}'_J}.
\end{align}

Let \(u \in G'_{\Sigma}(\AA^{\infty, p})\) be the central element
used in the construction of $\Psi_{IJ}$.
We have a canonical identification
$\widetilde{\rho}_u^{*}\widetilde{\cV}_{\kappa}
\cong \widetilde{\cV}_{\kappa}$, restricting to
$\widetilde{\rho}_u^{*}\widetilde{\omega}_{\kappa}
\cong \widetilde{\omega}_{\kappa}$.
Pulling back (\ref{eqn:pullback-V_tau}) and, when
$\sigma\tau\notin J$, (\ref{eqn:pullback-omega_tau})
by $\widetilde{\rho}_u$, we obtain
\[
\widetilde{\rho}_u^{*}\widetilde{\Psi}_{IJ}^{\prime *}
\tilde{t}^{*}\widetilde{\cV}_{\kappa}
\xrightarrow{\sim}
\widetilde{\cV}_{\kappa}\big|_{\widetilde{Y}'_J},
\qquad
\widetilde{\rho}_u^{*}\widetilde{\Psi}_{IJ}^{\prime *}
\tilde{t}^{*}\widetilde{\omega}_{\tilde{\tau}}
\xrightarrow{\sim}
\widetilde{\omega}_{\tilde{\tau}}\big|_{\widetilde{Y}'_J}.
\]
Since $u$ is central, these isomorphisms are prime-to-$p$
Hecke-equivariant. By construction, these isomorphisms are compatible with the
descent datum defining
\(Y'_J\) from \(\widetilde{Y}'_J\) (see \cite[\S2.2.3]{dks} for a description of the descent datum).
Since \(\Psi_{IJ}\) is obtained by restricting \(\Psi'_{IJ}\circ \rho_u\), descending these isomorphisms to $Y'_J$ and then restricting to the open and closed subscheme \(Y_J\) finishes the proof.
\end{proof}

\begin{lemma}\label{lem:pullback-det}
For each $\tau\in\Omega$, there is a prime-to-$p$
Hecke-equivariant isomorphism
$\Psi_{IJ}^{*}t^{*}\delta_{\tau}\cong\delta_{\tau}|_{Y_J}$.
\end{lemma}
\begin{proof}
For $\tau\notin J$, this is immediate from
Lemma~\ref{lem:pullback-omega}.
For $\tau\in J$, we have $\sigma^{-1}\tau\notin J$.
Take the $p$th tensor power of the determinant comparison
at $\sigma^{-1}\tau$ and use the Hecke-equivariant
isomorphism $\delta_\tau\cong\delta_{\sigma^{-1}\tau}^{p}$
of \cite[\S3.2.2]{dks} on both $Y_U(G_\Sigma)$ and
$Y_{U_{IJ}}(G_{IJ})$.
\end{proof}

\begin{lemma}\label{lem:minimal-cone-origin}
    For each $\tau \in J$, there exists a prime-to-$p$ Hecke-equivariant isomorphism $$\omega_{\tau}|_{Y_J} \cong \left(\omega_{\sigma^{-1}\tau}^{-p} \otimes \delta_{\tau}\right)|_{Y_{J}}.$$
\end{lemma}
\begin{proof} 
Pullback along the Verschiebung $V_{\cA}$ gives a morphism
from \eqref{eqn:hodge-to-dR} to the analogous exact sequence
for $\cA^{(p)}$. The induced map on the quotient bundles identifies canonically
with the differential of $(V_{\cA})^{\vee}$ at the identity.
This differential vanishes because $(V_{\cA})^{\vee}$ is the
relative Frobenius of $\cA^{\vee}$.
Since $V_{\cA}$ is $\cO_D$-linear, applying the idempotents
used in \eqref{eqn:idempotent-H-to-dR} therefore gives, for each
$\kappa\in\widetilde\Omega$, a map
$$\widetilde{\cV}_{\kappa}\to
\widetilde{\omega}^{(p)}_{\sigma^{-1}\kappa}.$$
This map is surjective, because its image and
$\widetilde\omega^{(p)}_{\sigma^{-1}\kappa}$ have the same
fiberwise rank by the rank computations of
\cite[\S3.2.2]{dks}.

For $\tau \in J$, the vanishing of $\widetilde{\mathrm{Ha}}_{\tilde{\tau}}$ on $\widetilde{Y}'_{J}$ gives a short exact sequence
$$0 \to \widetilde{\omega}_{\tilde{\tau}}|_{\widetilde{Y}'_J} \to \widetilde{\cV}_{\tilde{\tau}}|_{\widetilde{Y}'_J} \to \widetilde{\omega}^{p}_{\sigma^{-1}\tilde{\tau}}|_{\widetilde{Y}'_J} \to 0,$$ which, by descent to $Y'_J$ and restriction to $Y_J$, gives:
$$0 \to \omega_{\tau}|_{Y_J} \to \cV_{\tau}|_{Y_J} \to \omega_{\sigma^{-1}\tau}^{p}|_{Y_J} \to 0.$$
Since Verschiebung commutes with the quasi-isogenies defining
the prime-to-$p$ Hecke action, this short exact sequence is
Hecke-equivariant. Taking determinants gives the desired statement.
\end{proof}

%LEMMA 3.3. ON PAGE 37 OF MICOLET GIVES A VERSION OF LEMMA ABOVE.
\begin{theorem}\label{thm:pushfwd-sheaf}
Let $k, l \in \Z^{\Omega}$ such that $k_{\tau} \geq 2$ for each $\tau \in \Sigma$.
There is a prime-to-$p$ Hecke-equivariant isomorphism
$(t \circ \Psi_{IJ})_{*}\cL^{k,l}|_{Y_J} \cong \cL^{k',l'}$, where
\begin{align*}
    (k'_{\tau}, l'_{\tau}) = \begin{cases}
     (2, l_{\tau}-1) &\text{ if } \tau \in J, \\
     (pk_{\sigma \tau} - k_{\tau} +2, l_{\tau}+k_{\tau}-1)&\text{ if } \tau \in \sigma^{-1}J, \\
        (k_{\tau}, l_{\tau}) &\text{ otherwise.}
    \end{cases}
\end{align*}
\end{theorem}
\begin{proof}
Using Lemmas~\ref{lem:pullback-omega} and~\ref{lem:pullback-det},
the pullback/pushforward adjunction gives a prime-to-$p$
Hecke-equivariant map of sheaves on $Y_{U_{IJ}}(G_{IJ})$
\begin{equation}\label{eqn:easy-push}
\begin{aligned}
&\left(\otimes_{\tau \in \Omega \smallsetminus \Sigma}
  \delta_{\tau}^{l_{\tau}}\right)
 \otimes
 \left(\otimes_{\tau \in \Omega \smallsetminus \Sigma_{IJ}}
  \omega_{\tau}^{k_{\tau}}\right)
 \otimes
 \left(\otimes_{\tau \in \Sigma}
  \bigl(\delta_{\tau}^{l_{\tau}+1}
  \otimes \Sym^{k_{\tau}-2}\cV_{\tau}\bigr)\right)
 \longrightarrow \\
&\quad
(t \circ \Psi_{IJ})_{*}\!\left(
  \left(\otimes_{\tau \in \Omega \smallsetminus \Sigma}
   \delta_{\tau}^{l_{\tau}}\right)
  \otimes
  \left(\otimes_{\tau \in \Omega \smallsetminus \Sigma_{IJ}}
   \omega_{\tau}^{k_{\tau}}\right)
  \otimes
  \left(\otimes_{\tau \in \Sigma}
   \bigl(\delta_{\tau}^{l_{\tau}+1}
   \otimes \Sym^{k_{\tau}-2}\cV_{\tau}\bigr)\right)
  \big|_{Y_J}
\right).
\end{aligned}
\end{equation}

Next, for $\tau\in J$, Lemma~\ref{lem:minimal-cone-origin}
gives an isomorphism
\[
\left(\omega_{\tau}^{k_{\tau}}\otimes
\omega_{\sigma^{-1}\tau}^{k_{\sigma^{-1}\tau}}\right)|_{Y_J}
\cong
\left(\omega_{\sigma^{-1}\tau}^{-pk_{\tau}+k_{\sigma^{-1}\tau}}
\otimes\delta_{\tau}^{k_{\tau}}\right)|_{Y_J}.
\]
For each $\tau\in J$, the map
$Y_J\to\PP^1(\cV_{\sigma^{-1}\tau})$ induced by $\Psi_{IJ}$
is specified by a rank-one quotient of
$\Psi_{IJ}^{*}t^{*}\cV_{\sigma^{-1}\tau}$.
By the construction of $\Psi_{IJ}$ and
\eqref{eqn:pullback-O1}, this quotient is
\begin{equation}\label{eqn:tautological-quotient}
\Psi_{IJ}^{*}t^{*}\cV_{\sigma^{-1}\tau}
\xrightarrow{\sim}\cV_{\sigma^{-1}\tau}|_{Y_J}
\twoheadrightarrow v_{\sigma^{-1}\tau}|_{Y_J}.
\end{equation}
Both arrows are prime-to-$p$ Hecke-equivariant.

Taking determinants in \eqref{eqn:Hodge-to-dR-quat} and
using the Hecke-equivariant identification
$\delta_{\sigma^{-1}\tau}^{p}\cong\delta_{\tau}$ from
\cite[\S3.2.2]{dks}, we find
\[
\begin{aligned}
\omega_{\sigma^{-1}\tau}^{-pk_{\tau}+k_{\sigma^{-1}\tau}}
\cong
\delta_{\sigma^{-1}\tau}^{-pk_{\tau}+k_{\sigma^{-1}\tau}}
\otimes v_{\sigma^{-1}\tau}^{pk_{\tau}-k_{\sigma^{-1}\tau}} \cong
\delta_{\tau}^{-k_{\tau}}
\otimes\delta_{\sigma^{-1}\tau}^{k_{\sigma^{-1}\tau}}
\otimes v_{\sigma^{-1}\tau}^{pk_{\tau}-k_{\sigma^{-1}\tau}}
\end{aligned}
\]
on $Y_U(G_\Sigma)$.
For each $\tau\in J$, we have
\[
(t\circ\Psi_{IJ})_*
\left(v_{\sigma^{-1}\tau}^{pk_{\tau}-k_{\sigma^{-1}\tau}}
\big|_{Y_J}\right)
\cong
\Sym^{pk_{\tau}-k_{\sigma^{-1}\tau}}\cV_{\sigma^{-1}\tau}.
\]
Here $\Sym^n\cV=0$ for $n<0$.
For $pk_{\tau}\geq k_{\sigma^{-1}\tau}$, this
isomorphism is induced by \eqref{eqn:tautological-quotient}, and its Hecke-equivariance follows from that of
\eqref{eqn:tautological-quotient} and $t\circ\Psi_{IJ}$.
If $pk_{\tau}<k_{\sigma^{-1}\tau}$, both sides vanish.
Combining the inverse isomorphism with the map adjoint to the
$k_{\sigma^{-1}\tau}$th tensor power of the isomorphism in
Lemma~\ref{lem:pullback-det}, we obtain a map
\begin{equation}\label{eqn:push-O(1)}
\delta_{\sigma^{-1}\tau}^{k_{\sigma^{-1}\tau}}
\otimes\Sym^{pk_{\tau}-k_{\sigma^{-1}\tau}}
\cV_{\sigma^{-1}\tau}
\longrightarrow
(t\circ\Psi_{IJ})_*
\left(\left(\omega_{\tau}^{k_{\tau}}\otimes
\omega_{\sigma^{-1}\tau}^{k_{\sigma^{-1}\tau}}\right)|_{Y_J}\right).
\end{equation}

Together, \eqref{eqn:easy-push} and \eqref{eqn:push-O(1)} give
\begin{equation}\label{eqn:compare-push}
\cL^{k',l'}\longrightarrow
(t\circ\Psi_{IJ})_*\cL^{k,l}|_{Y_J}.
\end{equation}
The map $t \circ \Psi_{IJ}$ is proper and $\cO$-connected. By Grauert's theorem, $(t \circ \Psi_{IJ})_{*} \cL^{k, l}|_{Y_J}$ is a locally free sheaf or the zero sheaf. The preceding identifications show that
\eqref{eqn:compare-push} is fiberwise an isomorphism. Therefore, by Nakayama's lemma, the map is a surjection. Since the target is locally free (or zero), the fibers of the kernel sheaf are isomorphic to the kernels of the fiberwise maps. Hence, the kernel vanishes as well and (\ref{eqn:compare-push}) is an isomorphism.
\end{proof}

\section{Hilbert modular forms}\label{sec:HMF}
We continue the setup and notation of \S\ref{sec:sh-var}.
Let $k,l \in \Z^{\Omega}$, and let $U = U^pU_p \subset G(\AA^\infty)$ be a sufficiently small open compact subgroup with $U_p = \GL_2(\cO_{F,p})$. Fix a finite set $Q$ containing all $v | p $ and all $v$
such that $\GL_2(\cO_{F, v}) \not \subset U$.
\begin{definition}\label{def:HMF}
    The space of mod $p$ \emph{Hilbert modular forms} of weight $(k,l)$ and level $U$ is the $\Fpbar$-vector space
$$
M_{k,l}(U) := H^0(Y_U(G), \cL^{k,l}).
$$
\end{definition}

\subsection{\texorpdfstring{$q$}{q}-expansions}\label{subsec:q-expansion}

This section follows \cite{DiamondSasaki} closely. Let $X_U(G)_W$ denote the minimal compactification of
$Y_U(G)_W$, and let $X_U(G)$ be its special fiber;
see \cite[\S6.4]{DiamondSasaki}. Each connected component $C$ of $X_U(G)_W \smallsetminus Y_U(G)_W$ with the reduced induced scheme structure is isomorphic to $\Spec W$ and is called a \emph{cusp} of $X_U(G)_W$. After shrinking $U$ if necessary, we may assume that $U=U(N)$,
where $N\geq 3$ is prime to $p$. The ring of global functions on the completion of $X_U(G)_W$ along a cusp $C$ is $$\widehat{S}_C \cong W[[q^\alpha]]_{\alpha \in (I_C)_+ \cup \{0\}}^{U_{N,+}},$$where $I_C$ is a fractional ideal depending on $C$, and
\begin{equation}\label{eqn:UN+}
U_{N,+}=\ker\bigl(\cO_{F,+}^{\times} \to (\cO_F/N)^{\times}\bigr)
\end{equation}
acts by $q^\alpha \mapsto q^{\mu\alpha}$ for $\mu \in U_{N,+}$. 
We recall the parametrization of cusps from \cite[\S10.7]{DiamondSasaki}. Fix prime-to-$p$ representatives $J$ of the strict ideal class group, representatives $\mathfrak a$ of the ideal class group, and, for each $\mathfrak a$, an isomorphism $$t: \cO_F/N\cO_F \cong \mu_N \otimes (\mathfrak a \mathfrak d)^{-1}.$$ 
For each pair $(J,\mathfrak a)$, also fix an isomorphism $$s: \cO_F/N\cO_F \cong (NJ)^{-1}\mathfrak a/J^{-1}\mathfrak a.$$ With these choices, the cusps of $X_U(G)_W$ are in bijection with quadruples $(J,\mathfrak a,w,g)$, where $w$ and $g$ run through fixed sets of representatives containing $1$
for $(\cO_F/N\cO_F)^\times$ modulo the image of
$\cO_{F,+}^\times$, and for
$P_N\backslash\SL_2(\cO_F/N\cO_F)$, respectively. The group $P_N$ is defined in \cite[\S9.1]{DiamondSasaki}. We denote the corresponding cusp by $C({J,\mathfrak a,w,g})$, and in denoting a cusp in such a way, we implicitly assume that $t$ and $s$ have been fixed. 
%If we choose a lift $\widetilde C$ of $C({J,\mathfrak a,w,g})$ to a cusp of a toroidal compactification of a fine Hilbert–Blumenthal moduli space, then on the associated toroidal formal chart, the pullback of the universal semi-abelian scheme is the Tate semi-HBAV denoted  $T_{\mathfrak{a}, J^{-1} \mathfrak{a}}$ in \cite[\S9.1]{DiamondSasaki}.

Let $j:Y_U(G)\hookrightarrow X_U(G)$ be the inclusion map. For a cusp $C$, let $\overline{Q}_C^{k,l}$ denote the completion of $j_*\cL^{k,l}$ at its special fiber $C_{\Fpbar}$. By \cite[\S9.4]{DiamondSasaki}, there exists an isomorphism $$\overline{Q}_C^{k,l} \cong D^{k, l} \otimes_{W} \widehat{S}_C \otimes_{W} \Fpbar$$ of $\widehat{S}_C \otimes_W \Fpbar$-modules, where $D^{k, l}$ denotes the free rank $1$ $W$-module $$\otimes_{\tau \in \Omega}(\mathfrak{a} \otimes_{\cO_F, \tau} W)^{\otimes k_{\tau}} \otimes_{W} (J \mathfrak d^{-1} \otimes_{\cO_F, \tau} W)^{\otimes l_{\tau}}.$$ The \emph{$q$-expansion} of $f\in M_{k,l}(U)$ at $C$ is its image in $\overline{Q}_C^{k,l}$, and can be written uniquely as $$\sum_{\alpha \in (I_C)_{+} \cup \{0\}} r^{C}_{\alpha}(f) q^{\alpha},$$ where $r^{C}_{\alpha}(f)$ takes values in $D^{k, l} \otimes_W \Fpbar$. An element $f\in M_{k,l}(U)$ is called \emph{cuspidal},
or a \emph{cusp form}, if its $q$-expansion at every cusp
has zero constant term.

\begin{lemma}[The $q$-expansion principle, {\cite[Lem.~9.2.1]{DiamondSasaki}}]\label{lem:q-expansion}Let $\cS$ be a set of cusps meeting every connected component
of $X_U(G)_W$. Then the $q$-expansion map $$M_{k,l}(U) \longrightarrow \bigoplus_{C\in \cS} \overline{Q}_C^{k,l}$$ is injective.\end{lemma}

For $m\in (I_C)_+\cup\{0\}$, we write $r_m^C(f)$ for the coefficient of $q^m$ in the $q$-expansion of $f$ at $C$. The discussion in \cite[\S10.1]{DiamondSasaki} shows that one may take $\cS$ to be the set of cusps corresponding to quadruples $(J,\cO_F,w,1)$. Another possible choice is the set of ``cusps at $\infty$'' in \cite[\S6.4]{diamond2024compactifications}. These cusps are parametrized by elements $a\in (\AA_F^{\infty,p})^\times$, up to an equivalence relation which we suppress, and are denoted $c_a$. 
In order to compare $q$-expansion formulas in \cite{DiamondSasaki} and \cite{diamond2024compactifications}, we record the quadruple
$(J,\mathfrak a,w,g)$ corresponding to the cusp $c_a$. 
Choose $\mathfrak d^{-1}$ as the fixed representative of its ideal class, and
$\mathfrak d^{-1}J_a^{-1}
$
as the fixed representative of its strict ideal class, where
$J_a=a^{-1}\widehat{\cO}_F\cap F$.

Comparison of the Tate semi-abelian varieties corresponding to the cusps in the toroidal compactifications, together
with the twist relating the moduli problem in \cite{DiamondSasaki} to the one in \cite{diamond2024compactifications} (which agrees with the one in \cite{diamond2023geometric}) described in \S\ref{subsec:compare-HMV-construction}, then gives
$$
J=\mathfrak d^{-1}J_a^{-1}, \qquad \mathfrak a=\mathfrak d^{-1}.
$$
Fixing a primitive $N$-th root of unity $\zeta_N$, we choose for our auxiliary isomorphism $t$ the map $y \mapsto \zeta_N\otimes y \in \mu_N \otimes \cO_F$. Let 
$s_a \colon \cO_F/N\cO_F \cong N^{-1}J_a/J_a$ be the map given by $x\mapsto a^{-1}x/N \bmod J_a$. Let $w_a$ be the chosen representative of the class of
$s_a s^{-1} \in (\cO_F/N\cO_F)^{\times}$ modulo the image of $\cO_{F,+}^{\times}$.
The cusp $c_a$ then corresponds to the quadruple $(J,\mathfrak a,w_a,1)$. To see this, one must pass from the level structure used in
\cite[\S6.4]{diamond2024compactifications} to the level structure attached to the cusp
$C({J,\mathfrak a,w,g})$ in \cite[\S10.7]{DiamondSasaki}. This passage is obtained by viewing the former as inducing a
level structure on the $N$-torsion of the semi-abelian variety $T_{\mathfrak a, \mathfrak a J^{-1}}$ (described in \cite[\S9.1]{DiamondSasaki}) associated with the cusp.
We leave the details to the reader, noting that the required identification follows immediately from the description of $N$-torsion in
\cite[\S4]{rapoport1978compactifications}.
%; this identification is also laid out
%as a step in the proof of \cite[Lem.~3.6.1]{diamond2024compactifications}.

\subsection{Weight-shifting operators on Hilbert modular forms}
\label{subsec:automorphic-weight-shifting}
Let $f \in M_{k,l}(U)$ be a $\bT^{\mathrm{univ}}_Q$-eigenform. We explain now three different ways of obtaining a $\bT^{\mathrm{univ}}_Q$-eigenform $g$ with the same eigencharacter as $f$ but in a different weight, possibly on a different quaternionic Shimura variety.
\medskip
\subsubsection{Multiplication by partial Hasse invariants} The first family of weight-shifting operators we consider is given by multiplication by partial Hasse invariants, recalled in \S\ref{subsec:GO-strata}. For each $\tau \in \Omega$, define $k^{\mathrm{Ha}_\tau} \in \Z^\Omega$ by
\begin{itemize}
    \item If $\sigma^{-1}\tau = \tau$, then
    \[
    k^{\mathrm{Ha}_\tau}_{\tau'} =
    \begin{cases}
        p-1 & \text{if } \tau' = \tau, \\
        0   & \text{otherwise.}
    \end{cases}
    \]
    \item If $\sigma^{-1}\tau \neq \tau$, then
    \[
    k^{\mathrm{Ha}_\tau}_{\tau'} =
    \begin{cases}
        -1 & \text{if } \tau' = \tau, \\
        p  & \text{if } \tau' = \sigma^{-1}\tau, \\
        0  & \text{otherwise.}
    \end{cases}
    \]
\end{itemize}

\begin{prop}[{\cite[Prop.~5.1.1]{DiamondSasaki}}]
For any $k,l \in \Z^\Omega$ and any $\tau \in \Omega$, multiplication by $\mathrm{Ha}_\tau$ induces a $\bT^{\mathrm{univ}}_Q$-equivariant injective map
\[
M_{k,l}(U) \hookrightarrow M_{k + k^{\mathrm{Ha}_\tau},\,l}(U).
\]
\end{prop}

\subsubsection{Theta operators}
The second family is given by the partial theta operators. Let $\Theta_\tau$ denote the partial theta operator at $\tau$, defined in \cite[\S8.2]{DiamondSasaki} following \cite{AndreattaGoren}. For each $\tau \in \Omega$, define $k^{\theta_\tau}, l^{\theta_\tau} \in \Z^\Omega$ by
\begin{itemize}
    \item If $\sigma^{-1}\tau = \tau$, then
    \[
    (k^{\theta_\tau}_{\tau'}, l^{\theta_{\tau}}_{\tau'}) =
    \begin{cases}
        (p+1, -1) & \text{if } \tau' = \tau, \\
        (0,0)   & \text{otherwise.}
    \end{cases}
    \]
    \item If $\sigma^{-1}\tau \neq \tau$, then
    \[
    (k^{\theta_\tau}_{\tau'}, l^{\theta_\tau}_{\tau'}) =
    \begin{cases}
        (1, -1) & \text{if } \tau' = \tau, \\
        (p, 0) & \text{if } \tau' = \sigma^{-1}\tau, \\
        (0, 0) & \text{otherwise.}
    \end{cases}
    \]
\end{itemize}

\begin{prop}[{\cite[Thm.~8.2.2, Cor.~8.2.4]{DiamondSasaki}}]\label{prop:theta-equivariant}
For any $k,l \in \Z^\Omega$, the operator $\Theta_\tau$ defines a $\bT^{\mathrm{univ}}_Q$-equivariant map
\[
\Theta_\tau \colon M_{k,l}(U) \to M_{k+k^{\theta_\tau},\,l+l^{\theta_\tau}}(U).
\]
For $f \in M_{k,l}(U)$, $\Theta_\tau(f)$ is divisible by $\mathrm{Ha}_\tau$ if and only if either $f$ is divisible by $\mathrm{Ha}_\tau$ or $p \mid k_\tau$.
\end{prop}

The next proposition gives necessary conditions on the weight for $\ker(\Theta_{\tau})$ to be nonzero.

\begin{prop}\label{prop:ker-theta}
Let $f \in M_{k,l}(U)$ be nonzero, and let $v \mid p$ be a prime of $F$. Assume that $0 \le k_{\tau'} \le 2p-2$ for all $\tau' \in \Omega_v$, and that $k_{\tau'} \ne 0$ for some $\tau' \in \Omega_v$. If $\Theta_\tau(f)=0$ for some $\tau \in \Omega_v$, then $k_{\tau'}$ is constant on $\Omega_v$, with common value
in $\{p-1,p,2p-2\}$.
\end{prop}

\begin{proof}
Let $C$ be an arbitrary cusp of $X_{U}(G)_W$.
By \cite[Prop.~9.4.1]{DiamondSasaki}, after fixing an isomorphism $(I_C)_v \cong \mathcal O_{F_v}$, the $q^m$-coefficient of $\Theta_\tau(f)$ for $m \in (I_C)_{+} \cup \{0\}$ is the $q^m$-coefficient of $f$ multiplied by $\tau(m)$, where, via this isomorphism, we consider $\tau(m)$ as an element of $\overline{\mathbb F}_p$. Hence $\Theta_\tau(f)=0$ implies that the $q^m$-coefficient of $f$ vanishes unless $\tau(m)=0$. Since $\tau(m)=0$ if and only if $\tau'(m)=0$ for every $\tau'\in \Omega_v$, we deduce that $\Theta_{\tau'}(f)=0$ for every $\tau'\in\Omega_v$.

Let $k^{\min}\in \Xi^{\min}$ be the minimal weight of $f$ in the sense of \cite[\S5.2]{DiamondSasaki}, where $\Xi^{\min}$ denotes the cone defined there. Then there exist integers $n_{\tau'}\ge 0$ for $\tau'\in\Omega$ and a form $g\in M_{k^{\min},l}(U)$ such that
$$
f=\left(\prod_{\tau'\in\Omega} \mathrm{Ha}_{\tau'}^{n_{\tau'}}\right)g.
$$
Therefore, for every $\tau'\in\Omega$,
\begin{equation}\label{eq:cone-wts}
k_{\tau'}=k^{\min}_{\tau'}+p n_{\sigma\tau'}-n_{\tau'}.
\end{equation}
The $q$-expansion of $\mathrm{Ha}_{\tau'}$ is the constant $1$ for all $\tau' \in \Omega$, by \cite[\S9.3]{DiamondSasaki}. Thus, $\Theta_{\tau'}(g)=0$ for each $\tau' \in \Omega_v$.
We conclude from Proposition~\ref{prop:theta-equivariant} that $p|k^{\min}_{\tau'}$ for all $\tau' \in \Omega_v$. 

% Let $r=|\Omega_v|$. Iterating \eqref{eq:cone-wts} around the $\sigma$-orbit gives
% \begin{align}
% (p^r-1)n_{\tau'}
% &= \sum_{i=1}^{r} p^{r-i}\bigl(k_{\sigma^{-i}\tau'}-k^{\min}_{\sigma^{-i}\tau'}\bigr)
% \label{eq:n-tau}
% \end{align}
Since $k^{\min} \in \Xi^{\min}$, either $k^{\min}_{\tau'}=0$ for all $\tau' \in \Omega_v$, or $k^{\min}_{\tau'}$ is a positive multiple of $p$ for all $\tau' \in \Omega_v$.
% If $k^{\min}_{\sigma^{-1}\tau'} \ge p^2$ for some $\tau' \in \Omega_v$, then the right-hand side of \eqref{eq:n-tau} is at most
% $
% p^{r-1}(2p-3-p^2)+(2p-3)(p^{r-2}+\cdots+1)<0,
% $
% which is impossible. Hence $k^{\min}_{\tau'}$ is either $0$ for all $\tau' \in \Omega_v$ or $p$ for all $\tau' \in \Omega_v$.
Suppose first that $k^{\min}_{\tau'}=0$ for all $\tau' \in \Omega_v$. If $k_{\tau_1} \neq 0$ for some $\tau_1 \in \Omega_v$, then $n_{\sigma\tau_1} > 0$ by \eqref{eq:cone-wts}. Moreover, if $n_{\tau'} > 0$ for some $\tau' \in \Omega_v$, then $n_{\sigma\tau'} >0$ as well. 
Thus, $n_{\tau'}>0$ for all $\tau' \in \Omega_v$.
Now if $n_{\sigma\tau'} > n_{\tau'}$ for some $\tau' \in \Omega_v$, then
$$
k_{\tau'}=p n_{\sigma\tau'}-n_{\tau'}
\ge p(n_{\tau'}+1)-n_{\tau'}
= p+(p-1)n_{\tau'} \geq 2p-1
> 2p-2,
$$
a contradiction. Hence, there exists $n \in \Z_{>0}$ such that $n_{\tau'}=n$ for all $\tau' \in \Omega_v$. Thus $k_{\tau'}=(p-1)n$ for all $\tau'\in\Omega_v$.
The bound $(p-1)n\le2p-2$ forces $n\in\{1,2\}$,
so the weights are either all $p-1$ or all $2p-2$.

Suppose next that $k^{\min}_{\tau'} \geq p$ for all $\tau' \in \Omega_v$. If $n_{\sigma\tau'} > n_{\tau'}$ for some $\tau' \in \Omega_v$, then
$$
k_{\tau'}\geq p+p n_{\sigma\tau'}-n_{\tau'}
\ge p+p(n_{\tau'}+1)-n_{\tau'}
=2p+(p-1)n_{\tau'} \geq 2p
> 2p-2,
$$
a contradiction. Hence, there exists $n \in \Z_{\geq 0}$ such that $n_{\tau'}=n$ for all $\tau' \in \Omega_v$. In this case, $k^{\min}_{\tau'}\ge p$ and
$p\mid k^{\min}_{\tau'}$, so the bound
$k_{\tau'}=k^{\min}_{\tau'}+(p-1)n\le2p-2$ forces
$n=0$ and $k_{\tau'}=p$ for all $\tau'\in\Omega_v$.
\end{proof}

\subsubsection{Restriction to Goren--Oort strata} The third family of weight-shifting operators we will define will be related to restriction to Goren--Oort strata. We start with a few lemmas.

\begin{lemma}\label{lem:vanishing-on-GO-1}
Let $p>2$, $f\in M_{k,l}(U)$ nonzero, and $v \mid p$ a prime of $F$ with $|\Omega_v| > 1$. Assume that $0 \le k_{\tau'} \le p+1$ for all $\tau' \in \Omega_v$, and there exists $\tau \in \Omega_v$ such that $k_\tau \in \{0,1\}$. If $f|_{Y_{\{\tau\}}}=0$, then $k_{\sigma^{-1}\tau} \ge p$.
\end{lemma}
\begin{proof}
Since $Y_{\{\tau\}}$ is the zero locus of $\mathrm{Ha}_\tau$, we have
$f=\mathrm{Ha}_\tau g$ for some nonzero $g\in M_{k-k^{\mathrm{Ha}_\tau},\,l}(U)$.
Put $$k'=k-k^{\mathrm{Ha}_\tau}.$$ Thus,
$k'_\tau \in \{1, 2\}$, $k'_{\sigma^{-1}\tau}=k_{\sigma^{-1}\tau}-p$, and
$k'_{\tau'}=k_{\tau'}$ for $\tau'\notin\{\tau,\sigma^{-1}\tau\}$. 
By \cite[Thm.~1.1, Cor.~1.2]{dk2017minimal}, there exists a weight
$k^{\min}(g)\in \Xi^{\min}$ (with $\Xi^{\min}$ as in \cite[\S5.2]{DiamondSasaki}) and integers
$n_{\tau'}\ge0$ such that
$
k'=k^{\min}(g)+\sum_{\tau' \in \Omega} n_{\tau'}k^{\mathrm{Ha}_{\tau'}}.
$
Thus, for each $\tau' \in \Omega_v$,
\begin{align}\label{eqn:n_tau-2}
(p^r-1)n_{\tau'}
&= \sum_{i=1}^{r} p^{r-i}\bigl(k'_{\sigma^{-i}\tau'}-k^{\min}(g)_{\sigma^{-i}\tau'}\bigr)
\end{align}
where $r = |\Omega_v|$.
Suppose $k_{\sigma^{-1}\tau}<p$, so that $k'_{\sigma^{-1}\tau}\le -1$. We will show that (\ref{eqn:n_tau-2}) is not true for some $\tau' \in \{\tau, \sigma\tau\}$. 
We note that $k^{\min}(g)\in \Xi^{\min}$ implies that its components are all nonnegative, and for $\tau' \in \Omega_v$, they are all zero or they are all positive.

Suppose first that $k^{\min}(g)_{\tau'}=0$ for all
$\tau'\in\Omega_v$. Since
$k'_\tau=p n_{\sigma\tau}-n_\tau\ge1$, we have
$n_{\sigma\tau}\ge1$.
However, setting $\tau'=\sigma\tau$ in
\eqref{eqn:n_tau-2}, the right-hand side is at most
$2p^{r-1}+p^{r-2}<p^r-1$, a contradiction. Suppose next that $k^{\min}(g)_{\tau'}>0$ for all $\tau' \in \Omega_v$. Setting $\tau'=\tau$ in \eqref{eqn:n_tau-2}, the
right-hand side is at most
$
-2p^{r-1}+p(\sum_{j=1}^{r-2} p^j)+1<0,
$
so there is no solution for $n_\tau$.
\end{proof}

\begin{theorem}\label{thm:aut-nu}
Let $p>2$.
%and $f \in M_{k,l}(U)$ a nonzero $\bT^{\mathrm{univ}}_Q$-eigenform with eigencharacter
%$\lambda:\bT^{\mathrm{univ}}_Q \to \overline{\mathbf{F}}_p$. 
Let $v \mid p$ be a prime of $F$
such that $|\Omega_v|>1$, and fix $\tau \in \Omega_v$. Assume that
$1 \le k_{\tau'} \le p+1$ for all $\tau' \in \Omega_v$, and that $k_\tau=1$. For $a \in \Z$, let $k', l(a)' \in \Z^{\Omega}$ be given by
\begin{align*}
(k'_{\tau'}, l(a)'_{\tau'}) &=
\begin{cases}
(2, l_{\tau'}-1+a) & \text{if } \tau'=\tau,\\
(p-k_{\tau'}+2, l_{\tau'}+k_{\tau'}-1-pa) & \text{if } \tau'=\sigma^{-1}\tau,\\
(k_{\tau'}, l_{\tau'}) & \text{otherwise.}
\end{cases}
\end{align*}
If $1 \le k_{\sigma^{-1}\tau} \le p-1$, there exists a $\bT^{\mathrm{univ}}_Q$-equivariant injection 
$$M_{k, l}(U) \into H^0(Y_{U_{IJ}}(G_{IJ}), \cL^{k',l(0)'}),
$$ where $J = \{\tau\}$.
If $k_{\sigma^{-1}\tau} \in \{p, p+1\}$, there exists a $\bT^{\mathrm{univ}}_Q$-equivariant injection
$$M_{k, l}(U) \into M_{k',l(1)'}(U).$$

% there exists a nonzero $\bT^{\mathrm{univ}}_Q$-eigenform $g$ with eigencharacter $\lambda$ such that
% $$
% g \in M_{k',l(1)'}(U)
% \quad\text{or}\quad
% g \in H^0(Y_{U_{IJ}}(G_{IJ}), \cL^{k',l(0)'}),
% $$ where $J = \{\tau\}$.
\end{theorem}
\begin{proof}
Suppose first that $1\le k_{\sigma^{-1}\tau}\le p-1$.
By Lemma~\ref{lem:vanishing-on-GO-1}, the restriction of $M_{k, l}(U)$ to $Y_J$
is injective. Theorem~\ref{thm:pushfwd-sheaf} identifies
its target with
$H^0(Y_{U_{IJ}}(G_{IJ}),\cL^{k',l(0)'})$.
The $\bT^{\mathrm{univ}}_Q$-equivariance follows from
Theorem~\ref{thm:pushfwd-sheaf} and our choice
$\xi_{\varnothing,J}=\xi_{\Sigma_{IJ}}$; see
\eqref{eqn:xi-isom} and \eqref{eqn:quaternion-adelic-isom}. 

If $k_{\sigma^{-1}\tau}=p$, Propositions~\ref{prop:theta-equivariant}
and~\ref{prop:ker-theta} give a $\bT^{\mathrm{univ}}_Q$-equivariant injection $$\mathrm{Ha}_{\sigma^{-1}\tau}^{-1} \circ \Theta_{\sigma^{-1}\tau} \colon M_{k, l}(U) \hookrightarrow M_{\widehat{k}, \widehat{l}}(U),$$ where 
\begin{align*}
    \widehat{k}_{\tau'}, \widehat{l}_{\tau'} =\begin{cases}
(k_{\tau'}+2,l_{\tau'}-1)
  & \text{if }\tau'=\sigma^{-1}\tau,\\
(k_{\tau'},l_{\tau'})
  & \text{otherwise.}
\end{cases}
\end{align*}By Theorem~\ref{thm:pushfwd-sheaf}, the restriction of
$\cL^{\widehat{k},\widehat{l}}$ to $Y_J$ has no global
sections. Hence division by $\mathrm{Ha}_\tau$ gives a
$\bT^{\mathrm{univ}}_Q$-equivariant injection
$M_{\widehat{k},\widehat{l}}(U)\hookrightarrow M_{k',l(1)'}(U)$.

Finally, if $k_{\sigma^{-1}\tau}=p+1$, the restriction
of $\cL^{k,l}$ to $Y_J$ again has no global sections by
Theorem~\ref{thm:pushfwd-sheaf}. Therefore, we can directly divide by $\mathrm{Ha}_\tau$ to obtain a $\bT^{\mathrm{univ}}_Q$-equivariant injection $M_{k, l}(U) \hookrightarrow M_{k', l(1)'}(U)$.
\end{proof}

\section{Galois representations and local-global compatibility}\label{sec:mainthms}

We continue the setup and notation of
\S\S\ref{sec:sh-var}--\ref{sec:HMF}. We record the following theorem attaching Galois representations to Hecke eigenforms.

\begin{theorem}[{\cite[Thm.~6.1.1]{DiamondSasaki}}]\label{thm:DS-main} Suppose 
$U \subset \GL_2(\AA_F^{\infty})$ is a sufficiently small open compact subgroup containing 
$\GL_2(\cO_{F, p})$, and $Q$ is a finite set of primes containing all $v | p $ and all $v$
such that $\GL_2(\cO_{F, v}) \not \subset U$. Suppose $k, l \in \Z^{\Omega}$ and $f \in M_{k, l}(U)$ is a nonzero eigenform for $\bT^{\mathrm{univ}}_Q$-action. Then there is a totally odd Galois representation 
$$\rhobar_f: G_F \to \GL_2(\Fpbar)$$ such that if $v \not\in Q$, then $\rhobar_f$ is unramified at $v$ and the characteristic polynomial of $\rhobar_f(\mathrm{Frob}_v)$ is
$$X^{2} - a_v X + \mathrm{Nm}_{F/\Q}(v) d_v, $$ where $\mathrm{Frob}_v$ denotes a geometric Frobenius element at $v$, $T_vf = a_v f$ and $S_v f = d_v f$.
\end{theorem}
\begin{remark}\label{rmk:galois-rep-twist}
%By Remark~\ref{rmk:Hecke-normalization},
The representation attached to $f$ in \cite[Thm.~5.2.1]{DSr} is $\rhobar_f(-1)$ because of a difference in normalizations of Hecke operators.
\end{remark}

When $\rhobar_f$ is irreducible, the proof of
\cite[Thm.~6.1.1]{DiamondSasaki} gives the following
Hecke-algebra-valued refinement.

\begin{theorem}\label{thm:Hecke-valued-Galois}
In the setup of Theorem~\ref{thm:DS-main}, let
$\mathfrak m$ be the kernel of the eigencharacter of $f$, and set
$$
\overline{\mathbb T}
:=
\operatorname{Im}\left(
(\bT_Q^{\mathrm{univ}})_{\mathfrak m}
\longrightarrow
\End_{\Fpbar}\left(M_{k,l}(U)_{\mathfrak m}\right)
\right).
$$
Suppose $\rhobar_f$ is irreducible.
Then there is a continuous, totally odd representation
$$
\rho_{\mathfrak m}\colon
G_F\longrightarrow\GL_2(\overline{\mathbb T})
$$
such that, for every $v\notin Q$, the representation $\rho_{\mathfrak m}$
is unramified at $v$ and the characteristic polynomial of
$\rho_{\mathfrak m}(\Frob_v)$ is
$$
X^2-T_vX+\mathrm{Nm}_{F/\Q}(v)S_v.
$$
Here $T_v$ and $S_v$ also denote their images in
$\overline{\mathbb T}$. The reduction of $\rho_{\mathfrak m}$ modulo the maximal ideal of
$\overline{\mathbb T}$ is isomorphic to $\rhobar_f$.
\end{theorem}
\begin{proof}
Applying the reductions in \cite[\S6.5]{DiamondSasaki} to
$M_{k,l}(U)_{\mathfrak m}$, we may assume $l=\mathbf{-1}$.
We write the modification of the last paragraph of the proof of
\cite[Thm.~6.1.1]{DiamondSasaki}, and refer the reader to
\textit{loc. cit.} for any unexplained constructions.

Let $N$ denote the localization at $\mathfrak{m}$ of (the base change to $W$) of the space denoted $M_{m+2, -1}(U'; \cO)$ in \textit{loc. cit.}
Let
$\mathbb{T}'$ be the localization at $\mathfrak{m}$ of the image of $\mathbb{T}^{\mathrm{univ}}_Q$ in the ring of endomorphisms of $N$. Thus, 
there exists a quotient $$\mathbb{T}' \onto \overline{\mathbb T}$$ of $\mathbb{T}^{\mathrm{univ}}_Q$-algebras.

We claim that $\mathbb T' \otimes_W \Qpbar$ is reduced. 
Indeed, we may regard $N$
as a localized subspace of the
space $A$ of classical automorphic Hilbert modular forms of parallel weight $m+2$ and level
$U'$, defined in \cite[\S3.5]{DiamondSasaki}. 
The space $A$ is finite-dimensional, due to
the Koecher principle. Moreover, $$
A_{\mathfrak m}=(A^{\mathrm{cusp}})_{\mathfrak m}
$$ where
$A^{\mathrm{cusp}}\subset A$ is the $\mathbb{T}^{\mathrm{univ}}_Q$-stable subspace of cusp forms, in
the sense of \cite[Ch.~II, \S10]
{JacquetLanglands}.
This is because every Hecke eigensystem
occurring in $A/A^{\mathrm{cusp}}$ is attached to a pair of (algebraic)
Hecke characters by \cite[Ch. II, Thm.~10.10]{JacquetLanglands}, and is associated to a reducible
pseudorepresentation obtained using global class field theory. This is incompatible with reduction to the
eigensystem of $f$, since $\rhobar_f$ is irreducible.

The space $A^{\mathrm{cusp}}$ decomposes as a finite direct sum of subspaces of $U'$-fixed vectors in
irreducible admissible automorphic representations, by
\cite[Ch.~II, Prop.~10.9]{JacquetLanglands}. 
Each such representation is a
restricted tensor product of local representations, by
\cite[Ch.~II, Prop.~9.1]{JacquetLanglands}. 
For all finite places $w$ not dividing the level, the $\mathrm{GL}_2(\mathcal O_{F_w})$-fixed line in the
local component is one-dimensional; see the proof of
\cite[Ch.~I, §3, Lem.~3.9]{JacquetLanglands}. Therefore the local spherical Hecke
algebra at $w$ acts on this fixed line through a character. 
This gives an embedding
$$
\mathbb T'\otimes_{W}\overline{\mathbb Q}_p
    \hookrightarrow \prod_{\lambda} \overline{\mathbb Q}_p,
$$
where $\lambda$ runs over the finitely many distinct $\mathbb{T}^{\mathrm{univ}}_Q$-eigensystems
occurring in $N\otimes_W\overline{\mathbb Q}_p$. By the Chinese remainder theorem,
this embedding is an isomorphism. 

For each $\lambda$, choose an eigenform
in $N\otimes_W\Qpbar$ with eigencharacter $\lambda$.
By \cite[Thm.~(A)]{Carayol} and \cite[Thm.~2]{taylor1989galois}, it has an associated Galois representation $$
\rho_{\lambda}:G_F\to \GL_2(\Qpbar),
$$ such that if $v \not\in Q$, then $\rho_{\lambda}$ is unramified at $v$ and the characteristic polynomial of $\rho_{\lambda}(\Frob_v)$ is $X^2 - \lambda(T_v)X + \mathrm{Nm}_{F/\Q}(v) \lambda(S_v) $. The product 
$\prod_{\lambda} \rho_{\lambda}$ defines trace and determinant functions with
values in $\mathbb T'\otimes_W\Qpbar$. At almost all finite places $v$, these functions lie in $\mathbb T'$. 
Since $W$ is closed in $\Qpbar$ and $\mathbb T'$ is finite free
over $W$, its image in $\mathbb T'\otimes_W\Qpbar$ is closed.
%Since $\mathbb T'$ is finite over
%$W$, it is closed in $\mathbb T'[1/p]$. 
By Chebotarev density and continuity, the trace and determinant
take values in $\mathbb T'$ for every $g\in G_F$. By the irreducibility of $\rhobar_f$ and Carayol's theorem \cite{MR1279611}, there is a representation
$$
\rho_{\mathbb T'}:G_F\to \GL_2(\mathbb T')
$$
with the trace and determinant at $\mathrm{Frob}_v$ for $v \not\in Q$ given by the images of $T_v$ and $\mathrm{Nm}_{F/\Q}(v) S_v$ respectively in $\mathbb{T}'$. Composition with the map $\mathbb{T}' \to \overline{\mathbb T}$ finishes the proof.
\end{proof}

Let $(\Lambda,\mathfrak m_\Lambda)$ be a commutative Artinian local
$\Fpbar$-algebra with residue field $\Fpbar$. Let
$
\rho\colon G_F\longrightarrow \GL_2(\Lambda)
$
be a continuous, totally odd representation such that
$\bar\rho:=\rho\bmod\mathfrak m_\Lambda$ is irreducible.
We extend \cite[Defn.~7.1.1]{DiamondSasaki} as follows.

\begin{definition}\label{defn:geom-modularity}
Let $\Sigma\subset\Omega_\infty$ have even cardinality. We say that
$\rho$ is \emph{geometrically $\Sigma$-modular of weight $(k,l)$}
if there exist
\begin{itemize}
\item a sufficiently small open compact subgroup
$U\subset G_\Sigma(\A^\infty)$, hyperspecial at $p$;
\item a finite set $Q$ of finite places of $F$ containing all places
above $p$ and all places $v$ such that
$\GL_2(\cO_{F,v})\not\subset\xi_\Sigma(U)$;
\item a maximal ideal
$\mathfrak m\subset\mathbb{T}_Q^{\mathrm{univ}}$ such that
$$
H^0(Y_U(G_\Sigma),\cL^{k,l})_{\mathfrak m}\neq 0;
$$
and
\item a local $W$-algebra homomorphism
$$
\lambda\colon
(\mathbb{T}_Q^{\mathrm{univ}})_{\mathfrak m}\longrightarrow \Lambda
$$
which factors through
$$
\operatorname{Im}\left(
(\mathbb{T}_Q^{\mathrm{univ}})_{\mathfrak m}
\longrightarrow
\End_{\Fpbar}\left(
H^0(Y_U(G_\Sigma),\cL^{k,l})_{\mathfrak m}
\right)
\right),$$
\end{itemize}
such that, for every $v\notin Q$, the representation $\rho$ is
unramified at $v$ and
$$
\det\left(X-\rho(\Frob_v)\right)
=
X^2-\lambda(T_v)X
+\mathrm{Nm}_{F/\Q}(v)\lambda(S_v).
$$
If $\Sigma=\varnothing$, we say simply that $\rho$ is
\emph{geometrically modular of weight $(k,l)$}.
\end{definition}

% Let $\rho \colon G_F \to \GL_2(\Fpbar)$ be an irreducible, continuous, totally odd representation. 
% We extend \cite[Defn.~7.1.1]{DiamondSasaki} as follows.

% \begin{definition}
% Let $\Sigma \subset \Omega_{\infty}$. We say that $\rho$ is
% \emph{geometrically $\Sigma$-modular of weight $(k,l)$} if there exist
% \begin{itemize}
% \item an open compact subgroup $U \subset G_{\Sigma}(\A^\infty)$, hyperspecial at $p$;
% \item a finite set $Q$ of finite places of $F$ containing all places above $p$ and all
% places $v$ such that $\GL_2(\cO_{F,v}) \not\subset \xi_{\Sigma}(U)$; and
% \item a nonzero $\bT^{\mathrm{univ}}_Q$-eigenform
% $f \in H^0(Y_U(G_{\Sigma}), \cL^{k,l})$,
% \end{itemize}
% such that, for each $v \not\in Q$, $\rho$ is unramified at $v$
% and the characteristic polynomial of $\rho(\Frob_v)$ is
% $$
% X^2 - a_v X + \mathrm{Nm}_{F/\Q}(v)\, d_v,
% $$ where $T_v f = a_v f$ and $S_v f = d_v f$.

% If $\Sigma=\varnothing$, we say simply that $\rho$ is
% \emph{geometrically modular of weight $(k,l)$}. In this case
% $G_{\Sigma}=G$, and the condition is equivalently that
% $\rho \cong \rhobar_f$ for some $\mathbb{T}^{\mathrm{univ}}_Q$-eigenform $f \in M_{k,l}(U)$.
% \end{definition}

Motivated by \cite[Conj.~7.3.1]{DiamondSasaki}, we define the
local-global compatibility condition that we will use.
For $v\mid p$, take $\cO$ as in \S\ref{sec:fields}
with $K=F_v$, enlarging the coefficient field so that
$\bar\rho_v := \bar\rho|_{G_{F_v}}$ takes values in $\GL_2(\F)$.
Let $R_{\rhobar_v}^{\square}$ denote the universal framed
deformation ring of this $\F$-valued representation over
$\cO$, and let
$$
R_{\rhobar_v}^{\square}
\twoheadrightarrow
R_{\rhobar_v}^{\mathrm{crys},(k,l)}
$$
denote its reduced $p$-torsion-free quotient
whose characteristic-zero points correspond to crystalline
representations with $\tau$-labelled Hodge--Tate weights
$$
(k_\tau+l_\tau-1,l_\tau),
\qquad \tau\in\Omega_v;
$$
see \cite[Cor.~2.7.7]{kisindefrings}.

\begin{definition}\label{defn:LGC}
Let $k,l\in\Z^\Omega$, let $v\mid p$, and suppose that either
\begin{itemize}
    \item $1\leq k_\tau\leq p+1$ for every $\tau\in\Omega_v$; or
    \item $k_\tau \geq 2$ and $pk_\tau \geq k_{\sigma^{-1}\tau}$ for every $\tau\in\Omega_v$. 
\end{itemize} Let
$\rho\colon G_F\to\GL_2(\Lambda)$ be geometrically $\Sigma$-modular of
weight $(k,l)$. We say that $\rho|_{G_{F_v}}$ satisfies
\emph{local-global compatibility in weight $(k,l)$} if the local
$\cO$-algebra homomorphism
$$
R_{\rhobar_v}^{\square}\longrightarrow \Lambda
$$
corresponding to $\rho|_{G_{F_v}}$ factors through
$R_{\rhobar_v}^{\mathrm{crys},(k,l)}$.
\end{definition}

% We say that $\rho|_{G_{F_v}}$
% satisfies \emph{local-global compatibility in weight $(k,l)$}
% if $\rho|_{G_{F_v}}$ admits a crystalline lift
% $$
% \widetilde{\rho}_v \colon G_{F_v} \to \GL_2(\Qpbar)
% $$
% whose $\tau$-labelled Hodge--Tate weights are
% $$
% \{k_{\tau}+l_{\tau}-1,\, l_{\tau}\}
% $$
% for every $\tau \in \Omega_v$. If moreover $1 \le k_{\tau} \le p+1$ for all $\tau \in \Omega$, and $\rho|_{G_{F_v}}$ satisfies
% local-global compatibility in weight $(k,l)$ for every place $v \mid p$, then
% we say that $\rho$ satisfies \emph{local-global compatibility at $p$ in weight $(k,l)$}.

% \begin{remark}
% The definition above differs from the conventions of
% \cite[Defn.~7.2.2, Conj.~7.3.1]{DiamondSasaki} because of a different
% normalization of Hecke operators, and from those of
% \cite[Defn.~6.2.2, Conj.~6.3.1]{DSr} because of a different normalization
% of Hodge--Tate weights.
% \end{remark}

\subsection{Parallel weight one}\label{subsec:parallel-wt-one}

For this section, fix $$k, l \in \Z^{\Omega} \qquad \text{and} \qquad v_0 \mid p$$ such that for each $\tau \in \Omega_{v_0}$, $k_{\tau} = 1$. By shrinking $U$ if necessary, we assume that $U = U(N)$ for some $N \geq 3$ and prime to $p$. 
Fix a maximal ideal $\mathfrak{m} \subset \mathbb{T}_Q^{\mathrm{univ}}$ such that there exists a nonzero eigenform $f \in M_{k, l}(U)$ on which $\mathbb{T}_Q^{\mathrm{univ}}$ acts via reduction mod $\mathfrak{m}$, and such that $\rhobar_f$ is (absolutely) irreducible.
Let $$\rho = \rho_\mathfrak{m}: G_F \to \GL_2(\overline{\mathbb{T}}),$$ where $\overline{\mathbb{T}}$ is the endomorphism subalgebra of $M_{k,l}(U)_{\mathfrak m}$ generated by $(\mathbb{T}_Q^{\mathrm{univ}})_{\mathfrak m}$. The main theorem for this section is the following.

\begin{theorem}\label{thm:parallel-wt-1}
    The representation $\rho|_{G_{F_{v_0}}}$ satisfies local-global compatibility in weight $(k, l)$.
\end{theorem}
The proof follows the strategy of \cite{DDW}, using the ``doubling map". Our arguments will use the operators $T_{v_0}$, $S_{v_0}$ and $S_{\pi_{v_0}}$ of \cite[\S6.6, \S6.7]{diamond2024compactifications}, where $$\pi_{v_0} \in F_{+}$$ is a fixed uniformizer at $v_0$ such that $\pi_{v_0} \cO_{F, p} = v_0 \cO_{F, p}$, together with the partial Frobenius operator $V_{v_0}$ of \cite[\S6.2]{diamond2023geometric}. However, we will need to modify the approach of \cite{DDW}, by using a variant of the argument of \cite[Thm.~10.7.1]{DiamondSasaki} in order to pass $\mathbb{T}^{\mathrm{univ}}_Q[T_{v_0}]$-equivariantly to modular forms of some parallel weight and prime-to-$v_0$ Iwahori level, where liftability to characteristic $0$ is available. We will describe this auxiliary space as well as define the operators $T_{v_0}$ and $S_{v_0}$ acting on it in \S\ref{subsubsec:mixed-Iwahori-lifting}.

For compatibility with the use of \cite[Thm.~10.7.1]{DiamondSasaki}, we record that the operator $T_{v_0}$ in \cite[\S6.6]{diamond2024compactifications} agrees with the one in \cite[\S9.7]{DiamondSasaki}, whenever both are defined. Indeed, write $T_{v_0}^{\mathrm{DS}}$ for the operator of \cite{DiamondSasaki} acting on $M_{k',\mathbf 0}(U)$ where $k'_{\tau}\geq 2$ for all $\tau \in \Omega$ and for $a \in \Z$, we write $\mathbf a$ for the constant tuple $(a)_{\tau\in\Omega}$.

Let
\begin{equation}\label{eqn:x}
    x \in (\mathbb A_F^{\infty,p})^\times
\end{equation}
be the prime-to-$p$ adelic component of the chosen uniformizer $\pi_{v_0}\in F_{+}$ at $v_0$. For $C=c_a=C(\mathfrak d^{-1}J_{a}^{-1},\mathfrak d^{-1},w_a,1)$,
let $J_1$, $w_1$, $\beta_1$, and
$
C_1=C(J_1,\mathfrak d^{-1},w_1,1)
$
be as in \cite[(10.9)]{DiamondSasaki}.
Since $J_{x^{-1}a}=\pi_{v_0}v_0^{-1}J_a$, the relation
$v_0J=\beta_1J_1$ gives
$
J_1=\pi_{v_0}\beta_1^{-1} \mathfrak d^{-1}J_{x^{-1}a}^{-1}.
$
The congruence defining $w_1$ identifies $C_1$ with
$c_{\pi_{v_0}\beta_1^{-1} x^{-1}a}=c_{x^{-1}a}$. 
Thus, for $g \in M_{k', \mathbf{0}}(U)$, the formula
$$
r_m^{c_a}(T_{v_0}^{\mathrm{DS}}g)=r_{\pi_{v_0} m}^{c_{x^{-1}a}}(g)
$$
from \cite[(10.9)]{DiamondSasaki} agrees with the expression for $r_m^{c_a}(T_{v_0} g)$ in \cite[Prop.~6.8.1]{diamond2024compactifications}, the second term of the latter vanishing since $k'_\tau\geq2$
for all $\tau\in\Omega_{v_0}$. Since this holds for arbitrary $a$, the $q$-expansion principle gives $T_{v_0}^{\mathrm{DS}}=T_{v_0}$. Thus, we use $T_{v_0}$ without further qualification. 

To distinguish the induced endomorphisms on the different spaces of modular forms appearing below, we use the following convention. If $M$ is such a space, write $$
T_{v_0}^M,\, S_{v_0}^M, \; S_{\pi_{v_0}}^M\in \operatorname{End}(M)
$$
for the endomorphisms induced by $T_{v_0}$, $S_{v_0}$ and $S_{\pi_{v_0}}$, respectively, whenever defined. For brevity, set $M({k'})=M_{k',\mathbf 0}(U)_{\mathfrak{m}}$ for all $k' \in \Z^{\Omega}$.
%Since $T_v^{M(k)}$, $\mathbb T_Q(M(k))$ commute with each other, we may, and do, replace $f$ with an eigenvector for $T_v^{M_k}$. 
With this notation in place, we next establish analogues of \cite[Prop.~2.5(i),(ii)]{DDW}.

\begin{lemma}\label{lem:support-vanishing}
Let $ g \in M(k)$ be nonzero, and let $\mathcal S$ be a set of cusps meeting every connected component of
$X_U(G)_{W}$. There exists a cusp
$C\in\mathcal S$ and an element $m\in (I_C)_+$ with $m\notin v_0 I_C$
such that $r_m^C(g)\ne 0$.
\end{lemma}

\begin{proof}
Suppose, for contradiction, that $r_m^C(g)=0$ for every
$C\in\mathcal S$ and every $m\in(I_C)_+$ with
$m\notin v_0I_C$. Fix $\tau\in\Omega_{v_0}$ and $C\in\mathcal S$. We consider the $q$-expansion of
$\Theta_\tau(g)$ at $C$ using \cite[Prop.~9.4.1]{DiamondSasaki}. For $m=0$ or $m \in v_0 I_C \cap (I_C)_{+}$, $\tau(m)=0$ in $\Fpbar$, so $r^{C}_m(\Theta_\tau(g)) = 0$. If $m\in (I_C)_+$ and $m\notin v_0 I_C$, then
$r_m^C(\Theta_\tau g)=0$ by assumption. Since $C$ was arbitrary, Lemma~\ref{lem:q-expansion} therefore gives
$\Theta_\tau(g)=0$. If $p>2$, this contradicts
Proposition~\ref{prop:ker-theta}, since $k_{\tau'}=1$
for every $\tau'\in\Omega_{v_0}$.

Suppose $p=2$. The proof of
Proposition~\ref{prop:ker-theta} gives
\[
g=\Bigl(\prod_{\tau'\in\Omega_{v_0}}\mathrm{Ha}_{\tau'}\Bigr)g_0,
\qquad g_0\in M_{k_0,\mathbf0}(U),
\]
where $(k_0)_{\tau'}=0$ for $\tau'\in\Omega_{v_0}$ and
$(k_0)_{\tau'}=k_{\tau'}$ otherwise. Hence, the operator $V_{v_0}$ of
\cite[\S6.2, (14)]{diamond2023geometric} is an injective
endomorphism of $M_{k_0,\mathbf0}(U)$. This space is finite-dimensional
\cite[\S7.2]{diamond2023geometric}, so $V_{v_0}$ is
surjective. Thus, $g_0$ lies in the image of $V_{v_0}^r$
for every $r\geq1$. The $q$-expansion formula in
\cite[\S8.3, (32)--(33)]{diamond2023geometric} therefore
gives, at every cusp $C$,
\[
r_m^C(g_0)=0 \qquad\text{if }m\notin v_0^rI_C.
\]
Every $m\in(I_C)_+$ lies outside $v_0^rI_C$ for
sufficiently large $r$, so all positive coefficients
of $g_0$ vanish. The Hasse invariants have $q$-expansion
$1$ by \cite[\S9.3]{DiamondSasaki}, so all positive
coefficients of $g$ vanish as well. By absolute irreducibility of $\rhobar_f$ and the argument in the proof
of \cite[Lem.~10.1.1]{DiamondSasaki}, the constant terms
of $g\in M(k)$ vanish at a set of cusps meeting every
connected component of $X_U(G)_W$. Therefore,
Lemma~\ref{lem:q-expansion} gives $g=0$, a contradiction.
\end{proof}

 Let $k_1$ be the weight $k + \sum_{\tau \in \Omega_{v_0}}k^{\mathrm{Ha}_{\tau}}$. We define a doubling map
 $$D_{v_0}: M(k)^{\oplus 2} \to M(k_1)$$ by $(g, h) \mapsto \mathrm{Ha}_{v_0} g  + V_{v_0}(h)$, where $\mathrm{Ha}_{v_0}$ is defined to be $\prod_{\tau \in \Omega_{v_0}} \mathrm{Ha}_{\tau}$.

\begin{proposition}\label{prop:doubling}
The following are true.
\begin{enumerate}
    \item The map $D_{v_0}$ is $\mathbb T_Q^{\mathrm{univ}}$-equivariant and injective.

    \item Setting $\lambda(\pi_{v_0}) = \prod_{\tau \in \Omega} \tau(\pi_{v_0})^{k_{\tau} -1}$, one has
    $$
    T_{v_0}^{M({k_1})}\circ D_{v_0}
    =
    D_{v_0}\circ
    \begin{pmatrix}
        T_{v_0}^{M(k)} & 1\\
        -\lambda(\pi_{v_0})S_{\pi_{v_0}} & 0
    \end{pmatrix}.
    $$
\end{enumerate}
\end{proposition}
\begin{proof}

Equivariance for $\mathbb{T}^{\mathrm{univ}}_Q$-action follows from equivariance of multiplication by $\mathrm{Ha}_{v_0}$ and of the partial
Frobenius operator $V_{v_0}$.
To see that $D_{v_0}$ is injective, let $g, h \in M(k)$. If $g \neq 0$, then by Lemma~\ref{lem:support-vanishing}, there exist $t \in (\AA^{\infty, p}_F)^{\times}$ and $m\in (I_{c_t})_+$ such that
$m\notin {v_0} I_{c_t}$ and $r_m^{c_t}(g)\ne0$.
Suppose that $D_{v_0}(g,h)=0$. Taking the
coefficient of $q^m$ in the $q$-expansion at $c_t$, and using that
$\mathrm{Ha}_{v_0}$ has $q$-expansion $1$ at every cusp \cite[\S9.3]{DiamondSasaki},
together with the $q$-expansion formula for $V_{v_0}$ \cite[(7)]{DSr}, gives
$$
0
=
r_m^{c_t}(D_{v_0}(g,h))
=
r_m^{c_t}(g)+r_{\pi_{v_0}^{-1}m}^{c_{xt}}(h).
$$
Here, as in \cite[(7)]{DSr}, the term $r_{\pi_{v_0}^{-1}m}^{c_{xt}}(h)$ is
understood to be zero unless $m\in {v_0}I_{c_t}$. Since our chosen $m$ is not
in ${v_0}I_{c_t}$, we get
$$
r_m^{c_t}(g)=0.
$$
This is a contradiction. Hence, $g=0$ and $V_{v_0}(h)=0$. Since the map $V_{v_0}$ is
injective, we get $h=0$.

It remains to prove (ii). We compare $q$-expansions at the cusps $c_t$.
By \cite[Prop.~6.8.1]{diamond2024compactifications}, for $g\in M(k)$,
$$
r_m^{c_t}(T_{v_0}^{M(k)}g)
=
r_{\pi_{v_0} m}^{c_{x^{-1}t}}(g)
+
\lambda(\pi_{v_0})r_{\pi_{v_0}^{-1}m}^{c_{xt}}(S_{\pi_{v_0}}g).
$$
while for $h\in M(k_1)$,
$$
r_m^{c_t}(T_{v_0}^{M(k_1)}h)=r_{\pi_{v_0} m}^{c_{x^{-1}t}}(h).
$$
Therefore, for $g\in M(k)$,
$$
\begin{aligned}
r_m^{c_t}(T_{v_0}^{M(k_1)}(\mathrm{Ha}_{v_0} g))
&=r_{\pi_{v_0} m}^{c_{x^{-1}t}}(g)\\
&=r_m^{c_t}(T_{v_0}^{M(k)}g)
-\lambda(\pi_{v_0})r_{\pi_{v_0}^{-1}m}^{c_{xt}}(S_{\pi_{v_0}}g)\\
&=r_m^{c_t}\bigl(\mathrm{Ha}_{v_0}(T_{v_0}^{M(k)}g)
      -V_{v_0}(\lambda(\pi_{v_0})S_{\pi_{v_0}}g)\bigr).
\end{aligned}
$$
Similarly, 
$$
\begin{aligned}
r_m^{c_t}(T_{v_0}^{M(k_1)}(V_{v_0} g))
&=r_{\pi_{v_0} m}^{c_{x^{-1}t}}(V_{v_0} g)\\
&=r_m^{c_t}(g)\\
&=r_m^{c_t}(\mathrm{Ha}_{v_0} g).
\end{aligned}
$$
The $q$-expansion principle gives
$$
T_{v_0}^{M(k_1)}(\mathrm{Ha}_{v_0} g)
=
\mathrm{Ha}_{v_0}(T_{v_0}^{M(k)}g)-V_{v_0}(\lambda(\pi_{v_0})S_{\pi_{v_0}}g)
$$
and
$$
T_{v_0}^{M(k_1)}(V_{v_0} g)=\mathrm{Ha}_{v_0} g,
$$ as desired.
\end{proof}

\subsubsection{Forms at partial Iwahori level}\label{subsubsec:mixed-Iwahori-lifting}

Denote by $\mathfrak{P}$ the product of all primes $v \neq v_0$ dividing $p$. 
% Let $$
% U^{(v_0)}=U^p\GL_2(\cO_{F_{v_0}})
% \prod_{\substack{v\mid p \\ v \neq v_0}}U_1(v),
% $$
% where
% $$
% U_1(v)=\left\{
% \begin{pmatrix}a&b\\c&d\end{pmatrix}\in\GL_2(\cO_{F_v}):
%  c,d-1\in v\cO_{F_v}\right\}.
% $$
Replacing $N$ by a prime-to-$p$ multiple, enlarging $Q$, and pulling back the forms under
consideration if necessary, we assume that $U=U(N)$ is $\mathfrak{P}$-neat in
the sense of \cite[\S4]{diamond2024compactifications}. 

For $\Lambda$ a $W$-algebra, let $Y_1(\mathfrak P)_\Lambda$ be the integral model of level
$U_1(\mathfrak P)$ constructed in
\cite[\S4.1]{diamond2024compactifications}, and base changed to $\Lambda$. Let
$$
\pi_\Lambda:Y_1(\mathfrak P)_\Lambda\longrightarrow Y_U(G)_\Lambda
$$
be the morphism forgetting the $U_1(\mathfrak P)$-level structure. The scheme $Y_1(\mathfrak P)_W$ is Cohen--Macaulay of relative
dimension $d$ over $W$; denote its relative dualizing sheaf by
$\cK_W$ and by $\cK_\Lambda$ the pullback of $\cK_W$ along $\Spec \Lambda \to \Spec W$.  If $\Lambda$ is Noetherian, $\cK_\Lambda$ is the relative dualizing sheaf of $Y_1(\mathfrak P)_\Lambda$ over $\Lambda$ by
\cite[Tags~\href{https://stacks.math.columbia.edu/tag/0BZV}{0BZV},\href{https://stacks.math.columbia.edu/tag/0BV8}{0BV8}]{stacks-project}. 

Let $j': Y_1(\mathfrak P)_W \into X_1(\mathfrak P)_W$ be the minimal compactification constructed in \cite[\S4.4]{diamond2024compactifications}. By its construction, there exists an extension $$\widetilde{\pi}_W \colon X_1(\mathfrak P)_W \to X_U(G)_W$$ of $\pi_W$. For a cusp $C = C(J, \mathfrak a, w, g)$ of $X_U(G)_W$, the connected components of $\widetilde{\pi}_W^{-1}C$ are described in \cite[\S4.5]{diamond2024compactifications}
as being parametrized by pairs $$(\mathfrak{f}, P), \quad \text{ where }\mathfrak P \subset \mathfrak f \subset \cO_F, \; P \in (J^{-1} \mathfrak a/ \mathfrak P J^{-1} \mathfrak a) \text{ and } \mathfrak f = \mathrm{Ann}_{\cO_F}P.$$ The completion of $X_1(\mathfrak P)_W$ along the component  corresponding to $(\mathfrak{f}, P)$ is a formal scheme over $\Spf \widehat{S}_{C}$ with global functions
$$ \cO'_{\mathfrak f}[[q^{\alpha}]]^{U_{N, +}}_{\alpha \in (\mathfrak f^{-1} I_C)_{+} \cup \{0\}},$$
where $U_{N, +}$ is as in \eqref{eqn:UN+} and $\Spec \cO'_{\mathfrak f}$ is the finite flat $W$-scheme representing $\cO_F$-generators of $\mu_p \otimes \mathfrak f  \mathfrak{a}^{-1}\mathfrak d^{-1}/ \mathfrak P \mathfrak{a}^{-1}\mathfrak d^{-1}$.

Let $m \in \Z_{>0}$. We follow \cite[\S6.3]{DiamondSasaki} in defining
$$
M_{m+2,\mathbf 0}(U_1(\mathfrak P);\Lambda)
=H^0\!\left(Y_1(\mathfrak P)_\Lambda,
\cK_\Lambda\otimes\pi_\Lambda^*\cL^{\mathbf m,\mathbf 1}_\Lambda\right),
$$
where 
$\cL^{\mathbf m,\mathbf 1}_\Lambda$ is the automorphic line bundle denoted $\cL^{\mathbf m,\mathbf 1}_{U, \Lambda}$ in \cite[\S.~3.2]{DiamondSasaki}.

\begin{remark}
    We have previously defined the line bundle $\cL^{k, l}$ on the special fiber $Y_U(G)$, for arbitrary $(k, l)$. Following \cite[\S3.1]{DiamondSasaki}, one can define a corresponding line bundle for arbitrary $W$-coefficients and sufficiently large $N$ for \textit{paritious} weights, i.e. weights $(k, l)$ such that $k_{\tau}+ 2 l_{\tau}$ is independent of $\tau$. In particular, the weight $(\mathbf a, \mathbf b)$ is paritious for $a, b \in \Z$.
\end{remark}

Exactly as in \cite[\S6.3]{DiamondSasaki}, 
$M_{m+2,\mathbf 0}(U_1(\mathfrak P);\Lambda)$ admits a $\mathbb{T}_Q^{\mathrm{univ}}$-action given by double coset operators.
 On $M_{m+2,\mathbf 0}(U_1(\mathfrak P);W[1/p])$, we follow \cite[\S10.7]{DiamondSasaki} in defining $T_{v_0}$ to be the
usual characteristic-zero Hecke operator associated to the double coset
$$
\left[U_1(\mathfrak P)
\begin{pmatrix} 1& 0 \\ 0 & \varpi_{v_0}
\end{pmatrix}
U_1(\mathfrak P)\right],
$$ where $\varpi_{v_0}$ is a finite id\'ele which is a uniformizer at $v_0$ and $1$ everywhere else. Similarly, let $S_{v_0}$ be the Hecke operator associated to $$
\left[U_1(\mathfrak P)
\begin{pmatrix}\varpi_{v_0}&0\\0&\varpi_{v_0}\end{pmatrix}
U_1(\mathfrak P)\right].
$$ Recall that the
map on modular forms induced by a double coset representative $g$ is obtained by pulling back along an isogeny and
multiplying by
$\left\lVert\det(g)\right\rVert$.

\begin{remark}
    The argument of \cite[\S6.3]{DiamondSasaki} applies verbatim to identify the space of automorphic forms of
weight $(\mathbf{m+2},\mathbf 0)$ and level $U_1(\mathfrak P)$ in the sense of
\cite[\S3.5]{DiamondSasaki} with
$M_{m+2,\mathbf 0}(U_1(\mathfrak P);\C)$, equivariantly for the actions of
$\mathbb{T}_Q^{\mathrm{univ}}$, $T_{v_0}$, and $S_{v_0}$ through the
corresponding double coset operators.
\end{remark}

For each cusp $C$ of $X_U(G)_W$, let $C'$ denote the unique boundary
component of $X_1(\mathfrak P)_W$ lying over $C$ and corresponding to the
pair $(\cO_F,0)$. On the associated toroidal formal chart, the finite
flat $\cO_F/\mathfrak P$-module scheme whose generator defines the
$U_1(\mathfrak P)$-structure is purely multiplicative; see the proof of \cite[Lem.~4.4.1]{diamond2024compactifications}.

Let $L$ denote the finite field extension of $W[1/p]$ over which $\mu_p$ splits. Then, $\cO'_{\cO_F} \otimes_{W} L \cong \prod_{\zeta_p} L$, where the product indexes over the $\cO_F/\mathfrak P$-generators $\zeta_p$ of $\mu_p(L) \otimes \mathfrak a^{-1}\mathfrak d^{-1}/ \mathfrak P \mathfrak a^{-1}\mathfrak d^{-1}$.
Thus, $C'_L$
is a union of disjoint copies of $\Spec L$ indexed by such $\zeta_p$. Consider the formal completion along the preimage of the component indexed by
$\zeta_p$ in the toroidal compactification of the $U_1(\mathfrak P)$-level Hilbert-Blumenthal moduli problem used in
\cite[\S4.3]{diamond2024compactifications}. The universal semi-abelian object on this completion is
obtained from a $U_0(\mathfrak P)$-level object independent of $\zeta_p$ by choosing
the generator $\zeta_p$ of its (multiplicative) $\mathfrak P$-subgroup.

\begin{proposition}\label{prop:mixed-Iwahori-lifting}
Let $k^\dagger\in\Z^\Omega$ satisfy $k^\dagger_\tau\ge2$ for every $\tau$ and
$k^\dagger_\tau=p$ for $\tau\in\Omega_{v_0}$. There exists an integer $m\gg0$ such that there exists a
finite free $W$-lattice stable under $\bT_Q^{\mathrm{univ}}[T_{v_0}, S_{v_0}]$-action
$$
\widetilde M_{m+2,\mathbf 0}(U_1(\mathfrak P);W)
\subset M_{m+2,\mathbf 0}(U_1(\mathfrak P);W[1/p]),
$$
along with a $\bT_Q^{\mathrm{univ}}[T_{v_0}]$-equivariant injection
\begin{equation}\label{eqn:mixed-Iwahori-lifting}
M_{k^\dagger,\mathbf 0}(U)
\hookrightarrow
\widetilde M_{m+2,\mathbf 0}(U_1(\mathfrak P);W)\otimes_W\Fpbar.
\end{equation}
\end{proposition}

\begin{proof}
Choose $n\gg0$ and set
$$
m=p-2+(p-1)n,
$$
with $m\ge k^\dagger_\tau+p-3$ for every $\tau$. For each $v\mid p$, choose
$\tau_{v,0}\in\Omega_v$ and let
$\tau_{v,i+1}=\sigma^{-1}\tau_{v,i}$. For $v\mid p$, write $f_v=|\Omega_v|$.  Let $r_v$ be the integer such that
$0\le r_v<p^{f_v}-1$ and
$$
r_v\equiv\sum_{i=0}^{f_v-1}
(m+2-k^\dagger_{\tau_{v,i}})p^{f_v-1-i}
\pmod{p^{f_v}-1}.
$$
Write
$$
r_v=\sum_{i=0}^{f_v-1}\kappa_{\tau_{v,i}}p^{f_v-1-i},
\qquad 0\le\kappa_{\tau_{v,i}}\le p-1,
$$
so that the $\kappa_{\tau_{v,i}}$ are not all $p-1$. For $v=v_0$, the sum
defining $r_v$ is $n(p^{f_{v_0}}-1)$, and hence
\begin{equation*}
\kappa_\tau=0\qquad(\tau\in\Omega_{v_0}).
\end{equation*}
Put $k'_\tau=m+2-\kappa_\tau$. The calculation in the proof of
\cite[Thm.~6.1.1]{DiamondSasaki} gives
$$
k'-k^\dagger=\sum_{\tau\in\Omega}n_\tau k^{\mathrm{Ha}_\tau}
\qquad(n_\tau\in\Z_{\ge0}).
$$
Multiplication by $\prod_{\tau}\mathrm{Ha}_{\tau}^{n_\tau}$ therefore gives a
$\bT_Q^{\mathrm{univ}}[T_{v_0}]$-equivariant injection
\begin{equation*}
M_{k^\dagger,\mathbf 0}(U)\hookrightarrow M_{k',\mathbf 0}(U).
\end{equation*}

As in the proof of \cite[Thm.~6.1.1]{DiamondSasaki}, after passing to a Hilbert--Blumenthal moduli cover of $Y_U(G)_{\Fpbar}$, the $\mathfrak P$-primary part of the relative Frobenius kernel of the universal abelian scheme defines a section at $U_0(\mathfrak P)$-level. Pulling back the image of this section to $U_1(\mathfrak P)$-level and descending gives a closed subscheme
$$i: Y^\mu_U \hookrightarrow Y_1(\mathfrak P)_{\Fpbar}.$$ 
As in \textit{loc. cit.}, we have
%Raynaud calculation in \textit{loc. cit.}, applied
%only at the primes dividing $\mathfrak P$, gives
$$
(\pi_{\Fpbar})_{*} i_*\cO_{Y^\mu}
\cong\bigoplus_a\cL^{a,\mathbf 0},
$$
where $a_\tau=0$ for $\tau\in\Omega_{v_0}$ and, for each
$v\mid\mathfrak P$, the integers $a_\tau$, $\tau\in\Omega_v$, lie in
$[0,p-1]$ and are not all $p-1$; see also \cite[\S5.1]{diamond2025trace}. Thus the summand indexed by
$\kappa$ occurs. 

For $m$ sufficiently large, the remainder of the proof of
\cite[Thm.~6.1.1]{DiamondSasaki} applies verbatim, with
$U_1(\mathfrak P)$ in place of $U_1(p)$. The vanishing of $R^{1}(\pi_W)_{*}\cK_W$ required in the arguments follows from
\cite[Thm.~5.3, Cor.~5.9]{diamond2025trace}.
Thus, there is a $\bT_Q^{\mathrm{univ}}$-equivariant injection
$$
M_{k',\mathbf 0}(U)
\hookrightarrow
M_{m+2,\mathbf 0}(U_1(\mathfrak P);W)\otimes_W\Fpbar.
$$

In order to define $\widetilde{M}_{m+2, \mathbf{0}}(U_1(\mathfrak P); W)$, we will use $q$-expansions for $U_1(\mathfrak P)$-level forms with $L$-coefficients, where, as before, $L$ is the extension of $W[1/p]$ over which $\mu_p$ splits. 
Exactly as explained in the proof of \cite[Thm.~10.7.1]{DiamondSasaki}, the completion of $j_{*}'(\cK_{W} \otimes_{\cO_{Y_{1}(\mathfrak P)}} \pi^{*}_W \cL_W^{\mathbf m, \mathbf 1})$ at $C'$, denoted $Q^{m+2, 0}_{C'}$, is canonically isomorphic to $$ \Hom_{W}(\cO'_{\cO_F}, D^{\mathbf{m+2}, \mathbf 0}) \otimes_W \widehat{S}_C$$ as a module over the completed local ring at $C'$, which is isomorphic to $\cO'_{\cO_F} \otimes_{W} \widehat{S}_C$. Thus, if $h \in M_{m+2, \mathbf{0}}(U_1(\mathfrak P); L)$, its  image in $Q^{m+2, 0}_{C'} \otimes_W L$ is uniquely of the form 
$$
\sum_{\alpha\in(I_C)_+\cup\{0\}}
r_{\alpha}^{C'}(h)q^\alpha,
$$  where $r_{\alpha}^{C'}(h) \in \oplus_{\zeta_p} (D^{\mathbf{m+2}, \mathbf{0}} \otimes_{W} L)$ for each $\alpha$.

Let $\cS$ be the set of all the cusps of $X_{U}(G)_W$. We define $\widetilde{M}_{m+2, \mathbf{0}}(U_1(\mathfrak P); W)$ to be the preimage of $\oplus_{C \in \cS} Q^{m+2, 0}_{C'}$ in $M_{m+2, \mathbf{0}}(U_1(\mathfrak P); L)$ under the natural map to $\oplus_{C \in \cS}Q^{m+2, 0}_{C'}\otimes_W L$. This is a 
$\mathbb{T}^{\mathrm{univ}}_Q$-stable $W$-lattice as in the proof of \cite[Thm.~10.7.1]{DiamondSasaki}, and we claim that it is also stable under $T_{v_0}$-action. To see this, we first compute $r_{\alpha}^{C'}(T_{v_0}h)$ for $C=C(J,\mathfrak a,w,g)$, exactly as in the proof of \cite[Prop.~9.5.1]{DiamondSasaki}.
 Choose fixed strict ideal
class representatives $J_1,J_2$ and elements $\beta_1,\beta_2\in F_+^\times$
such that
$$
v_0J=\beta_1J_1
\qquad\text{and}\qquad
v_0^{-1}J=\beta_2J_2.
$$
For $i=1,2$, let
$$
s_i:\cO_F/N\cO_F\xrightarrow{\sim}
N^{-1}J_i^{-1}\mathfrak a/J_i^{-1}\mathfrak a
$$
be the fixed isomorphism associated to $(J_i,\mathfrak a)$. Choose $w_1$ and $w_2$ so
that
$
\beta_1\varpi_{v_0}^{-1}ws(1) \equiv w_1 s_1(1)$ in $N^{-1}J_1^{-1}\mathfrak a/J_1^{-1}\mathfrak a$ and $
\beta_2\varpi_{v_0}ws(1) \equiv w_2 s_2(1)$ in $N^{-1}J_2^{-1}\mathfrak a/J_2^{-1}\mathfrak a$.
Set
$
C_i=C(J_i,\mathfrak a,w_i,g)
$.
We find
\begin{equation}\label{eqn:Tp-expansion}
    r_{\alpha}^{C'}(T_{v_0}h)= r_{\beta_1 \alpha}^{C'_1}(h) + \mathrm{Nm}_{F/\Q}(v_0) r_{\beta_2 \alpha}^{C'_2}(S_{v_0}h)
\end{equation}
where  we take $r_{\beta_2 \alpha}^{C'_2} = 0$ if $\beta_2 \alpha \not\in I_{C_2}$.

Thus, the stability of $\widetilde{M}_{m+2, \mathbf{0}}(U_1(\mathfrak P); W)$ under $T_{v_0}$-action will follow once we show its stability under $S_{v_0}$-action. The isogeny underlying (the unnormalized) $S_{v_0}$ is an isomorphism on the
$v$-primary part for every $v\mid\mathfrak P$, and hence carries the Iwahori
structures at these primes unchanged. The calculation of
\cite[\S6.7]{diamond2024compactifications} therefore applies directly to the toroidal charts associated to the $C'$. In weight $(\mathbf{m+2},\mathbf 0)$, the morphism on the integral
automorphic line bundle induced by this isogeny is divisible by
$\operatorname{Nm}_{F/\Q}(v_0)^2$, since
$(m+2)|\Omega_{v_0}|
\geq 2|\Omega_{v_0}|
$. Thus, (the normalized) $S_{v_0}$ stabilizes $\widetilde{M}_{m+2, \mathbf{0}}(U_1(\mathfrak P); W)$. Furthermore, for $h$ in this lattice, the mod $p$ reduction of \eqref{eqn:Tp-expansion} is
$$r_{\alpha}^{C'}(T_{v_0}h) \equiv r_{\beta_1 \alpha}^{C'_1}(h) \mod p.$$

The rest of the argument in the proof of \cite[Thm.~10.7.1]{DiamondSasaki} applies verbatim to give the desired statement.
\end{proof}

\begin{proof}[Proof of Theorem~\ref{thm:parallel-wt-1}]
We first reduce to the case $l=\mathbf 0$. By \cite[\S1.3]{DSr}, choose a
continuous character $\smash{\chi:G_F\to\Fpbar^\times}$ such that the idelic character
$\xi$ associated to $\chi$ via class field theory satisfies
$$
\xi|_{\cO_{F_v}^\times}
=
\prod_{\tau\in\Omega_v}\tau^{l_\tau}
$$
for every $v\mid p$. By the proof of \cite[Prop.~6.4.2(1)]{DSr},
$\chi\otimes\rho_\mathfrak{m}$ is geometrically modular of weight $(k,\mathbf 0)$.
Moreover, by the proof of \cite[Prop.~6.4.2(2)]{DSr},
$\rho_\mathfrak{m}|_{G_{F_{v_0}}}$ satisfies local-global compatibility in weight $(k,l)$
if and only if $(\chi\otimes\rho_\mathfrak{m})|_{G_{F_{v_0}}}$
satisfies local-global compatibility in weight $(k,\mathbf 0)$. 
We therefore replace $\rho_{\mathfrak m}$ by
$\chi\otimes\rho_{\mathfrak m}$ and assume that $l=\mathbf 0$. With this assumption, local-global compatibility at $v_0$ is equivalent to saying that
$\rho_{\mathfrak m}|_{G_{F_{v_0}}}$ is unramified. Multiplication by
partial Hasse invariants induces
$\smash{\mathbb{T}_Q^{\mathrm{univ}}}$-equivariant injections, so,
after replacing $k$ by
$\smash{k+n\sum_{\tau\notin\Omega_{v_0}}k^{\mathrm{Ha}_\tau}}$
for a suitable $n\in\Z_{\geq0}$, we may also assume
$k_\tau\geq2$ for every $\smash{\tau\notin\Omega_{v_0}}$.

Denoting the space 
$\widetilde M_{m+2,\mathbf 0}(U_1(\mathfrak P);W)_{\mathfrak{m}}$ of Proposition~\ref{prop:mixed-Iwahori-lifting} simply as $\widetilde{M}$, we let $\overline{P}(X)$ be the characteristic polynomial of the endomorphism of $\widetilde{M}\otimes_W \Fpbar$ induced by $T_{v_0}$. Write
$$
\overline P(X)=\overline P_0(X) X^a,
\qquad
\overline P_0(0)\ne0.
$$
By Hensel's Lemma, the characteristic polynomial of $T^{\widetilde{M}}_{v_0}$ admits a factorization
$
P(X)=P_0(X)P_1(X)
$
where
$$
P_0(X)\equiv \overline P_0(X) \pmod p,
\qquad
P_1(X)\equiv X^a \pmod p.
$$
Since the reductions of $P_0$ and $P_1$ are coprime, they generate the unit
ideal in $W[X]$. Thus there exist $A(X),B(X)\in W[X]$ such that
$
A(X)P_0(X)+B(X)P_1(X)=1.
$
Together with Cayley--Hamilton, this gives
$$
\widetilde M
=
\ker P_0(T^{\widetilde{M}}_{v_0})\oplus\ker P_1(T_{v_0}^{\widetilde M}),$$ where the two summands reduce mod $p$ to $\ker \overline{P}_0(T^{\widetilde{M} \otimes \Fpbar}_{v_0})$ and $\ker \overline P_1(T_{v_0}^{\widetilde M \otimes \Fpbar})$ respectively. Both summands are also stable under the actions of $\mathbb T_Q^{\mathrm{univ}}$ and $S_{v_0}$, since these operators commute with $T_{v_0}$. The action of $T_{v_0}$ is invertible on the first summand, and nilpotent on the reduction mod $p$ of the second. We set
$$
N=\ker P_0(T^{\widetilde{M}}_{v_0}), \qquad \overline{N} = N \otimes_{W} \Fpbar.$$

Let
$$\mathbb T'
=
\operatorname{Im}\left(
(\mathbb T_Q^{\mathrm{univ}})_{\mathfrak m}
\longrightarrow
\End_W(N)
\right)$$
and let $\widetilde{\mathbb T}$ be the $W$-subalgebra of $\End_W(N)$ generated
by $\mathbb T'$, $T_{v_0}^N$, and $S_{v_0}^N$. We have
$\smash{T_{v_0}^N\in\widetilde{\mathbb T}^\times}$. The argument
in the proof of Theorem~\ref{thm:Hecke-valued-Galois}, applied to $N$, shows that
$$
\mathbb T'\otimes_W\Qpbar
\cong\prod_\lambda\Qpbar,
%\mathbb T'[1/p]=\prod_\lambda K_\lambda
$$
%for finite extensions $K_\lambda/W[1/p]$, 
where $\lambda$ runs over the distinct
$\mathbb T_Q^{\mathrm{univ}}$-(necessarily cuspidal) eigensystems occurring in $N\otimes_W\Qpbar$. Each $\lambda$-eigenspace is preserved under the action of $T_{v_0}^N$ and $S_{v_0}^N$.
Since $v_0$ does not divide the level $U_1(\mathfrak P)$, the nonzero
$\GL_2(\cO_{F_{v_0}})$-fixed space of the component at $v_0$ of a cuspidal automorphic representation contributing to $N\otimes_W\Qpbar$ is one-dimensional by
\cite[Ch.~I, \S3, Lem.~3.9]{JacquetLanglands}. Thus,
by strong multiplicity one, the operators $T_{v_0}^N$ and $S_{v_0}^N$ act by
scalars on each $\lambda$-eigenspace, defining an extension of 
$\lambda$ to $\smash{\widetilde{\mathbb T}}$, which we continue to denote by $\lambda$. 
Consequently,
$$
\widetilde{\mathbb T}\otimes_W\Qpbar
=\mathbb T'\otimes_W\Qpbar.
$$
Comparing dimensions over $W[1/p]$, we obtain
$\widetilde{\mathbb T}[1/p]=\mathbb T'[1/p]$.
% In particular, after base changing to a finite extension of $W[1/p]$ if necessary,
% $$
% T_{v_0}^N,\ S_{v_0}^N\in\mathbb T'[1/p],
% $$
% and therefore
% $
% \widetilde{\mathbb T}[1/p]=\mathbb T'[1/p].
% $

For each $\lambda$, choose a characteristic-zero eigenform occurring in the
corresponding eigenspace. By
\cite[Thm.~(A)]{Carayol} and
\cite[Thm.~2]{taylor1989galois}, it has an associated Galois representation
$$
\rho_\lambda:G_F\longrightarrow\GL_2(\Qpbar)
$$
such that, for every $v\notin Q$, the representation $\rho_\lambda$ is unramified at
$v$ and
$$
\det\bigl(X-\rho_\lambda(\Frob_v)\bigr)
=
X^2-\lambda(T_v)X+
\mathrm{Nm}_{F/\Q}(v)\lambda(S_v).
$$
Define
$$
t(g)=\bigl(\operatorname{tr}\rho_\lambda(g)\bigr)_\lambda,
\qquad
d(g)=\bigl(\det\rho_\lambda(g)\bigr)_\lambda.
$$
These are continuous functions from $G_F$ to $\mathbb T'\otimes_W\Qpbar$, such that for each $v \not\in Q$, $t(\Frob_v) = T_{v}^{N}$ and $d(\Frob_v) = \mathrm{Nm}_{F/\Q}(v)S_v^N$ belong to $\mathbb{T}'$, whose image in $\mathbb T'\otimes_W\Qpbar$ is closed.
%which is finite over $W$ and hence closed in $\mathbb T'[1/p]$.
Chebotarev density and continuity therefore imply that
$$
t(g),d(g)\in\mathbb T'
$$
for every $g\in G_F$. 

Consider the polynomial
$$
X^2-T_{v_0}^N X+
\mathrm{Nm}_{F/\Q}(v_0)S_{v_0}^N
\in\widetilde{\mathbb T}[X].
$$
Since $T_{v_0}^N$ is a root of this polynomial mod $p\widetilde{\mathbb T}$ and the derivative evaluated at 
$T_{v_0}^N$ equals $T_{v_0}^N \in \widetilde{\mathbb T}^{\times}$, Hensel's lemma
gives a unique $\alpha\in\widetilde{\mathbb T}^\times$ such that
$$
\alpha^2-T_{v_0}^N\alpha+
\mathrm{Nm}_{F/\Q}(v_0)S_{v_0}^N=0
$$
and
$$
\alpha\equiv T_{v_0}^N\pmod{p\widetilde{\mathbb T}}.
$$
%Consequently, the reduction of $\alpha$ restricts to $\mathcal U$ on $V$. 
Since $T_{v_0}^N$ acts invertibly on $N$,
$\lambda(T_{v_0}^N)$ is a $p$-adic unit for every $\lambda$.
Thus $\lambda(\alpha)$ is the unique unit root of
$
X^2-\lambda(T_{v_0}^N)X+
\mathrm{Nm}_{F/\Q}(v_0)\lambda(S^N_{v_0}).
$
The automorphic representation associated to $\lambda$ admits a
$v_0$-stabilization with $U_{v_0}$-eigenvalue $\lambda(\alpha)$;
see the proof of \cite[Prop.~3.4.4]{bergdall2024p}. The main theorem of \cite{skinner2009note} then implies that $\rho_\lambda|_{G_{F_{v_0}}}$ contains a one-dimensional unramified
subrepresentation on which geometric Frobenius acts by $\lambda(\alpha)$, as explained in the proof of \cite[Thm~10.7.1]{DiamondSasaki}.

Fix a geometric Frobenius element $\Phi\in G_{F_{v_0}}$. In a basis whose first
vector spans this unramified subrepresentation, for every $h\in I_{v_0}$ we have
$$
\rho_\lambda(\Phi)-\lambda(\alpha)I_2
=
\begin{pmatrix}
0&*\\
0&*
\end{pmatrix}, \qquad
\rho_\lambda(h)-\det(\rho_\lambda(h))I_2
=
\begin{pmatrix}
1-\det(\rho_\lambda(h))&*\\
0&0
\end{pmatrix}.
$$
It follows that
$$
\bigl(\rho_\lambda(\Phi)-\lambda(\alpha)I_2\bigr)
\bigl(\rho_\lambda(h)-\det(\rho_\lambda(h))I_2\bigr)=0.
$$
Multiplying on the left by $\rho_\lambda(g)$ and taking traces gives
$$
\operatorname{tr}\rho_\lambda(g\Phi h)
-\det(\rho_\lambda(h))\operatorname{tr}\rho_\lambda(g\Phi)
=
\lambda(\alpha)\bigl(
\operatorname{tr}\rho_\lambda(gh)
-\det(\rho_\lambda(h))\operatorname{tr}\rho_\lambda(g)
\bigr)
$$
for every $g\in G_F$ and $h\in I_{v_0}$. Taking the product over $\lambda$ gives
the identity
\begin{equation}\label{eqn:trace}
t(g\Phi h)-d(h)t(g\Phi)
=
\alpha\bigl(t(gh)-d(h)t(g)\bigr)
\end{equation}
in $\widetilde{\mathbb T}[1/p]$. Every term in
\eqref{eqn:trace} belongs to $\widetilde{\mathbb T}$, and
$\widetilde{\mathbb T}$ is $p$-torsion-free, so the identity already holds in
$\widetilde{\mathbb T}$.

We identify $$V:= D_{v_0}\bigl(M(k)^{\oplus2}\bigr) \subset M(k_1)$$ with $M(k)^{\oplus2}$ using the $\mathbb T_Q^{\mathrm{univ}}$-equivariant injectivity of $D_{v_0}$. Proposition~\ref{prop:doubling} shows that the action of $T_{v_0}$ on $V$ is given by the endomorphism 
$$
\mathcal U
=
\begin{pmatrix}
T_{v_0}^{M(k)} & 1\\
-\lambda(\pi_{v_0})S_{\pi_{v_0}}^{M(k)} & 0
\end{pmatrix}.
$$
Since $\lambda(\pi_{v_0})S_{\pi_{v_0}}^{M(k)}$ is an automorphism,
$\mathcal U$ is invertible. Therefore, under \eqref{eqn:mixed-Iwahori-lifting},  $V$ can be viewed as a subspace of $\overline{N}$. 
Reduction modulo $p$ followed by restriction to $V$ identifies the image of
$\mathbb T'$ with the diagonal copy of $\overline{\mathbb T}$ in
$\End_{\Fpbar}(M(k)^{\oplus2})$. Moreover, the reductions of $t$ and $d$ agree
with the trace and determinant of $\rho_{\mathfrak m}$, because they do for
every $\Frob_v$ with $v\notin Q$ by
Theorem~\ref{thm:Hecke-valued-Galois}. Since the reduction of $\alpha$ restricts to
$\mathcal U$ on $V$, reducing \eqref{eqn:trace} and restricting to $V$
gives
\begin{equation}\label{eqn:trace-id}
    \operatorname{tr}\rho_{\mathfrak m}(g\Phi h)
-\det(\rho_{\mathfrak m}(h))
 \operatorname{tr}\rho_{\mathfrak m}(g\Phi)=
\mathcal U\bigl(
\operatorname{tr}\rho_{\mathfrak m}(gh)
-\det(\rho_{\mathfrak m}(h))
 \operatorname{tr}\rho_{\mathfrak m}(g)
\bigr)
\end{equation}
in $\End_{\Fpbar}(V)$. In $\End_{\Fpbar}(V)$, one has, furthermore,
$$
\overline{\mathbb T}\cap\mathcal U \overline{\mathbb T}=0.
$$
Indeed, if $a,b\in\overline{\mathbb T}$ satisfy $a=\mathcal U b$, then
$$
\begin{pmatrix}
a&0\\
0&a
\end{pmatrix}
=
\begin{pmatrix}
T_{v_0}^{M(k)}&1\\
-\lambda(\pi_{v_0})S_{\pi_{v_0}}^{M(k)}&0
\end{pmatrix}
\begin{pmatrix}
b&0\\
0&b
\end{pmatrix}
=
\begin{pmatrix}
T_{v_0}^{M(k)}b&b\\
-\lambda(\pi_{v_0})S_{\pi_{v_0}}^{M(k)}b&0
\end{pmatrix}.
$$
The upper-right entry gives $b=0$, and then $a=0$. The two sides of \eqref{eqn:trace-id} therefore vanish. In particular,
$$
\operatorname{tr}\rho_{\mathfrak m}(gh)
=
\det(\rho_{\mathfrak m}(h))
\operatorname{tr}\rho_{\mathfrak m}(g)
$$
for every $g\in G_F$ and $h\in I_{v_0}$. Fixing $h\in I_{v_0}$, we have
$$
\operatorname{tr}\left(
\rho_{\mathfrak m}(g)
\bigl(
\rho_{\mathfrak m}(h)
-\det(\rho_{\mathfrak m}(h))I_2
\bigr)
\right)=0
$$
for every $g\in G_F$. The $\overline{\mathbb T}$-submodule of $M_2(\overline{\mathbb T})$ generated
by the matrices $\rho_{\mathfrak m}(g)$ reduces modulo the maximal ideal of
$\overline{\mathbb T}$ to the $\Fpbar$-span of the matrices $\rhobar_f(g)$, where $f \in M(k)$ is an eigenform on which $\mathbb{T}^{\mathrm{univ}}_Q$ acts via reduction mod $\mathfrak{m}$. Since $\rhobar_f$ is
irreducible, Burnside's theorem gives
$$
\operatorname{span}_{\Fpbar}\{\rhobar_f(g):g\in G_F\}
=
M_2(\Fpbar).
$$
Nakayama's lemma therefore shows that the matrices
$\rho_{\mathfrak m}(g)$ generate $M_2(\overline{\mathbb T})$ as a $\overline{\mathbb T}$-module.
Since the trace pairing on $M_2(\overline{\mathbb T})$ is perfect, it follows that
$$
\rho_{\mathfrak m}(h)
=
\det(\rho_{\mathfrak m}(h))I_2.
$$
Taking determinants gives
$
\det(\rho_{\mathfrak m}(h))
=
\det(\rho_{\mathfrak m}(h))^2.
$
The determinant is a unit, so it equals $1$. Hence
$
\rho_{\mathfrak m}(h)=I_2
$
for every $h\in I_{v_0}$, and
$\rho_{\mathfrak m}|_{G_{F_{v_0}}}$ is unramified.
\end{proof}

\subsection{General weight}\label{subsec:general-wt}
Assume $p\geq7$ and fix a place $v_0\mid p$.
As above, let $(\Lambda,\mathfrak m_\Lambda)$ be a
commutative Artinian local $\Fpbar$-algebra with residue
field $\Fpbar$, and let $\rho:G_F\to\GL_2(\Lambda)$ be
continuous and totally odd, with irreducible reduction
modulo $\mathfrak m_\Lambda$.

\begin{hypothesis}\label{assume:lgc-regular}
For every weight $(k',l')$ with
$2\leq k'_\tau\leq p+1$ for every $\tau\in\Omega_{v_0}$,
there exists a tuple $m\in\Z_{\geq0}^{\Omega}$,
constant on each $\Omega_w$ for $w\mid p$ and zero on
$\Omega_{v_0}$, with the following property.
If $\rho$ is geometrically $\Sigma$-modular of weight
$(k'+(p-1)m,l')$ for some $\Sigma\subset\Omega_{v_0}$
of cardinality $0$ or $2$, then the map
$R_{\bar\rho_{v_0}}^{\square}\to\Lambda$ defined by
$\rho|_{G_{F_{v_0}}}$ factors through
\[
\left(
R_{\bar\rho_{v_0}}^{\mathrm{crys},(k',l')}/p
\right)_{\red}.
\]
\end{hypothesis}

Factorization through the reduced special fiber is stronger
than Definition~\ref{defn:LGC} for nonreduced coefficient
rings; the conditions agree for $\Lambda = \Fpbar$.
As explained in the Introduction, we believe it should be possible to establish Hypothesis~\ref{assume:lgc-regular} by combining the methods of \cite{DedingSiqi1,DedingSiqi2} with Taylor--Wiles--Kisin patching, together with \emph{ad hoc} arguments to remove the Taylor--Wiles hypothesis. This would yield unconditional versions of the results below.

% \begin{hypothesis}\label{assume:lgc-regular}

% The following implication holds for every weight $(k',l')$
% with $2\leq k'_\tau\leq p+1$ for all $\tau\in\Omega$.
% If $\rho$ is geometrically $\Sigma$-modular of weight
% $(k',l')$ for some $\Sigma\subset\Omega_\infty$ with
% $|\Sigma|\in\{0,2\}$, then, for every $v\mid p$, the map
% $R_{\bar\rho_v}^{\square}\to\Lambda$
% defined by $\rho|_{G_{F_v}}$ factors through
% \[
% \left(R_{\bar\rho_v}^{\mathrm{crys},(k',l')}/p\right)_{\red}.
% \]
% \end{hypothesis}

\begin{theorem}\label{thm:lgc-general-weight}
Fix a weight $(k,l)$ with $1\leq k_\tau\leq p+1$
for every $\tau\in\Omega_{v_0}$, and take
$\overline{\mathbb T}$ and $\rho_{\mathfrak m}$ as in
Theorem~\ref{thm:Hecke-valued-Galois}.
Assume Hypothesis~\ref{assume:lgc-regular} for
$\Lambda=\overline{\mathbb T}$ and
$\rho=\rho_{\mathfrak m}$.
Then $\rho_{\mathfrak m}|_{G_{F_{v_0}}}$ satisfies
local-global compatibility in weight $(k,l)$.
% unless there are
% $\tau\in\Omega_v$ and an integer 
% $2\leq e<|\Omega_v|$
% such that
% \begin{equation}\label{eq:lgc-exceptional-weight}
% \begin{gathered}
% k_\tau=1,\qquad k_{\sigma\tau}\in\{1,p+1\},\\
% k_{\sigma^{-r}\tau}=p\quad(1\leq r<e),\qquad
% k_{\sigma^{-e}\tau}=p+1.
% \end{gathered}
% \end{equation}
% If this condition holds, the morphism
% \[
% \Spec\overline{\mathbb T}\longrightarrow
% \Spec(R_{\bar\rho_v}^{\square}/p)
% \]
% defined by $\rho_{\mathfrak m}|_{G_{F_v}}$
% factors through a closed subscheme with the same
% underlying closed subset as
% \[
% \Spec\left(R_{\bar\rho_v}^{\mathrm{crys},(k,l)}/p\right).
% \]
% This subscheme is generically reduced
% and can be chosen to depend only on $\bar\rho_v$
% and $(k_\tau,l_\tau)_{\tau\in\Omega_v}$; in particular,
% this choice is independent of the prime-to-$p$ level.
\end{theorem}

\begin{proof}
We use the following consequence of
Hypothesis~\ref{assume:lgc-regular}.
If $\rho_{\mathfrak m}$ is geometrically $\Sigma$-modular
of weight $(k',l')$, where $\Sigma\subset\Omega_{v_0}$
has cardinality $0$ or $2$ and
$2\leq k'_\tau\leq p+1$ for every $\tau\in\Omega_{v_0}$,
then the map
$R_{\bar\rho_{v_0}}^\square\to\overline{\mathbb T}$
factors through
$\left(R_{\bar\rho_{v_0}}^{\mathrm{crys},(k',l')}/p\right)_{\red}$.
Indeed, choose $U'\subset G_\Sigma(\A^\infty)$
as in Definition~\ref{defn:geom-modularity},
and $m$ for $(k',l')$ as in the hypothesis.
Since $m$ is constant on each $\Omega_w$, multiplication by
$\prod_{\tau\notin\Omega_{v_0}}\mathrm{Ha}_\tau^{m_\tau}$
induces a Hecke-equivariant injection
(see \cite[Prop.~3.10]{micolet})
\[
H^0(Y_{U'}(G_\Sigma),\cL^{k',l'})
\hookrightarrow
H^0(Y_{U'}(G_\Sigma),\cL^{k'+(p-1)m,l'}).
\]
Thus $\rho_{\mathfrak m}$ is geometrically
$\Sigma$-modular of weight $(k'+(p-1)m,l')$,
and the hypothesis gives the claimed factorization.

If $k_\tau\geq2$ for every $\tau\in\Omega_{v_0}$,
taking $(k',l')=(k,l)$ and $\Sigma=\varnothing$
in this observation proves local-global compatibility
for $\rho_{\mathfrak m}|_{G_{F_{v_0}}}$ in weight $(k,l)$.
If $k_\tau=1$ for every $\tau\in\Omega_{v_0}$,
local-global compatibility follows from
Theorem~\ref{thm:parallel-wt-1}.
We may therefore assume that $k_\tau=1$ for some,
but not all, $\tau\in\Omega_{v_0}$.

% Otherwise, we first make the weight regular outside $\Omega_v$ without
% changing it on $\Omega_v$.
% For $\tau\in\Omega\smallsetminus\Omega_v$ with $k_\tau=1$,
% use multiplication by $\mathrm{Ha}_\tau$ if $\sigma\tau=\tau$.
% Otherwise, use multiplication by $\mathrm{Ha}_{\sigma\tau}$ when
% $k_{\sigma\tau}\geq3$, and $\Theta_{\sigma\tau}$ when
% $k_{\sigma\tau}\leq2$.
% These maps are Hecke-equivariant and injective by
% \S\ref{subsec:automorphic-weight-shifting} and
% Proposition~\ref{prop:ker-theta}; each reduces the number
% of entries equal to $1$ and preserves the bounds on $k$.
% Repeating gives a weight regular outside $\Omega_v$ in which
% $\rho_{\mathfrak m}$ is geometrically modular.
% Retain the notation $(k,l)$ for this weight.
% If it is regular on $\Omega_v$ as well, apply
% Hypothesis~\ref{assume:lgc-regular} with $\mathfrak b=0$.
% Henceforth, some, but not all, entries of $k$ on $\Omega_{v_0}$
% equal $1$.

Put $f=|\Omega_{v_0}|\geq2$ and enumerate the embeddings as
$\kappa_0,\ldots,\kappa_{f-1}$ with
$\kappa_{i+1}^p=\kappa_i$.
Set $\kappa_{i+f}=\kappa_i$ for $i\in\Z$, and put
\[
\ru_i=(k_{\kappa_i}+l_{\kappa_i}-1,l_{\kappa_i}),
\qquad u_i=k_{\kappa_i}-1.
\]
We use the Emerton--Gee stacks with $K=F_{v_0}$.
If the morphism $\Spec\overline{\mathbb T}\to\cX_2$
defined by $\rho_{\mathfrak m}|_{G_{F_{v_0}}}$ factors through
$\cX^{\ru}_{\red}$, then this representation satisfies
local-global compatibility in weight $(k,l)$,
by \cite[Prop.~4.8.10]{EGmoduli}.

\par\smallskip
\noindent\textit{Choice of regularization operators.}
We construct a transverse family of regularization operators
for $\sigma(\ru)$ taking it to non-Steinberg true Serre weights.

In a sequence of operations $\mu_{i_1},\mu_{i_2},\ldots$,
each valid on the Hodge type obtained from $\ru$ by the
preceding operations, no index can occur twice.
Indeed, suppose $\mu_i$ is the first operation to occur twice.
Its first application makes the difference between the
Hodge--Tate weights at $i+1$ equal to $p$.
Only $\mu_{i+1}$ can decrease it, by $1$, and it occurs
at most once before the second $\mu_i$.
Thus the second application cannot be valid.
Every such sequence has length at most $f$.

Choose such a sequence of maximum length, and take its
composition as the first member of the family.
This factorization is in normal form.
The resulting Hodge type is regular.
Otherwise, it would be regular at some index $i$ and
irregular at $i+1$, since the two Hodge--Tate weights
are distinct at some index.
We could then append $\mu_i$, contradicting the choice
of the sequence.
If $\mu_i$ is the final operation, the difference at $i$
in the resulting Hodge type lies in $[1,p-1]$, so the
corresponding Serre weight is non-Steinberg.
The factorization contains $\mu_a$ whenever $u_{a+1}=0$,
since only $\mu_a$ can make the Hodge type regular at
$a+1$ in such a sequence.

We construct the next member using the following construction.
Given an irregular $p$-bounded Hodge type, choose an
index $i$ at which it is irregular.
Apply $\mu_{i-1}$ if its Hodge--Tate weights at $i-1$
differ by at least $2$, and $\theta_{i-1}$ otherwise.
The Hodge type obtained is regular at $i$ and $i-1$,
and unchanged at all other indices; its two weights
at $i-1$ differ by an integer in $[1,p-1]$.
Each operation reduces the number of irregular indices.
Repeating with the Hodge type obtained therefore gives
a regular Hodge type after finitely many operations, such that the associated Serre weight is non-Steinberg.
With $\ru$ as the initial Hodge type, choose a sequence
of operations as above and include its composition
in the family.
This factorization has no factor at $a$ whenever $u_{a+1}>0$,
since regularity at $a+1$ is preserved throughout.

Next, for each $a$ with $u_{a+1}=0$ and $2\leq u_a\leq p-1$, we construct a member by
applying $\theta_a$ to $\ru$ and, if the Hodge type obtained
is irregular, apply the preceding construction to it.
The associated Serre weight is non-Steinberg unless
$u_a=p-1$ and $u_b=p$ for every
$b\not\equiv a,a+1\pmod f$.
In that case, use instead
$\theta_{a+1}\circ\nu_{a+1}$ if $f>2$, and $\nu_{a+1}$ if $f=2$.
These give regular Hodge types with non-Steinberg Serre
weights, and their factorizations have no factor at $a$.

Finally, for each $a$ with $u_{a+1}=0$ and $u_{a}\in\{0,p\}$,
we construct a member whose factorization has no factor
at $a$.
Starting with $\ru$, proceed as follows.
\begin{enumerate}
\item If $u_r=0$ for some $a+1<r<a+1+f$ with
$u_j=1$ for $a+1<j<r$, apply $\mu_j$ for $a+1<j<r$
in decreasing order of $j$.
The Hodge type obtained is irregular at $a+2$, so apply
$\theta_{a+1}$.
\item If $u_{a+2}=p$, apply $\theta_{a+1}\circ\nu_{a+1}$.
\item If $u_{a+2}=p-1$ and there is an index $r$ with
$a+2<r<a+1+f$, $u_r=0$ and $u_j=1$ for $a+2<j<r$,
apply $\mu_j$ for $a+2<j<r$ in decreasing order of $j$,
followed by $\theta_{a+2}$.
The Hodge--Tate weights at $a+2$ now differ by $p$,
so apply $\theta_{a+1}\circ\nu_{a+1}$.
\item The remaining case is $0<u_{a+2}<p$.
As long as the Hodge type is irregular at some $s\ne a+1$,
choose such an $s$ and apply $\mu_{s-1}$ or $\theta_{s-1}$
as prescribed above.
Throughout, the Hodge--Tate weights at $a+2$ differ
by an integer in $[1,p-1]$.
Once the Hodge type is regular away from $a+1$,
apply $\nu_{a+1}$ as the final operation.
\end{enumerate}
In the first three cases, if the Hodge type obtained is irregular,
choose $s$ such that it is irregular at $s$ and apply a valid
operation $\mu_{s-1}$ or $\theta_{s-1}$.
Repeat until the Hodge type is regular.
Regularity at $a+1$ is preserved, so $s\ne a+1$ and no
factor at $a$ is introduced.
The fourth case also uses no factor at $a$.
In all four cases, the two Hodge--Tate weights at $a+1$ in the final Hodge type differ
by $1$ or $2$, so the associated Serre weight is
non-Steinberg.

Put these factorizations in normal form using the changes
in the proof of Theorem~\ref{thm:normal-form-existence},
which introduce no factors at new indices.
To check transversality, consider an index $a$ at which
every factorization has a factor.
Since we constructed a factorization with no factor at $a$
whenever $u_{a+1}>0$ or $u_a\in\{0,p\}$, we must have $u_{a+1}=0$ and $1\leq u_a\leq p-1$. Moreover, the first factorization contains $\mu_a$.
If $u_a\geq2$, we constructed a member with $\theta_a$
applied first.
The subsequent operations preserve regularity of the
Hodge type at $a$, so no factor at $a-1$ occurs.
The changes used to put this factorization in normal form
leave $\theta_a$ unchanged.
If $u_a=1$, every factor at $a$ is $\mu_a$ or $\theta_a$,
by Lemma~\ref{lem:normal-weight-shifts}(iv).
Thus the family is transverse.
Since the first factorization contains only factors $\mu_r$,
the first operator satisfies neither condition~\textup{(i)}
nor~\textup{(ii)} of Theorem~\ref{thm:transverse-weight-shifts}
for any tuple of the form \eqref{eq:bad-interval}.
Writing $w_1,\ldots,w_n$ for the family, we obtain
\begin{equation}\label{eq:hecke-complete-intersection}
\bigcap_{\epsilon=1}^n\cX(w_\epsilon(\sigma(\ru)))
=\cX^{\ru}_{\red}.
\end{equation}

\par\smallskip
\noindent\textit{Deduction of local-global compatibility.}
Put $R=R_{\bar\rho_{v_0}}^\square/p$, with the map
$R\to\overline{\mathbb T}$ defined by $\rho_{\mathfrak m}|_{G_{F_{v_0}}}$.
The universal framed deformation modulo $p$ defines a morphism
$\Spf R\to\cX_2$. By the proofs of \cite[Prop.~4.8.10, Lem.~A.30]{EGmoduli}
and base change modulo $p$, we have
\[
\Spf R\times_{\cX_2}\cX^\ru
\cong \Spf(R_{\bar\rho_{v_0}}^{\mathrm{crys},(k,l)}/p).
\]
When this pullback is nonempty, its projection to the mod $p$ fiber
of $\cX^\ru$ is versal by \cite[Prop.~4.8.10]{EGmoduli} and base change.
Since this fiber is an algebraic stack of finite type over $\cO/p$
by \cite[Thm.~4.8.12]{EGmoduli}, we may then choose, by Artin approximation,
a smooth chart $V$ and a point $x\in V$ over $\bar\rho_{v_0}$ such that
the induced map from $\Spf\widehat{\cO}_{V,x}$ identifies with this
versal morphism.

Define $I\subset R$ by
\[
\Spf(R/I)
= \Spf R\times_{\cX_2}\cX^\ru_{\red}
\cong (\Spf R\times_{\cX_2}\cX^\ru)
      \times_{\cX^\ru}\cX^\ru_{\red}.
\]
Then
\begin{equation}\label{eq:lgc-reduced-crystalline-ring}
R/I=\left(R_{\bar\rho_{v_0}}^{\mathrm{crys},(k,l)}/p\right)_{\red}.
\end{equation}
Indeed, if $\Spf R\times_{\cX_2}\cX^\ru$ is empty, both sides are zero.
Otherwise, the inverse image of $\cX^\ru_{\red}$ in $V$ is $V_{\red}$
by smoothness, so $R/I=\widehat{\cO}_{V_{\red},x}$. Since $\cO_{V,x}$
is excellent, $\widehat{\cO}_{V_{\red},x}=(\widehat{\cO}_{V,x})_{\red}$.

For each $\epsilon$, let $I_\epsilon\subset R$ be the ideal defining
$\Spf R\times_{\cX_2}\cX(w_\epsilon(\sigma(\ru)))$.
The same argument gives the corresponding identification for $R/I_\epsilon$.
The scheme-theoretic intersection in \eqref{eq:hecke-complete-intersection}
gives $I=\sum_{\epsilon=1}^n I_\epsilon$, so it remains to show that
each $I_\epsilon$ maps to zero in $\overline{\mathbb T}$.

Fix $\epsilon$ and follow the sequence of elementary
operations chosen in the construction of $w_\epsilon$.
Replace each $\mu_i$ by multiplication by $\mathrm{Ha}_{\kappa_i}$
and each $\theta_i$ by $\Theta_{\kappa_i}$.
These maps are Hecke-equivariant and injective by
\S\ref{subsec:automorphic-weight-shifting} and
Proposition~\ref{prop:ker-theta}.
If the sequence contains no $\nu_i$, then
$\rho_{\mathfrak m}$ is geometrically modular of a
weight $(k',l')$ such that $2\leq k'_\tau\leq p+1$
for every $\tau\in\Omega_{v_0}$ and the Serre weight
associated to the Hodge type
$\bigl(k'_{\kappa_i}+l'_{\kappa_i}-1,l'_{\kappa_i}\bigr)_i$
is $w_\epsilon(\sigma(\ru))$.
The observation at the start of the proof and
\cite[Prop.~4.8.10]{EGmoduli} then imply that
$I_\epsilon$ maps to zero.

Otherwise, the sequence contains a single $\nu_q$,
either immediately followed by $\theta_q$ or applied last.
Apply the maps on modular forms corresponding to the
operations preceding $\nu_q$ in the chosen sequence,
and write $(\widetilde k,\widetilde l)$ for the resulting weight.
Put $M=M_{\widetilde k,\widetilde l}(U)_{\mathfrak m}$
and $J=\{\kappa_q\}$.
If $\nu_q$ is followed by $\theta_q$ in this sequence, then
$$\widetilde k_{\kappa_q}=1, \quad \widetilde k_{\kappa_{q+1}}=p+1.$$
Theorem~\ref{thm:pushfwd-sheaf} shows that every form in $M$
vanishes on $Y_J$.
Division by $\mathrm{Ha}_{\kappa_q}$ followed by $\Theta_{\kappa_q}$
is injective by Proposition~\ref{prop:ker-theta},
and induces $\theta_q\circ\nu_q$ on virtual Serre weights
by Lemma~\ref{lem:interchanging-weight-shifts}(iv).
Apply the maps corresponding to any remaining operations
in the chosen sequence, and write $(k',l')$ for the resulting weight. Then $2\leq k'_\tau\leq p+1$ for every $\tau\in\Omega_{v_0}$. Thus, $I_\epsilon$ maps to zero.

Suppose now that $\nu_q$ is applied last. Then
\[
\widetilde k_{\kappa_q}=1,\qquad
2\leq\widetilde k_{\kappa_{q+1}}\leq p,\qquad
2\leq\widetilde k_{\kappa_i}\leq p+1
\quad\text{for } i\not\equiv q,q+1\pmod f.
\]
Theorem~\ref{thm:aut-nu} gives a Hecke-equivariant injection
from $M$ into either $M_{k',l(1)'}(U)_{\mathfrak m}$ or
$H^0(Y_{U_{IJ}}(G_{IJ}),\cL^{k',l(0)'})_{\mathfrak m}$,
where $\Sigma_{IJ}=\{\kappa_q,\kappa_{q+1}\}$ and
the weights $(k',l(a)')$ are obtained from
$(\widetilde k,\widetilde l)$ as defined in that theorem.
In either case, $2\leq k'_\tau\leq p+1$
for every $\tau\in\Omega_{v_0}$.
For $a=0,1$, the Serre weight associated to the Hodge type
$\bigl(k'_{\kappa_i}+l(a)'_{\kappa_i}-1,
l(a)'_{\kappa_i}\bigr)_i$
is $w_\epsilon(\sigma(\ru))$.
The observation at the start of the proof therefore
shows that $I_\epsilon$ maps to zero.
\end{proof}

\begin{theorem}\label{thm:lgc-residual}
Let $\rho:G_F\to\GL_2(\Fpbar)$ be continuous, irreducible
and totally odd. Assume Hypothesis~\ref{assume:lgc-regular}
for $\Lambda=\Fpbar$ and $\rho$.
If $\rho$ is geometrically modular of a weight $(k,l)$
with $1\leq k_\tau\leq p+1$ for every
$\tau\in\Omega_{v_0}$, then
$\rho|_{G_{F_{v_0}}}$ satisfies local-global compatibility
in weight $(k,l)$.
\end{theorem}

% \begin{theorem}\label{thm:lgc-residual}
% Let $\rho:G_F\to\GL_2(\Fpbar)$ be continuous, irreducible
% and totally odd. Assume Hypothesis~\ref{assume:lgc-regular}
% for $\Lambda=\Fpbar$ and $\rho$.
% If $\rho$ is geometrically modular of a weight $(k,l)$
% with $1\leq k_\tau\leq p+1$ for every $\tau\in\Omega$,
% then $\rho|_{G_{F_v}}$ satisfies local-global compatibility
% in weight $(k,l)$ for every $v\mid p$.
% \end{theorem}

\begin{proof}
Choose $U,Q,\mathfrak m$ and
$\lambda \colon (\bT_Q^{\mathrm{univ}})_{\mathfrak m}\to\Fpbar$
as in Definition~\ref{defn:geom-modularity}.
Repeat the proof of Theorem~\ref{thm:lgc-general-weight},
using $\lambda$ in place of the quotient homomorphism
to $\overline{\mathbb T}$ and $\rho$ in place of
$\rho_{\mathfrak m}$.
\end{proof}

\bibliographystyle{math}
\bibliography{reverse}
\end{document}